\documentclass[11pt]{article}

\renewcommand{\baselinestretch}{1.2}
\usepackage{authblk}
\usepackage{floatrow}
\usepackage{amsmath,amsthm,amssymb,amsfonts}
\usepackage{xcolor}
\usepackage{graphicx,tikz,caption,subfig}
\usepackage{float}
\usepackage[shortlabels]{enumitem}
\usepackage{needspace}
\definecolor{sectionink}{HTML}{183950}
\definecolor{runningink}{HTML}{335568}
\definecolor{accentink}{HTML}{13645F}
\newtheoremstyle{articlethm}{9pt plus 1pt minus 1pt}{5pt plus 1pt minus 1pt}
  {\itshape}{}{\bfseries\color{sectionink}}{.}{.5em}{}
\theoremstyle{articlethm}
\usepackage[hidelinks]{hyperref}
\hypersetup{
  pdftitle={A proof of Bouchet's 6-flow conjecture},
  pdfauthor={Miaomiao Han, Jiaao Li, You Lu, Rong Luo},
  pdfkeywords={signed graph, nowhere-zero flow, integer lifting, boundary values, matching}
}
\ifdefined\DeclareFontFamilySubstitution
  \IfFileExists{ts1lmr.fd}{\DeclareFontFamilySubstitution{TS1}{cmr}{lmr}}{}
\fi

\usetikzlibrary{arrows,positioning}
\tikzset{
  vertex/.style={circle,draw,fill=black,minimum size=3pt,inner sep=0pt},
  edge line/.style={line width=.9pt},
  negative edge/.style={line width=.9pt,dash pattern=on 2.8pt off 1.8pt}
}
\newtheorem{theorem}{Theorem}[section]

\newtheorem{lemma}[theorem]{Lemma}

\newcommand{\Z}{\mathbb{Z}}

\newcommand{\JCTB}{{\it J. Combin. Theory Ser. B}}

\newcommand{\DM}{{\it Discrete Math.}}

\newcommand{\ElecCom}{{\it Electron. J. Combin.}}

\newtheorem{proposition}[theorem]{Proposition}
\newtheorem{corollary}[theorem]{Corollary}

\newcommand{\F}{\mathbb{F}}

\usepackage{fancyhdr}
\fancypagestyle{articlepages}{%
  \fancyhf{}
  \fancyhead[L]{\small\color{runningink}\itshape Bouchet's $6$-flow conjecture}
  \fancyhead[R]{\small\sffamily\color{accentink}\nouppercase{\rightmark}}
  \fancyfoot[C]{\small\bfseries\color{sectionink}\thepage}
  }
\renewcommand{\sectionmark}[1]{\markboth{}{Section \thesection}}
\renewcommand{\subsectionmark}[1]{\markright{Section \thesubsection}}
\makeatletter
\renewcommand*\@pnumwidth{2.12em}
\renewcommand*\@tocrmarg{3.0em}
\renewcommand{\@maketitle}{%
  \newpage\null\vskip-.75em%
  \begin{center}{\LARGE\bfseries\color{sectionink}\@title\par}%
  \ifx\@author\@empty\else\vskip.7em{\large\@author\par}\fi
  \end{center}\vskip.2em}
\renewcommand*\l@section[2]{\addpenalty{-300}\vskip3.8pt plus .2pt
  \begingroup\color{sectionink}\bfseries\@dottedtocline{1}{0em}{2.5em}{#1}{\bfseries #2}\endgroup\nobreak}
\renewcommand*\l@subsection{\@dottedtocline{2}{2.5em}{3.55em}}
\newcommand{\tocnext}{\clearpage\thispagestyle{plain}\noindent
  {\large\bfseries\color{sectionink} Contents\quad\normalfont\small\itshape (continued)\par}\vspace{4pt}}
\renewcommand\tableofcontents{%
  \par\medskip\pdfbookmark[1]{Contents}{contents}%
  \noindent{\large\bfseries\color{sectionink} Contents\par}\vspace{4pt}%
  \begingroup\renewcommand{\baselinestretch}{1}\fontsize{10.25}{12.65}\selectfont
  \setlength{\parindent}{0pt}\setlength{\parskip}{0pt}%
  \@starttoc{toc}\endgroup}
\renewcommand\section{\keepstart{7}\@startsection{section}{1}{\z@}%
  {-3.1ex plus -.6ex minus -.15ex}{1.55ex plus .2ex}%
  {\normalfont\Large\bfseries\raggedright\color{sectionink}}}
\renewcommand\subsection{\keepstart{6}\@startsection{subsection}{2}{\z@}%
  {-2.75ex plus -.4ex minus -.15ex}{1.2ex plus .15ex}%
  {\normalfont\large\bfseries\raggedright\color{sectionink}}}
\makeatother
\newcommand{\contentsgroup}[1]{\par\addvspace{5pt}%
  {\color{accentink}\sffamily\bfseries\small #1\par}\nobreak}
\newcommand{\proofstage}[1]{\par\keepstart{4}\addvspace{.7\baselineskip}%
  \noindent\textcolor{sectionink}{\bfseries #1}\enspace\ignorespaces}
\hypersetup{linktoc=all,bookmarksopen=true,bookmarksopenlevel=1,bookmarksnumbered=true}
\setlist{topsep=4pt plus 1pt,partopsep=1pt,parsep=2pt,itemsep=3pt}
\makeatletter
\newcommand{\keepstart}[1]{\par\if@nobreak\else\needspace{#1\baselineskip}\fi}
\makeatother
\AddToHook{env/theorem/before}{\keepstart{5}}
\AddToHook{env/lemma/before}{\keepstart{5}}
\AddToHook{env/proposition/before}{\keepstart{5}}
\AddToHook{env/corollary/before}{\keepstart{5}}
\AddToHook{env/claim/before}{\keepstart{4}}
\AddToHook{env/proof/before}{\keepstart{3}}
\AtBeginDocument{%
  \abovedisplayskip=8pt plus 2pt minus 2pt
  \belowdisplayskip=8pt plus 2pt minus 2pt
  \abovedisplayshortskip=3pt plus 2pt
  \belowdisplayshortskip=5pt plus 2pt minus 1pt}
\begin{document}
\title{A proof of Bouchet's $6$-flow conjecture}
\author{Miaomiao Han,\quad Jiaao Li,\quad You Lu,\quad Rong Luo}
\date{}
\maketitle

\begin{abstract}
We prove Bouchet's $6$-flow conjecture that every flow-admissible signed graph admits a nowhere-zero $6$-flow.

\end{abstract}
\tableofcontents
\clearpage
\pagestyle{articlepages}
\addtocontents{toc}{\protect\contentsgroup{I. Reduction and integer lifting}}
\section{Introduction}\label{sec1}
All graphs considered in this paper are finite and may have loops and parallel edges.
A \emph{signed graph} $(G,\sigma)$ consists of a graph $G$ and a mapping
$\sigma:E(G)\to\{1,-1\}$. In an integer flow, the contributions of the two ends
of an edge $e$ are $a$ and $-\sigma(e)a$ for some integer $a$, and the sum of
the contributions at each vertex is zero. A flow is \emph{nowhere-zero} if
$a\ne0$ for each edge. A signed graph is \emph{flow-admissible} if it admits
a nowhere-zero integer flow. A nowhere-zero $6$-flow ($6$-NZF for short)
is an integer flow such that $1\le |a|\le5$ for each edge. For convenience,
a $6$-flow always means a $6$-NZF unless otherwise specified.

Seymour~\cite{seymour} proved that every bridgeless graph admits a nowhere-zero
$6$-flow. In 1983, Bouchet~\cite{bouchet} extended the notion of integer flows
to signed graphs and conjectured that every flow-admissible signed graph
admits a nowhere-zero $6$-flow. DeVos, Li, Lu, Luo, Zhang and Zhang~\cite{devos}
proved that every flow-admissible signed graph admits a nowhere-zero
$11$-flow. DeVos, Nurse and \v{S}\'amal~\cite{dns} proved that every
$3$-edge-connected flow-admissible signed graph admits a nowhere-zero
$8$-flow. Nurse~\cite{nurse} proved that every flow-admissible cyclically
$5$-edge-connected cubic signed graph admits a nowhere-zero $6$-flow. Recently, Han, Li, Luo and Zhou~\cite{hllz} improved this bound to $9$, and  Echeverr\'{\i}a and Henderschedt~\cite{eh} further
proved that every flow-admissible signed graph admits a nowhere-zero $8$-flow.

The main result of this paper is the following.

\begin{theorem}\label{r1.1}
Every flow-admissible signed graph admits a nowhere-zero $6$-flow.
\end{theorem}

A flow-admissible signed graph may contain bridges. For example, two negative
loops joined by a positive edge admit a flow with values $1$ and $-1$ on the
loops and absolute value $2$ on the joining edge. Let $e=uv$ be a bridge of a
flow-admissible signed graph $(G,\sigma)$. Summing the vertex equations
on one side of $e$, we see that the contribution of $e$ is even, since
each negative edge on this side contributes twice its value. Hence the
absolute value on $e$ in a $6$-flow is either $2$ or $4$.

In fact, it follows from Theorem~\ref{r1.1} that any $a\in\{\pm2,\pm4\}$
can be prescribed as the contribution of $e$ at $u$. To see this, take
three copies of the component of $G-e$ containing $u$ and join a new
vertex $x$ to the three copies of $u$ by positive edges. The resulting
signed graph is flow-admissible. Indeed, restrict a nowhere-zero integer
flow of $(G,\sigma)$ to this component, retaining the contribution of $e$
at $u$, and multiply the three copies of this flow by $1,1,-2$,
respectively. By Theorem~\ref{r1.1}, the resulting graph admits a
$6$-flow. Since the three edges incident with $x$ are bridges, their
contributions at $x$ are even and sum to zero. Thus their absolute values
are $2,2,4$ in some order. Choosing a suitable copy and negating the flow
if necessary, we obtain the prescribed contribution $a$ at $u$. Similarly,
we obtain the contribution $-\sigma(e)a$ at $v$ on the other side of $e$.
The two flows together with a $6$-flow on each of the remaining components
give the desired $6$-flow of $(G,\sigma)$.

\subsection{The cubic case and the bridge tree}\label{sec:bridges}
We first reduce Theorem~\ref{r1.1} to the cubic case.
\begin{theorem}[Cubic equivalence]\label{r:cubic}
The following statements are equivalent.
\begin{enumerate}[(i)]
\item Every flow-admissible signed graph admits a $6$-NZF.
\item Every flow-admissible signed cubic graph admits a $6$-NZF.
\end{enumerate}
\end{theorem}
\begin{proof}
The implication (i)$\Rightarrow$(ii) is immediate.
For the converse work componentwise. An isolated vertex needs no
assignment. On a connected $2$-regular component, flow-admissibility
forces a balanced circuit, which admits a flow of magnitude one.
A flow-admissible graph has no vertex of degree one. On every
remaining component apply Lemma~\ref{ext:cub} and then \textup{(ii)}.
\end{proof}
It remains to prove \textup{(ii)}. The cubic graph may have bridges.

Keep a severed edge end as a \emph{port}, counted in the degree and
in the vertex equation. Call a graph with no ports \emph{closed}.
A \emph{circuit} is a connected $2$-regular graph. It is negative if the product of
its edge signs is $-1$. A signed graph is balanced if it contains no negative
circuit. In order to deal with bridges, we shall prove the following stronger
result for bridgeless cubic graphs with ports in Section~\ref{sec23}.

\begin{theorem}\label{r23.1}
Let $K$ be a connected bridgeless signed graph, cubic counting its $p$ ports.
\begin{enumerate}[(i)]
\item If $p=0$ and $K$ is flow-admissible, then $K$ has a $6$-flow.
\item If $p\ge1$, assume that $K$ is unbalanced when $p=1$. Any contribution in $\{\pm2,\pm4\}$ prescribed at one port extends to a $6$-flow in which all ports are even.
\end{enumerate}
\end{theorem}

\begin{proof}[Deduction of Theorem~\ref{r1.1} from Theorem~\ref{r23.1}]
By Theorem~\ref{r:cubic} we may work in a connected flow-admissible
cubic graph. If it is bridgeless, apply (i). Otherwise delete all
bridges and retain their ends as ports. Every surviving edge lies on
a circuit, and contracting the resulting components gives a tree.
A component with one port is unbalanced. Otherwise switch it positive
and sum the vertex equations of a nowhere-zero integer flow to force
zero on its unique bridge.

Root the tree at any leaf and prescribe $2$ at its port. Apply (ii)
from the root outwards. If a parent assigns $b$ to a bridge $f$,
prescribe $-\sigma(f)b$ at the child. This is in $\{\pm2,\pm4\}$
and is the child's only prescription, so all the flows fit together.
\end{proof}

\subsection{Outline of the proof}

It remains to prove Theorem~\ref{r23.1}. In the above proof, when a component
is considered, only one contribution has been prescribed. For a $2$-edge-cut,
the two contributions may both have been prescribed, and they need not extend.
Consider two vertices joined by a positive and a negative edge, with
one port at each vertex. For port contributions $a,b$ the absolute
values on the two edges are
\[
                 \tfrac12|a+b|,\qquad \tfrac12|a-b|.
\]
Thus neither $(1,1)$ nor $(1,-1)$ extends. On the other hand, if
$|a|=3$ and $|b|\in\{1,5\}$, then both edge values are nonzero and
have absolute value at most four, regardless of the signs of $a$ and $b$.

\paragraph{Two-edge-cuts.}
Accordingly, we distinguish two types of odd values, namely, those of
absolute value three and those of absolute value one or five. We call the
latter \emph{units}. Consider a chain of $s$ two-port pieces as in
Section~\ref{sec5}. By alternating the two types, we may prescribe values
of the same type at its ends if $s$ is even, and of different types if $s$
is odd. The signs of the prescribed values are arbitrary.

Contract each of the remaining components to a vertex and replace
each chain joining two such components by an edge. A chain returning
to the same component gives a loop. Let $Q$ be the resulting multigraph.
Let $L$ be an inclusion-maximal even edge set of $Q$. Then $E(Q)-L$
induces a forest, since otherwise a circuit in the complement could be
added to $L$. We first choose the odd types simultaneously at the ends
of the chains corresponding to the edges of $L$. For the remaining chains we use
even values. Starting at a root of each tree, we need to prescribe only
one even value at each subsequent component, keeping the odd types fixed.
This is precisely condition (R) in Section~\ref{sec6}.
The use of an even subgraph and its complementary forest is motivated by
the work of Echeverr\'{\i}a and Henderschedt~\cite{eh}.

\paragraph{Lifting a modular flow.}
A starting point of our proof is the balanced nowhere-zero
$\Z_2\times\Z_3$-flow of DeVos et al.~\cite{devos}. Identify this group
with $\Z_6$. For each nonzero residue $r\in\{1,\ldots,5\}$, the two
possible integer representatives are $r$ and $r-6$. If the sum of the
positive representatives at a vertex is $6b$, then precisely $b$ of them
must be decreased by six. The choices at the two ends of an edge agree
on a negative edge and are complementary on a positive edge. This leads
to the factor criterion in Theorem~\ref{r3.1}.

For a closed $3$-edge-connected signed graph, if the modular flow in
Lemma~\ref{r2.2} cannot be lifted, then there are at least six pairwise
disjoint and nonadjacent unbalanced sets by Lemma~\ref{r3.2} and Corollary~\ref{r3.3}. Each has boundary weight four. In particular, if such a set has
four outgoing edges, all four have to be units. Thus it suffices to give
one of these edges an even residue or the residue three to exclude this
set. We say that the set is \emph{protected}.

\paragraph{Three-edge-cuts and four-port shores.}
At a nontrivial $3$-edge-cut we consider an inclusion-minimal nonsingleton shore,
called a leaf. In some cases we can replace the leaf by a vertex after
fixing the signs at its three incidences. In the other cases we need
the lists of integers in condition (L) of Section~\ref{sec4}. To see
how four ports arise, delete a terminal of a leaf. Two old ports remain
and two new ports are obtained. The equation at the deleted terminal
determines one new contribution once the other is chosen. Hence it is
important to determine which pairs of contributions can be realized
simultaneously at the two new ports. This is the purpose of
Sections~\ref{sec7} and~\ref{sec8}.

\paragraph{Organization of the paper.}
In Section~\ref{sec9}, we deal with leaves containing no two vertex-disjoint
negative circuits. In Section~\ref{sec10}, we give a parity criterion for
the graph remaining after the deletion of a circuit. The four-port result
is proved in Sections~\ref{sec11}--\ref{sec15} and is applied in
Sections~\ref{sec16}--\ref{sec18} to obtain the even and mixed lists at a
leaf. Sections~\ref{sec19} and~\ref{sec20} deal with a marked terminal
and the opening of an edge, respectively. We collect the required
extension results in Section~\ref{sec21} and prove (R) in Section~\ref{sec22}.
Finally, in Section~\ref{sec23}, we apply these results and
Lemma~\ref{r6.1} to complete the proof of Theorem~\ref{r23.1}.
%%%%%%%%%%%%%%%%%%%%%%%%%%%%%%%%%%%%%%%%%%%%%
\section{Notation and preliminary results}\label{sec2}
Both ends of a loop are counted in the degree and in the vertex equation. Switching a vertex negates all its contributions and reverses the signs of its nonloop edges. Switching a spanning forest positive shows that a graph is balanced precisely when it switches to an all-positive graph.

For a signed graph $G$ let $\nu(G)$ denote the maximum number of vertex-disjoint negative circuits. Two disjoint vertex sets are \emph{nonadjacent} if no edge joins them.

A \emph{link} joins two vertices. When taking an induced subgraph, retain the ends of the cut edges as ports. For $Y\subseteq V(H)$ let $\delta_H(Y)$ be the set of edges with exactly one end in $Y$ and let
\[
d_H(Y)=|\delta_H(Y)|+\#\{\text{ports in }Y\}.
\]
These incidences are the \emph{exits} of $Y$. Thus restriction preserves the number of exits of each subset. We identify a vertex set with its induced subgraph when convenient. A graph without ports is \emph{closed}.

\begin{lemma}[Bouchet~\cite{bouchet}]\label{r2.1}
A closed signed graph is flow-admissible if and only if deleting any edge preserves the number of balanced components.
\end{lemma}
\begin{proof}
Let $B$ be the incidence matrix over $\mathbb Q$ whose column for an edge
$e=uv$ has entries $1$ at $u$ and $-\sigma(e)$ at $v$, added if $e$ is a loop.
Then $x^t B=0$ if and only if $x_u=\sigma(e)x_v$ for each edge $e=uv$.
On a balanced component one coordinate can be chosen freely and determines
all the others. On an unbalanced component a negative circuit forces all
coordinates to be zero. Thus the left nullity of $B$ equals the number of
balanced components. There is a vector $f$ with $Bf=0$ and $f(e)\ne0$ if and
only if deleting the column of $e$ preserves the rank of $B$. If the rank is preserved for every $e$, the kernel of $B$ is not
covered by the finitely many proper subspaces given by $f(e)=0$.
Clearing denominators gives the required flow.
\end{proof}

A \emph{modular flow} is a nowhere-zero $\Z_6$-flow. We use $\Z_6=\Z_2\times\Z_3$ in binary and ternary coordinates. Nonzero even residues are $\pm2$. The three odd residues correspond bijectively to $\F_3$. A \emph{unit} is $\pm1$ modulo six. The two odd types are the units and the residue three. For integer representatives the types have magnitudes $\{1,5\}$ and $\{3\}$, respectively. Let $h(f)$ denote the parity of the number of negative internal edges with odd residue. On a closed graph this is invariant under switching, since each
vertex is incident with an even number of odd ends.

\begin{lemma}[DeVos et al.~{\cite[Theorem~1.3]{devos}}]\label{r2.2}
Every flow-admissible signed graph has a modular flow $f$ with $h(f)=0$.
\end{lemma}
Indeed the binary support of the balanced $\Z_2\times\Z_3$-flow in that theorem is exactly the set of odd edges.

\begin{lemma}[Three exits]\label{r2.3}
Suppose a graph has at least three exits at every nonempty set. Its inclusion-minimal nonsingleton sets with three exits are disjoint. Capping any one of them by a vertex on its three ends gives a simple $3$-edge-connected cubic graph with only trivial three-edge-cuts if the original graph is cubic counting ports. The same conclusion about a single minimal shore holds in a closed $3$-edge-connected cubic graph when only proper sets are tested.
\end{lemma}
\begin{proof}
Add a common vertex at all ports. Each cut of the resulting graph has size at least three. If two three-edge-cuts cross, submodularity applied to two shores and then to one shore and the other's complement gives boundary three at all four corners. Each of the two original shores is the union of two of these corners and hence has even boundary, a contradiction. Shores missing the common vertex are consequently nested or disjoint. In the individual completion every cut lifts by expanding the cap. A nontrivial three-edge-cut would give a smaller nonsingleton shore away from the cap. The order is even and at least four, excluding loops and parallel edges by cubicity and edge-connectivity. The completion argument also works in the closed case.
\end{proof}

\begin{lemma}[Capping]\label{r2.4}
Let $H$ be connected. If every component after deleting the bridges has at least two ports, counting severed ends, then $H$ admits a modular flow with all ports even. One nonzero even residue can be prescribed. In particular this applies if every nonempty set has at least three exits.
\end{lemma}
\begin{proof}
At each port of a component add a link to its own new vertex bearing a negative loop. Deleting a new link leaves two unbalanced components. Deleting any other edge leaves a connected unbalanced graph. Apply Lemma~\ref{r2.1} and Lemma~\ref{r2.2}. The new links are even by the equations at the loops. Restore the bridges along the component tree rooted at the prescription, negating each successive flow to fit the required sign.
\end{proof}
\subsection{Cubic reduction and other tools}
The reduction and the frustration index bound concern closed graphs.
\begin{lemma}[Rollov\'a, Schubert and Steffen~{\cite[Section~2, p.~5, after Theorem~6]{rss}},
see also Li et al.~{\cite[Section~1]{lllzz}}]\label{ext:cub}
For every connected flow-admissible signed graph $G$ with a vertex
of degree at least three there is a flow-admissible signed cubic graph
$H$ such that a nowhere-zero $k$-flow on $H$ yields one on $G$.
\end{lemma}

\begin{lemma}[Seymour~\cite{seymour}]\label{ext:sey}
Every ordinary bridgeless graph admits a $6$-flow.
\end{lemma}

\begin{lemma}[Lu, Luo and Zhang~{\cite[Theorem~4.1]{llz3}}]\label{ext:llz}
Let $\epsilon(G)$ be the minimum number of negative edges over
all switchings of a signed graph $G$, its frustration index.
If $G$ is flow-admissible and $\epsilon(G)\le3$, then $G$ has
a $6$-flow.
\end{lemma}

\begin{lemma}[Hall~\cite{hall}]\label{ext:hall}
A finite family has distinct representatives if and only if
the union of each subfamily has size at least the size of that
subfamily.
\end{lemma}

\begin{lemma}[Menger~\cite{menger}]\label{ext:menger}
For disjoint vertex sets the maximum number of vertex-disjoint
paths between them equals the minimum order of a vertex set
meeting all such paths, allowing end vertices. The analogous
equality holds for edge-disjoint paths and edge cuts. For a fan
from one vertex to distinct vertices of a target set, allow the
paths to share only their initial vertex and exclude it from the
separator.
\end{lemma}

\begin{lemma}[Tutte~\cite{tutte}]\label{ext:tutte}
For a finite simple graph $F$ and integers $0\le b(v)\le d_F(v)$
let $b(S)=\sum_{v\in S}b(v)$. A spanning subgraph of degree
$b(v)$ at each vertex exists if and only if for all disjoint $S,T$
\[
 q_b(S,T)\le b(S)+\sum_{v\in T}\big(d_{F-S}(v)-b(v)\big),
\]
where $q_b$ counts the components $D$ of $F-S-T$ with
$b(D)+|E_F(D,T)|$ odd. In particular a graph has a perfect
matching if and only if deleting any $S$ leaves at most $|S|$
odd components.
\end{lemma}
The subdivision argument in the proof of Theorem~\ref{r3.1}
covers loops and parallel edges in the factor criterion. For a
perfect matching one may simply discard loops and duplicate edges.

\begin{lemma}[Slilaty~\cite{slilaty}, as stated by Chen and Pivotto~{\cite[Theorem~1.2]{chen}}]\label{ext:slilaty}
Let a connected signed graph be unbalanced with no two disjoint
negative circuits and no vertex meeting every negative circuit.
Then it embeds in the projective plane with precisely the
noncontractible circuits negative, is obtained up to switching
from the all-negative $K_5$ by parallel copies and balanced loops,
or is an $i$-sum of a tangled signed graph and a balanced graph
with at least $2,3,5$ vertices for $i=1,2,3$, respectively.
Here \emph{tangled} means the three signed-graph conditions above.
An $i$-sum identifies a common balanced $K_i$ and deletes its
edges, with each summand having more than $i$ vertices.
\end{lemma}

\begin{lemma}[Dual differences, cf.~Brewer Castano, McDonald and Nurse~\cite{brewer}]\label{ext:dual}
Orient the boundary of each face in a cellular embedding. In
the dual assign a positive sign to an edge if the two traversals are opposite
and a negative sign if they agree. Successive differences
of integer vertex labels around each face define an integer flow
on this signed dual, allowing zero values.
\end{lemma}
\begin{proof}
The differences telescope at each dual vertex. On a shared edge
reversing the traversal negates the difference, exactly as required.
\end{proof}

\begin{lemma}[Even subgraph and forest]\label{ext:forest}
In any finite multigraph the complement of an inclusion-maximal
even edge set is a forest.
\end{lemma}
\begin{proof}
A circuit in the complement could be added to the even set.
\end{proof}

\subsection{Relations on the ternary grid}\label{sec:grid}
An odd port has three possible residues. Two odd ports therefore
give a grid of nine points. Each column records the possible second
entries for one fixed first entry.
The definitions below are used in Section~\ref{sec8}. The proofs
of the three propagation lemmas can be read at their first use in
Section~\ref{sec11.10}.
The next three lemmas concern two relations on $\F_3$.
In the application each records the attainable values at two odd
ports for one choice of parity. A step represents adding one edge
between two parallel paths. The flag records how far a pair of
units restricts later choices.

In a list of points of $\F_3^2$, we denote $(x,y)$ by $xy$, where
$2=-1$. Elsewhere juxtaposition denotes multiplication. A column
corresponds to a fixed $x$ and a row to a fixed $y$. Let $L$ and $H$
denote the conditions that each row and each column has at least one
and at least two points, respectively. We use $G$ for the condition
that $H$ holds and there are at least seven points. An $F$ line is a
line of slope $\pm1$ missing the origin.

Call a pair of relations \emph{admissible} if both have $L$, at
least one has $H$, and their union contains a line of each slope
$1,-1$. Given the degree bounds, the last requirement is equivalent
to $G$ for the union. Indeed the holes of an $H$-set form a partial
matching. Three holes form a permutation, hence an affine line,
meeting every line of the other slope. At most two holes leave a
whole line of each slope.

For $s=\pm1$ let
\[
 O=00,\quad X_s=(s,0),\quad Y_s=(0,s),\quad
 C_s=(s,s),\quad D_s=(s,-s),\qquad Z=\{O,D_+,D_-\}.
\]
Call the four axial points $\mathcal A$. Subscripts $+,-$ mean $1,-1$.
A \emph{corner} has both coordinates nonzero. A state is a set of
points with flags $f\in\{0,1,2\}$. Flag zero means \emph{clean},
and a bar indicates flag two in this subsection. Corners may not have flag two.
For a step of sign $t=\pm1$, replace $y$ by $ty$, raising a positive
flag to two if $t=-1$. At a corner raise the flag to at least one.
Take both other points on the line of constant sum, retaining the
flag but omitting corner outputs at flag two. The step commutes
with union. Keep only the least flag at each point, since the update
is nondecreasing and any move allowed at a larger flag is allowed
at a smaller one. Apply a common sequence of signs to both members
of a pair. Exchanging their names at any step does not matter.

\begin{lemma}[Propagation on the grid]\label{lem:grid}
Starting with all points clean, each of $L,H,G$ persists under
any sequence of steps. From $H$ we retain a clean nonzero point
on each axis. A clean $F$ line gives an $F$ line with both axial
points clean at every length. In particular an all-clean admissible
pair stays admissible.

For a state with initial flags zero or two, the same conclusion
for $H$, including the two clean axial points, holds if it has
$H$ initially and satisfies either of the following conditions.
\begin{enumerate}[(i)]
\item $O$ and some $X_a,Y_b$ are clean, and there is a corner of
each kind $C,D$.
\item All four axial points are clean and there are two antipodal
corners.
\end{enumerate}
In \textup{(i)} a union containing this state and at least seven
points retains $G$. In \textup{(ii)} the same holds if the union
contains a clean point outside the four axial points and the two
specified corners.
\end{lemma}
\begin{proof}
The rule
\[
 X_s\longmapsto Y_s,\qquad Y_s\longmapsto X_{ts}
\]
permutes the axes, preserving cleanliness. Each clean axis also gives
the clean corner on its sum line. After the sign change, $C_s$ gives
$X_{-s},Y_{-s}$, while $D_s$ gives $O,D_{-s}$ and $O$ gives both
$D$'s, subject to the flag rule.

\paragraph{Lines and the lower degree bound.}
Let
\[
 F(a,b)=\{X_a,Y_b,(-a,-b)\},\qquad a,b\in\{1,-1\}.
\]
These are the four $F$ lines. From a clean line we retain either
a clean $F(s,s)$ or the following six points for some $s$:
\[
 \mathcal B_s=F(s,-s)\cup\{O,C_+,C_-\},
 \qquad X_s,Y_{-s},C_+,C_-\text{ clean},\quad f(O)\le1 .
\]
Indeed, if $a=tb$ the axes alone give a clean $F(a,a)$.
Otherwise the axes give both $C$'s and the two new axes, and the
old corner gives $O$ and the missing corner of $F(tb,a)$.
From $\mathcal B_s$ a positive step gives $\mathcal B_{-s}$ by the
same calculation, and a negative step gives a clean $F(s,s)$.
Thus one $F$ line with both axes clean survives indefinitely.

An all-clean $L$-set contains a minimal edge cover of $K_{3,3}$.
Every edge has an end of degree one in the cover, so it consists
of three independent edges or two disjoint two-edge stars.
A matching is an $F$ line or a line through $O$. The latter gives
all four axes or $Z$ with flags at most one. All four axes persist
with arbitrary flags. From $Z$ with flags at most one a positive step
retains $Z$, and a negative step gives all axes.

For two stars let $a,b$ be the coordinates of their centres on the
two sides. If both are zero we have all axes. If just one is zero
we have $O$ and two corners sharing a coordinate, hence $Z$ at the
next step. If neither is zero we have $X_a,Y_b,(a,-b),(-a,b)$.
When $a=tb$ the axes give a clean $F$ line. Otherwise the corners
give all axes. This proves $L$ at every length. It also shows that
we can retain a minimal cover with all noncorners clean, except that
a line through $O$ or all four axes may have arbitrary flags.
For the bound $L$ alone we may likewise start with clean $O$ and
two clean corners sharing a coordinate, with any further point
needed for $L$ at length zero.

\paragraph{The higher degree bound and the seventh point.}
We use two forms of a permutation complement with a clean point on
each axis. The first is $\mathcal B_s$ above. The other is
\[
 \mathcal B'_s=F(s,s)\cup Z,\qquad
 F(s,s)\text{ clean},\qquad f\le1\text{ on }Z.
\]
The following inclusions specify the subscript as well as the form.
\[
\begin{array}{c|cc}
 & t=1 & t=-1\\ \hline
\mathcal B_s   &\mathcal B_{-s} &\mathcal B'_s\\
\mathcal B'_s  &\mathcal B'_s &\mathcal B_{-s}
\end{array}
\]
Indeed the clean axes give the indicated new axes and the clean
$C$'s on their sum lines. For a positive step use the old $O$ and
$D$'s for the required part of $Z$. For the negative step from
$\mathcal B_s$ the clean $C$'s supply $Z$. In the other direction
the clean $F(s,s)$ suffices.

In either form an extra point in the union remains available outside
the new six points. An extra axis persists by the axis permutation.
For an extra corner, observe that each form misses just one corner.
When the new axes have equal subscripts, the missing corner becomes
a $C$ after the sign change and supplies both extra axes. When they
have opposite subscripts, the two old corners that become $C$'s
already supply all four axes. This works even at flag two on arrival
at an axis.

In case (i) the first step gives both $D$'s from $O$ and a new
$O$ from a corner. The axes complete $\mathcal B'_a$ if $a=tb$,
and $\mathcal B_{tb}$ otherwise. With at least seven points in
the union there is an extra axis or all four corners occur. In the
latter case the corners supply all four axes.

In case (ii) after one step we have all four clean axes and both
clean $C$'s, which persist. A clean extra point gives $O$ or a $D$
at flag at most one. Indeed a transformed $D$ or a clean $O$
suffices at the first step. Thereafter a positive step carries this
extra point forward, and at a negative step the clean $C$'s
supply $Z$. In particular three clean corners suffice regardless of
the flag at $O$.

Every all-clean $H$-set contains the complement of a permutation,
by completing the matching of holes. It satisfies (i) if that
permutation misses $O$, and (ii) otherwise. We have proved $H$ and,
when applicable, $G$ at every length. For an all-clean start we
retain a permutation complement with all its axial points clean.
The holes of this complement form a line. Of its two parallel
translates at least one misses $O$, giving an $F$ line with clean axes.
\end{proof}

\begin{lemma}[Initial states for a signed sum]\label{lem:inputs}
For a nonzero direction $(a,b)$ up to sign, form the state of points
\[
 (x,y)=(-u-ga,-v-gb),\qquad u+v=1,\quad g=\pm1,\quad xyuv=0,
 \qquad f=2\mathbf1_{uv\ne0}.
\]
Its clean part has $L$. The union of the states for any two
distinct directions has $H$ and satisfies \textup{(i)} of
Lemma~\ref{lem:grid} or \textup{(ii)} with three clean corners.
\end{lemma}
\begin{proof}
In the order $(1,0),(0,1),(1,1),(1,-1)$, substitution of
$(u,v)=(1,0),(0,1),(2,2)$ gives the following states, with
unbarred points clean.
\[
\begin{array}{ll}
 00\,10\,12\,22\,\overline{01}, & 00\,01\,21\,22\,\overline{10},\\
 10\,01\,21\,12\,\overline{00}, & 20\,11\,02 .
\end{array}
\]
Each clean part has $L$. Any two of the first three give the clean
complement of $\{11,20,02\}$. Adding the fourth to any one of the
first three leaves only one hole, respectively $21,12,22$.
Only the union of the last two states needs (ii).
\end{proof}

\begin{lemma}[Joining two arms]\label{lem:arms}
An arm consists of a pair of states followed by any number of
steps. Start the first arm with an all-clean admissible pair and
the second with another such pair or a clean $F$ line in one
parity. At their ends choose $(x,u)$ and $(y,v)$ of parities $i,j$
with $g=u+v=\pm1$ and at least one of the two points a clean
noncorner. Include the point
\[
       (gx,gy)\quad\text{with flag }2\mathbf1_{uv\ne0}
       \quad\text{in parity }i+j\pmod2 .
\]
The resulting pair is admissible after any number of further
steps, including zero. One member has $H$ and a clean nonzero point on each axis.
\end{lemma}
\begin{proof}
On the second arm fix one $F$ line with clean axial points
in one parity, by the proof of Lemma~\ref{lem:grid}. On the first use the
minimal cover and permutation complement retained in that proof,
keeping the full union for the size bound.
Negating $y$ if necessary and simultaneously negating both arms if necessary
transforms the second line into $10,01,22$. The latter operation
also negates $g$, leaving the output unchanged. A reflection of
the second output coordinate can be carried through the first
further step by changing its sign parameter, since all flags just
after the join are zero or two. The two axes of this line give the clean injection
\[
 (x,0)\mapsto(x,0),\qquad (x,u)\mapsto(ux,u)\quad(u\ne0).
\]
We may add $\overline{(-x,0)}$ from $(x,1)$, and $(-x,1)$ from a
clean $(x,0)$ using $22$. In particular the union keeps seven points.

The injection meets every row and the zero column of a cover.
If column $-a\ne0$ is still missing among clean outputs, all
nonzero first coordinates in the image equal $a$. An input with
first coordinate $a$ must be in row $1$ or row $0$. In row zero
it would be clean and give $(-a,1)$, unless the cover was all
axes, when both columns are present anyway. Thus $(a,1)$ occurs.
The input with first coordinate $-a$ must be $(-a,-1)$, and row
zero must contain $O$. We have clean $O,(a,1),(a,-1)$ and the extra
$\overline{(-a,0)}$, as required for $L$ by the lower bound argument in Lemma~\ref{lem:grid}.

For a permutation complement missing $O$ the injection gives all
axes and two corners in a common column. Using both clean $(x,0)$
adds both corners in row one, so Lemma~\ref{lem:grid}(ii) applies with three clean corners. Otherwise let the
two retained axes be $X_a,Y_b$. The holes before injection are
$X_{-a},Y_{-b},(a,b)$, so afterwards they are
$X_{-a},Y_{-b},(ab,b)$. If $b=-1$ the first and last holes share
a column, but $(a,1)$ gives the missing barred axis. Hence we have
$H$ in either case, clean $O$, both clean axes and three clean
corners. Apply Lemma~\ref{lem:grid}(i). This proves all three bounds, with a clean nonzero point
on each axis in the high parity after any further rungs.
\end{proof}

%%%%%%%%%%%%%%%%%%%%%%%%%%%%%%%%%%%%%%%%%%%%%
\section{Lifting prescribed residues}\label{sec3}
At an incidence of residue $r$, $1\le r\le5$, the choice is
between $r$ and $r-6$. At the two ends of a negative edge these
choices must agree. At a positive edge they must be complementary.
This is the reason for subdividing the positive edges in the proof
below. We shall use the criterion mainly through its consequence
(5), which counts how many obstructions a failed lift requires.
Fix a modular flow $f$ on a connected graph $H$. At a fixed port prescribe an integer representative $p$ of magnitude at most five. At a free port only the residue is prescribed. A \emph{lift} is a $6$-flow representing $f$ at every end and respecting the prescriptions. If all ports are fixed, summing the vertex equations gives the necessary compatibility condition
\[
2h(f)+\sum p\equiv0\pmod4. \tag{1}
\]
Indeed only negative edges contribute to the internal sum, each twice its representative.

\subsection{A factor criterion}
Switch at $T\subseteq X\subseteq V(H)$, including the fixed integers there. At each other incidence take the positive representative $r\in\{1,\dots,5\}$. Let $r_X(e)$ denote its value at the end in $X$ of a crossing edge. All quantities below are evaluated after switching. Let
\[
 B(X,T)=\sum_{e\in\delta_H(X)}r_X(e)+2L_X+
 \sum_{\text{fixed in }X}p+\sum_{\text{free in }X}r,\qquad
 L_X=\sum_{e\in E^-(H[X])}r(e). \tag{2}
\]
Positive internal edges contribute zero modulo six, so $6\mid B(X,T)$.
For a component $C$ of $H-X$ with no free port, transmit the crossing values from $X$ with their signs. Use the fixed integers in $C$ and consistent representatives on its internal edges. Define $\eta(C)$ as the parity of the sum of its vertex sums divided by six. Changing an internal representative alters this sum by a multiple of twelve. Let $q(X,T)$ count these components with $\eta(C)=1$.

\begin{theorem}\label{r3.1}
The flow lifts if and only if
\[
6q(X,T)\le B(X,T)\quad(T\subseteq X\subseteq V(H)). \tag{3}
\]
A violation has excess at least six, and at least twelve if all ports are fixed and (1) holds.
\end{theorem}
\begin{proof}
After switching, call a nonfixed end \emph{selected} if it receives $r-6$.
For each component counted by $q(X,T)$, an odd number of the cut ends
in $X$ must be selected, since each selection changes the sum transmitted
to that component by $6$ or $-6$. Summing the vertex equations over $X$,
we see that $B(X,T)/6$ is the number of selected cut ends in $X$ plus the
number of selected free ports in $X$ and twice the number of selected
negative edges in $H[X]$. This proves the necessity of (3).

\proofstage{Encoding the lift.} For the converse return to the original coordinates. Keep negative edges, subdivide each positive edge once with demand one, and omit fixed ports. This makes selection indicators equal on negative edges and complementary on positive edges. Set
\[
 b(v)=\frac{\sum_{\text{nonfixed ends at }v}r+\sum_{\text{fixed at }v}p}{6}
\]
at an old vertex. If there are $s>0$ free ports, join all to one extra vertex $t$, add $s$ loops there, and choose $b(t)$ from $\{s,s+1\}$ to make the total demand even. In the resulting graph $F$, a $b$-factor gives exactly a lift after ignoring these loops. Conversely, if $k$ port edges are selected by a lift, then $k\equiv b(t)\pmod2$ by the degree sum off $t$, so $(b(t)-k)/2$ loops complete the factor. Indeed, $0\le k\le s\le b(t)\le s+1\le2s$.

For disjoint $S,T\subseteq V(F)$ let $Q$ count the components $D$ of $F-S-T$ with $b(D)+|E_F(D,T)|$ odd, where $b(D)=\sum_{v\in D}b(v)$. By Lemma~\ref{ext:tutte} failure gives a positive deficiency
\[
 \Delta=Q-b(S)-\sum_{v\in T}\big(d_{F-S}(v)-b(v)\big).
\]
It has the parity of the total demand. A demand outside $[0,d_F(v)]$ gives a violation directly at a singleton.

\proofstage{Removing auxiliary vertices from the two sets.}
We may assume that $S,T$ contain only old vertices. Indeed,
move a degree-two vertex of demand one from $S$ to the remainder.
If it has $j$ edges to $T$, the change outside $Q$ is $1-j$.
The change in $Q$ is at least $j-1$. For $j=0$ the new odd
demand merges at most two components, losing at most one odd
component. For $j=1$ the new contribution to the parity is even
and at most one component is involved. For $j=2$ the new vertex
alone gives an odd component. Thus $\Delta$ does not decrease.
Complementing the demands, $b(v)\mapsto d_F(v)-b(v)$, and
exchanging $S,T$ preserves $\Delta$ by the degree sum. This
handles a move out of $T$ as well.

The same argument justifies the multigraph case. Replace a loop
or an extra parallel edge by a path of length three with two new
vertices of demand one, identifying its ends for a loop. Its two
end indicators agree. Move both new vertices to the remainder.
If both old ends are deleted, the new pair forms an odd component
exactly when one end is in each class. This cancels the extra
unit of degree counted in $T$. Otherwise the two new demands
sum to two and the component parity is unchanged. Suppression
therefore preserves $\Delta$.

Finally moving $t$ out of $S$ merges at most $s-|E_F(t,T)|$
components and gains at least this much outside $Q$. The dual
move uses $3s-b(t)\ge s$.

\proofstage{Returning to the signed graph.} For $S,T$ consisting of old vertices, let $X=S\cup T$ and switch at $T$. Then
\[
 \Delta=q(X,T)+\epsilon-B(X,T)/6,\quad
 \epsilon\in\{0,1\},\qquad \epsilon=0\ \text{if }s=0. \tag{4}
\]
To check this identity, group the remaining vertices by components of $H-X$. On an internal positive edge the subdivision demand cancels the six from the two positive representatives after division by six modulo two. On a crossing edge the correction at the exterior end has parity
\[
\begin{array}{c|cc}
\text{original sign}&S&T\\ \hline
 -&0&1\\ +&1&0
\end{array}
\]
from the subdivision demand, if present, and the incidence with $T$. These are exactly the parities of the difference between the transmitted and the original representatives divided by six. This gives $\eta(C)$ for each component without free ports. The component containing $t$, when present, contributes $\epsilon$. Isolated subdivisions inside $X$ count in $Q$ precisely when both ends are in the same class. Together with $E_F(S,T)$ they count the internal edges positive after switching. For $v\in T$, the demand changes from $b(v)$ to $d_F(v)-b(v)$, since
$r$ is replaced by $6-r$ at a nonfixed end and $p$ by $-p$ at a fixed
port. Hence the sum of the switched demands on $X$ is $B(X,T)/6$
plus the number of positive edges in $H[X]$ after switching. Cancelling
this number gives (4).

If $s>0$, positive deficiency is at least two. Otherwise $\epsilon=0$ and $6b(V(F))\equiv 2h+\sum p\pmod4$, since an internal positive edge contributes twelve including its subdivision. Thus a positive deficiency always violates (3), and (1) makes every deficiency even when $s=0$. This proves both bounds.
\end{proof}

\subsection{Counting the obstructions}
The weight of a residue is $\min(r,6-r)$. Let $w_f(Y)$ denote the total weight of the exits of $Y$, and $m(Y)$ for the same sum using actual magnitudes on fixed ports. Both are even by binary conservation. Let $A_Y$ denote the sum of prescribed magnitudes in $Y$, and $A=A_{V(H)}$.

\begin{lemma}\label{r3.2}
Suppose (1) holds if all ports are fixed. A failed lift gives a nonempty switched side $X$, a set $Z\supseteq X$, and a family $\mathcal C$ of pairwise nonadjacent unbalanced components of $H-X$ without free ports. They lie with all their neighbours in $Z$ and satisfy $\eta(C)=1$ and
\[
2\le m(C)\le\omega(C):=A_C+\sum_{e\in\delta_H(C)}r_X(e)\le4.
\]
With $\ell$ the weight of the exits of $Z$ other than fixed ports,
\[
 \sum_{\mathcal C}(6-m(C))\ge\sum_{\mathcal C}(6-\omega(C))
 \ge 2L_X+\begin{cases}12-A&\text{all ports fixed},\\
 6-A_Z+\ell&\text{otherwise}.\end{cases}\tag{5}
\]
In the first case $Z=V(H)$.
\end{lemma}
\begin{proof}
Take a violation of (3). The empty side is excluded by compatibility or the presence of a free port. Let $\mathcal D$ consist of all components of $H-X$ without free ports and let $Z=X\cup\bigcup\mathcal D$. The exits of $Z$ other than the fixed ports are the free ports in $X$ and the edges from $X$ to components outside $\mathcal D$. Their representatives have sum at least $\ell$. Since the sum of the fixed contributions in $X$ is at least $-A_X$, it follows that
\[
 6q-B\le A_Z-\ell-2L_X+\sum_{C\in\mathcal D}(6\eta(C)-\omega(C)).
\]
Keep only positive summands. Their costs are positive and even. A balanced member could be switched positive without changing $\eta$, since each vertex sum is divisible by six. Its exit sum would then be an odd multiple of six of magnitude below six. Apply Theorem~\ref{r3.1}.
\end{proof}

For the remainder of this section assume that
\[
d_H(Y)\ge3\quad(\varnothing\ne Y\subsetneq V(H)).\tag{6}
\]
For a proper port-free set with $w_f(Y)=4$ use consistent nearest representatives $f^*$ to define
\[
 \chi_f(Y)=\frac16\sum_{v\in Y}\sum_{\text{ends }e\text{ at }v}f^*(v,e)\pmod 2.
\]
The exit weights are $1,1,2$ or $1,1,1,1$. Thus ties occur only internally and do not affect $\chi_f$. Switching and negation also preserve it. Such a set is \emph{critical} if it is connected, unbalanced and $\chi_f(Y)=1$. Let $\beta(f)$ be the maximum size of a pairwise disjoint nonadjacent family of critical sets.

\begin{corollary}\label{r3.3}
Under (6), each member in Lemma~\ref{r3.2} satisfies $m(C)=\omega(C)=4$. Members missing the fixed ports are critical.
\end{corollary}
\begin{proof}
Three exits and evenness force equality. All transmitted representatives must then be nearest, so $\eta(C)=\chi_f(C)$ for port-free members.
\end{proof}

\begin{corollary}\label{r3.4}
A flow-admissible $3$-edge-connected signed graph with no six vertex-disjoint, pairwise nonadjacent negative circuits admits a $6$-flow. In particular this holds if $\nu(G)\le5$.
\end{corollary}
\begin{proof}
Apply Lemma~\ref{r2.2}. For this closed graph (1) holds. Failure would give $2|\mathcal C|\ge12$ by (5) and Corollary~\ref{r3.3}. Take a negative circuit in each member.
\end{proof}

\begin{corollary}\label{r3.5}
A flow-admissible $3$-edge-connected cubic signed graph with only trivial three-edge-cuts and at most $34$ vertices has a $6$-flow.
\end{corollary}
\begin{proof}
Suppose otherwise. Lemma~\ref{r2.2} provides a modular flow with $h=0$. For every such flow a failed lift gives a family as above, from which we retain six members. The graph is simple and triangle-free, since its order is now greater than four. Each member has four unit exits, since neither side of its cut is a singleton. Nonadjacency requires at least $24$ distinct unit edges.

From one such family choose a shortest negative circuit in each member. Each is chordless, as a chord would give a shorter negative circuit. Let $s$ be their total length and let $R$ be the remaining graph. Let $n$ be the order of the graph. Since these circuits are chordless
and pairwise nonadjacent, each of their vertices has exactly one neighbour
in $R$. Counting degrees in $R$ gives $3(n-s)=2|E(R)|+s$. Thus
\[
24\le s\le 3n/4\le25.5,\qquad 2|E(R)|=3n-4s\le6.
\]
Since $R$ is simple and triangle-free and has at most three edges, it is a forest. Also $s\le25$, and hence at least five of the six circuits are squares. Propagate equal even contributions at each vertex of each tree from a root, respecting edge signs. Make each chosen circuit odd. Its ternary equations have a unique solution, since propagation round a negative circuit gives a return map of slope $-1$. This yields $h=0$ from the six negative circuits. On a negative square the four edges cannot all be units. Indeed, at each vertex of such a square the third contribution is even and nonzero. Thus the two unit contributions would agree, whereas an odd number of positive edges would reverse their sign around the square. We have at most $s-5\le20$ unit edges, a contradiction.
\end{proof}

%%%%%%%%%%%%%%%%%%%%%%%%%%%%%%%%%%%%%%%%%%%%%
\addtocontents{toc}{\protect\contentsgroup{II. The boundary data at small cuts}}
\section{Leaves and their integer boundary lists}\label{sec4}
Consider the first reduction at a cut of size three. We would
like to replace a minimal shore by a vertex and later expand
it for any three integers summing to zero. When this fails, we
keep a list of allowed changes of representatives at its ports.
The matching in Section~\ref{sec22.7} will select from these lists.
A \emph{leaf} is the graph $W=H-x$ with the three severed ends retained, where $H$ is simple, cubic and $3$-edge-connected and has only trivial three-edge-cuts. The three vertices bearing its ports are the \emph{terminals}. A \emph{four-port shore} is a simple connected bridgeless graph, cubic counting four ports at distinct vertices, with at least four exits at every nonsingleton set. An unbalanced set with four exits is \emph{protected} by a modular assignment if some exit is a nonunit.

Each nonzero residue has two integer representatives of magnitude at most five. Starting with one of least magnitude (either sign for three), a \emph{change} replaces it by the other. For three nonzero even residues, the initial values are $p_i\in\{-2,2\}$ and a change replaces $p_i$ by $-2p_i$. Call a subset of positions \emph{feasible} if making exactly those changes gives a list that extends to a $6$-flow. The following condition on the list will be used in the matching argument.
\[
\begin{gathered}
\varnothing\text{ is feasible, and either all singletons are feasible}\\
\text{or at least two singletons and all three pairs are feasible.}
\end{gathered}\tag{7}
\]
Different feasible sets may use different flows in the interior. An \emph{additive triple} consists of three nonzero integers of magnitude at most five with sum zero.

\paragraph{The leaf condition (L).}
The objective is to choose one of the following alternatives for each leaf before receiving the boundary values.
\begin{enumerate}[(i)]
\item There are fixed signs $s_i$ such that $(s_1a_1,s_2a_2,s_3a_3)$ extends for every additive triple $(a_1,a_2,a_3)$, and $\nu(W)\le1$.
\item Every nonzero even residue triple satisfies (7). For a mixed triple consisting of a three, an odd entry and a nonzero even entry, choose nearest representatives, breaking ties arbitrarily. For some parity $p$ every list obtained by a number of changes congruent to $p$ modulo two and of total magnitude at most ten extends.
\end{enumerate}

In (i) replace the leaf by one vertex, multiplying the sign of link $i$ by $s_i$. The contribution at its other end is unchanged. Conversely, the vertex equation gives an additive triple, and the fixed signs recover an extending list on the leaf. In (ii) the choice of $p$ may depend on the residues. Theorems~\ref{r17.2} and~\ref{r18.1} and Corollary~\ref{r18.2} give the two parts of (ii) whenever a replacement is unavailable. Section~\ref{sec21.1} proves (L) with a single choice of alternative for each leaf.

%%%%%%%%%%%%%%%%%%%%%%%%%%%%%%%%%%%%%%%%%%%%%
\section{Integer extensions at two ports}\label{sec5}
A balanced side of a two-edge-cut can be switched positive. To replace it by one edge, we need to recover its internal values for each pair of opposite contributions. The following lemma also covers a positive leaf.

\begin{lemma}\label{r5.1}
Let $B$ be connected and positive with two or three ports. If adding a common vertex at the ports makes a bridgeless graph, every nonzero integer list of sum zero and magnitudes at most five extends to a $6$-flow.
\end{lemma}
\begin{proof}
Lemma~\ref{ext:sey} on the capped graph gives a nonzero modular list of sum zero. All such lists have the same number of nowhere-zero extensions. Indeed in inclusion-exclusion on the edges forced to zero, a term is nonzero exactly when the ports remain together, since no proper nonempty sublist sums to zero. When this holds the number is determined by the free entries off a spanning forest. For the desired list $A\le10$ and (1) holds. Failure in Lemma~\ref{r3.2} would require an unbalanced component.
\end{proof}

For an unbalanced side the two integers need not be opposite. A \emph{two-port piece} in the next lemma is any signed graph with two specified ports. An extension is a $6$-flow with the indicated port contributions. We will use the following three properties.
\begin{enumerate}[(i)]
\item At either port, any one of $\pm2,\pm4$ can be followed by some element of this set at the other port.
\item Every pair of different odd types extends, with independent signs and all magnitudes of the specified types.
\item At least one pair of units extends, where an integer unit is an element of $\{\pm1,\pm5\}$.
\end{enumerate}
Theorem~\ref{r20.2} gives these properties for an unbalanced piece obtained by opening an edge of a simple cubic $3$-edge-connected graph, provided that edge lies in every nontrivial three-edge-cut. They also hold for a digon with one positive and one negative edge. Indeed, if its port contributions are $a,b$, the two edge magnitudes are $|a+b|/2$ and $|a-b|/2$. For (i) take different even magnitudes, for (ii) take three and either one or five, and for (iii) take one and five. Taking equal unit magnitudes instead would force a zero. Thus (iii) does not give arbitrary unit pairs.

\begin{lemma}\label{r5.2}
Let $s\ge1$ pieces with properties \textup{(i)}--\textup{(iii)} form a chain, consecutive ports being joined by links of arbitrary signs.
\begin{enumerate}[(a)]
\item Any nonzero even integer of magnitude at most four at one end extends to a $6$-flow on the chain with a nonzero even integer at its other end.
\item Two prescribed odd contributions of magnitudes at most five extend if their types agree for even $s$ and differ for odd $s$.
\item A cyclic chain of at least two such pieces admits a $6$-flow.
\end{enumerate}
\end{lemma}
\begin{proof}
On each link the two contributions are related by $a\mapsto-\sigma a$, which preserves magnitude. For (a) apply (i) from the prescribed end, transmitting the resulting value across each link. For (b) change type once in each piece. The given types agree with this rule. Choose any allowed value at one end of each internal link and transmit it to the other. Each piece now extends by (ii).

For an even cycle the types can alternate around the cycle. For an odd cycle first realize a pair given by (iii) on one piece. Transmit the two resulting integers to the remaining chain. The chain has positive even length and its end types agree, so (b) applies.
\end{proof}

%%%%%%%%%%%%%%%%%%%%%%%%%%%%%%%%%%%%%%%%%%%%%
\section{Joining the pieces along an even subgraph and a forest}\label{sec6}
Consider a family of disjoint connected graphs $R_j$, cubic counting ports, in which every nonempty set has at least three exits, including $V(R_j)$. Within any $R_j$ we may join disjoint triples of ports to leaves satisfying (L)(ii) by links of specified signs. Call the unused ports the remaining ports. The following condition refers to this fixed family with its fixed groups.

\paragraph{Simultaneous extension (R).}
Designate an even number of remaining ports in each $R_j$ as odd. Pair all these odd ports, allowing pairs in different graphs, and require the same or different types on each pair. All other ports, including grouped ports, are even. It must be possible to choose the odd types simultaneously so that, in each expanded graph, any subsequent prescription in $\{\pm2,\pm4\}$ at any one remaining even port can be fitted by a $6$-flow with those types. A flow must also exist when there is no prescription.

The three-exit bound is imposed before restoring the grouped leaves. Theorem~\ref{r22.1} and Corollary~\ref{r22.7} will establish (R). We first show precisely why the order of the choices suffices.

\begin{lemma}\label{r6.1}
Suppose the family satisfies \textup{(R)}. Join some disjoint pairs of remaining ports by nonempty chains of the pieces of Section~\ref{sec5} satisfying \textup{(i)}--\textup{(iii)}. Allow a chain to return to the same member. The resulting graph has a $6$-flow with every unjoined port even. If there is an unjoined port, one such port may be prescribed any contribution in $\{\pm2,\pm4\}$.
\end{lemma}
\begin{proof}
Make a multigraph $Q$ with one vertex per member and one edge per chain. An edge records the two incidences of its chain, including when it is a loop. Take an inclusion-maximal even edge set $L$ in $Q$. Its complement $N$ is a forest by Lemma~\ref{ext:forest}.

Designate exactly the ends of $L$ as odd and pair the two ends of each edge. For a chain of $s$ pieces prescribe equal types if $s$ is even and different types if $s$ is odd. Each member has an even number of odd ends. By (R), we may choose all the odd types simultaneously. In particular,
a loop of $Q$ belongs to $L$ and contributes two odd ends at the same
vertex. The prescribed relation between these two types is included in
the same application of (R). We keep these choices fixed.

Root each tree of $N$ arbitrarily, except that a tree containing the prescribed port is rooted at its member. Choose a flow at each root by (R), fitting the prescription if present. Moving away from the root, the flow at a parent determines an even integer at the near end of the next chain. Use Lemma~\ref{r5.2}(a) along the chain, with the signs of its joining links. This fixes exactly one even integer at the child. By (R) choose a flow there with the previously fixed odd types. This also deals with isolated vertices of $N$.

The actual integers at both ends of every edge of $L$ are now known. Their types satisfy Lemma~\ref{r5.2}(b), so fill the corresponding chains independently. This completes the flow.
\end{proof}
%%%%%%%%%%%%%%%%%%%%%%%%%%%%%%%%%%%%%%%%%%%%%
\section{From modular triples to integer lists}\label{sec7}
Changing one even representative adds two to the port sum
modulo four. Thus a single change and a double change require
opposite parities in (1). We first isolate the precise amount of
control over critical sets needed at each parity.
Let $W=H-x$ be a leaf with $\nu(W)\ge2$. Every proper nonsingleton set has at least four exits. In particular $W$ is bridgeless and every two-edge-cut isolates a terminal. To see this, restore $x$ on the side containing at least two terminals. The other side must be a singleton. The order of $H$ exceeds four, so it is triangle-free.

\begin{proposition}\label{r7.1}
Let $f$ extend an even residue triple on $W$ with $h(f)=0$ and $\beta(f)\le3$. At least two single changes lift $f$.
\end{proposition}
\begin{proof}
For any pair $a,b$ of terminals join their ports to a new vertex $z$ with both contributions $2$ at $z$, choosing link signs accordingly. Give $z$ a fixed port $2$ and fix the nearest value at the third terminal $c$. This preserves parity zero and satisfies (1). In an integer lift the two link contributions at $z$ belong to $\{2,-4\}$ and have sum $-2$. Thus exactly one of them is $-4$, giving precisely one of the two desired changes.

A violation would need deficit at least eight by (5). A member avoiding $z$ costs four, since it is unbalanced, the whole of $W$ costs six, and proper nonsingletons have at least four exits. It therefore misses the terminals and is critical for $f$. If a member contains $z$, its intersection $Y$ with $W$ cannot be empty. When $Y$ is proper the port at $z$ and two internal cut edges already cost four, forcing $a,b\in Y$, $c\notin Y$ and $Y=W-\{c\}$. No further member is possible, just as for $Y=W$. Thus a failure needs four critical sets avoiding $z$, impossible. Every pair of positions contains a feasible singleton.
\end{proof}

\begin{proposition}\label{r7.2}
Suppose an even triple has extensions $f_i$ with $h(f_i)=i$, $\beta(f_0)\le3$, $\beta(f_1)\le2$, and at one parity an extension with no critical set. Then (7) holds for this triple.
\end{proposition}
\begin{proof}
A member of Corollary~\ref{r3.3} must have four unit exits, so it misses every terminal. The nearest list has sum $2$ modulo four and every change adds two modulo four. For no changes, (5) requires three critical sets at parity one, which is impossible. Proposition~\ref{r7.1} gives two single changes at parity zero. The critical-set-free extension gives all single changes at parity zero or all double changes at parity one, since $A=8$ or $10$ respectively.
\end{proof}

%%%%%%%%%%%%%%%%%%%%%%%%%%%%%%%%%%%%%%%%%%%%%
\section{Four-port relations and the deletion of a terminal}\label{sec8}
We turn to the last hypothesis of Proposition~\ref{r7.2}. Deleting a terminal leaves four ports. This is why a statement about three integers leads to a calculation with four boundary positions.

For a four-port shore $D$, fix two nonzero even residues and let the other two entries be odd. Use their ternary coordinates $x,y\in\F_3$. For $i\in\{0,1\}$ let $R_i$ denote the set of pairs $(x,y)$ having a modular extension of parity $i$ with all required four-boundaries protected. We use admissibility as defined in Section~\ref{sec:grid}. Equivalently, we require both bipartite graphs to have minimum degree at least one, one to have minimum degree at least two, and the union to contain affine bijections of both slopes.
A table of boundary assignments need only give a subset of the feasible assignments. We choose its order of positions, signs and parity convention once for all its entries. These conditions are preserved when we add feasible pairs. The common point assertion of Lemma~\ref{r15.3} will be kept in the same induction.

\begin{lemma}\label{r8.1}
Let $W=H-x$ be a leaf with $\nu(W)\ge2$. Delete a terminal $k$ and retain the severed ends. Suppose the resulting four-port shore $D$ has one of the following properties, with all unbalanced four-boundaries protected.
\begin{enumerate}[(a)]
\item Every all-even residue list extends.
\item For any two fixed nonzero even entries, the union of the two relations at the other positions meets the graph of every affine bijection of $\F_3$.
\end{enumerate}
Then each nonzero even residue triple on $W$ has a modular extension with no critical set.
\end{lemma}
\begin{proof}
The graph $D$ is unbalanced since two disjoint negative circuits cannot both meet $k$. It has four distinct port vertices by triangle-freeness and simplicity. Its minimum internal degree is two. Disconnection would require at least eight exits, and a bridge would give at most six between its two nonsingleton sides. Thus $D$ is a four-port shore.

In (a), give all three incidences at $k$ its prescribed even residue. Their sum is zero modulo six. Transmit the two link values to $D$ with their signs. In (b), retain the two given even entries on $D$ and make both links to $k$ odd. The equation at $k$ is an affine bijection between the two ternary coordinates, including the link signs. Take a pair on its graph and use the corresponding extension in $D$.

Every critical set in $W$ must miss its three terminals. Its four unit exits would therefore give an unprotected four-boundary in $D$, which is impossible.
\end{proof}

Theorem~\ref{r15.1} and Corollary~\ref{r15.2} will supply this alternative. The next two sections first treat leaves that contain no two vertex-disjoint negative circuits and establish the parity results needed off a path or circuit.
%%%%%%%%%%%%%%%%%%%%%%%%%%%%%%%%%%%%%%%%%%%%%
\section{Replacements and intersecting unbalanced circuits}\label{sec9}
Throughout this section $W=H-x$ is a leaf. We seek fixed signs at its terminals extending every additive triple, or the lists in (7). A switch at a terminal is absorbed into its fixed sign. The elementary cut properties proved at the start of Section~\ref{sec7}, apart from triangle-freeness, apply to every leaf directly by restoring $x$.
There are two separate arguments here. If one negative edge
suffices after switching, we must choose the terminal signs
\emph{before} receiving an additive triple. The positive extension
lemmas lead to Theorem~\ref{r9.14}. If no such switching exists
but all negative circuits meet pairwise, the proof of
Proposition~\ref{r9.17} instead uses a projective-plane embedding.
Only these two conclusions about leaves are needed in
Theorem~\ref{r17.2}.

\subsection{Positive graphs with at most five ports}\label{sec9.1}
In a connected positive graph with at least two ports, if both sides of each bridge contain a port, Lemma~\ref{r2.4} applies. Indeed every leaf block in the bridge tree has a port as well as its bridge end, and every internal block has at least two bridge ends. Hence there is an even-port modular solution fitting one prescribed nonzero even residue. We call this capping.

\begin{lemma}\label{r9.1}
Let $B$ be a connected bridgeless positive graph, cubic counting at least four ports.
Two specified ports can be given arbitrary nonzero even residues in a modular solution with
all other ports nonzero and even.
\end{lemma}

\begin{proof}
We argue by induction on the order. The terminals are distinct, since a vertex incident
with two ports would have just one internal edge. A bridgeless subcubic graph here is $2$-connected, since any cut vertex would have an incident bridge. Denote the prescribed terminals
by $a,b$ and call the other terminals free.

If a circuit $C$ contains a prescribed terminal and two free terminals, cap each component
off $C$, fitting the possible one prescription there. Each component has at least two attachments
to $C$, and each side of each of its bridges has an attachment, by bridgelessness of $B$. Give all
chords of $C$ nonzero even values. The two free contributions on $C$ can have any sum modulo
three, so we can make the total external contribution at $C$ zero modulo three. Give its edges
binary coordinate one and solve around $C$ in the ternary coordinate. This gives the desired
solution by $\mathbb{Z}_{6}\cong\mathbb{Z}_{2}\times\mathbb{Z}_{3}$.

Otherwise choose a circuit $C$ through $a$ and a free terminal $f$. No other free terminal lies
on $C$. A path with distinct ends on $C$ and interior off $C$ is called an ear here. Neither $a$ nor $f$
can be an end, by degree. Every ear through a free terminal has ends on opposite open arcs
of $C-\{a,f\}$, since otherwise replacing a segment would retain both $a$ and $f$. No ear can
contain two free terminals, or a free terminal and $b$ off $C$. In the first case close the ear by the
arc containing $a$, and in the second by the arc containing $f$.

Let $D$ be a component off $C$ containing a free terminal. Suppose it contains at least two
terminals. All of them must lie in a single nonsingleton component $U$ of $D$ after its bridges
are deleted. To see this, contract the components after bridge deletion to obtain a tree. If two
terminals, one free, lie at different nodes, extend the tree path between those nodes outwards
in both directions to attachments to $C$. Each side of a bridge has such an attachment. Inside
a nonsingleton component we can join the prescribed entrance and exit through its designated
terminal, if any, by $2$-connectivity. At a singleton there is nothing to choose. The two contacts
on $C$ are distinct by cubicity. This gives a forbidden ear.

Each edge leaving $U$ towards the rest of $B$ continues directly or through a separate branch
to $C$. For any two of these edges, their ends in $U$ can be joined through a free terminal by
$2$-connectivity. They therefore lead to opposite open arcs of $C-\{a,f\}$. There are exactly
two such edges, since there are at least two by bridgelessness and three contacts could not be
pairwise on opposite arcs. Counting these two exits as ports, $U$ has at least four ports and is
smaller than $B$. We may apply induction there. Every resulting even nonzero exit value can
be transmitted through its branch by capping and negation. No branch contains an original
terminal.

If some $D$ with a free terminal contains no prescribed terminal, we can make its total
contribution to $C$ nonzero modulo three. For just one terminal this follows from capping
and conservation. For at least two, give both exits of $U$ equal nonzero even contributions
by induction and use conservation on the branches. The contribution of $D$ can be negated
independently. Cap the other components, fitting $b$ if needed. The signs for $D$ and the free
value at $f$ can now cancel any ternary sum at $C$.

In the remaining case, all free terminals off $C$ are in the component containing $b$. At least
one exists. Apply induction in its $U$ to prescribe $b$ and one exit, with the contribution at
that exit equal to the prescription at $a$. Both exits transmit their contributions with opposite
signs to $C$. The first cancels $a$, and the other contributes a nonzero residue modulo three.
Components without terminals contribute zero in total, so $f$ can cancel the remaining sum.
In both cases give chords nonzero even values, use binary coordinate one on $C$, and solve its
ternary equations as above.
\end{proof}

\begin{lemma}\label{r9.2}
Let $Q$ be a connected positive graph, cubic counting at most five ports. Assign
nonzero integer contributions of absolute value at most five to the ports, of sum zero, with
exactly two odd. Assume the sum of the positive contributions is at most seven. For each
internal bridge, suppose that the sum of the ports on either side is odd and has absolute value
at most five. Then the prescription extends to a nowhere-zero integer $6$-flow.
\end{lemma}

\begin{proof}
First suppose $Q$ is bridgeless and has at least two vertices. Its terminals are distinct.
Choose a path $P$ between the two odd terminals containing as many terminals as possible. If
a third terminal exists, $P$ contains at least one such terminal by $2$-connectivity. Consequently
at most two terminals lie off $P$.

For a component off $P$ with at most one terminal use capping and negation. If two
terminals lie in one component, they lie in the same nonsingleton component $U$ after its
bridges are deleted. Otherwise, the tree argument in Lemma~\ref{r9.1} gives a path through both
with distinct ends on $P$ and interior off $P$. Distinctness uses that the ends of $P$ have ports,
leaving at most one attachment at each end. Replacing the corresponding segment would
gain two terminals and lose at most one. The component $U$ has the two prescribed terminals
and at least two exits. Apply Lemma~\ref{r9.1} and extend through the branches by capping and
negation. Give the chords of $P$ nonzero even values. Use binary coordinate one on $P$ and
solve its ternary equations from one end. The last equation follows by the total sum. This
gives a modular solution.

To lift it, take the representative $r\in\{1,\ldots,5\}$ at each internal edge end. The two
representatives of an edge sum to six. Let $b(v)$ be the sum of the representatives and the
given integer ports at $v$, divided by six. We seek to assign each edge to one end, with $b(v)$
edges assigned to $v$, and subtract six at the assigned ends. Since $\sum_{v}b(v)=|E(Q)|$, Lemma~\ref{ext:hall} gives such an assignment provided
\[
\sum_{v\in S}b(v)\ge |E(Q[S])|\qquad(S\subseteq V(Q)).
\]
The singleton inequalities ensure nonnegativity, and one applies the lemma to the edges
and $b(v)$ copies of their incident vertices. A violation on a nonempty proper set $S$ would imply
that the negative of its port sum is at least $6+|\delta_{Q}(S)|\ge8$, which is impossible. This proves
the assertion for bridgeless $Q$.

In general the contribution of each bridge is determined by summing on either side, and
is odd and allowed by hypothesis. Cut every bridge into ports. In the tree of components
the two odd original ports must lie on opposite sides of every bridge. Thus the tree is a path
between their components, and each component has exactly two odd ports, counting the new
ports. Each has at most five ports since each new port replaces a disjoint nonempty group of
old ports. Replacing a group by its sum cannot increase the total positive part. Apply the
bridgeless case in each nonsingleton component. A singleton already satisfies its equation by
the prescribed bridge sums.
\end{proof}

For clarity, the modular part of Lemma~\ref{r9.2} on a bridgeless graph with two odd ports uses
only the modular sum condition. The Hall test in that proof works for any modular solution
with integer port sum zero. Indeed, if $p(S)$ is the integer port sum and $r_{S}(e)$ is the positive
residue representative at the end of $e$ in $S$, then
\[
6\left(\sum_{v\in S}b(v)-|E(Q[S])|\right)=p(S)+\sum_{e\in\delta_Q(S)}r_S(e).
\]
A violation forces the right hand side to be at most $-6$. Hence $-p(S)\ge6+|\delta_{Q}(S)|$, and
equality forces $r_{S}(e)=1$ on the whole cut. These two observations will be used separately.

\begin{lemma}\label{r9.3}
A connected bridgeless positive graph cubic counting four ports admits an integer
$6$-flow with all internal magnitudes nonzero for any permutation of $(2,2,-2,-2)$ at its ports.
\end{lemma}

\begin{proof}
Take a circuit through as many terminals as possible. It contains at least two by
$2$-connectivity. If two terminals remain in one component off the circuit, they belong to one
nonsingleton component after deleting its bridges. Otherwise the tree argument of Lemma~\ref{r9.1}
gives an ear through both. Closing it by an arc containing a terminal gives a circuit through
at least three terminals. Thus in this case Lemma~\ref{r9.1} applies to the common component,
counting its at least two exits. Extend on its branches by capping. In all other components
off the circuit, cap directly and fit the possible single prescription by negation. Give chords
nonzero even residues. Set binary coordinate one on the circuit and solve around it in the
ternary coordinate, using the prescribed total sum. The Hall argument of Lemma~\ref{r9.2} lifts this
modular solution, since the positive port sum is only four.
\end{proof}

\subsection{Ordinary extensions with at most seven ports}\label{sec9.2}
In the next two lemmas $Q$ is positive, connected, bridgeless and cubic counting its ports. We
assume that every subset containing a circuit has at least four outgoing incidences, counting
its ports. A position is a vertex bearing a port. With at least four ports these positions are
distinct and $Q$ is $2$-connected. We give some details of the ordinary extension arguments since
a set containing a circuit may have exactly four outgoing incidences here.

\textbf{Circuits, paths and attachments.}

For a circuit $L$ or a path $L$ between positions, consider the components $D$ of $Q-V(L)$. Call
each component of $D$ left after deleting its bridges a block, possibly a singleton. Contracting
these blocks gives a tree. Add an extra leaf at each attachment to $L$. Then every direction
from a block leads to such a leaf, since $Q$ has no bridge. We call the edges leading out of a
block its exits, including direct attachments. Each block has at least two exits. Two exits
from a nonsingleton block can be joined through any one of its positions, by $2$-connectivity.
In particular, two positions at distinct nodes of the tree can be included in an ear with ends
on $L$ and interior in $D$. Extend their tree path in both directions to leaves and join up inside
each block as above. The same argument applies to any number of positions at distinct nodes
on one tree path. The attachments used on $L$ have distinct ends there by cubicity, since the
ends of a path $L$ already bear ports.

We seek nonzero even residues on all attachments. A branch with no position can transmit either nonzero even value at its first edge, by capping and negation. More generally, a
component $D$ with at most one prescription is handled by capping and negation. To see why
capping applies to a branch, count its cut edge back to the rest of $D$ as a port, along with all
attachments to $L$. Each side of every internal bridge contains such a port.

Suppose $D$ contains just two prescribed positions. If the tree path between them, including
its ends, contains a nonsingleton block $U$, the two prescriptions can always be fitted. Starting
at each prescribed position outside $U$, use capping and negation on its branch to determine a
value reaching $U$. Thus $U$ has two prescriptions, counting any of the original ones on $U$ itself.
Apply Lemma~\ref{r9.1} there, since counting its exits it has at least four ports. Extend on the other
branches by capping. Otherwise the path consists of singleton blocks $z=w_{0},w_{1},\ldots,w_{\ell}=t$.
One sufficient relation is
\[
d_{t}=(-1)^{\ell}d_{z}\pmod{6}.\tag{8}
\]
Indeed one may take all three contributions at each vertex equal, reversing signs across each
edge, and cap the branches.

Once all components off $L$ are solved, give chords nonzero even values. If $L$ is a circuit
with all ports even, or if $L$ is a path with the only two odd ports at its ends, give every edge
of $L$ binary coordinate one. Solve the ternary equations successively on $L$. The last equation
follows from the zero total sum of the ports. This yields a nowhere-zero modular solution.

\begin{lemma}\label{r9.4}
The following port prescriptions of sum zero modulo six have nowhere-zero
modular extensions.

\noindent\hangindent=2em\hangafter=1
\makebox[2em][l]{\normalfont(1)}All ports even, with five ports, or with six ports including three of each nonzero even
residue.

\noindent\hangindent=2em\hangafter=1
\makebox[2em][l]{\normalfont(2)}Six ports, two odd, and among the four even ones three of one residue and one of the
other.
\end{lemma}

\begin{proof}
First prove (1) by induction on the order. Take a circuit $L$ containing as many
positions as possible, say $m\ge2$. If $m\le3$, there is no ear through two outside positions.
Closing it with the arc containing at least half the positions on $L$ would improve $m$. Thus
a component $D$ off $L$ with $d\ge2$ positions has all of them in a single nonsingleton block $U$.
For $d=2$ we already know how to proceed. Otherwise, each two exits of $U$, continued to
attachments, lead to different open arcs between consecutive positions on $L$. Indeed one can
take an ear through a position of $U$ between them. Hence the number $r$ of exits satisfies
$2\le r\le m$. Choose nonzero even values at these exits to obtain sum zero modulo six, possible
since two such values have any even sum. We have $5\le d+r\le6$. If $d+r=6$, choose the
residues missing from the original list to obtain three of each. Apply induction to $U$, which
inherits the outgoing incidence condition, and cap the remaining branches.

Only $m=4$ with two positions $z,t$ outside in one component need still be considered. We
need only treat the singleton chain above. Every pair of attachments reached through the
outer branches of $z,t$ splits the four positions of $L$ into two pairs, by maximality. Thus the
contacts from $z$ are all on one open arc, and those from $t$ on the opposite arc. A contact from
an internal branch can be on neither, since otherwise an ear through $z$ or $t$ could replace a
segment missing all positions of $L$.

If there is an internal vertex of the chain, orient $L$ so the next arc after the one at $z$
contains a contact from an internal branch. Choose the first such contact in that arc, reached
from $w_{h}$. Replace the segment from a contact of $z$ to it by the ear through $z,w_{h}$. This loses
one position of $L$ and gains $z$. The lost position is now separated from $t$ outside the new
circuit. Indeed the side of $t$ at the bridge $w_{h}w_{h+1}$ has contacts only on the retained part of
$L$. Capping finishes this case.

Consequently in a failure $z,t$ are adjacent with equal residues, by (8). Close an ear through
them with each of the two arcs of $L$. Both new circuits have four positions, so the same
argument requires each omitted pair to have equal residues. This would partition the six
positions into three pairs of equal residues, impossible.

For (2) take a path $L$ between the odd positions containing a maximum number $m$ of
positions, at least three by $2$-connectivity. An ear through $j$ positions off $L$ must straddle at
least $j$ internal positions of $L$, by maximality. For $m=3$ all positions in any component with
at least two of them are in one nonsingleton block, with just two exits. Indeed two contacts
reached by different exits have to straddle the unique internal position. With two prescriptions
use Lemma~\ref{r9.1}, and with three use (1) after choosing two exit values of the required sum.

Only $m=4$ with two positions $z,t$ in one outside component remains. As before we
need only treat the singleton chain. Let $s,u$ be the internal positions on $L$ in order. After
interchanging $z,t$ if needed, all contacts from $z$ precede $s$ and all from $t$ follow $u$. Every contact
from an internal branch lies between $s,u$. If such a branch exists, take its earliest possible
contact and replace the segment from a contact of $z$ to this one by the ear through $z$. The
omitted position $s$ is separated from $t$ as in the circuit argument. Thus a failure requires $z,t$
adjacent with equal residues. Replace the segment spanning $s,u$ by the ear through $z,t$. The
same reasoning now forces $s,u$ to have equal residues, contrary to the multiplicities.
\end{proof}

\begin{lemma}\label{r9.5}
Consider seven nonzero port entries with two specified odd positions. Let a
nonempty family of lists of sum zero modulo six be given. The two odd values may vary with
the list. On every four of the five even positions suppose some list is nonconstant. For each
pair of even positions suppose some list gives equal signs there and some list gives opposite
signs there, with at most one exceptional pair. If there is an exceptional pair, assume its two
positions are nonadjacent. Then some list extends to a nowhere-zero modular flow.
\end{lemma}

\begin{proof}
Take a path $L$ between the two odd positions containing a maximum number $m\ge3$ of
positions. Again an ear through $j$ further positions must straddle at least $j$ internal positions
of $L$. After the exterior has been fitted, the two odd entries are needed only when solving
along $L$. The last equation is exactly the sum condition for the chosen list.

For $m=3$ proceed as in Lemma~\ref{r9.4}(2). The only new possibility is a block with four
prescriptions and two exits. Choose a list nonconstant on these four. Neither residue then
occurs more than three times, so choose the exit residues giving three of each and apply
Lemma~\ref{r9.4}(1).

Suppose $m=4$ and one component $D$ off $L$ contains all three remaining positions. If a
single block contains all three, it has two or three exits by the ear condition. Choose the exit
values as before and use Lemma~\ref{r9.4}(1). If the positions are in three distinct blocks, their nodes
cannot lie along one tree path since an ear would contain all three. Otherwise continue the
three branches from the common branching node through the three positions to leaf contacts.
Every two of these contacts must straddle both internal positions of $L$, which is impossible.

The remaining distribution is a block $U$ with two positions and a different block with one.
Each has exactly two exits. Indeed continue the exit towards the other block through one
of its positions to a contact. Each other exit must lead to the opposite side of both internal
positions of $L$. Two such exits are impossible, since an ear through a position of the block
itself must straddle an internal position. Thus the block with just one position is a singleton
$z$, by the outgoing incidence hypothesis. If the two positions of $U$ do not form the exceptional
pair, choose a list making them opposite. Cap the branch towards $z$, fitting $z$ and determining
the exit value at $U$. Give the other exit the opposite value and apply Lemma~\ref{r9.3} to $U$.

If the two positions of $U$ are the exceptional pair, one may assume they always agree, since
otherwise the preceding argument works. Their two exit values must both be the opposite
residue. If an intermediate nonsingleton block occurs towards $z$, we may fit both incoming
values there by Lemma~\ref{r9.1} and cap its remaining branches. Otherwise all intermediate blocks
are singletons. The value arriving from $U$ then determines a required sign at $z$ by alternation
along the chain. Choose the list giving this relative sign between $z$ and a position of $U$, and
finish by Lemma~\ref{r9.3} and capping.

Now take $m=4$ with two positions in one component and the third in another, or $m=5$
with two in one component. All other cases are immediate by capping. Unless the two
positions $z,t$ are the exceptional pair in a singleton chain, the observation (8) and the choice
of signs suffice. The chain has an internal vertex by nonadjacency. For $m=4$ the rerouting
in Lemma~\ref{r9.4}(2) includes $z$ and separates $t$ from the omitted position. It also separates $t$
from the position in the other original component, since the side of $t$ has no contact on the
discarded segment. Thus any two remaining together are outside the exceptional pair and can
be fitted.

For $m=5$ number the four intervals of $L$ cut by its three internal positions $0,1,2,3$ in
order. The internal positions are excluded and contacts at the two ends of $L$ are allowed. Let
$A,B$ be the sets of interval indices reached by the outer branches at $z,t$, and $J$ the set reached
by all internal branches. All three are nonempty. Every index in $A$ differs by at least two
from every index in $B$, and $J$ misses $A\cup B$, by the ear condition. Hence, interchanging the
ends if necessary, $A\subseteq\{0,1\}$ and $B\subseteq\{2,3\}$. Neither set can straddle the two halves, since
no index could then differ by two or more from every member.

If $1\in J$, then $A=\{0\}$. Use the earliest internal contact in interval $1$ and an ear through
$z$ to replace just the first internal position. The side of $t$ then misses the discarded segment as
before. The case $2\in J$ is symmetric. Otherwise, reversing order if needed, $3\in J$, so $B=\{2\}$,
$A=\{0\}$ and $J=\{3\}$. Use a contact of $t$ in interval $2$ and the ear through $t$ to the earliest
internal contact in interval $3$. The side of $z$ has contacts only in interval $0$ and on the retained
part of interval $3$. Again the two omitted positions are separated, and capping suffices.
\end{proof}

\subsection{Two prescribed threes}\label{sec9.3}

\begin{lemma}\label{r9.6}
For a positive four-port shore $Q$, every nonzero list of sum zero modulo six
extends, including four threes.
\end{lemma}

\begin{proof}
For two odd entries use the modular argument of Lemma~\ref{r9.2}. With no odd entries
the list contains two occurrences of each nonzero even residue, so Lemma~\ref{r9.3} applies. Suppose
now all four entries are odd. Take two disjoint paths $P,Q^{\prime}$ pairing the four terminals. For
instance, in a spanning tree with the four port leaves adjoined, take the subtree joining the
four leaves and remove the path between its two branch vertices, retaining its ends. We first
arrange an edge $g$ joining $P,Q^{\prime}$. If none exists, minimize the order of a component $D$ off the
paths meeting both by edges, over all such pairs of paths. Since $D$ has at least three exits,
two contacts lie on the same path. Reroute between consecutive such contacts through $D$. An
attachment from the other path now joins the paths or leads to a smaller component of the
same kind. Indeed the discarded open interval has no edge to $D$, and every remaining part of
$D$ attaches to the detour. This proves the assertion.

We show that the total ternary contribution to $P$ from the exterior can be chosen arbitrarily with all attachments and chords even. Two joining edges suffice, since each has two
independent nonzero choices. Suppose no pairing has two joining edges. Besides $g$ there is a
component $D$ attached to both paths, since otherwise $g$ is a bridge. Minimize its order over
pairings having a joining edge. On either side of the end of $g$ on each path there is at most
one contact of $D$. The same detour between consecutive contacts there would retain $g$ and
contradict minimality or give a second joining edge. Thus there are at most two contacts on
each path.

A single contact on either path gives a nonzero sum there by capping, hence on both paths
by conservation. With two contacts on each path and $D$ bridgeless, use Lemma~\ref{r9.3} to prescribe
equal contributions at the two contacts of $P$ and their opposites at those of $Q^{\prime}$. If $D$ has a
bridge, both sides are singletons, since their exit counts sum to six. All three contributions
at one singleton can be $2$ and all at the other $-2$. This suffices if the two contacts on $P$ lead
to one singleton. Otherwise each singleton meets both paths. Rerouting $P$ through the two
singletons gives two joining edges, contrary to assumption.

Consequently the contribution from $D$ can be chosen nonzero and negated independently
of $g$. Cap all other components and assign even values to the remaining chords. The two
choices at each of $g,D$ permit any total at $P$, so we can cancel the prescribed ternary sum
there and hence on $Q^{\prime}$ as well. Solve on both paths with binary value one.
\end{proof}

\subsection{Four odd entries on a positive five-port graph}\label{sec9.4}

\begin{lemma}\label{r9.7}
Let $B$ be a simple connected bridgeless positive graph, cubic counting five ports,
with at least four outgoing incidences at every nonsingleton set. Every nonzero list of sum
zero modulo six extends to a nowhere-zero modular flow.
\end{lemma}

\begin{proof}
For no odd entry use Lemma~\ref{r9.4}(1), and for two use the modular part of Lemma~\ref{r9.2}.
For four odd entries we use induction on the order. Denote the even position by $z$. As in
Lemma~\ref{r9.6}, take two disjoint paths $P,Q$ pairing the four odd positions, with the pairing free
to vary. Call an edge between the paths a joining edge and a component of $B-V(P\cup Q)$
meeting both paths by edges a joining component. Here and below a pairing includes the
choice of the two paths.

We will first try to make both paths odd, fitting all their attachments with nonzero even
values. Chords may be given either even sign. Components off the paths can be capped, fitting
$z$ by negation if necessary. Each side of a bridge in such a component has an attachment by
bridgelessness of $B$. It suffices to arrange total zero modulo three at $P$, including its prescribed
contributions, for then the total at $Q$ is also zero and we can solve on both paths. Thus two
joining edges suffice. So do a joining edge and a joining component missing $z$ that can give a
nonzero ternary total to $P$. Indeed their signs can be chosen independently.

We use the following detour. If a joining component $D$ has two consecutive contacts on $P$,
replace the interval between them by a route through $D$. The contacts are distinct by cubicity,
counting the ports at the ends of $P$. An attachment from $Q$ to $D$ now gives a joining edge
or reaches a smaller joining component contained in $D$. In fact no remaining part of $D$ can
meet the discarded open interval and every such part attaches to the new route. A previously
specified joining edge is retained if the two contacts are on the same side of its end on $P$.

Connectedness ensures a joining edge or a joining component. Some pairing has a joining
edge. Otherwise, over all pairings minimize the order of a joining component missing $z$, if
one exists. It has at least three attachments, so a detour contradicts minimality. Thus the
unique joining component for every pairing contains $z$. It has at least two contacts on each
path, since a single attachment there would be a bridge. Minimizing its order again gives a
contradiction by a detour.

Suppose some pairing has a joining edge $g$ and a joining component $D$ missing $z$. Minimize
$|V(D)|$ over such choices. We can assume no pairing has two joining edges. Thus $D$ has at
most two contacts on each path, by a detour retaining $g$. With a single contact on either path,
capping gives nonzero total there and hence on both paths. With two contacts on each path
a bridgeless $D$ gives the desired nonzero total by Lemma~\ref{r9.3}. At a bridge of $D$ both sides are
singletons by the incidence bound. Assign equal nonzero even values at each singleton with
opposite signs at the two vertices. This works unless each singleton meets both paths. In that
event reroute $P$ through both singletons to obtain two joining edges. This finishes the case.

For every pairing with a joining edge $g$ there is therefore exactly one joining component
$D$, and it contains $z$. Existence follows as otherwise $g$ is a bridge. Minimize $|V(D)|$ over these
choices. The same detour retaining $g$ shows that the numbers $a,b$ of contacts on $P,Q$ belong
to $\{1,2\}$. Adjoin to each path all components off the paths meeting only that path. Take the
induced graphs on the resulting two sets and on $V(D)$, retaining severed ends as ports. They
are connected proper subgraphs with $3+a,3+b,1+a+b$ ports, respectively. Each inherits
the incidence bound.

On any of these three graphs a nonzero zero-sum list extends provided that no pair of ports
cut off at a singleton by a bridge sums to zero. Indeed every bridge cuts off such a singleton,
since the two sides have at most seven outgoing incidences in all. Give the bridge the forced
nonzero value and split at all bridges. A remaining nonsingleton component is bridgeless with
four or five ports. Apply Lemma~\ref{r9.6} or induction. A singleton satisfies its equation by the
zero sum. With four ports and a bridge the graph consists of two singletons, so testing one
pair suffices. With five ports every bridge cuts off a distinct singleton bearing two of the five
original ports, so at most two disjoint pairs need be tested. On each path side a singleton pair
must contain one original odd port and one of the links to the other two graphs. Indeed these
positions all lie on the path, which uses two internal incidences at each inner vertex. Its two
ends are distinct since $B$ is bridgeless and has more than one vertex.

Denote the odd entries on $P,Q$ by $p_{1},p_{2}$ and $q_{1},q_{2}$, and the even entry at $z$ by $c$. We
choose the value $d$ on $g$ and lists $A,B^{\prime}$ on the other links so that the three rows
\[
(p_{1},p_{2},d,A),\qquad(q_{1},q_{2},-d,B^{\prime}),\qquad(c,-A,-B^{\prime})
\]
have sum zero modulo six, and the two entries in every tested pair have nonzero sum.

Choose $d$ odd. On a side with just one contact to $D$, its entry is forced by the row sum
and is odd. The single possible pair test on this side forbids at most one value of $d$, since it
pairs a prescribed odd entry with a variable entry of coefficient $1$ or $-1$ in $d$. On a side with
two contacts, consider for now just the possible pair using $g$. This again forbids at most one
value. Thus at least one of $1,3,5$ works for $d$.

On each side with two contacts to $D$, their required sum is odd. Give these contacts
opposite parities. We can do this so that every tested pair in the last row also has opposite
parities. Indeed these requirements form the union of two matchings, one on the contacts of
each double attachment and the other given by the tests at $D$. Every circuit alternates, hence
is even. The entry at $z$ is fixed even and a single contact on either side is fixed odd. If both
sides have a single contact, the last row has no test. Otherwise at most one entry is fixed odd.
A path between two fixed entries starts and ends with a test edge, hence has odd length, as
required. This proves that the parities can be assigned.

On a side with two contacts choose the odd contact value from $1,3,5$. Avoid its required
pair sum with the even contact, to keep the latter nonzero. At most one more value is excluded
by a test with a prescribed odd entry on this side. The even contact automatically passes
any such test. This completes the first two rows. The sum in the last row is now zero by the
original sum condition, and opposite parities ensure all its tests. Joining the three extensions
proves the induction.
\end{proof}

\subsection{Lifting across a chain of minimum cuts}\label{sec9.5}
Let $D$ be a connected bridgeless positive graph, cubic counting four ports at distinct vertices.
Suppose each set of at least two vertices has at least four outgoing incidences, ports included.
Use port contributions $5,4,-5,-4$, the first two at the sources and the last two at the sinks.
A source set contains both source vertices and neither sink vertex. Measure its cut in internal
edges of $D$.
\par
The two sources send nine units in total. A cut of size three
is the only place where the Hall bound used in
Lemma~\ref{r9.2} might fail. We shall arrange the integer sum on a
chain of such cuts while solving only modular problems inside its
layers.

\begin{lemma}\label{r9.8}
If the minimum size of a source cut is three, the given contributions extend to
a nowhere-zero integer $6$-flow.
\end{lemma}

\begin{proof}
Take a maximal chain $X_{1}\subset\cdots\subset X_{h}$ of source sets with cuts of size three. The layers
are $X_{1}$, the successive differences and $V(D)-X_{h}$. By submodularity the minimum source
sets are closed under union and intersection. Hence every minimum source set $Y$ is a union
of layers. Indeed $Y$ contains $X_{1}$ and is contained in $X_{h}$ by extremality. Between consecutive
sets $X_{i},X_{i+1}$, the minimum set $X_{i}\cup(Y\cap X_{i+1})$ equals one of them.

Orient each edge between layers in their increasing order. On each of the cuts in the chain
use a triple from
\[
\mathcal P=\{\text{permutations of }A=(2,3,4),\ B=(2,2,5),\ C=(1,4,4)\}.
\]
Use negative contributions on the earlier side and positive ones on the later side. All triples
have integer sum nine. An edge passing over a layer retains its value. Inside each layer we
first seek only a modular solution.

\textbf{The first and last layers.} The first layer is connected. Otherwise each component has at
least two exits by bridgelessness of $D$. Each side of an internal bridge in this layer contains a
source. Indeed a side without sources has at least one exit, and deleting this side would leave
a smaller source set with at most three exits. Each bridge therefore separates the two sources.
Each side has at least one exit, so one side has exactly one. Its three outgoing incidences force
it to be a singleton. Thus each bridge cuts off a source with one exit, and there are at most
two such bridges.

For a source of weight $t$ in such a singleton, exclude the value $t$ at its exit. This makes
the forced bridge value nonzero. After removal of the singletons the remaining connected part
is bridgeless or a single vertex. Before removal there are exactly two odd port values, one
prescribed and one among the exits. Replacing a pair by its sum leaves at most two odd
values. With no removal use the modular part of Lemma~\ref{r9.2}, which uses only the zero sum
modulo six and the two odd positions. After one removal there are four positions, and at most
two odd, so Lemma~\ref{r9.6} applies. After two removals the remaining three outgoing incidences
force a singleton. Thus one may allow all of $\mathcal{P}$, exclude equality with $4$ or $5$ at one position,
or exclude equality with $4$ and $5$ at two different positions, respectively. There are thirteen
such families. The same argument in reverse applies at the last layer.

\textbf{An intermediate layer.} Let $L=X_{i+1}-X_{i}$ and suppose that $m$ edges enter $L$ from $X_{i}$.
Exactly $m$ edges leave $L$ forwards, and $3-m$ edges pass over it. We have $2\le m\le3$ by the
incidence bound and connectivity. If $T$ is a nonempty proper subset of $L$ with $a$ entering and
$b$ leaving edges to the other layers, then
\[
|\delta_{D[L]}(T)|>|a-b|.
\]
For the two inequalities apply minimality of the cut and maximality of the chain to $X_{i}\cup T$
and $X_{i+1}-T$. Consequently $D[L]$ is connected and each bridge has equal numbers of inputs
and outputs on either side. Neither side can have none, by bridgelessness of $D$.

For $m=2$ preserve the value on the bypass. Pair the two remaining inputs with the
two outputs, respecting the two singletons if a bridge occurs. With a bridge both sides are
singletons by the incidence bound. Require a fixed input to differ from its paired output. The
two remaining sums agree, so this suffices for a nonzero bridge. Without a bridge the same
rule suffices by Lemma~\ref{r9.6}, since the four entries cannot all be three.

For $m=3$ require one triple to be a permutation of $A$ and the other of $B$ or $C$. Each bridge
cuts off a singleton with one input and one output, by the same incidence count. These pairs
form a partial matching. Require unequal values in every matched pair. With no bridge we
have two odd positions, and the four even residues, using opposite signs at input and output,
split three to one. Apply Lemma~\ref{r9.4}(2). With bridges remove all the singletons as before.
With five positions use the modular part of Lemma~\ref{r9.2} for two odd values, or Lemma~\ref{r9.4}(1)
for none. With four use Lemma~\ref{r9.6} and with three use the singleton equation. In these
applications the incidence bound is inherited, counting the severed ends as ports.

\textbf{Composition of the layers.} We show directly that at every cut at least four permutations
of $A$ can be reached from the first layer. Denote the set of the six permutations by $\mathcal{A}$. Let $B_{i}$
be the permutation of $B$ with $5$ in position $i$, and $C_{i}$ the permutation of $C$ with $1$ in position
$i$. Set
\[
\mathcal{A}_{i,t}=\{p\in\mathcal{A}:p_{i}\ne t\},\qquad i\in\{1,2,3\},\qquad t\in\{2,4\}.
\]
At each cut the available triples contain at least one of the following families, with $i\ne j$ in
the second line.
\[
\mathcal{H}_{i}=\mathcal{A}_{i,4}\cup\{B_{s}:s\ne i\},
\]
\[
\mathcal{D}_{ij}=\mathcal{A}_{i,4}\cup\{B_{s}:s\ne j\}\cup\{C_{i}\},
\]
\[
\mathcal{G}_{i}=\mathcal{A}_{i,2}\cup\{B_{1},B_{2},B_{3}\}\cup\{C_{s}:s\ne i\}.
\]
Indeed the first layer allows some $\mathcal{D}_{ij}$. We can impose the exclusions of $4$ at $i$ and $5$ at $j$ even
if one or both are unnecessary.

For $m=3$, complete the partial matching arbitrarily to a perfect matching and number
the positions accordingly. A permutation of $A$ can be followed by $B_{s}$ if its $2$ is at $s$, and by $C_{s}$
if its $4$ is at $s$. Both rules are reversible. Hence $\mathcal{H}_{i}$ gives $\mathcal{G}_{i}$, and $\mathcal{G}_{i}$ gives $\mathcal{H}_{i}$. Also $\mathcal{D}_{ij}$ gives
$\mathcal{H}_{k}$, where $k$ is the remaining index. Indeed all $B_{s}$ are available as outputs. For an output in
$\mathcal{A}_{k,4}$, use the input $B_{s}$ at the position of its $2$ if $s\ne j$. Otherwise its $4$ is at $i$, so use $C_{i}$.

For $m=2$, number the positions according to the pairing, with bypass at $r$. Among
triples having the same entry at $r$, any two distinct triples are compatible. In fact their other
coordinates have equal sum and differ in both positions. There are four triples with entry $2$
at $r$, four with entry $4$, and two with entry $3$. Each displayed family contains at least two
triples with entry $2$ at $r$, so all four are available as outputs. For $\mathcal{H}_{r}$ or $\mathcal{D}_{rj}$ both triples with
entry $3$ are present and can be interchanged. This gives $\mathcal{H}_{r}$.

In every other family at least two triples have entry $4$ at $r$. Indeed $\mathcal{H}_{i}$ and $\mathcal{D}_{ij}$ with $i\ne r$
contain both such permutations of $A$, while $\mathcal{G}_{i}$ contains at least one such permutation and
at least one such $C_{s}$. Thus all four triples with entry $4$ at $r$ are available as outputs. Every
family has at least one triple with entry $3$ at $r$. Interchange its other two entries and let $k$ be
the position of $2$ in the resulting triple. The available outputs contain $\mathcal{D}_{kr}$. This proves the
induction.

The last layer accepts at least four permutations of $A$ as well. Two subsets of $\mathcal{A}$ of size
at least four must intersect. We can therefore select consistent triples through all layers and
combine their modular solutions.

Finally the only possible Hall violation in the proof of Lemma~\ref{r9.2} has port sum $-9$ and
internal boundary three. Its complement is a minimum source set. The violating set must
therefore be a union of whole layers. At every layer the contributions at its external ports and
interlayer edges have integer sum zero, since the through triples have sum nine. Summing over
the union shows that the actual contributions on its three cut edges sum to nine. Replacing
them by their positive residue representatives cannot decrease the sum. This contradicts the
strict Hall violation, proving the lemma.
\end{proof}

\subsection{One negative edge incident with a terminal}\label{sec9.6}

\begin{theorem}\label{r9.9}
Suppose that $W$ has only one negative edge $e$ in some switching. If $e$ has a
terminal as an end, then $W$ admits a replacement.
\end{theorem}

\begin{proof}
The assertion for $K_{4}$ follows by direct calculation. If $ij$ is negative, use port contributions $(a,b,-c)$ for $a+b+c=0$, value $c$ at both ends of $ij$, and values $b,a$ at the first ends of
$ik,jk$, respectively. For larger orders there is no triangle, since its three outgoing edges would
give a nontrivial three-edge-cut.

Suppose $e=pu$ at the terminal $p$. Let $v$ be the other neighbour of $p$ in $W$, and $i,k$ the
other terminals. The positive graph $D=H-\{x,p\}$ has four distinct terminals $i,k,u,v$. It is
bridgeless. Indeed $W$ is bridgeless, and a bridge in $D$ would produce a two-edge-cut in $W$ not
isolating one terminal, since $D$ has minimum degree two. Every two-edge-cut of $W$ isolates a
terminal by completing at $x$.

Choose $i$ so that no cut of two edges in $D$ separates $\{i,v\}$ from $\{k,u\}$. This is possible
unless both choices give such cuts. In the latter case the two cuts cross. The four intersection
regions each have at least two edges leaving them internally in $D$. Summing shows equality
throughout. Each region has also exactly one port. It must be a singleton by the cut hypothesis
in $H$, so $D$ is a square. Then $H=K_{3,3}$ by triangle freeness. For this case denote the
three terminals by $i,j,k$ and the other two vertices of $W$ by $h,l$ with $kl$ negative. Use the
contributions $(-a,b,c)$ at the terminals and the following pairs from them toward $h,l$.
\[
(t,a-t),\qquad(-b-t,t),\qquad(b,a).
\]
Choose $t$ within five of $0,a,-b$ and different from all three. These three numbers span at most
five, so at least six integers are available before the exclusions. The equations now follow from
$a+b+c=0$.

For the chosen $i$ prescribe $-a,b,c$ at $i,p,k$, with $a+b+c=0$. Give $e$ contribution $a$ at
both ends. The remaining end at $p$ must have contribution $c$, so the four positions $i,k,u,v$
in $D$ require $(-a,c,a,-c)$. They cannot all be three modulo six. A modular flow therefore
exists by Lemma~\ref{r9.6}. For a lift use the Hall argument in Lemma~\ref{r9.2}. A violating proper set
with internal boundary $r$ requires its port sum in absolute value to be at least $6+r$. The total
positive sum $|a|+|c|$ is at most nine. Thus the set must separate two ports of one sign from
the other two, with $r=2$ or $3$. As $a,c$ have opposite signs in this case, this is the partition
$\{i,v\}|\{k,u\}$. We excluded $r=2$. If $r=3$ and $|a|+|c|=9$, this cut separates precisely
the prescribed terminals of the two signs. The minimum source cut now has size three, so
Lemma~\ref{r9.8} gives the required extension. In all other cases Hall's inequalities already hold.
Restoring $p$ gives the asserted replacement.
\end{proof}

\subsection{An interior negative edge}\label{sec9.7}
A balanced $W$ admits a replacement by Lemma~\ref{r5.1} after
switching positive. We discuss the remaining case in which the
only negative edge $e=uv$ meets none of the three terminals.

\begin{lemma}\label{r9.10}
For each ordering $i,j,k$ of the terminals and every additive integer triple
$(a,b,c)$ the positive graph $Q=W-e$ admits a nowhere-zero modular extension of
\[
(-a,b,c,a,a)\quad\text{at }i,j,k,u,v.\tag{9}
\]
\end{lemma}

\begin{proof}
All five positions are distinct. The graph $Q$ is connected and bridgeless since $W$ is
bridgeless and a two-edge-cut in $W$ must isolate a terminal. Every proper nonsingleton set
has at least four outgoing incidences since its complement in $H$ contains $x$ and another vertex.
The whole of $Q$ has five ports. The sum of (9) is $a+b+c=0$, so the assertion follows from
Lemma~\ref{r9.7}.
\end{proof}

Fix one such ordering and give $e$ contribution $a$ at both ends. Any integer extension of (9)
gives the required replacement, reversing the incidence at $i$. Here is the precise list of potential
failures of the Hall argument for a given modular solution. By negation and interchanging
$j,k$ assume $a>0$ and $b\le c$. Each port alone has absolute value at most five. A violating cut
therefore has two ports on one side and three on the other. Let $P$ denote the two positions,
$s$ the absolute value of their sum, and $r$ the internal cut size. Restoring $e$ and placing $x$ with
the majority of $i,j,k$ gives a cut of $H$ of size at least four. Hence
\[
4-[|P\cap\{u,v\}|=1]-[P\cap\{i,j,k\}\ne\varnothing]\le r\le s-6.
\]
For a pair with one member of each kind, the sum is $0,-c$ or $-b$. For a pair among $i,j,k$ only
$-a+b$ can have magnitude at least nine, as $b\le c$ and $b+c=-a$. For $u,v$ one needs $2a\ge10$.
Substitution gives precisely
\[
\begin{array}{cccc}
(a,b,c)&P&s&r\\
(4,-5,1)&i,j&9&3\\
(5,-4,-1)&i,j&9&3\\
(5,-4,-1)&u,v&10&4\\
(5,-3,-2)&u,v&10&4
\end{array}\tag{10}
\]
In particular one must allow both cut sizes for the same triple in the middle two rows.

\subsection{A protected four-port assignment with the negative edge odd}\label{sec9.8}
We keep actual port contributions in the switching with just one negative edge. In particular
there are no changes of sign at individual ports below.

\begin{lemma}\label{r9.11}
Let $D$ be an unbalanced four-port shore with just one negative edge $e$. Require
$e$ to be odd and every unbalanced four-boundary to be protected, including that of $D$. Then the
following modular assignments exist.

\noindent\hangindent=2em\hangafter=1
\makebox[2em][l]{\normalfont(1)}Every permutation of $(2,2,2,4)$ and its negative.

\noindent\hangindent=2em\hangafter=1
\makebox[2em][l]{\normalfont(2)}At any two odd positions the relation contains an affine line of slope $1$ in ternary coordinates whenever the other two positions receive opposite nonzero even values. Moreover
there is a partition of the four positions into two pairs such that if the odd positions are
in different pairs the same assertion holds for arbitrary nonzero even values at the other
two.
\end{lemma}

\begin{proof}
Induct on the order. First suppose that there is no nontrivial internal two-edge-cut. In this case we show (2) for all choices of positions and even values. The terminals are
independent, since an adjacent pair would give such a cut.

Suppose there is no proper unbalanced set of boundary four. For (1) prescribe the odd
value $q$ at both ends of $e$ such that twice $q$ plus the prescribed sum is zero modulo six. Delete
$e$. If neither end is a terminal the remaining six-port graph is bridgeless, since a bridge would
give a nontrivial two-edge-cut together with $e$. Apply Lemma~\ref{r9.4}(2). If one end is a terminal,
delete this vertex as well. The remaining incidence there is determined by its two prescribed
entries, one odd and one even. It is odd. This leaves five ports with two odd entries in a
bridgeless graph, since a bridge after deleting $e$ could only isolate that terminal. Apply the
modular argument of Lemma~\ref{r9.2}.

Otherwise each proper unbalanced set of boundary four contains both ends of $e$, and at
most one terminal. Indeed two terminals in the set would give an internal cut of size at most
two, with neither side a singleton. The union and intersection of two such sets both have
boundary at least four. By submodularity both have boundary four and the union is still
proper, as it contains at most two of the four terminals. The union is unbalanced since it
contains either original set. Let $J$ be the unique largest such set. Its induced graph is itself
an ordinary four-port shore. It contains a circuit, and deleting a vertex of internal degree at
most one would give a nonsingleton set of boundary at most three. Thus the terminals are
distinct. It is connected by the incidence bound, and each side of an internal bridge would
require at least three ports, which is impossible.

Contract $J$ to $s$ in $K$. The remaining edges are positive. No ordinary vertex sends two
edges to $s$ by the boundary bound on its union with $J$. Every proper set containing $s$ and at
least one further vertex has boundary at least five by maximality. The graph $K$ is bridgeless
by contraction and only $s$ could be a cut vertex. If it were, two components would each send
two edges to $s$, making both components single terminals by the two-edge-cut condition. But
$K-s$ has at least three terminals. Thus $K$ is $2$-connected. For the child at $s$ call the pairs
meeting both classes of its inductive partition allowed. Thus at most one of the three other
positions is disallowed with a given one.

We prove (2) in both cases just considered. Use a path between the odd terminals passing
through $e$ in the first case and through $s$ by an allowed pair in the second, counting the port
as one position at an end. A path through a given edge exists by $2$-connectivity. In the second
case start with a path through $s$. If its passage is disallowed, an unused edge there can start
a detour to another vertex of the path, by connectivity after deleting $s$. It replaces one of the
two incidences at $s$ by one in the other class.

Give nonzero even values to all attachments and chords. As in the preliminary argument
of Section~\ref{sec9.2}, the only possible difficulty off the path is a chain of ordinary singleton blocks
between the two prescribed even terminals. Its length is at least two by independence. Take
routes from its two ends and its first internal vertex to the chosen path. The routes are disjoint
except possibly at the contacts. In the first case two contacts are on the same side of $e$ and
distinct, giving a detour through at least one of the prescribed even terminals while retaining
$e$. In the second case two distinct contacts on one open side of $s$ work in the same way. If
none exist, there is a contact at $s$ with the other two on different sides, or a repeated contact
at $s$. Indeed only $s$ can receive two such edges. Combine a contact at $s$ with another distinct
contact. There are two choices of the resulting passage at $s$ sharing one incidence, so at least
one is allowed. Either detour visits at least one even terminal. To justify the choice when one
contact is at $s$, pair it with either of two contacts on opposite sides. The new passages share
the new edge into $s$ and have different retained edges. When two contacts are at $s$, pair either
with the third contact. The new passages then share a retained edge and have different new
edges. In both cases just one partner of a fixed edge is forbidden. With at most one remaining
prescription off the path, capping and negation suffice. Thus all exterior values can be fixed.

In the first case use odd values along the path. The negative edge changes the ordinary
relation of slope $-1$ between end contributions to one of slope $1$. In the second case the
inductive relation at $s$ has slope $1$ and the rest of the path transmits it unchanged. The
negative edge is odd in either case. This proves (2).

For (1) with a child at $s$, it suffices to find a circuit through $s$ with an allowed passage
and an exterior solution with all attachments even. Indeed the positive path through the
remainder gives a line of slope $-1$ between the two odd contributions at $s$. It meets the line
of slope $1$ from the child. The unused incidences at $s$ are even.

Finding the circuit. Let $R=K-s$. Call the original ports of $R$ positions of type $A$ and the
attachments to $s$ positions of type $T$. There are $p$ of each type, $p\in\{3,4\}$. If $X$ is a nonempty
proper vertex set in $R$ with $a$ positions of type $A$ and $t$ of type $T$, then
\[
|\delta_{R}(X)|>|a-t|.
\]
In fact the boundary of $X\cup\{s\}$ in $K$ has size $4+|\delta_{R}(X)|+a-t$, at least five by maximality.
Using the other side in place of $X$ interchanges $a-t$ and $t-a$. Thus on each side of a bridge
there are equally many positions of the two types and at least one of each, by bridgelessness of
$K$. Every block obtained on deleting the bridges has $k$ positions of each kind and tree degree
$d$ with $k+d\le p$. A singleton has $(k,d)=(1,1)$ or $(0,3)$. A nonsingleton is $2$-connected and
$2k+d\ge4$.

Group the four incidences at $s$ into two complementary allowed pairs. When $p=3$, choose
the pair consisting of two $T$-positions. For $p=4$ prefer a pair split between blocks. Follow
the path of blocks joining this pair. A branch off this path has at most two $A$-positions, as
it contains at most two unused $T$-positions. Its prescriptions fit with a free even value at its
attaching edge unless the two marks lie in singleton blocks joined by a chain of singletons.
Indeed the capping and two-port argument preceding (8) applies with the attaching edge and
all $T$-ports free. In that exception both marks lie on leaves bearing one position of each
kind. All other blocks in the branch have degree at least three, including the attaching edge.
Consequently the branch consists of the two leaves and one singleton of degree three.

Such an obstruction requires $p=4$. Choose the two $T$-positions of the obstructing branch
instead, which form the complementary allowed pair. Unless the opposite branch has the same
form, the branches can now be solved. For two such branches joined at their centres choose
one leaf from each with the resulting pair allowed. The two omitted leaves each have only one
even prescription.

In a visited block the odd positions are the entrance and exit, counting a chosen $T$-port at
an end. Fit the original $A$-prescriptions and the even values received from branches, leaving
unused $T$-ports free and even. At a singleton the result is an affine bijection on the two odd
coordinates. In a nonsingleton block we have at most three even prescriptions unless $R$ is a
single block with $p=4$. In fact a nontrivial path of blocks gives at most $k+d-1$. For a single
visited block and $p=4$ both complementary pairs lie within blocks, by our preference. If in
different blocks these must be adjacent with $k=2$ each, since no block can have $k=0,d=2$.
If in one block then there is no other block. With at most three prescriptions apply the path
argument of Lemma~\ref{r9.2}. Choose a path through as many prescribed marks as possible. If two
remain in one component, a singleton chain would give a detour through both, losing at most
one mark. Thus the even attachments can be fitted, with free even ports counted as extra
exits. The resulting lines compose through all visited blocks.

The single block with four marks. In this case $A$-positions and $T$-positions are distinct since
$R$ has minimum degree two. The $A$-positions are independent by the two-edge-cut condition
in $D$, and the $T$-positions are independent by the strict inequality for $X$ above. Maximize
the number $m$ of $A$-positions on a path $P$ joining an allowed pair of $T$-positions, over all such
pairs. We have $m\ge1$.

If $m=1$, an ear through any two of the remaining three marks is impossible. Thus if
all three are in one component they lie in one nonsingleton block $M$, with exactly two exits
towards $P$ since their contacts must straddle the unique mark. The strict inequality for $M$
forces both unused $T$-ports to be on $M$. Go from one of them through a mark of $M$ to a
contact on $P$ and then to an end of $P$ via its mark. We may start at either of the two $T$-ports
in $M$, so this gives an allowed pair, a contradiction. Otherwise all outside components have
at most two marks and fit by the preceding argument.

Only $m=2$ with a singleton chain between the two omitted marks $z,t$ can therefore fail.
Let $a,b$ be the marks in order on $P$. Extend the chain at $z,t$ to contacts $l,h$ on $P$. These
contacts are distinct since every vertex of $P$ has at most one edge available. By maximality
they precede $a$ and follow $b$, respectively, up to interchange. The same holds for all choices
of contacts. Any internal chain vertex without a $T$-port gives a contact strictly between $a,b$,
since a contact in either outer interval yields a detour gaining a mark. Choose the last such
vertex towards $t$ and detour from $l$ via $z$ to its contact. This retains $b$, and the omitted tail
towards $t$ has no contact on the discarded segment. Indeed the chosen vertex lies on the new
path. Any vertices strictly between it and $t$ along the chain have a free $T$-port as their third
incidence, and all the contacts reached beyond $t$ follow $b$. Thus the omitted marks are now
separated and capping suffices. As the two types are each independent, failure requires the
chain $z,r,t$ of types $A,T,A$. This applies to every path with two marks between allowed ends.

Let $r^{\prime}$ be the fourth $T$-position. The pair $r,r^{\prime}$ is allowed since it is complementary to the
allowed end pair of $P$. Deleting $z,r,t$ leaves $R$ connected since they are consecutive vertices
of degree two in a $2$-connected graph. Join $r^{\prime}$ to the union of $P[l,h]$ and the routes from $z,t$
to $l,h$, deleting $z,t$ from those routes and stopping at first contact. A contact on the route
towards $l$ or on $P[l,a]$ gives a path from $r$ via $t,h,b,a$ to $r^{\prime}$, with three marks. The other end
is symmetric. Hence the contact is strictly between $a,b$. Follow $r,t$ to $h$, then $b$ to this contact
and on to $r^{\prime}$. The omitted marks $z,a$ must be joined through a single $T$-position. It is the
neighbour of $z$ other than $r$, and lies on $P$ since $a$ has degree two. Thus it is $l$. Similarly $h$
is adjacent to $t,b$. The seven vertices $a,l,z,r,t,h,b$ form a path with just two edges out in
$R$. Its complement contains $r^{\prime}$ and has only three outgoing incidences, so is the singleton $r^{\prime}$.
On this alternating eight-cycle take the longer arc between consecutive $T$-positions forming
an allowed pair. Such a pair exists since each $T$-position has only one forbidden partner. The
omitted single mark fits by capping. This proves (1) in the unsplit case.

Splitting at two edges. Split at a nontrivial internal two-edge-cut. Both sides have two original
ports by the boundary bound. Continue to split cuts separating the left and right pairs of each
piece, with the two severed incidences forming a new pair. Each resulting piece is connected.
Indeed, on splitting a bridgeless piece, every component of a side needs at least two of the
cut edges. There are only two. If there is a further split separating the inherited pairs, we
continue until no such split remains. A bridge in a piece requires at least two ports on each
side, so both sides have just three outgoing incidences and are singletons. This is a rung, two
vertices joined by one edge, each carrying one port of each pair since the preceding piece was
bridgeless. Every other piece is an ordinary four-port shore of smaller order. Each positive
shore simulates a positive rung by Lemma~\ref{r9.6}, since a rung accepts only zero-sum lists. For a
positive piece, the four prescribed contributions of the simulated rung already satisfy the sum
condition in the original coordinates. The inductive assertion is applied to a smaller piece
with $e$ internal only when it is bridgeless. In that case $e$ lies on a circuit there, so the piece
really is unbalanced.

Every cyclic set of boundary four meeting both sides of a join uses both joining edges.
Indeed its intersection with each side has at least three outgoing incidences, and at least four
unless a singleton. If only one edge joins the intersections they must both be singletons. If
both are used, both intersections have at least two vertices by distinctness of the ends at
the join. They consequently have boundary four. Within the first and last piece met, a
proper intersection using both ports at the join and having boundary four would leave a cut
separating the two pairs, or an internal bridge if it included one further outer port. In a rung
the two joining ends exhaust the vertices. Thus the set is an interval of complete pieces. For
clarity, a piece strictly between the first and last meets the set in all four joining positions.
Successive application of the two-side count gives boundary four on that intersection, leaving
no internal edge to its complement. Connectivity of the piece then forces its inclusion in
full. This argument applies after each split and allows further recursion inside a piece. If $e$
is internal to a bridgeless piece, use (1) and (2) there by induction. If $e$ is one of the joining
edges, use the two incident pieces as rungs, obtaining an unbalanced square. For the square
all even lists are possible with $e$ odd by using odd values on the circuit. For (2) make precisely
the arc through $e$ between the two odd positions odd. Its complementary arc is positive and
even. If that arc has no internal vertex, give its edge either even nonzero value. If it has one
internal vertex, give both incidences there the value of its port. With two internal vertices
this same rule works when their port values are opposite, since the two contributions across
their common edge must be opposite. This last case occurs exactly when the odd arc is $e$
itself. The odd arc gives a line of slope $1$ because it contains exactly one negative edge. Thus
the ends of $e$ and the other two vertices form a partition as required in (2).

Here and below the elementary transmissions along a positive rung have the following precise form. With incoming contributions $a,b$ and with $c,d$ transmitted to the next piece, its two
outgoing contributions are $-c,-d$. For a choice of row order its rung edge has contributions
$c-a$ and $d-b$. Thus the conditions are
\[
c+d=a+b,\qquad c\ne a\pmod{6}.
\]
They also imply $d\ne b$. For a change from an even pair to an odd pair, or conversely, only
the sum matters. For mixed pairs a change of odd row requires only equality of sums. In a
fixed odd row the two even entries must differ in transmission coordinates, equivalently have
nonzero sum in the local end coordinates.

In these two cases we have a central piece satisfying (1),(2), with two possibly empty
sequences of positive rungs on its sides. If these sequences are both empty we are done. In
using the square simulation on two pieces, a positive piece is restored with the same four
contributions. An unbalanced interval must contain both simulated pieces in full. In the
other case it must contain the central unbalanced piece in full.

For (1) the external pairs are one equal and one opposite. Transmit the opposite pair by
exchanging the two even entries at successive rungs. If the equal pair reaches the central piece
directly use (1) there. Otherwise use odd pairs of the same sum through that sequence of
rungs. Such a pair fits the first rung by change of parity. The relation of slope $1$ at the centre
from (2) meets any prescribed sum, since the sum has nonzero coefficient on that line. In
propagating through further rungs the same sum is preserved, and one may work backwards
from the central pair by changing the first odd coordinate at each step. The opposite even
side has no unit pair.

For (2) with opposite even values at one end transmit these by exchanges. On the other
side use the slope $1$ line at the central piece, and transmit the two odd entries by translations,
fixing an arbitrary even nonzero value on each rung edge. Finally for one odd position at each
end use one odd position on each join, changing rows at each rung. The internal even entries
are free. Since at least one sequence is nonempty, choose the two even values at the central
piece opposite. The corresponding line transmits to a line of slope $1$ on the outer pair. In this
last construction every join contains an even entry.

It remains possible that $e$ is the internal edge of a rung. At least one of the two positive
sequences on its sides is nonempty. For (1) choose a nonempty side to carry odd pairs from
that rung to its last join, then change to the required even pair. Transmit the prescribed
even pair $(a,b)$ on the other side to the rung, choosing this other side to have opposite inputs
if possible. If it has equal inputs it is empty. For $q$ as in the first paragraph the other two
contributions at the negative rung are $-a-q,-b-q$. They are odd and their sum is precisely
the prescribed sum at the far end modulo six. As before, odd pairs pass from one rung to the
next by changing the first coordinate and preserving the sum.

For (2) with opposite even values on one side take $(a,b)$ there as before. Now let $q$ vary
through all three odd residues. The pair $(-a-q,-b-q)$ gives the required line, and any
further positive rungs transmit it by translations. When the odd positions are at different
ends use different rows for them at the negative rung, say $(w,f)$ and $(g,z)$ in row order, with
$f,g$ even. This can be done since at least one positive sequence is nonempty. At a positive
rung a change of odd row always works. If the odd row is to remain the same, choose the
two even entries so that their sum is nonzero. The position of the odd row at the end of a
nonempty sequence can therefore be chosen freely, with the final even entry at the negative
rung not prescribed in advance. We obtain $q=-w-g$ and $z=w+g-f$, as required. In the
split construction with at least one exterior rung, the left and right pairs themselves form the
partition required in (2). In all cases with both odd positions at the same end or with no odd
positions one whole side has no unit pair. The two even positions at the external boundary
protect the whole piece in a mixed prescription, including in the unsplit case. When a mixed
prescription passes through the negative rung itself, an interval containing it must contain a
join or an outer pair on either side. In the remaining case all joins are mixed. This protects
every unbalanced interval by the decomposition above and proves both assertions.
\end{proof}

\subsection{The cuts separating the two ends of the negative edge}\label{sec9.9}
For $a=5$ consider all vertex sets containing $u,v$ but none of $i,j,k$ with boundary four in $W$.
They include $\{u,v\}$. They are closed under union and intersection by submodularity and the
lower bound of four, since both resulting sets contain $u,v$ and omit the three terminals. Let
$U$ be their union. Every possible violation with the pair $u,v$ is on a cut of such a set and has
all four outgoing residues equal to $5$ at this set. Indeed its complement has port sum $-10$
and four positive representatives adding to less than ten, thus adding to four by divisibility.
If the set is disconnected in $Q$, each component has two exits by bridgelessness of $Q$, so each
must contain one of $u,v$ and be a singleton by the cut bound in $H$. But $\{u,v\}$ cannot give a
violation, since three contributions of residue $5$ cannot sum to zero at $u$.

\begin{lemma}\label{r9.12}
For $a=5$ there exists a modular extension of (9) avoiding every violation with
the pair $u,v$. Consequently the last row of (10) admits an integer extension.
\end{lemma}

\begin{proof}
We may assume $U\ne\{u,v\}$ by Lemma~\ref{r9.10} and the preceding observation. Thus
$Q[U]$ is connected and $W[U]$ is an unbalanced four-port shore. Indeed the path from $u$ to $v$
in $Q[U]$ closes with $e$ to an unbalanced circuit. A bridge in $W[U]$ would leave two sides with
six outgoing incidences in total. Both sides would be singletons, contrary to the choice of
$U$. By Lemma~\ref{r9.11} we can give its four ports the negatives of any permutation of $(2,2,2,4)$.
We shall choose the permutation on the exterior first. At $e$ the common contribution is odd
and twice it is $10$ modulo six, so it equals $5$. Every smaller candidate for a violation that is
connected in $Q$ also contains an unbalanced circuit after restoring $e$. All these candidates are
protected by the lemma.

Let $Y=W-U$, with three original positions and four positions at the cut, called exits.
It is connected. Otherwise every component needs at least two exits by bridgelessness of $Q$
and at least one original position by maximality of $U$. A component with two exits and one
original position would enlarge $U$ to a set of boundary three in $W$, impossible. Let $b_{X},t_{X}$
denote the numbers of original positions and exits on a set $X$ in $Y$, counting incidences. For
every nonempty $X$ with $b_{X}=0$ we have
\[
|\delta_{Y}(X)|>t_{X}
\]
by maximality. In particular any two distinct vertices bearing exits and no original position
cannot be adjacent if each bears one exit and has degree two in $Y$.

Suppose first that $Y$ is bridgeless. The original entries are $-5,-3,-2$ or $-5,-4,-1$. Use
the modular argument of Lemma~\ref{r9.5} with the two odd entries as prescribed here. In either
case the odd values themselves are used only in solving along the final path by the total sum.
Of the five even positions four are exits and any one of those four can take residue $4$, the
others taking $2$. Thus for any two even positions either relative sign is possible. Any four of
the five even positions include at least three exits. Taking the exceptional residue $4$ at one
of those exits makes the four nonconstant, as required in that lemma. The two original odd
entries and all five even entries have total zero modulo six since the original entries sum to
$-10$ and the cut entries sum to $10$. This proves the modular assertion in both cases.

Suppose next that $Y$ has a bridge. On either side $X$ of it we have $0\le t_{X}-b_{X}\le1$, since
adding either side to $U$ gives boundary at least four. Both sides contain original positions by
the strict inequality above and bridgelessness of $Q$. Thus the side with one original position
has either one or two exits. In the former case this side is a singleton. To keep each bridge
sum nonzero, only a side with an even original position can impose a restriction. For original
residue $4$, choose the exit of residue $4$ at the singleton if present. The sum of the two exits
and that original residue in a three-position side is never zero. For original residue $2$, give a
singleton exit residue $2$ and place the exit of residue $4$ in the three-position side if present.
These rules are consistent since all the one-original sides containing the same original position
are nested, and distinct bridges have distinct partitions.
Indeed two bridges inducing the same partition would enclose a nonempty region with neither an original position nor an exit to $U$. It would have boundary two in $W$.

If there is a three-position side, or at least two singleton sides, all remaining components
after bridge deletion have at most five ports. Each resulting piece has zero or two odd entries,
since a new entry is the sum of the entries on a disjoint branch. Apply the modular part of
Lemma~\ref{r9.2}, Lemma~\ref{r9.3} or Lemma~\ref{r9.4}(1), or use a singleton equation at three ports. With
exactly one bridge cutting off a singleton the remaining piece is bridgeless with six ports, two
odd. Three of the four even positions are the unchanged exits. They are pairwise nonadjacent
by the strict inequality above. Indeed in the remaining bridgeless piece the endpoint of the
bridge cannot bear any other port. Hence two adjacent exit vertices would have four incidences
in $Y$, two of which form their common edge. Their two outgoing edges would contradict the
strict inequality with $t_{X}=2$. Now the proof of Lemma~\ref{r9.4}(2) applies without a multiplicity
assumption. That proof leaves only two disjoint adjacent pairs covering the four even positions,
impossible here. This finishes the extension on $Y$. The cut list agrees at both ends, proving the
modular assertion. In the last row of (10) there is no other kind of possible Hall violation.
\end{proof}

\subsection{Choosing the terminal at which to reverse the sign}\label{sec9.10}
Call a pair of terminals of $W$ separated if some three edges of $Q$ separate the pair from the
third terminal and $u,v$. By the cut bound preceding (10) three is the minimum possible size
of such a cut. If at most one pair is separated, choose $i$ in no separated pair. Otherwise choose
$i$ in two separated pairs. This choice is made before the additive triple is given.

\begin{lemma}\label{r9.13}
Suppose both $i,j$ and $i,k$ are separated pairs. Then each of the two triples
\[
(4,-5,1),\qquad(5,-4,-1)
\]
admits an integer extension of (9).
\end{lemma}

\begin{proof}
Choose shores $A,B$ of the indicated cuts in $Q$ containing $i,j$ and $i,k$, respectively,
and excluding all the other positions. Set
\[
I=A\cap B,\qquad J=A-B,\qquad K=B-A,\qquad R=V(Q)-(A\cup B).
\]
Thus $u,v\in R$. Denote $|\delta_{Q}(X)|$ by $\lambda_{Q}(X)$, excluding the ports. We have $\lambda_{Q}(I)\ge2$ by
bridgelessness. Also $\lambda_{Q}(R)\ge4$, since $e$ is internal to $R$ in $H$ and all three terminals are
outside $R$. Now
\[
6=\lambda_{Q}(A)+\lambda_{Q}(B)=\lambda_{Q}(I)+\lambda_{Q}(R)+2|E_{Q}(J,K)|.
\]
Consequently $\lambda_{Q}(I)=2$, $\lambda_{Q}(R)=4$ and no edge joins $J$ and $K$. As $I$ has just three exits in
$H$, it consists of $i$ alone. Both $Q[A]$ and $Q[B]$ are connected, since a disconnected shore would
have at least four exits in $Q$. Hence $i$ sends one edge to each of $J,K$. Each of $J,K$ then sends
two edges to $R$.
The two shores are $J\cup\{i\}$ and $K\cup\{i\}$. The vertex $i$ has port $-a$ and one link to each of $J,K$. The pairs $T_J,T_K$ record the contributions at $J,K$ on their links to $R$. The edge $uv$ is internal to $R$ when restored.
The three sets $J,K,R$ have boundary four in $H$. Each induces a connected graph in $W$,
since two components would require at least six exits. An internal bridge gives two parts with
six exits altogether and thus two singletons. Consequently each induced graph is a four-port
shore or a single edge. In particular the latter case for $R$ means $R=\{u,v\}$.

We use the following observation for the positive pieces. On a positive four-port shore any
nonzero integer list with entries of magnitude at most five, sum zero and positive part of sum
at most six extends by Lemma~\ref{r9.6} and the Hall argument of Lemma~\ref{r9.2}. On a single edge
the same holds whenever the two entries at one end have nonzero sum modulo six. Indeed the
forced edge value then has magnitude between one and five.

In the following table $h_{J},h_{K}$ are the contributions at $i$ towards $J,K$. The pairs $T_{J},T_{K}$
give the contributions at $J,K$ on their edges to $R$, respectively. Their negatives are used at
$R$. The first column specifies the triple by its first entry. The two rows for $a=4$ and the two
rows for $a=5$ will be used as indicated below.
\[
\begin{array}{ccccccc}
a&h_J&h_K&T_J&T_K&\text{list on }J&\text{list on }K\\
4&1&3&(4,2)&(1,1)&(-5,-1,4,2)&(1,-3,1,1)\\
4&-1&5&(2,2)&(1,3)&(-5,1,2,2)&(1,-5,1,3)\\
5&2&3&(2,4)&(2,2)&(-4,-2,2,4)&(-1,-3,2,2)\\
5&1&4&(2,3)&(3,2)&(-4,-1,2,3)&(-1,-4,3,2)
\end{array}
\]
In each row $h_{J}+h_{K}=a$, as required at $i$. The lists on $J,K$ are $(b,-h_{J},T_{J})$ and $(c,-h_{K},T_{K})$.
Their positive sums are at most six. When $J$ or $K$ is a single edge, its original terminal and
the link to $i$ are at distinct ends. Otherwise $i,j,x$ or $i,k,x$ would form a triangle and hence
yield a nontrivial three-edge-cut, since the five positions of $Q$ are distinct. Thus each end of
the single edge bears exactly one link to $R$. The two entries at either end have nonzero sum
modulo six in every row, with just one possible exception on $J$ in the third row. In that row
use the link of value $2$ at $j$ and the link of value $4$ at the other end. The two sums are $-2,2$.
The order of $T_{J}$ can be chosen freely in this row. This verifies the observation for $J$ and $K$.

Case 1. $R=\{u,v\}$. Each of $u,v$ has one neighbour in $J$ and one in $K$. Otherwise $Q-i$
separates $J$ together with one of $u,v$ from $K$ together with the other, and the two edges at
$i$ are bridges of $Q$. For $a=5$ take the last row, ordering both pairs by $u,v$. For $a=4$
take $h_{J}=-1$, $h_{K}=5$ and $T_{J}=T_{K}=(2,2)$. The latter lists on $J,K$ are permutations of
$(-5,1,2,2)$, so both extend. In either case the two entries received at either vertex of $R$ sum
to $-a$. Give $e$ contribution $a$ at both ends.

Case 2. $|R|>2$ and $a=5$. Here $W[R]$ is a four-port shore. Deleting $e$ leaves it connected,
so a path between $u,v$ together with $e$ gives an unbalanced circuit. Use the third row. By
Lemma~\ref{r9.11} there is a protected modular assignment on $W[R]$ with $e$ odd. Its contribution
at both ends is $5$ modulo six, by summing on $R$. We lift on the positive graph $Q[R]$, retaining
the contributions $5,5$ at $u,v$.

A Hall violation would have, on the side $X$ of positive port sum, a sum at least $6+|\delta_{Q[R]}(X)|$. Both $u,v$ must lie in $X$. If $t$ of the four links from $R$ to $J\cup K$ have their end in
$X$, then $|\delta_{Q[R]}(X)|+t\ge4$ by the cut bound in $H$. The positive port sum is at most $10-2t$.
It follows that $t=0$ and the internal cut has size four. The violation on the complementary
side requires the four positive representatives there to sum to at most $10-6=4$. Thus all
four cut entries are units.

If $Q[X]$ is connected, $W[X]$ is unbalanced, contrary to protection. If it is disconnected,
each component has at least two exits in $Q$ by bridgelessness, so there are just two, with two
exits each. Each must contain one of $u,v$ by the cut bound in $H$, and is then a singleton.
At $u$ the contribution $5$ and two unit entries cannot sum to zero modulo six, by parity. This
proves the lift.

Case 3. $|R|>2$ and $a=4$. Again $W[R]$ is a four-port shore and $Q[R]$ is connected. If both
links to $J$ are at $u,v$, take the second row. Since the four link ends in $R$ are distinct, each of
$u,v$ now has one further edge in $Q[R]$, with contribution $-2$ there. Deleting these two leaves
of $Q[R]$ gives a positive piece with list $(2,2,-1,-3)$. Its four exits again make it a four-port
shore or a single edge, and the observation applies.

Otherwise use the first row, placing the $4$ at a link whose end in $R$ is neither $u$ nor $v$.
With the prescribed $4,4$ at $u,v$, the list on $Q[R]$ is $(4,4,-4,-2,-1,-1)$. If $Q[R]$ is bridgeless,
apply Lemma~\ref{r9.4}(2). If there are bridges, each separates $u,v$, since restoring $e$ makes the
graph bridgeless. Each side of such a bridge contains at least one of the four link ends, by
the cut bound in $H$. A side with one link is a singleton by the same bound. Its port sum is
nonzero modulo six by the placement of the $4$. For two links the sum is also nonzero, since
no two entries of $(4,2,1,1)$ sum to four. This treats all bridges, by taking the side with fewer
links.

If there are bridges, cut them into ports with their forced residues. Each resulting component has at most five ports, as at least one group of two or more of the original six ports has
been replaced by its sum. Each list sums to zero modulo six. Use Lemmas~\ref{r9.6} and \ref{r9.7} on the
nonsingleton components and the equation on a singleton. This gives a modular extension on
$Q[R]$. In a failed lift the side $X$ of positive port sum again contains both $u,v$. With $t$ as in
Case 2 we obtain
\[
8-t\ge6+|\delta_{Q[R]}(X)|\ge10-t,
\]
a contradiction. Restoring $e$ with value $4$ finishes the proof.
\end{proof}

\begin{theorem}\label{r9.14}
Let $H$ be a simple $3$-edge-connected cubic graph with no nontrivial three-edge-cut, and set $W=H-x$. If a signing of $W$ can be switched to have at most one negative
edge, then $W$ admits a replacement.
\end{theorem}

\begin{proof}
The balanced case was handled before Lemma~\ref{r9.10}, and a negative edge meeting a
terminal is covered by Theorem~\ref{r9.9}. Otherwise choose $i$ as above and reverse the incidence at
$i$. For any additive triple, negate throughout and interchange the names of the other terminals
if necessary so that $a>0$ and $b\le c$. This does not change the choice of $i$. Use Lemma~\ref{r9.10}
and the Hall argument unless one of the cuts in (10) occurs. If $i,j$ is a separated pair and the
triple is $(4,-5,1)$ or $(5,-4,-1)$, then $i,k$ is also a separated pair by the choice of $i$. Apply
Lemma~\ref{r9.13}. In every remaining case with a possible violation we have $a=5$ and need only
exclude violations at the pair $u,v$. Lemma~\ref{r9.12} does so. Restoring $e$ with contribution $a$ at
both ends gives the replacement.
\end{proof}

\subsection{Intersecting unbalanced circuits and the projective plane}\label{sec9.11}
A signed graph is tangled if it is unbalanced, has no two vertex-disjoint unbalanced circuits
and has no vertex whose deletion leaves a balanced graph. We first specify the connectivity
needed in applying Slilaty's theorem.

\begin{lemma}\label{r9.15}
Let $J$ be a simple $3$-edge-connected cubic signed graph with only trivial three-edge-cuts. Suppose $J$ has no two vertex-disjoint unbalanced circuits and no switching leaves
at most one negative edge. Then $J$ has an embedding in the projective plane in which the
unbalanced circuits are exactly the noncontractible circuits.
\end{lemma}

\begin{proof}
The graph is tangled. Indeed if deleting a vertex leaves a balanced graph, switch that
graph positive and switch at the deleted vertex if necessary. At most one of its three edges is
then negative.

Apply Lemma~\ref{ext:slilaty} to $J$.

The $K_{5}$ alternative is impossible by cubicity. The graph $J$ is $3$-vertex-connected. A cut
vertex would give a bridge, and at a separating pair exactly two components would each have
three attachments. One vertex of the pair would send at least two edges to one component.
Adjoining it to that component would give a cut of size at most two. Thus it remains to
exclude a $3$-sum with common vertex set $S$. Let $A,B$ be the vertices outside $S$ in the tangled
and balanced summands, respectively. Then $|B|\ge2$. Every vertex of $S$ has a neighbour on
each side. Otherwise deleting the other two vertices of $S$ disconnects the two sides. If $|A|\ge2$,
both sides need at least four edges to $S$. Hence $S$ is independent, since an edge within $S$ leaves
at most seven such edges. Place each vertex of $S$ on the side of its two neighbours there. The
resulting three-edge-cut is nontrivial, a contradiction. Thus $A=\{a\}$ and $S$ consists of the
three neighbours of $a$. They are independent since a triangle in this graph of order at least
six gives a nontrivial three-edge-cut. Restoring the common balanced triangle, deletion of $a$
leaves just that triangle in the tangled summand. This contradicts its definition.
\end{proof}

\begin{lemma}\label{r9.16}
Let $J$ be as in Lemma~\ref{r9.15}. Subdivide each of $r\le3$ distinct edges once. At
each subdivision prescribe an integer contribution nonzero modulo six. At each original vertex
$v$ allow a prescribed additional integer contribution $b_{v}$, possibly zero. Suppose the sum of all
prescribed contributions is even, and $b_{v}=0$ for every $v$ when $r=3$. Then the vertex equations
can be satisfied over the integers with each edge value nonzero modulo six, with the following
possible exception. We have $J=K_{4}$, the three subdivided edges form a triangle or a star, and
their prescriptions are all even. The signs on the two segments of an edge have product equal
to its original sign.
\end{lemma}

\begin{proof}
First solve the integer equations allowing zeros. Switch a spanning tree positive,
switching the prescriptions as well. The sum of the switched prescriptions is even. At both
ends of one negative cotree edge take minus half this sum, and on all other cotree edges
take zero. Solve on the tree and undo the switches. This works since subdivision preserves
unbalance.

Take the embedding in Lemma~\ref{r9.15}. It is cellular, since cutting along a noncontractible
circuit gives a disk and the remaining graph together with its boundary is connected. Let
$L$ be its geometric dual. Local orientations of the faces of $L$ give a positive sign across a
common edge where they induce opposite directions, and a negative sign where they induce
the same direction. The sign of a circuit of $J$ is then negative exactly when transport around it
reverses local orientation, that is, exactly when it is noncontractible. Two signatures agreeing
on circuits are switching equivalent, as is seen by switching a spanning tree positive in each.
Thus we may take the local orientations giving our signs. Every facial walk of $L$ has length
three, by cubicity. Euler's formula gives $|V(L)|=1+|V(J)|/2\ge3$. A contractible loop or
digon would give a cut of size at most two in $J$, as there are faces on both sides. Cutting
along a noncontractible loop gives a disk. Orienting its faces consistently would leave at most
the single edge across this cut negative. Thus $L$ has no loops or contractible digons, and every
facial triangle has three distinct vertices. Two vertices have at most two edges between them.
Indeed lift three arcs between them to the spherical double cover, starting from the same lift
of the first vertex. Two lifts end at the same point. Their union projects to a contractible
digon, since every closed walk on the sphere is null-homotopic.

Choose a colour in $\Z_6$ at each vertex of $L$. Add the
flow of Lemma~\ref{ext:dual} from integer representatives of
these colours. On a subdivided edge transmit this addition
through both segments with zero additional boundary at the
subdivision. All integer equations persist. To avoid a zero residue, each
edge of $L$ forbids one colour difference, or two if it corresponds to a subdivided edge. In the
latter case, if $a,b$ are the original contributions at the subdivision, the additions there are
$d,-d$. The forbidden values $-a,b$ differ by the prescription $-(a+b)$. Hence in common colour
coordinates their difference is the prescription up to sign.

Double the $r$ edges with two forbidden differences. Repeatedly delete a vertex of degree
at most five, counting multiplicities. The deleted vertices can be coloured in reverse order.
A surviving component with $s$ vertices would have at least $3s$ edges after doubling. We have
$s\ge3$ by the bound on parallel edges. But every connected subgraph of $L$ of order $s\ge3$
has at most $3s-3$ original edges, with equality only for a triangulation. Indeed, if it has no
noncontractible circuit it lifts to a simple planar graph in the spherical double cover. Otherwise
cutting along a noncontractible circuit gives a disk divided into disk faces by the remaining
arcs, by connectivity. All facial walks have length at least three. A digon of distinct edges
bounding a face is impossible, and a doubled traversal of one edge cannot be a whole face of
this connected loopless graph of order at least three. Euler's formula gives the bound.

Consequently $r=3$ and the surviving original edges triangulate the surface. If any of their
triangular faces were further divided in $L$, its boundary would give a nontrivial three-edge-cut
of $J$. Indeed the divided face contains at least two faces of $L$, and at least three faces lie on
the other side since a projective triangulation on $s\ge3$ vertices has $2s-2$ faces. Thus the
entire doubled graph is $6$-regular.

Deleting any two vertices $u,w$ of $L$ leaves a connected graph. The complement in the
surface of the two points and all edges joining them is connected. In the case of two parallel
edges their union is a noncontractible circuit with open disk complement. A path in this
complement through successive triangles crosses only edges with a surviving end, and the
surviving vertices of each triangle are mutually adjacent. This proves the assertion.

Let $D_{uv}$ be the set of forbidden differences $c(v)-c(u)$ and $m_{uv}$ the multiplicity in the
doubled graph, taking the empty set and zero for nonedges. If $|D_{uv}|<m_{uv}$ for some pair,
colour children before parents in a spanning tree rooted at $v$. At most five colours are forbidden
at each step. Otherwise it suffices to find distinct neighbours $u,w$ of $v$ with
\[
|D_{uv}-D_{wv}|>m_{uw}.
\]
Give $u,w$ colours with $c(w)-c(u)$ in this difference set but outside $D_{uw}$. Their forbidden
colours at $v$ overlap. Again colour with $v$ last, using connectivity after deletion of $u,w$.

If the underlying simple graph is incomplete, take two nonadjacent neighbours on a shortest
path. For a complete graph with nonconstant multiplicities choose $m_{uv}>m_{uw}$ and use a
translate of $D_{uv}$. Otherwise the common multiplicity $m$ satisfies $m(s-1)=6$, with $s\ge3$ and
$m>1$ by doubling. Thus $(s,m)=(4,2)$ or $(3,3)$.

For $(4,2)$ use as $uv$ a doubled edge with an even prescription, which exists by the even sum
and $b_{v}=0$ at all original vertices. Its forbidden differences differ by neither zero nor three.
Hence a nonzero translation cannot preserve $D_{uv}$, and two distinct translates by elements of
$-D_{wv}$ give the strict inequality.

For $(3,3)$ we have $J=K_{4}$ and $L$ originally has two edges on each vertex pair. Each
parallel pair corresponds to two disjoint edges of $K_{4}$, since no facial triangle uses parallel
edges. Exactly one edge of each pair has been doubled. Thus the three subdivided edges
in $K_{4}$ are pairwise incident and form a triangle or a star. If one prescription is odd, use its
pair as $uv$. Then $D_{uv}$ contains both parities. A three-element subset of $\mathbb{Z}_{6}$ invariant under
a nonzero translation would be a coset of the subgroup of order three, and so have just one
parity. Again two distinct translates give the strict inequality. This leaves only the stated
exception.
\end{proof}

\subsection{A maximum packing of order one}\label{sec9.12}

\begin{proposition}\label{r9.17}
Let $W=H-x$ be a leaf with $H$ simple, cubic and $3$-edge-connected, having
only trivial three-edge-cuts. Suppose $W$ is unbalanced with no two vertex-disjoint unbalanced
circuits and no switching of $W$ leaves at most one negative edge.

\noindent\hangindent=2em\hangafter=1
\makebox[2em][l]{\normalfont(1)}Every signed permutation of $(2,2,2)$ and $(2,2,4)$ extends to a nowhere-zero integer $6$-flow,
with the possible exception of the signing of the cube specified below. In the exceptional
case $W$ admits replacement by a single vertex.

\noindent\hangindent=2em\hangafter=1
\makebox[2em][l]{\normalfont(2)}Every nonzero list modulo six having two odd entries and one even entry extends to a
nowhere-zero modular flow, including in the exceptional case.
\end{proposition}

\begin{proof}
For $H=K_{4}$ or $K_{3,3}$ the graph $W$ is a triangle or consists of three paths with the
same pair of ends. In the latter case at least two paths have the same sign. In either case
one can switch to at most one negative edge. In all other cases $H$ is triangle-free and has
at least eight vertices. Indeed a triangle would give a nontrivial three-edge-cut and the only
triangle-free simple cubic graph of order six is $K_{3,3}$.

The graph $W$ is connected and bridgeless. Each component needs three ports and each
side of a bridge would need at least two. Each internal two-edge-cut isolates a terminal, since
its two sides have a total of seven outgoing incidences and a proper nonsingleton set has at
least four. Suppress the three independent terminals, multiplying signs, and mark the three
resulting edges of $K$. Thus $K$ is a $3$-edge-connected cubic graph, simple since it has at least
four vertices. Each side of a nontrivial three-edge-cut of $K$ contains a mark strictly inside.
Otherwise restore all subdivisions and $x$ on the other side, giving a nontrivial three-edge-cut
of $H$. Disjoint unbalanced circuits in $K$ would lift to $W$, as would a switching leaving at most
one negative edge.

\textbf{The nontrivial three-edge-cuts of} $K$\textbf{.} Each such cut has exactly one balanced side. Two
unbalanced sides give disjoint unbalanced circuits. If both are balanced, switch each positive
and reverse one side if necessary to leave at most one negative edge. Both sides are connected
and bridgeless. A disconnected side would need at least six exits, and at an internal bridge
one part would have at most one exit besides the bridge. The three cut edges have distinct
ends on each side, as otherwise moving one vertex across the cut reduces its size.

The inclusion-maximal balanced sides of these cuts are pairwise disjoint. Indeed two three-edge-cuts cannot cross. If all four regions are nonempty, submodularity for the two sides and
then for one side and the complement of the other shows that each region has boundary
three. The union of two regions then has even boundary, a contradiction. Two intersecting
incomparable balanced sides cannot cover $K$ either, since one would contain the unbalanced
complement of the other.

Switch each maximal balanced side positive and contract it to one vertex, discarding its
internal edges. Denote the result by $J$. It is cubic and $3$-edge-connected, since its cuts lift. It
is loopless and still has no switching leaving at most one negative edge, since such a switching
could be made constant on each contracted side. Thus $J$ cannot have order two, and hence is
simple. Two disjoint unbalanced circuits in $J$ could be expanded independently through the
positive sides. A nontrivial three-edge-cut in $J$ would have a balanced side, which expands to
a balanced side of a nontrivial three-edge-cut of $K$. This is impossible, since any such side is
contained in one of the contracted sets. Hence $J$ satisfies Lemma~\ref{r9.15}.

\textbf{Expansion of the balanced sides.} In (1) take the given integer contributions and in (2)
take any integer representatives. Carry out the above switches also in $W$, switching each
subdivision of an internal edge of a contracted side so that both its segments are positive. Use
the switched prescriptions throughout. Retain a subdivision on each surviving marked edge
of $J$. A contracted side $U$ contains $t=1$ or $2$ internal marks. At its image prescribe $b_{v}$ equal
to the sum of their $t$ contributions. Take $b_{v}=0$ elsewhere. The total of all prescriptions is
even, and if three marks survive there has been no contraction.

Apply Lemma~\ref{r9.16} outside its stated exception and reduce modulo six. Expand $U$, including exactly its internal subdivisions, retaining the three severed ends as ports. The $3+t$
entries, consisting of the contributions at the three severed ends and the $t$ prescriptions, are
nonzero with sum zero modulo six by the equation at the image of $U$. The positive graph on
this side is connected and bridgeless and inherits the incidence bound from $H$. Use Lemma~\ref{r9.6}
for $t=1$ and Lemma~\ref{r9.7} for $t=2$. Subdivisions of cut edges have already been fitted in the
solution on $J$. This proves (2), since the possible exception requires three even entries.

In (1) the modular extension has exactly the parity required by (1). Indeed summing the
integer equations on the subdivided $J$ gives this congruence, with each $b_{v}$ already accounting
for its internal prescriptions. All edges inserted on expansion are positive. Undoing any switch
changes the parity of the odd negative edges by the binary sum of the ports switched, which
is zero here. It also leaves the sum of the even integer prescriptions unchanged modulo four.
Since their total magnitude is at most eight, a failure of lifting would give at least two disjoint
unbalanced sets by Corollary~\ref{r3.3}, contrary to hypothesis.

\textbf{The cube.} In the remaining case $K=J=K_{4}$ and the three marks form a triangle or a star.
A star would leave a triangle in $H$. The eight switching classes of $K_{4}$ are represented by the
empty signature, the six single edges and the marked triangle. Indeed there are $2^{6-4+1}=8$
classes by switching a spanning tree positive, and these eight are distinct by their triangle
signs. Thus we may take precisely the marked triangle negative. The completion $H$ is the
cube. We give the integer check directly. Name the vertices of the negative triangle $u_{i}$ in cyclic
order, and let its centre be the fourth vertex of $K_{4}$. The three original edges to the centre are
positive. On the subdivided edge $u_{i}u_{i+1}$ take the first half negative and the second positive.
For a triple $p,q,r$ with $p+q+r=0$ prescribe $P=(p,q,-r)$ at the successive subdivisions,
in suitable sign coordinates. At each subdivision take contributions $-X_{i},-Y_{i}$ towards its two
neighbours, so $X_{i}+Y_{i}=P_{i}$. The contribution at $u_{i}$ towards the centre is $X_{i}-Y_{i-1}$. Thus
the exact conditions, with subscripts modulo three, are
\[
X_i,\ Y_i,\ X_i-Y_{i-1}\in\{\pm1,\ldots,\pm5\},\qquad\sum_iX_i=\sum_i Y_i.
\]
By negation we may take $p>0$. For a pair $(d,e)$ let
\[
X=(p-d,e,q+d-e),\qquad Y=(d,q-e,p+e-d).
\]
Then $X+Y=P$ and the two row sums are both $p+q$. The three contributions towards the
centre are $-e,e-d,d$. The following table gives the index of a pair $(d,e)$ in the list
\[
(1,-1),\qquad(1,-2),\qquad(2,-1),\qquad(-1,1).
\]
A dash means that $-p-q$ is zero or out of range.
\[
\begin{array}{ccccccccccc}
p\backslash q&-5&-4&-3&-2&-1&1&2&3&4&5\\
1&3&3&4&3&-&3&3&4&4&-\\
2&2&2&4&-&2&2&2&4&-&-\\
3&1&1&-&4&4&1&1&-&-&-\\
4&1&-&1&3&2&1&-&-&-&-\\
5&-&1&1&3&2&-&-&-&-&-
\end{array}
\]
For each entry the four remaining quantities $p-d,q-e,q+d-e,p+e-d$ have magnitudes
between one and five. This proves the required replacement with the third sign reversed
for every additive triple. Finally, two disjoint unbalanced circuits would suppress to disjoint
circuits in $K_{4}$, which is impossible.
\end{proof}

%%%%%%%%%%%%%%%%%%%%%%%%%%%%%%%%%%%%%%%%%%%%%
\addtocontents{toc}{\protect\tocnext}
\addtocontents{toc}{\protect\contentsgroup{III. Circuits and four-port shores}}
\section{Even ports and the parity of the odd support}\label{sec10}
When even attachments have been fixed, an odd negative circuit
can absorb any ternary imbalance. Choosing disjoint negative
circuits therefore gives one parity at once. The question is
when we can change that parity. Theorem~\ref{r10.4} answers it in
terms of the blocks left after deleting the bridges.
In this section and Section~\ref{sec16} a block means a component left on deleting all bridges. A
position is a vertex incident with a port. Retain every severed incidence as a port in an
induced subgraph. In particular the number of outgoing incidences of a set is unchanged.
When a circuit is chosen, positions refer to the ports of the graph before the circuit is deleted.
For a nonempty induced forest on $X$ with $c$ components the degree sum gives $|X|+2c$ exits.
Thus a lower bound of four on sets containing a circuit gives at least three exits for every
nonempty set and at least four for every nonsingleton set. Unless otherwise specified, all ports
in this section have nonzero even values in $\mathbb{Z}_{6}$. For a graph $D$ let $\nu(D)$ be the maximum
number of vertex-disjoint unbalanced circuits in $D$.

When $D$ is cubic counting its ports, its edges of odd value form disjoint circuits. The
parity $h$ of the number of negative edges on these circuits equals the parity of the number of
unbalanced circuits among them. If a circuit $C$ is to be odd and all its other incidences have
been assigned even values, its ternary equations simplify as follows. Switch a path obtained
by deleting one edge from $C$ positive and propagate the ternary value of that edge around
the path. The resulting equation has the form $z=\sigma(C)z+d$. For an unbalanced circuit
this always has a unique solution. For a balanced circuit, in the coordinates in which all its
edges are positive, the condition is that the external contributions sum to zero modulo three,
counting both ends of any chord. The odd edges may have ternary value zero.

\subsection{Two prescribed even values}\label{sec10.1}
At a cubic vertex three nonzero even residues summing to zero
are equal. Thus a chain of bridges through singleton blocks
transmits an even value up to a fixed sign. The next lemma shows
exactly where this constraint disappears.

\begin{lemma}\label{r10.1}
Let $B$ be connected, loopless and cubic counting ports. Suppose
every nonsingleton block has at least four ports, counting severed
bridge ends. Fix two distinct port incidences and let $P$ be the
path between their blocks in the block tree, including its ends.
Consider modular flows with all ports even.
\begin{enumerate}[(i)]
\item If $P$ contains a nonsingleton block, all four nonzero even
pairs extend.
\item Otherwise the extendible pairs are exactly $(x,\epsilon x)$
for $x=\pm2$ and a fixed $\epsilon\in\{1,-1\}$.
\end{enumerate}
In either case a single parity works for all the indicated pairs.
\end{lemma}

\begin{proof}
Every bridge is even by summing the binary equations on one side.
In (ii) equality at each singleton propagates the first value along
$P$, each bridge $e$ multiplying it by $-\sigma(e)$. This includes
the empty product when the two ports coincide at a vertex.
Conversely any one solution from Lemma~\ref{r2.4} and its negative
realize the two pairs with unchanged odd support.

In (i) root the block tree at a nonsingleton block $U$ on $P$.
Each branch carries at most one prescription. Fix a solution of
Lemma~\ref{r2.4} on each branch, cutting its bridge to $U$ into
ports. Negating the branches with prescriptions fits those values
and leaves two prescribed incidences at $U$, counting original
prescriptions there. Fit the remaining branches by negation after
solving on $U$. None of these sign choices affects parity.

If $U$ is balanced, switch it positive and use Lemma~\ref{r9.1}.
The odd support in $U$ is a union of balanced circuits. Thus
$U$ contributes zero to the parity.
Otherwise fix a negative circuit through the first prescribed
position. Such a circuit exists since $U$ is $2$-connected. If a negative
circuit misses the position, take a two-fan from the position to
the circuit. Closing the fan by the two different arcs gives
circuits of opposite signs. Off the chosen circuit every block has at
least two ports by bridgelessness of $U$. Fix capped solutions
there up to negation, fitting the second prescription if it lies
there. Give the chords and all remaining attachments even values,
respecting the prescriptions. Make the circuit odd and solve its
ternary equation. This circuit contributes one to
the parity for every input. All the other pieces have fixed odd
support, as required.
\end{proof}

\subsection{A graph with no two disjoint unbalanced circuits}\label{sec10.2}
The count of four in the next three results is needed when a cyclic set of boundary four remains
outside a circuit. We give the argument at this bound throughout.

\begin{lemma}\label{r10.2}
Let $B$ be a connected bridgeless simple signed graph of order at least two, cubic
counting its ports, in which every vertex set containing a circuit has at least four outgoing
incidences. Suppose $B$ has no two disjoint unbalanced circuits. If $B$ is not itself a circuit,
then some balanced circuit contains at least two positions.
\end{lemma}

\begin{proof}
The graph is $2$-connected and there are at least four positions. Choose a circuit $N$
containing as many positions as possible, say $m\ge2$. Suppose that no balanced circuit contains
two positions. Thus $N$ is unbalanced. Any position outside $N$ belongs to an ear on $N$ by
$2$-connectivity. If the ends of this ear separate the positions of $N$ into two nonempty sets, each
completion of the ear has at least two positions and one completion is balanced. Otherwise
replacing the arc missing the positions increases $m$. Hence all positions lie on $N$ and $m\ge4$.

Let $v_{1},\ldots,v_{m}$ be the positions in cyclic order on $N$, and let $I_{i}$ denote the vertices strictly
between $v_{i},v_{i+1}$, with subscripts taken modulo $m$. Every component outside $N$ is balanced.
Include the chords of $N$ among these components in the following attachment argument,
regarding a chord as an ear with no internal vertex. The attachment points of a component
belong to one interval $I_{i}$ or two consecutive intervals. In fact any two can be joined by an
ear, so one of the arcs between them contains at most one position. Their interval indices are
therefore equal or consecutive. Since a cycle of length $m\ge4$ has no triangle, the assertion
follows for the whole set. Also each such ear has the sign of the arc with at most one position.
Otherwise its completion using the other arc is balanced with at least two positions.

Take the segment of $N$ from just after $v_{i-1}$ to just before $v_{i+2}$ through $v_{i},v_{i+1}$, and adjoin
the components and chords all of whose attachments are on that segment. The resulting graph
is balanced. Indeed between any two attachments of one component the segment uses the arc
with at most one position, since their interval indices differ by at most one in this linear order.
In particular $I_{i-1}$ and $I_{i+1}$ are nonconsecutive even for $m=4$. Switch the segment positive
and then make the components and their attachments positive by the preceding sign property.
Hence $v_{i},v_{i+1}$ lie on no common circuit in this graph. In a subcubic graph each nonsingleton
component after deleting the bridges is $2$-connected. Thus some edge $e_{i}$ between $v_{i}$ and $v_{i+1}$
on $N$ is a bridge of the graph just constructed.

The edges $e_{1},\ldots,e_{m}$ separate $B$ into pieces each having one position. To check this, for
a component attached only in $I_{i}$, the attachments cannot straddle $e_{i}$. For one attached in
$I_{i-1}$ and $I_{i}$, all attachments are between $e_{i-1}$ and $e_{i}$ on the segment through $v_{i}$, by the two
corresponding bridge tests. Chords obey the same restriction. Each piece has three outgoing
incidences, so it is a tree. A tree on $n$ vertices has $n+2$ outgoing incidences and therefore
each piece is a single vertex. This would make $B$ itself a circuit, a contradiction.
\end{proof}

\begin{lemma}\label{r10.3}
Let $D$ be a connected simple signed graph, cubic counting its ports. Assume
every vertex set containing a circuit has at least four outgoing incidences and there are no
two disjoint unbalanced circuits. There is a nowhere-zero modular $6$-flow with all ports even
in which the edges of odd residue form a union of balanced circuits, except when a component
after deletion of the bridges is an unbalanced circuit of even length.
\end{lemma}

\begin{proof}
The exception is necessary. All bridges have even residue by the binary sum equation.
On the indicated unbalanced circuit all its edges would have to be even. At a vertex with three
nonzero even incidences the three residues are equal. The transport of these equal residues
around an unbalanced circuit of even length is inconsistent.

For sufficiency use induction on the order. A singleton admits three equal even residues. If
there is a bridge, make it a port on each side. Apply induction and negate one side if necessary
to restore the bridge. Thus assume the graph is bridgeless. A balanced graph is handled by
capping as in Section~\ref{sec2}. An unbalanced circuit of odd length can be switched all negative and
all contributions taken equal to two.

In the remaining case use Lemma~\ref{r10.2} to choose a balanced circuit $C$ with at least two
positions. It suffices to solve in every component off $C$ with the stated properties. Indeed
switch $C$ positive, give its chords arbitrary nonzero even values and give the edges of $C$ binary
coordinate one. The two free positions there permit any required ternary sum. Thus the
ternary equations on $C$ can be solved.

By induction the only case left is that deleting $C$ leaves an unbalanced circuit $N$ of even
length as a whole component after bridge deletion. The graph $D-V(N)$ is balanced since $N$
is unbalanced. Each component off $C\cup N$ has at most one edge to $N$, since two would give
an ear on $N$ outside $C$. Every such component attached to $N$ must also be attached to $C$
by bridgelessness. In particular $N$ has no chord. Each vertex of $N$ without an original port
of $D$ can be joined to $C$ by a path having no internal vertices on either circuit. Choose one
such path at each of these vertices. The paths are disjoint, by the single attachment to $N$ and
cubicity on $C$. There are at least two of them by bridgelessness. Switch $D-V(N)$ positive
and switch the starting vertices on $N$ so that all chosen paths are positive.

Among consecutive starting vertices $u,v$ around $N$, choose a pair whose intervening arc
$J$ is negative. This is possible since $N$ is unbalanced. Its complementary arc is positive. Use
that complementary arc, the paths from $u,v$ to $C$ and an arc of $C$ containing at least one
position to form a balanced circuit $C^{\prime}$. The interior of $J$ consists of $q$ positions, possibly none.
All components off $C^{\prime}$ are balanced, since apart from the interior of $J$ they are contained in
$D-V(N)$. Thus two positions on $C^{\prime}$ suffice as above, by capping off the circuit.

If $q$ is even, the arc $J$ supplies an additional independent nonzero ternary sum at $C^{\prime}$.
Indeed take all three contributions equal and even at every internal vertex of $J$ and propagate
from one end. In the coordinates in which $C^{\prime}$ is positive the ratio of the contributions at its
ends is $(-1)^{q+1}\sigma(J)=(-1)^{q}$. Hence their sum is nonzero modulo three and may be negated.
This includes the negative chord when $q=0$. Together with the position on $C^{\prime}$ this suffices.

We may therefore assume $q$ is odd and no other position of $N$ exists outside $J$. Moreover
no other arc between consecutive starting vertices on $N$ is negative, since using that arc in
place of $J$ in the construction would retain the $q$ positions as well as a position of $C$. It follows
that deleting the interior of $J$ and making its two end incidences ports gives a positive graph.
This graph is bridgeless. Any new bridge would separate $u$ and $v$, which are on $C^{\prime}$. It has at
least four ports, the two new ports and at least two on $C$. By Lemma~\ref{r10.1} prescribe opposite
nonzero even values on the two new ports. The ratio calculated above is $-1$ for odd $q$, so $J$
can be restored with even incidences throughout. All odd edges in the resulting solution are
in the positive graph. This finishes the induction.
\end{proof}

\subsection{A maximum family of unbalanced circuits}\label{sec10.3}

\begin{theorem}\label{r10.4}
Suppose $D$ is simple and cubic counting its ports, and every vertex set
containing a circuit has at least four outgoing incidences, counting the ports. With all ports
even there are nowhere-zero modular $6$-flows of both parities if and only if some component
after the deletion of all bridges is unbalanced and is not a circuit of even length. In every
other case the only possible parity is $\nu(D)$ modulo two. One port in each connected component
may be prescribed either nonzero even residue.
\end{theorem}

\begin{proof}
All bridges are even by the binary equation. Cutting each bridge into two ports
reduces the problem to the components after bridge deletion. Indeed solutions on these components can be negated independently along the bridge forest to restore all bridges. No circuit
uses a bridge, so the packing numbers of the blocks add. Parities add, and negation preserves
parity. The four-incidence hypothesis is inherited. It is therefore enough to prove the result
for a connected bridgeless graph.

Choose a maximum family $\mathcal{A}$ of $r$ disjoint unbalanced circuits. The usual construction
gives parity $r$ modulo two. Use binary value one on the circuits and nonzero even values on
their attachments. The outside is balanced and can be solved by capping. Indeed a tree has
at least three outgoing incidences and every set containing a circuit has at least four, so both
sides of each bridge have a port in the corresponding piece. The ternary equations on the
chosen circuits can be solved independently.

If $D$ is balanced its only parity is zero. For an unbalanced circuit of even length the only
parity is one by the necessity argument of Lemma~\ref{r10.3}. In all other unbalanced cases we seek
the opposite parity. For $r=1$ it follows from Lemma~\ref{r10.3}. Assume $r\ge2$.

If some member $A$ is odd in length or can be replaced by another unbalanced circuit
avoiding the other members, omit $A$. The graph after deleting the other $r-1$ circuits has
packing number one. It has no component after bridge deletion which is an unbalanced
circuit of even length. Indeed every unbalanced circuit meets $A$, and in the replacement case
two distinct unbalanced circuits meet in the same component after bridge deletion. Apply
Lemma~\ref{r10.3} with missing incidences counted as ports. Restore the $r-1$ circuits as before to
obtain the opposite parity.

It remains that every member is even in length and is the unique unbalanced circuit disjoint
from the other members. Let $J$ be the incidence graph with left vertices $\mathcal{A}$ and right vertices
the components off the family, also using a right vertex of degree two for each edge between
different members. There are no chords on a member and a component has at most one edge
to each member, by uniqueness. Indeed an ear with ends on a member has an unbalanced
completion on that member. Thus $J$ is simple. It is connected and bridgeless by contraction
and subdivision. Since $r\ge2$, take a shortest circuit of $J$ with $k$ left vertices, corresponding
to $A_{1},\ldots,A_{k}$ in cyclic order.

For $k=2$ take two common neighbours of $A_{1},A_{2}$ with consecutive contacts on $A_{1}$ among
all such neighbours. Through them take two disjoint paths from $A_{1}$ to $A_{2}$. Use the arc of
$A_{1}$ containing all other contacts of common neighbours. One arc of $A_{2}$ now completes an
unbalanced circuit. Replace $A_{1},A_{2}$ by this circuit. The exterior of the new family is balanced.
In fact an unbalanced circuit there would have to meet both discarded open arcs, by uniqueness
of each original member off the others. A connection between these arcs would use a common
neighbour attached to the discarded open arc of $A_{1}$, which is impossible. Thus the same
construction with the new family gives parity $r-1$ modulo two.

Suppose $k\ge3$. No further right vertex meets two of $A_{1},\ldots,A_{k}$, since that would give a
circuit with at most $\lfloor k/2\rfloor+1<k$ left vertices. The chosen circuit has no chord. Through each
selected right vertex join the corresponding consecutive members by a path in its component,
including the two attaching edges, or by the single edge it represents. Together with one arc
$R_{i}$ on each $A_{i}$ these joining paths form a circuit $C$. The complementary arc $T_{i}$ on $A_{i}$ has the
same ends as $R_{i}$. These ends are distinct by cubicity. The two choices on one $A_{i}$ give opposite
signs for $C$. Choose $C$ unbalanced for even $k$ and balanced for odd $k$.

Use binary value one on $C$ and on the $r-k$ retained members. The joining paths use
the only attachments of their respective right vertices to the selected members. In each such
component cap the parts left off the joining path. Give any chords of that path arbitrary
nonzero even values. In every unselected exterior component use capping as well. These
capped parts are balanced, hence they add zero to the parity. Every interior vertex of $R_{i}$
or $T_{i}$ now has one remaining incidence whose nonzero even residue can be chosen freely,
independently of all the others and of the contributions on the joining paths. Indeed such
an incidence is an original port, a link to a retained circuit, or the only attachment of an
unselected component to the selected members. In the last case negate the whole component
if necessary. The retained unbalanced circuits can be solved last.

Give the edges of $T_{i}$ nonzero even residues. If $T_{i}$ is a single edge its value is free. Otherwise
at every interior vertex the three incident contributions must be equal, and this rule propagates
either choice at its first end, using the free incidences just described. If $C$ is unbalanced, its
ternary equations are now solvable. The new parity is $r-k+1$, as required for even $k$.

For odd $k$ switch $C$ positive. Its ternary equations have just one condition, that the sum
of its external contributions be zero. Each $T_{i}$ has negative sign since $R_{i}$ is positive. If $T_{i}$ has
length $\ell$, its two end contributions at $C$ have ratio
\[
(-1)^{\ell}\sigma(T_{i})=(-1)^{\ell+1}.
\]
Indeed transport across an edge of sign $s$ multiplies a contribution by $-s$, and at an interior
vertex the two contributions are equal. For odd $\ell$ this gives a free nonzero sum in $\mathbb{F}_{3}$. For
even $\ell$ the arc $R_{i}$ also has positive even length, since $A_{i}$ is even. It has an interior vertex with
a free incidence. Thus each $i$ supplies at least one independent nonzero term. Two such terms
suffice for any ternary sum. The equations on $C$ can therefore be solved. Its contribution to
the parity is zero and the resulting parity is $r-k$, as required. Negation in each connected
component fits its one prescribed port.
\end{proof}

\subsection{Circuits through prescribed edges and positions}\label{sec10.4}

\begin{lemma}\label{r10.5}
In a loopless $3$-edge-connected cubic graph three distinct edges lie on a common
circuit unless they form a cut.
\end{lemma}

\begin{proof}
If the three edges do not form a cut, deleting them leaves a connected graph. Take a
binary subgraph with even degrees containing the three edges, by completing on a spanning
tree of the remaining graph. Its components with edges are circuits by cubicity. Retain just
those meeting the three edges.

If one circuit contains two specified edges and a second contains the third, take three
edge-disjoint paths between the circuits, trimmed at first contact. They are vertex-disjoint
by cubicity. On the first circuit two contacts can be joined by an arc missing both specified
edges, since deleting the two edges leaves just two paths, possibly single vertices. Take the
complementary arc and, on the second circuit, the arc containing its specified edge. This gives
the desired circuit.

If the three edges are on separate circuits $A,B,C$, there are two disjoint paths between
two of the circuits missing the third. Indeed either this holds for $A,B$ off $C$, or deleting a set
of at most one edge in the graph without $C$ separates $A$ from $B$ by Lemma~\ref{ext:menger}. Take
the resulting component containing $A$. Every subset of that component containing $A$ has at
least two edges to its complement even when all vertices outside the component and $C$ are
ignored, by $3$-edge-connectivity. Hence there are two disjoint paths to $C$ avoiding $B$. In either
case join two circuits along these paths, retaining the two specified edges. The preceding case
finishes the proof.
\end{proof}

\begin{lemma}\label{r10.6}
Let $U$ be a connected bridgeless simple unbalanced graph, cubic counting its
ports. Suppose every cyclic set has at least four outgoing incidences. Prescribe nonzero even
residues at two distinct positions $r,s$. If every $r$--$s$ path meets every unbalanced circuit, there is
a nowhere-zero modular $6$-flow of parity one with all ports even and the two prescribed values.
\end{lemma}

\begin{proof}
An unbalanced circuit $C$ through $r$ exists by $2$-connectivity. Indeed one may use an
ear through $r$ on an unbalanced circuit missing $r$ and choose its unbalanced completion. If
the exterior of $C$ admits parity zero, fit the possible prescription at $s$ by negation and solve
on $C$ last, giving it binary value one.

Suppose this construction fails for every such $C$. By Theorem~\ref{r10.4} some unbalanced block
$B$ off $C$ is an even circuit. Necessarily $s$ lies on $B$. Otherwise the component of $U-V(B)$
containing $s$ must meet $C$, since if it did not it would have at most one edge to $B$ by the block
property. That would give a bridge of $U$. Hence an $r$--$s$ path would avoid $B$, a contradiction.

At each vertex of $B$ without an original port of $U$ there is a route to $C$ directly or through
a branch off $B$ in $U-V(C)$. Every such branch has a contact on $C$ by bridgelessness. There
are at least two such vertices, and the routes for distinct vertices are disjoint, including their
ends on $C$. Take the two consecutive such vertices whose intervening open arc contains $s$.
Join them by their routes to $C$ and the arc of $C$ containing $r$. Take the arc of $B$ making this
an unbalanced circuit $C^{\prime}$. If $s$ is not on $C^{\prime}$, it lies on the discarded open arc of $B$, all of whose
vertices have degree two in $U$. Thus no circuit off $C^{\prime}$ can contain $s$. This also holds if $s$ is on
$C^{\prime}$. It contradicts the necessity just proved for $C^{\prime}$.
\end{proof}

In Sections~\ref{sec18} and~\ref{sec20} we shall want a passage
through consecutive edges at a vertex of degree four. Splitting
the opposite pairs turns that requirement into a request to use
one specified edge.
\begin{lemma}[A circuit with a turn]\label{r20.1}
Let $Q$ be a loopless $3$-edge-connected multigraph of degrees three and four. Call
the vertices of degree four special, and fix a cyclic order of the incidences at each special vertex.
Suppose there are at least two special vertices and $e$ joins vertices of degree three. There is
a circuit through $e$ which uses consecutive incidences at one special vertex and meets another
special vertex.
\end{lemma}

\begin{proof}
Split a special vertex by giving the two pairs of opposite incidences to two vertices
joined by a new edge $g$. The original graph is $2$-connected, since a cut vertex would have
degree at least six. So is the split graph. For the deletion of an old vertex contract $g$, and for
the deletion of a new vertex use connectivity after deletion of the original special vertex.

Take a circuit through $e,g$. If it contains no vertex of degree four, join a vertex of degree
four to it by three edge-disjoint paths. Indeed, a set disjoint from the circuit misses both ends
of $g$, so its boundary still has size at least three. Stop the paths at first contact. The three
contacts are distinct by degree three. Minimize total length over the choices of the initial
vertex and of the paths. If two paths share an interior vertex $w$, then $w$ has degree four. Use
their tails from $w$ to the circuit and, for a third walk, follow one initial portion backwards and
take the third path. Erase closed subwalks. The three paths obtained are edge-disjoint and
shorter in total, a contradiction. Thus their interiors are disjoint. One arc between successive
contacts misses both $e$ and $g$. Replace that arc by the two paths to its ends. Contracting $g$
gives the required circuit.
\end{proof}
%%%%%%%%%%%%%%%%%%%%%%%%%%%%%%%%%%%%%%%%%%%%%
\section{Four ports without a split or a smaller unbalanced shore}\label{sec11}
The induction on four-port shores has two ways to reduce the
order. One cuts the shore into a sequence, the other contracts a
smaller unbalanced shore. Here neither operation is possible.
We first fit four even entries, then leave two odd entries free,
and finally prescribe a sum when all four are odd. This last
case is forced by a single rung with equal even inputs.
Let $D$ be an ordinary four-port shore. Thus $D$ is simple, connected and bridgeless, cubic
counting four ports at distinct terminals, and every nonsingleton set has at least four outgoing
incidences. A split is an internal two-edge-cut with neither side a singleton. Throughout this
section $D$ is unbalanced, has no split and has no proper unbalanced set of boundary four. We
allow proper balanced sets of boundary four. We give the details of the initial case of the
induction on four ports.

Every internal two-edge-cut isolates one terminal. The terminals are independent, since
two adjacent ones would give a split. Counting the edges from them to the other vertices
shows that $D$ has order at least eight. When vertices are deleted, retain all severed incidences
as ports. In particular the bound of four applies to each remaining cyclic set. A triangle is
excluded by the same bound. A square, if present, is balanced.

\subsection{Four even contributions}\label{sec11.1}

\begin{lemma}\label{r11.1}
Every nonzero even list extends to a modular flow on $D$.
\end{lemma}

\begin{proof}
Let $D_{0}$ be obtained from $K_{4}$ by subdividing the four edges of a spanning circuit once,
with ports at the subdivisions. Choose the signs so that each triangle of $K_{4}$ becomes an
unbalanced circuit. Call a circuit suitable if it is unbalanced and on each component outside
it we can fit every prescription on the original ports by a nowhere-zero modular solution,
choosing nonzero even residues on all attachments to the circuit and keeping the parity of the
number of negative edges of odd value in that component independent of the prescription.
This suffices for the modular assertion. Give the chords arbitrary nonzero even residues and
the circuit binary value one. The ternary closing equation on it has coefficient $2$ up to sign. If
no two disjoint unbalanced circuits exist, the odd support thus has precisely one unbalanced
circuit.

For a component outside an unbalanced circuit, the capping argument of Section~\ref{sec2} suffices
when it has at most one prescribed port. Indeed, each such component has at least two
attachments and each side of every bridge has an attachment by bridgelessness of $D$. Fix one
capped solution. A single nonzero even prescription is fitted by negation, which preserves the
odd support. Here and below the capping argument does not require a positive graph.

Suppose no suitable circuit exists. Take an unbalanced circuit $C$ containing as many
terminals as possible. Some component $B$ off $C$ contains at least two terminals $z,t$. We claim
that $C$ contains exactly two terminals. There is a path through $z,t$ with ends on $C$ and
interior in $B$. To see this, call the components of $B$ after deleting its bridges blocks, allowing
singletons. If $z,t$ belong to different blocks, extend the path between their blocks in the tree
of blocks at both ends to attachments to $C$. This is possible as every bridge side has an
attachment. Expand through each nonsingleton block by $2$-connectivity, requiring the path
to pass through its designated terminal, if any. If $z,t$ are in the same block, take a circuit
through them there. Three edge-disjoint paths join this circuit to $C$, since a cut of size at most
two cannot separate circuits in $D$. After trimming, the paths are vertex-disjoint by cubicity.
The three attachment points on the first circuit miss $z,t$ and determine an arc whose interior
misses both. Its complementary arc and two of the joining paths suffice. In either case the
resulting path through $z,t$ has an unbalanced completion by an arc of $C$. This proves the
claim by maximality.

In fact, for any unbalanced circuit $C$ through two terminals $a,b$, the other two $z,t$ lie in
a common component $B$ off $C$. Every block on the tree path between their blocks, including
both end blocks, must be a singleton. Otherwise each nonsingleton
block has at least four ports by the bound on proper cyclic sets.
Lemma~\ref{r10.1} would fit $z,t$ with parity independent of the
prescription, making $C$ suitable.

Thus a path of bridges in $B$ joins the two terminals, say
\[
z=w_{0},w_{1},\ldots,w_{\ell}=t.
\]
We have $\ell\ge2$ by independence of the terminals. At each $w_{i}$ one further internal edge leads
directly or through a branch to $C$. Call the vertices of $C$ reachable in this way from $w_{i}$ its
contacts. These nonempty contact sets are disjoint by cubicity, and the branches are disjoint
because the displayed edges are bridges. No contact is $a$ or $b$.

Any choice of contacts of $z,t$ lies in the same open arc $I$ between $a$ and $b$. Otherwise
the path through $z,t$ between them would have an unbalanced completion through a third
terminal. Thus all their contacts lie in $I$. Direct $I$ from $a$ to $b$ and denote the remaining
open arc by $J$. Switch the circuit positive except on the edge at $a$ towards $J$, and switch
the displayed path positive. For each path from $w_{i}$ to one of its contacts through its branch,
consider its sign. The signs for $z$ and $t$ must be opposite for any choices. Indeed their
completion along the segment inside $I$ must be unbalanced, since the other completion would
retain both $a,b$. In particular the sign for each of $z,t$ is fixed. All contacts of internal $w_{i}$ lie in
$J$. Otherwise choose the end $z$ or $t$ with the same sign as a path to such a contact in $I$. The
resulting ear and the arc retaining both $a,b$ would give an unbalanced circuit through three
terminals.

We next show that $\ell=2$. We give details since it matters that a terminal omitted on
replacing $C$ be separated from the other omitted terminal. For any contact of an internal $w_{i}$
in $J$ and one of an end in $I$, the unbalanced completion of the ear through this end uses the
arc through $a$ when the two signs agree and the arc through $b$ when they differ. In particular
the choice of arc depends only on these signs.

If both the first and last contacts on $I$ belong to the same end, say $z$, take the ear from $z$
to $w_{\ell-1}$, including their paths to $C$. Choose the last contact of $z$ if the unbalanced completion
uses $a$, and its first if it uses $b$. This retains all contacts of $t$. The omitted terminal on $C$ is
separated from $t$ off the new circuit. Indeed $w_{\ell-1}$ was used, and the portion of $B$ on the side
of $t$ has all its attachments on the retained arc. Thus the new circuit is suitable. The same
argument applies interchanging the ends.

We may now name the ends so that $z$ has the first contact on $I$ and $t$ the last. For the
ear from $z$ to $w_{\ell-1}$ using the first contact, a completion through $b$ again retains every contact
of $t$. Hence every path from $w_{\ell-1}$ to a contact has the sign at $z$. Likewise, using $t$ and its
last contact, a completion through $a$ retains all contacts of $z$, so every path from $w_{1}$ to a
contact has sign opposite to that at $t$. The two internal signs thus agree. If $\ell\ge3$, take the
ear between contacts of $w_{1},w_{\ell-1}$ through the whole internal segment of the displayed path.
Its completion retaining $a,b$ is unbalanced, and $z,t$ are separated off it. Indeed all internal $w_{i}$
have been used, and the two end branches attach only to the retained arc. This contradiction
proves $\ell=2$.

Let $r=w_{1}$. Apply the distance-two conclusion just proved to the unbalanced completion
through $z,r,a$. It shows that $t,b$ have a common neighbour off that circuit. The neighbour
lies on the original $C$, since $b$ is a terminal there. Call it $v$. Similarly $z,a$ have a common
neighbour $u$ on $C$, using the completion through $t,r,b$. Thus $u$ is the only contact of $z$ and
$v$ that of $t$, in the order $u,v$ along $I$. Completing the ear through $z,r,t$ inside $I$ now shows
that $a,b$ have a common neighbour $w$ on $C$. Thus $J$ consists of $w$ alone. The remaining
branch from $r$ can reach only $w$, and must be the edge $rw$. Otherwise its interior has no
ports and at most two outgoing edges, impossible by the hypotheses on cyclic sets and the
degree sum for a tree. Likewise the segment of $I$ between $u,v$ is a single edge. Otherwise its
interior together with all attached components off $C$ has no ports and at most two outgoing
edges, since $a,b,u,v,w$ have no unused incidences. Hence the whole graph is the subdivision
described for $D_{0}$.

In these coordinates $uz$ and $vt$ have opposite signs, the sign of $rw$ agrees with that of $uz$,
and $aw$ is the only negative edge on $C$. Consequently all four triangles of the suppressed $K_{4}$
are unbalanced. The circuit through all four terminals in $D_{0}$ is balanced. Switch it positive.
The two chords are negative, so their independently chosen nonzero even values can give
any required total contribution modulo three on the circuit. Use binary value one on this
circuit and solve its ternary equations. This gives the modular assertion also in $D_{0}$, with no
unbalanced circuit in the odd support.

\end{proof}

\subsection{Two odd contributions}\label{sec11.2}
Fix the two nonzero even residues and use the relations $R_0,R_1$ on the remaining odd positions defined in Section~\ref{sec8}.

\begin{theorem}\label{r11.2}
For every such prescription the pair $R_{0},R_{1}$ is admissible. Each slope is
attained on an entire line at a fixed parity.
\end{theorem}

Let the odd positions be $a,b$ and the even ones $c,d$. Fix the values at $c,d$. For an $a$--$b$
path $P$ give its edges binary value one and give all its chords and attachments nonzero even
residues. A solution off $P$ fixes the contributions to $P$ apart from the odd ports and the
chords. For any chord values the ternary equations on $P$ give a bijection between the two odd
port values. Indeed, switch $P$ positive, incorporating these switches in the port contributions.
If $s$ is the ternary sum of all other contributions to $P$, the two odd contributions satisfy
$p_{b}=-p_{a}-s$ modulo three. Each ternary symbol has a unique odd representative modulo six.
In the original coordinates the parity is the sum modulo two of the number of negative edges
of $P$ and the parity off $P$. If a chord with its segment of $P$ makes an unbalanced circuit, its
two choices give two distinct outputs at either end with the input fixed. Indeed after switching
$P$ positive the chord contributes twice its chosen nonzero ternary value. Thus one parity has
minimum degree at least two. The same conclusion follows if an unbalanced circuit $B$ off $P$
contains $c,d$ and has an edge to $P$. Use binary value one on $B$ and cap everything outside
$P$ and $B$. Vary the nonzero even value on the indicated edge freely and solve the ternary
equations on $B$ last. The parity stays fixed.

\subsection{Paths allowing both parities}\label{sec11.3}
Off $P$ a single prescription per component is fitted by
Lemma~\ref{r2.4} and negation. Every nonsingleton block has at
least four ports counting its exits. By Lemma~\ref{r10.1} the
only remaining difficulty is a path
\[
c=w_{0},w_{1},\ldots,w_{\ell}=d\tag{*}
\]
of bridges off $P$, all of whose vertices are singleton blocks. Here $\ell\ge2$ by independence of the
terminals. Each $w_{i}$ has one further internal edge leading directly or through a branch to $P$.
Call the vertices of $P$ reached in this way its contacts. The branches are disjoint, all contact
sets are nonempty by bridgelessness, and distinct attachments to $P$ have distinct ends there
by cubicity.

\begin{lemma}\label{r11.3}
Both parity relations contain a bijection.
\end{lemma}

\begin{proof}
First consider any $a$--$b$ path $P$ through at least one of $c,d$. If $D-V(P)$ is unbalanced
we claim both parities. Theorem~\ref{r10.4} gives them unless every unbalanced block after bridge
deletion is an even circuit. In this case choose one such circuit $B$ and let $T$ be its component
off $P$. Each component of $T-V(B)$ has just one edge to $B$. Label each attachment to $P$ from
$T$ by the vertex of $B$ reached directly or through the corresponding component. At least five
distinct labels occur. Indeed $B$ has length at least six, at most one vertex carries a port of $D$,
and every branch from $B$ has an attachment to $P$ by bridgelessness.

Take consecutive entries in the sequence of labels on $P$ with distinct labels. We may avoid
losing one fixed terminal from $\{c,d\}$ on $P$, since there are at least four gaps with distinct end
labels and their interiors are disjoint. Replace this segment by the paths to the two labels and
either arc of $B$. The two detours have opposite signs.
Their exteriors have the same circuits. Indeed the open interval
restored on $P$ has no contact with $T$. Both detours use the
same portions of the two approach branches. What remains of
$B$ is at most a path with separate branches, each attached
only once. No circuit can use a vertex on which the exteriors
differ. A common maximum packing therefore gives the same
exterior parity by Theorem~\ref{r10.4}. The assignments can be
chosen separately, fitting the possible prescription by negation.

We may therefore suppose every $a$--$b$ path through at least one of $c,d$ has balanced remainder. If both signs occur we are done. Otherwise take such a path $P$, which exists by
$2$-connectivity, and switch it and the components off it positive. There is a negative ear on
$P$, allowing a single chord, since otherwise every outside component has constant attachment
sign and $D$ is balanced. Choose such an ear minimizing the length of its intervening segment
on $P$. Replacing the segment gives a path $P^{\prime}$ of opposite sign with balanced remainder. Indeed all attachments from any one old component to the open segment have the same sign
and every chord internal to it is positive, by minimality. Thus, for each old component, one
simultaneous switch there makes all its links to the open segment positive. The remainder
after deleting the ear is a subgraph of this balanced graph.

The block argument now gives the other parity unless $(\ast)$ occurs off $P^{\prime}$. In that case switch
$P^{\prime}$ and $(\ast)$ positive separately. From $w_{0},w_{1},w_{\ell}$ take one path each to a contact. Two of the
three have the same sign. Use them and the intervening part of $(\ast)$ to change $P^{\prime}$ without
changing its sign. The new path contains at least one of $c,d$, contradicting the assumption on
signs.
\end{proof}

\subsection{An unbalanced circuit and two adjacent contacts}\label{sec11.4}

\begin{lemma}\label{r11.4}
There is an unbalanced circuit $C$ in $D$ with an edge $uv$ such that $a,b$ can be
joined to $u,v$, respectively, by disjoint paths meeting $C$ only at their ends. A path of length
zero is allowed. Moreover, after adding $ab$ and suppressing $c,d$, the image of $C$ has no chord
and its complement is connected.
\end{lemma}

\begin{proof}
Form $H$ by adding $e=ab$ and suppressing $c,d$, marking the two edges obtained
by suppression. Each such edge has the sign of the path it replaces. The sign of $e$ will be
immaterial. The graph $H$ is cubic. It is $3$-edge-connected, since each two-edge-cut of $D$
isolates a terminal. In detail, a cut of size at most two missing $e$ would separate two sets of
unsuppressed vertices in $D$, and $a,b$ are together. A cut containing $e$ would give a cut of size
at most one in $D$. Since $H$ has at least six vertices, a loop would force a bridge and a parallel
pair would yield a cut of size at most two. Hence $H$ is simple. It is also $3$-vertex-connected,
as it is cubic. Indeed a cut vertex would give a bridge. For a separating pair, each component
off the pair would require three edges to it. Thus there would be precisely two components,
and both vertices of the pair would have to be adjacent to each component. Adjoining to one
component the vertex with two neighbours in it would give a cut of size two.

Since $H-e$ is unbalanced, at least one of $H-a,H-b$ is unbalanced. Otherwise their
positive switchings could be made to agree on the connected graph $H-\{a,b\}$. Interchange $a,b$ if necessary and assume $H-a$ is unbalanced. Choose an unbalanced circuit $C$ avoiding $a$ which maximizes the order of the
component $A$ of $H-V(C)$ containing $a$, and subject to this minimizes the length of $C$. It is
chordless, since a chord gives a shorter unbalanced circuit without losing $A$.

In fact $H-V(C)=A$. There are at least three attachments from $A$ to $C$. If a second
component has attachments in two different open arcs between consecutive attachments of $A$,
join these by an ear through the component. Each of the two arcs of $C$ between the ends
contains an attachment of $A$. The unbalanced completion thus enlarges $A$. Otherwise every
other component attaches in just one open arc. Deleting its two bounding attachments of $A$
would disconnect $H$, a contradiction.

We find an unmarked edge $uv$ of $C$ with the two required paths. If $b$ belongs to $C$, take
$v=b$ and either neighbour $u$ on $C$. The edge is unmarked by terminal independence and $u$
has an attachment to $A$. Suppose now $e$ lies in $A$. If $e$ is a bridge of $A$, label each vertex of $C$
by the side of $A-e$ containing its unique outside neighbour. Both labels occur. If all edges
between different labels are marked, there are just two such edges. Deleting them in $H-e$
separates the two label classes together with their respective sides, each of order at least two.
This gives an impossible two-edge-cut in $D$, by taking one edge of each subdivided path.

If $e$ is not a bridge of $A$, let $U$ be its block after bridge deletion in $A$. Project the neighbour
in $A$ of each vertex on $C$ to $U$, using the unique attachment to $U$ for a component outside
$U$. At least three different projections occur. Indeed every branch off $U$ attaches to $C$ by
bridgelessness of $H$, and the edges leaving $U$ in $H$ have different ends in $U$ by cubicity. At
least three edges of $C$ therefore have different projections at their ends. In either case we
obtain an unmarked edge $uv$ with different labels or projections. The corresponding outside
neighbours can be joined through $e$ in $A$, using $2$-connectivity of $U$ in the latter case. Delete
$e$ from this path, attach its ends to $u,v$ and expand the marked edges. Interchange $u,v$ if
necessary.
\end{proof}

\subsection{Keeping a free even contribution}\label{sec11.5}
\begin{proof}[Proof of Theorem~\ref{r11.2}]
It remains to prove the bound two for one of the minimum degrees.
By the initial path argument, it suffices to have an $a$--$b$ path with a negative chord in its
positive coordinates for which the block argument applies. In particular it suffices if the path
contains $c$ or $d$.

Take $C,uv$ and the two joining paths of Lemma~\ref{r11.4}. Using $C-uv$ between them gives
an $a$--$b$ path $P$ with the required chord. We are done unless $(\ast)$ occurs off $P$. Thus neither $c$
nor $d$ is on $P$. In particular $C$ in $D$ is unchanged by suppression. Let $L,M,R$ be the vertices
of $P$ strictly before $u$, strictly between $u,v$ and strictly after $v$, respectively, in order from $a$.
All contacts of $(\ast)$ belong to these three sets. Switch $P$ and $(\ast)$ positive. A contact path is
the path from a $w_{i}$ to its contact through its branch, including its first and last edges. If there
is more than one path we consider all choices.

Two different indices with contacts in $L$ allow a detour through the intervening part of $(\ast)$,
keeping the unbalanced chord $uv$. Take the first and last such indices on $(\ast)$. Either $c$ or $d$ is
used, or the two remain in distinct components off the new path. Indeed neither end portion
of $(\ast)$ left outside has a branch to the reinstated interval of $L$. Thus we are done. The same
holds for $R$. For contacts in $M$ this argument works when the two contact paths have the
same sign, since the chord must stay negative. It is enough that one index be the first or last
with a contact in $M$. Then at least one end portion left outside cannot reach the reinstated
interval.

Consequently we may assume at most one index has a contact in $L$ and at most one in
$R$. At most two indices have contacts in $M$. Indeed if the first and last have opposite signs,
a third agrees with one of them. In the case of two, all contact paths into $M$ from one have
sign opposite to all those from the other. Since $\ell\ge2$, at least one index has a contact in $M$.

We record a property of a branch from $w_{i}$ with first vertex $t$ off $(\ast)$ and $P$. For any specified
contact $y$ there are two paths from $t$ to distinct contacts, one of them $y$, disjoint apart from
$t$. To see this, take the branch together with its edges to the contacts, omitting $w_{i}t$ and all
edges of $P$. Identify the contact ends to a new vertex. The resulting graph is bridgeless.
Otherwise the side of a bridge away from the identified vertex would have at most two edges
leaving it in $D$ and contain no terminal. Its complement contains all four terminals. Deletion
of the identified vertex leaves the branch connected, and the other vertices have degree at
most three. A cut vertex other than the identified vertex would therefore give a bridge. Thus
a circuit passes through $t$ and the edge of the specified contact, by subdividing that edge and
using $2$-connectivity. This includes the case of two parallel edges. Expanding the contacts
gives the assertion.

\textbf{Just one index has contacts in} $M$. There are precisely three vertices in $(\ast)$. The two
other indices have contacts in $L$ and $R$, respectively, and no index has contacts in two of the
three sets. Choose a contact $y$ in $M$ adjacent on $C$ to a vertex $s$ outside the contact set of
this index, for instance the first such contact along $M$ and its predecessor. From $s$ we can
reach one of $a,b$ off the rest of $C$, avoiding $(\ast)$ and its branches. This is immediate for $u,v$.
Otherwise the outside neighbour of $s$ can be joined to $L$ or $R$ by connectedness of $H-V(C)$
in Lemma~\ref{r11.4}. Stop at first contact with $L$ or $R$. The path up to that point cannot use $ab$ or
meet $(\ast)$ or its branches, since $s$ is not one of their contacts and all their exits off $C$ are to $L$
or $R$. Here both $L$ and $R$ are nonempty, so $a,b$ lie outside $C$. A path in the suppressed graph
may equivalently be followed with the marked edges expanded. To enter the chain component
before reaching $L\cup R$ it would have to enter directly from $s$ or from another vertex of $C$. The
former would make $s$ a contact, and the latter is excluded by the choice of the path. Thus
expansion creates no intersection with the joining path through the chain.

From the other terminal of $\{a,b\}$ follow $P$ as far as a contact in the other outside set, then
use $(\ast)$ to reach $y$. This uses two of the three vertices of $(\ast)$ at least, including $c$ or $d$. The
two joining paths are disjoint. Using $C-ys$ gives the required path with unbalanced chord
$ys$.

\textbf{Two indices have contacts in} $M$. Choose consecutive contacts $y,z$ of different indices $i,j$
in the sequence of all contacts along $M$, omitting vertices which are not contacts. Their paths
to $w_{i},w_{j}$, the segment of $(\ast)$ between these vertices and $P[y,z]$ form an unbalanced circuit $B$,
by the opposite signs. In particular no contact of any branch is internal to $P[y,z]$. The path
$P_{0}$ obtained from $P$ by using the edge $uv$ in place of $P[u,v]$ misses $B$.

If $w_{i},w_{j}$ are the two ends of $(\ast)$, then $B$ contains $c,d$. An internal vertex of $(\ast)$ has all its
contacts on $P_{0}$. If a contact is direct, we already have an edge from $P_{0}$ to $B$. Otherwise use
the branch property to replace a segment of $P_{0}$ through the first vertex of this branch. Again
there is an edge to $B$, and the new path still misses $B$. The second construction at the start
of the section applies.

In the remaining case we can name the contacts so that $w_{i}$ is internal to $(\ast)$. Choose a
vertex $w_{k}$ next to $w_{i}$ on the side away from $w_{j}$. This vertex has contacts only outside $M$. By
interchanging the ends of $P$ if needed, let $x\in L$ be one such contact. Join $a$ along $P$ to $x$,
then through $w_{k}$ to $w_{i}$. This joining path meets $B$ only at $w_{i}$.

Let $t$ be the first vertex after $w_{i}$ on the contact path to $y$. We join $b$ to $t$ so that the joining
paths and $B-w_{i}t$ form the desired path. If $t=y$, approach $y$ on $C$ from outside $P[y,z]$,
starting from $b$ along $P$ to $v$ and using $vu$ if necessary. If $t\ne y$, take the two paths of the
branch property from $t$ to $y$ and to a second contact $q$, using the first for $B$. This possible
change of path preserves the sign of $B$, since all paths from $w_{i}$ to its contacts in $M$ have the
same sign. The contact $q$ is not in $L$ since $w_{k}$ already has a contact there. It is outside $P[y,z]$
by consecutiveness. Reach $q$ from $b$ along $R$, or along $R$ and the part of $C$ outside $P[y,z]$,
using $vu$ if needed. Continue from $q$ to $t$ by the second branch path. This joining path is
disjoint from the first and meets $B$ only at $t$. More precisely, if $q$ belongs to the open part of
$C$ remaining after deleting $P[y,z]$, this part is a single path containing $uv$. It can be entered
at $v$ from the $b$ side without meeting $L$. The route along this path to $q$ therefore misses the
first joining path, whose vertices on $P$ all belong to $L$. If $q\in R$, stop on reaching $q$ before
entering $C$.

The resulting $a$--$b$ path has unbalanced chord $w_{i}t$. It contains at least one of $c,d$. Indeed
if $w_{j}$ is an end then it lies on $B$, and if both $w_{i},w_{j}$ are internal then $w_{k}$ is an end since $(\ast)$
has at most four vertices. This proves the degree bound.

For the assertion on slopes, disjoint paths joining $a,b$ to an unbalanced circuit and the
two arcs of that circuit give $a$--$b$ paths of both signs. A path starting on the circuit may have
length zero. For either sign solve off the path by the block argument. If $(\ast)$ prevents this,
switch the two paths positive separately and take contacts from $w_{0},w_{1},w_{\ell}$. Two contact paths
have the same sign. They give a detour preserving the sign and meeting $c$ or $d$. Now at most
one prescription remains off the path. The resulting equation is $p_{b}=-\sigma(P)p_{a}+r$ in the
original coordinates, with $r$ independent of $p_{a}$. The odd support is fixed on each such line.
This proves the theorem together with Lemma~\ref{r11.3}.
\end{proof}

\subsection{A prescribed signed sum on two odd ports}\label{sec11.6}
A linkage from $\{a,b\}$ to $\{c,d\}$ consists of two vertex-disjoint paths from the first set to the
second. Its sign is the product of their signs. Give all four ports odd values and prescribe
\[
p_{c}+\varepsilon p_{d}=s\pmod{6},\qquad\varepsilon\in\{1,-1\},\qquad s\in\{2,4\}.\tag{P}
\]
Consider the pair of relations on the other two odd positions, distinguishing the parities of
the extensions. A rung consists of two vertices joined by an edge, each with an input and
an output port. We may append rungs successively to the exposed positions $a,b$, with either
sign on each joining edge. The last pair becomes the exposed pair. As usual all unbalanced
four-boundaries must be protected. In particular $D$ must have a three at one of its four odd
positions.

\begin{theorem}\label{r11.5}
For either order of the prescribed and exposed pairs and
any partition into pairs, the two relations for (P) are admissible before and after appending
any number of rungs. Intermediate pairs are allowed to be even.
\end{theorem}

\begin{lemma}\label{r11.6}
Let $D$ be an unbalanced four-port shore as above. Suppose no two-edge-cut
separates $a,b$ from $c,d$. There are linkages of both signs from $\{a,b\}$ to $\{c,d\}$.
\end{lemma}

\begin{proof}
Take any such linkage and direct it from the first pair to the second. It exists by
$2$-connectivity and Lemma~\ref{ext:menger}. Regard it as an integral flow of capacity one in the
ordinary graph, with divergence one at $a,b$, minus one at $c,d$ and zero elsewhere.

Give each unused edge both directions and each used edge just its reverse direction, retaining the sign of the edge. This digraph is strongly connected. Otherwise some nonempty
proper set has no outgoing arc, so all its cut edges are used and carry flow out of the set, since
each used edge has just its reverse arc available. Their number would be at most two by the
divergence sum and at least two by bridgelessness. Equality gives the excluded cut.

There is a negative directed circuit. Indeed otherwise all directed closed walks have positive
sign. The sign of a directed walk from a fixed root to any vertex is then independent of the
walk, by appending a common directed return path. These signs would switch $D$ positive. A
negative directed circuit cannot use both directions of the same edge, since the resulting digon
would be positive.

Augment by one along this circuit, cancelling a used edge when its reverse arc is traversed.
The parity of the number of negative edges in the support changes. The new flow consists
of a linkage and disjoint circuits. This follows from cubicity and from degree two at each
terminal in $D$. If the circuits are all balanced the new linkage has the other sign. Otherwise
take a disjoint unbalanced circuit $B$. There are three edge-disjoint paths from $B$ to the union
of the two new linkage paths. A smaller separating cut would have a side containing $B$ with
no terminal and at most two outgoing incidences. Trim each path to its last vertex on $B$ and
its first contact with the linkage. The paths are vertex-disjoint by cubicity, since the original
terminals have degree two. Two end on the same linkage path. Replace the segment between
them by these two paths and either arc of $B$. This gives both signs.
\end{proof}

Take a linkage from $\{a,b\}$ to $\{c,d\}$, allowing either pairing, and give both paths binary
value one. Switch the two paths positive and choose the switch on each whole path to make the
two coefficients in (P) positive. Multiply all ternary values by the same nonzero scalar so that
the prescribed sum is one in $\mathbb{F}_{3}$. Let $x,y$ denote the outer odd values in these coordinates, and
$u,v$ the two values in (P), ordering the paths from $x$ to $u$ and from $y$ to $v$. A solution outside
the paths with their remaining incidences nonzero and even gives total ternary contributions
$A,B$ to the respective paths. Include both ends of any internal chord in its path total. The
path equations reduce to
\[
u=-x-A,\qquad v=-y-B,\qquad u+v=1.
\]
The protection of $D$ is precisely $xyuv=0$. All internal path values are odd, so solving the
path equations never introduces a zero residue modulo six.

\begin{lemma}\label{r11.7}
Fix the paths and fix the parity contributed off the paths. If the attainable
pairs $(A,B)$ span a space of dimension at least one over $\mathbb{F}_{3}$, the relation for this parity choice
contains a bijection of slope $-1$ in the displayed coordinates. In dimension two it contains at
least two different such bijections.
\end{lemma}

\begin{proof}
The attainable pairs are closed under simultaneous negation, without changing the
binary support. In each nonzero direction choose a representative with $A=1$ or $B=1$. This
gives the whole line $x+y=-1-A-B$. Indeed the only way to have $uv\ne0$ is $u=v=-1$,
which then forces $x=0$ or $y=0$. The directions represented by $(1,0),(0,1),(1,1),(1,-1)$ give
line sums $1,1,0,-1$, respectively. Only the first two coincide. If both occur, their negatives
$(-1,0)$ and $(0,-1)$ together give the line of sum zero. The respective failures of protection on
that line could only occur at $(-1,1)$ and $(1,-1)$, which are distinct.
\end{proof}

In the original coordinates the slope of each such bijection is $-\varepsilon\sigma(P)\sigma(Q)$ for the two
paths $P,Q$. Indeed the factors at the two starting vertices are the factors at the respective
ends multiplied by the two path signs. Their ratio is $\varepsilon\sigma(P)\sigma(Q)$. The common scaling cancels.
Parities here and below are evaluated before the path switches. Switching at internal vertices
changes the parity by a fixed amount for the specified binary pattern, since the odd support
has even degree counting ports.

\subsection{A nonzero contribution for either sign}\label{sec11.7}
For a linkage $P,Q$ from $\{a,b\}$ to $\{c,d\}$, orient the paths from the former pair to the latter,
and switch each path positive. Consider the two total contributions $(A,B)$ to the paths from
the remaining edges, including chords, as in Lemma~\ref{r11.7}. Independent changes of sign of
the two coordinates and the common scaling do not affect whether a contribution is zero.
We choose the assignments outside the paths before solving the four port equations. Require
every chord, every edge joining the two paths and every edge attaching a component to them
to have a nonzero even residue. Each component can be solved by capping, since all four
original terminals are on the paths and each nonempty subset of the component has at least
three outgoing incidences. By outside parity we mean the parity of the number of negative
edges of odd value in the components. In the original coordinates the total parity is the sum
of this parity and the parity of the negative edges on the two paths. Call a component of
$D-V(P\cup Q)$ mixed if it attaches to both paths.

\begin{lemma}\label{r11.8}
For either prescribed product of the path signs there is a linkage with this
product for which, at every attainable outside parity, some contribution $(A,B)$ is nonzero.
\end{lemma}

\begin{proof}
The product can be prescribed by Lemma~\ref{r11.6}. If the paths of any linkage of this
product are joined by an edge, changing its nonzero even value gives the assertion. Assume
there is no such linkage. Every linkage of the prescribed product then has a mixed component
by connectedness. Among these linkages choose one with a mixed component $T$ of minimum
order.

We record the following consequence of this choice. An ear through $T$ joining consecutive
contacts of $T$ along one path cannot have positive sign in the switched coordinates. Indeed
a detour through this ear preserves the product. If a contact edge from the other path ends
on the ear, we have an edge between the two new paths. Otherwise its end in $T$ belongs to a
smaller mixed component, since $T$ is connected and the reinstated open interval has no edge
to $T$. Both conclusions are impossible.

The component $T$ is balanced. Otherwise let $U$ be an unbalanced block after deletion of
its bridges. There are at least four edges leaving $U$, counting direct attachments to the paths.
Each gives a direction to a contact, since a branch off $U$ without a contact would give a bridge
in $D$. Thus on at least one path there are contacts in two different directions from $U$. Label
each contact on this path by its exit from $U$. There are consecutive contacts with distinct
labels. The two routes from them to $U$ are disjoint since each component of $T-V(U)$ has a
unique edge to $U$. The two exits of $U$ are at distinct vertices by cubicity. They can be joined
in $U$ by paths of either sign by $2$-connectivity and unbalance. This gives a forbidden positive
ear.

Switch $T$ positive. In order along $P$ and $Q$ let its contacts be $p_{1},\ldots,p_{m}$ and $q_{1},\ldots,q_{n}$,
respectively. The signs of the attaching edges alternate on each list, by the ear observation.
We claim that some even-port solution on $T$ gives a nonzero vector of contributions to the
two paths. Suppose otherwise. Then $m,n\ge2$, as a single contact gives a nonzero coordinate.

Take any spanning tree of $T$ and add one leaf for each contact using the attaching edge.
This is a subcubic tree. For every $i<m$, $j<n$, the unique pairing of $p_{i},p_{i+1},q_{j},q_{j+1}$ by two
vertex-disjoint tree paths must be
\[
p_{i}q_{j},\qquad p_{i+1}q_{j+1}.\tag{11.1}
\]
Indeed a subcubic tree on four specified leaves induces a unique such pairing, by the two
branch vertices of their minimal subtree. Either other pairing permits replacing the two
intervening path segments by the two tree paths. Pairing the two $p$-contacts together and
the two $q$-contacts together retains the terminal order. Pairing $p_{i}$ with $q_{j+1}$ and $q_{j}$ with
$p_{i+1}$ interchanges the destination terminals. In either of these two cases the product of signs
is unchanged, since the four attaching signs have positive product. The two new portions
through $T$ are joined in $T$, either directly or through a smaller mixed component. Neither
reinstated open interval has an edge to $T$, so that component is confined to $T$. This contradicts
our choice.

It follows that $m=2$ or $n=2$. In fact equation (11.1) says that the directed tree paths from $p_{i}$ to $p_{i+1}$
and from $q_{j}$ to $q_{j+1}$ share an edge in the same direction. Indeed each runs between the two
branch vertices of the quartet from the side of $p_{i},q_{j}$ to that of $p_{i+1},q_{j+1}$. If both lists have
at least three entries, let $z$ be the branch vertex of the subtree on $p_{1},p_{2},p_{3}$. A path meeting
both $p_{1}p_{2}$ and $p_{2}p_{3}$ in their indicated directions must enter $z$ from the $p_{1}$ branch and leave it
towards $p_{3}$. Indeed if it used the $p_{2}$ branch towards $p_{2}$, it would have to use the $p_{3}$ branch
away from $z$ as well, which is impossible on a simple directed path. The reverse direction on
the $p_{2}$ branch is excluded similarly. Thus $q_{1}q_{2}$ and $q_{2}q_{3}$ would have a common edge directed
alike. This is impossible since their common part is traversed towards $q_{2}$ and away from $q_{2}$,
respectively.

Interchange the paths if needed so that $m=2$. Every block on the path in the bridge
tree of $T$ between the two $P$-attachments must be a singleton. Otherwise the ordinary two-prescription argument of Lemma~\ref{r11.1} permits prescribing the two nonzero even contributions
at the attachments independently, contrary to their signed sum being identically zero. Here
four ports on a nonsingleton block suffice by Lemma~\ref{r10.1}. Any remaining branches extend
from one prescribed port by capping and negation.

The tree path from $p_{1}$ to $p_{2}$ thus consists of the attaching edges and a chain of singleton
blocks. By equation (11.1) the projections of $q_{1},\ldots,q_{n}$ onto this path are strictly increasing from $p_{1}$ to $p_{2}$.
In particular at most one $Q$-contact can be reached from each vertex of the chain off the chain
itself. A nonempty branch would have only its edge to the chain and at most one other exit,
impossible in $D$. Thus $T$ is precisely the path $v_{1},\ldots,v_{n}$, with $v_{i}$ adjacent to $q_{i}$ for each $i$. If
$n\ge3$, replace $Q[q_{1},q_{3}]$ by the path through $v_{1},v_{2},v_{3}$. This preserves the sign, and $p_{1}v_{1}$ now
joins the paths. If $n=2$, the two vertices of $T$ have opposite nonzero even contributions in the
positive coordinates of $T$, since the three contributions at each are equal. The two attaching
signs to $Q$ are opposite. Hence the two terms at $Q$ are equal and their sum is nonzero modulo
three. This proves the claim.

The linkage and $T$ have now been fixed using only the prescribed
product. At any attainable outside parity keep the other components
fixed. Use the nonzero contribution of $T$ or its negative.
At least one gives a nonzero total, and both have parity zero on
$T$ since it is balanced.
\end{proof}

\subsection{Controlling the parity}\label{sec11.8}

\begin{lemma}\label{r11.9}
For the prescription (P) there is a linkage with a nonzero contribution for each
of the two total parities on $D$. The linkages supplying the two parities need not be the ones
supplying the two signs.
\end{lemma}

\begin{proof}
First suppose there is a linkage with an edge $e$ between the paths leaving an unbalanced graph off the paths. If both outside parities are available, varying the nonzero even
value of $e$ suffices for each. Otherwise by the residual parity argument of Theorem~\ref{r10.4} every
unbalanced block off the paths is a circuit of even length. Choose one such circuit $C$ and let
$T$ be its component off the paths. It has length at least six since an unbalanced square would
be a proper set of boundary four.

Label each contact of $T$ on the two paths by the vertex of $C$ reached directly or through
the branch of $T-V(C)$ at that vertex. Each branch has just one edge to $C$ and has a contact
by bridgelessness of $D$. Thus at least six labels occur. The ends of $e$ cannot be contacts
by cubicity. Deleting the end of $e$ on each path leaves at most four subpaths, including
any surviving terminals. Thus some subpath contains two distinct labels. Take consecutive
contacts of $T$ with different labels there. Replace the intervening segment by the two routes to
the labels and either arc of $C$. The two new linkages have opposite products and both retain
$e$.

As in Lemma~\ref{r11.3}, the restored open interval has no contact
with $T$, so the two exteriors have the same circuits. A common
maximum packing gives the same exterior parity. The opposite path
products now give both total parities, and varying $e$ gives a
nonzero contribution at each.

It remains to suppose that every linkage with an edge between the paths has balanced
exterior. Use the linkages chosen in Lemma~\ref{r11.8} for the two products. If such a linkage
has no edge between the paths, its chosen mixed component $T$ is balanced. Any unbalanced
circuit left off the paths must therefore be disjoint from $T$. Keeping that circuit untouched we
can always obtain a linkage with an edge between its paths. Indeed choose two consecutive
contacts of $T$ on the same path, possible since $T$ has at least three attachments. Use an ear
through $T$ between them, now without prescribing its sign. As before this gives either the
desired edge or a smaller mixed component contained in $T$. The same argument applies to that
component, which again has at least three distinct contacts. Iterate. The unbalanced circuit
remains off the paths throughout, contrary to the supposition. Thus both chosen exteriors are
balanced. Their total parities are opposite by the two products, proving the lemma.
\end{proof}

\subsection{Obtaining minimum degree two}\label{sec11.9}
We now obtain the degree-two condition, with no further hypothesis on the signature or on
balanced four-edge-cuts.

\begin{proposition}\label{r11.10}
For (P) without added rungs at least one parity has minimum degree at
least two on both sides.
\end{proposition}

A linkage with an edge between the paths will be considered with both paths and one such
edge switched positive. Call this edge $e$. The tree formed by the linkage and $e$ has four arms,
the portions from the ends of $e$ to the four terminals. An arm may consist of one vertex. By
the span at an outside parity we mean the linear span over $\mathbb{F}_{3}$ of the attainable pairs $(A,B)$
of total contributions to the two paths with that parity outside them. In particular, after
making the paths positive we may reverse the switch on either whole path without changing
the dimension.

\begin{lemma}\label{r11.11}
Either some linkage has two-dimensional span at one fixed outside parity, or
there exists a linkage as above with the following configuration. A component off the linkage
consists of a single edge $ij$, with one attachment on each of the four arms. Switch $ij$ positive.
Each of $i,j$ has one positive and one negative attachment.
\end{lemma}

\begin{proof}
Assume no such two-dimensional span occurs. A linkage with an edge between the
paths exists by the last detour argument in Lemma~\ref{r11.9}, without prescribing its sign. Any
component off the linkage admits an even-port solution by capping. Each nonempty set has at
least three outgoing incidences, including the incidences to the linkage. For each such linkage,
varying the nonzero even value of $e$ gives a difference in direction $(1,-1)$. Therefore in these
coordinates every assignment outside the paths has $A+B=0$, even when different parities
are permitted. Otherwise the two choices of the value on $e$ would give dimension two at one
parity. In particular no negative chord or other negative edge between the paths is possible.
For each component $T$ off the paths, its total contribution to the two paths is zero for every
even-port assignment. Indeed negating the component and its attachments changes the sum
by twice its contribution up to sign, and both sums must be zero.

Some component $T$ has a negative path between two of its contacts, internally in $T$, since
$D$ is unbalanced. Indeed if an unbalanced block occurs in $T$, choose two different directions
from it to contacts as in Lemma~\ref{r11.8}, using a path of either sign through the block. If all
components are balanced, switch them positive. Some component must have attachments of
both signs. Choose $T$ of minimum order with such a negative path over all these linkages and
choices of $e$.

Take any spanning tree of $T$, switch it positive and label each contact by the sign on its
attaching edge. On an arm order the contacts from $e$ outwards. If $p,q$ are consecutive contacts
on this arm in that order, then
\textbullet{} every contact nearer $e$ than $p$, or on a different arm, has the label of $p$,
\textbullet{} every contact farther out than $q$ has the label of $q$.

Indeed replace the segment from $p$ to $q$ by the tree path through $T$ with its attaching edges.
The linkage still has $e$. To make the new tree of the linkage and $e$ positive, the tree portion
used inside $T$ receives the switch of sign given by the label of $p$, and the tail from $q$ onwards,
including $q$, receives the product of the two labels. If one of the assertions fails at a contact $r$,
follow the tree from $r$ up to its first meeting with the new portion. The sign of this path in the
new coordinates is the product of the labels of $r,p$ when $r$ is on the retained side containing
$e$, and of $r,q$ otherwise. This gives either a negative chord or a negative edge between the
paths, or a negative path through a smaller component. The latter component is confined to
$T$, since the reinstated open interval has no contact of $T$. Both alternatives are impossible.

Suppose an arm has at least two contacts. If all contacts are on this arm, there are at
least three and the first and last consecutive pairs force all labels to agree. Otherwise a
contact on another arm must have the label of the first member of every consecutive pair on
this arm. Thus all labels agree except possibly that of the last contact of this arm. This
conclusion holds for every spanning tree with the same possible exception. Consequently $T$
is balanced. Otherwise an unbalanced block has at least four directions to contacts. Even
avoiding the possible exception we may join two contacts by a negative path through the block
and extend its internal portion to a spanning tree, a contradiction. After switching $T$ positive
its attachments cannot all have one sign by the choice of $T$. A single exceptional sign is also
impossible, since conservation on $T$ would make its total contribution to the two paths equal,
up to sign, to twice one nonzero even value modulo three.

Thus there is at most one contact per arm. If $T$ contains a circuit, it is a proper set with
boundary four and hence balanced. Moreover it is bridgeless. Deleting a vertex of internal
degree at most one would give a nonsingleton set of boundary at most three, and a bridge
would give two nonsingleton parts each needing at least three attachments. Switch $T$ positive.
If just one attaching sign differs from the others, its total contribution cannot vanish. For two
signs of each kind prescribe the same nonzero even value $q$ on the two negative attachments
at $T$ by Lemma~\ref{r10.1}. By conservation the total contribution to the paths is $4q$ up to sign,
again nonzero modulo three. This is impossible.

We conclude that $T$ is a tree. A tree on $n$ vertices with no original terminal has $n+2$
exits, so $n\le2$. At a singleton the three equal nonzero even values could not give zero total
with both signs present. For $n=2$ the values at the two vertices are opposite. The sum of the
two attaching signs at each vertex must be the same modulo three, since the total vanishes.
These sums are from $\{-2,0,2\}$ and not all four signs agree. Hence both sums are zero, as
asserted.
\end{proof}

\begin{proof}[Proof of Proposition~\ref{r11.10}]
The first alternative in Lemma~\ref{r11.11} suffices by Lemma~\ref{r11.7}.
Assume henceforth no linkage has two-dimensional span at any one parity.

Use the configuration of Lemma~\ref{r11.11}. Let $A,C$ be the contacts on the first path in
that order, and $B,D^{\prime}$ those on the second, from the initial terminals towards the destination
terminals. Name the destinations $c,d$ in this order, changing the sign of the prescribed sum
if needed. Denote by $v,w$ the respective ends of $e$. The old routes are $AvC,BwD^{\prime}$, where
juxtaposition along an old path allows a segment of arbitrary positive length. Indeed neither
end of $e$ can be a contact by cubicity, so each arm in the configuration is nontrivial. Other
matches between old contacts can also use $vw$. The four tails outside the contacts are always
retained.

Name the ends of the single edge so that $i$ attaches to $A$. Suppose $i$ attaches to $A,B$.
The routes $AijC,BwD^{\prime}$ leave the two edges $iB,jD^{\prime}$ between the paths. Their signs must
agree since otherwise they give two independent directions. This comparison can be made
before switching the new paths positive. The two vertices $i,j$ have the same switch since $ij$
is positive, and the old second path has constant switch. The routes $AijD^{\prime},BwvC$ similarly
require agreement of $iB,jC$, impossible. Thus, taking $iA$ positive by switching both $i,j$ if
necessary, the only possibilities are
\[
\begin{array}{ccccc}
z&\text{positive at }i&\text{negative at }i&\text{positive at }j&\text{negative at }j\\
0& A& C& D^{\prime}& B\\
1& A& D^{\prime}& C& B
\end{array}
\]
Indeed when $i$ attaches to $A,C$, the paths $AijD^{\prime},BwvC$ require $iC,jB$ to agree. When it
attaches to $A,D^{\prime}$, the paths $AijC,BwD^{\prime}$ require $iD^{\prime},jB$ to agree.

Consider the following six linkages. In both columns the old path portions between $A,C$
or $B,D^{\prime}$ are retained when indicated by $v$ or $w$.
\[
\begin{array}{ccccccc}
k&z=0&z=1&\alpha&\beta&\text{swap}&(l,m)\\
0& AvC,BwD^{\prime}& AvC,BwD^{\prime}&+&+&0&(1,-1)\\
1& AijD^{\prime},BwvC& AijC,BwD^{\prime}&+&+&1-z&(1,1)\\
2& AvwD^{\prime},BjiC& AvC,BjiD^{\prime}&+&+&1-z&(1,1)\\
3& AiC,BjD^{\prime}& AiD^{\prime},BjC&-&-& z&(1,1)\\
4& AiC,BwD^{\prime}& AiD^{\prime},BwvC&-&+& z&(1,0)\\
5& AvC,BjD^{\prime}& AvwD^{\prime},BjC&+&-& z&(0,1)
\end{array}
\]
Here $\alpha,\beta$ are the path signs, and swap indicates whether $d$ is the first destination. The final
column gives a direction of contributions with the paths switched positive from their initial
terminals. In row zero use $e$. In rows one and two use a remaining edge from $i$ or $j$ to the
opposite path. In row two switching from $B$ makes both $i,j$ switch sign, so the indicated edge
is negative in these coordinates. In row three use $ij$, since $i$ and $j$ have opposite switches.
In row four $j$ is an isolated vertex off the paths with two oppositely signed attachments to
the second path and a third attachment to the first. Negating its solution gives the first axis.
Row five uses $i$ in the same way. In every case, at any attainable outside parity, the indicated
difference forces the entire span to be that line by the dimension assumption. At least one
nonzero multiple occurs by the indicated difference, and both occur by negation at the same
outside parity.

Retain the old coordinates for the four ports, including the switches making the original
linkage and $e$ positive. Normalize the signed sum to one over $\mathbb{F}_{3}$, using the same scalar for all
six rows. For each row choose any attainable outside parity $h_{k}$ and let
\[
H_k=h_k+\frac{1-\alpha\beta}{2}\pmod 2.
\]
This is the total parity in the retained coordinates, since the paths have odd values and their
product of signs is $\alpha\beta$. In the path equations take the switches along each route starting with
sign $+1$ at its initial terminal. Only the destination term of each route then acquires the
corresponding path sign. The relation at parity $H_{k}$ contains the pairs $(x,y)$ given by
\[
x+\alpha r+lt=0,\qquad y+\beta s+mt=0,\qquad u+\varepsilon v^{\prime}=1,\qquad xyuv^{\prime}=0,
\]
where $t=\pm1$, and $(r,s)=(u,v^{\prime})$ or $(v^{\prime},u)$ according to the swap column. Here $x,y,u,v^{\prime}$ are
the values at $a,b,c,d$ and the variable $v^{\prime}$ is unrelated to the vertex $v$.

For clarity the small relations are listed below. A triple lists the possible $y$ for $x=0,1,2$ in
that order, with a string of digits denoting a set. For example, $02$ denotes $\{0,2\}$. The entries
follow by substituting $t=1,-1$ and $u=0,1,-1$ in the displayed equations, retaining just the
pairs with $xyuv^{\prime}=0$.
\[
\begin{array}{cccc}
k&\varepsilon=1&\varepsilon=-1,z=0&\varepsilon=-1,z=1\\
0&(2,1,0)&(02,01,2)&(02,01,2)\\
1,2&(01,02,1)&(2,0,1)&(1,2,0)\\
3&(02,2,01)&(2,0,1)&(1,2,0)\\
4&(01,2,02)&(02,1,01)&(01,02,2)\\
5&(02,0,12)&(01,0,12)&(02,12,0)
\end{array}
\]

In either of the first two columns any two of rows $0,4,5$ have union of minimum degree at
least two. Two of them have equal parity. In the last column row zero together with any one
of $1,2,3$ has this property, as do $4,5$ together. The choices of outside parity for different rows
are independent, since the linkages realize alternative assignments. Thus if the degree bound
fails, every choice of the six parities satisfies
\[
z=1,\qquad\varepsilon=-1,\qquad H_{0}\ne H_{1}=H_{2}=H_{3},\qquad H_{4}\ne H_{5}.\tag{11.2}
\]
In particular $H_{3}$ cannot be varied independently.

In this last case let $Z$ be the old exterior less $i,j$. Let $J_{1},J_{2}$ be the open old segments
between $A,C$ and $B,D^{\prime}$, respectively. The exteriors in rows one, two and three are induced
on
\[
Z\cup J_{1},\qquad Z\cup J_{2},\qquad Z\cup J_{1}\cup J_{2},
\]
respectively. The last linkage has the joining edge $ij$. Every unbalanced block in its exterior is
an even circuit, since otherwise both outside parities could be obtained by the residual parity
argument of Theorem~\ref{r10.4} and $H_{3}$ could be varied. The required four-incidence bound on
cyclic sets is inherited by retaining missing incidences as ports. Consequently all unbalanced
circuits in this exterior are pairwise disjoint and each is a whole block. For each of the
displayed induced subgraphs and for $Z$ we may use as outside parity the number of these
circuits contained in it, modulo two. This follows by capping off a maximum disjoint family
and solving on the family last. The isolated edge $ij$ in row zero does not change this count.

Use these circuit-count parities for the first four rows. The path products in rows zero
through three are positive. Thus $H_{1}\ne H_{0}$ requires an odd number of circuits meeting just
$J_{1}$ of the two segments, and $H_{2}\ne H_{0}$ requires an odd number meeting just $J_{2}$. Since also
$H_{3}\ne H_{0}$, an odd number meet both. In particular there is an unbalanced circuit $N$ meeting
both $J_{1}$ and $J_{2}$. Every simple path in this exterior between vertices of $N$ lies on $N$. Indeed
an ear off $N$ would contradict that $N$ is a whole block after bridge deletion. Applying this
to the path through $vw$ shows that $N$ contains $v,w$ and the edge $vw$. Hence $N$ is the only
unbalanced circuit meeting both segments.

Now in row four the exterior, apart from the isolated vertex $j$, is induced on $Z$ together
with the two open segments from $A$ to $v$ and from $w$ to $D^{\prime}$. In row five, apart from $i$, it is
induced on $Z$ together with the open segments from $B$ to $w$ and from $v$ to $C$. Neither contains
$N$. Every unbalanced circuit meeting just $J_{1}$ lies, off $Z$, wholly on one side of $v$ in $J_{1}$. Indeed
it avoids $v$ by disjointness from $N$, and if it met both sides the intervening path in $J_{1}$ would
have to belong to this circuit, since it too is a whole block. The same assertion holds for $J_{2}$
and $w$. Thus each circuit meeting just one segment is counted in exactly one of the last two
exteriors, while each circuit in $Z$ is counted twice. The two odd counts for just one segment
add to an even number. Choosing the parities by these circuit counts and recalling that both
path products are negative in rows four and five, we obtain $H_{4}=H_{5}$. This contradicts equation (11.2)
and proves the proposition.
\end{proof}

\subsection{Propagation through rungs}\label{sec11.10}
\begin{proof}[Proof of Theorem~\ref{r11.5}]
By Lemmas~\ref{r11.8} and \ref{r11.9}, a nonzero contribution is available for each
product of signs and for each parity. These are separate statements. Lemma~\ref{r11.7} gives both
slopes in the union and a bijection at each parity when no rung is appended. Proposition~\ref{r11.10}
gives the other degree bound.

First keep all joining pairs odd. For each parity keep states $(x,y,f)$ with exposed coordinates $x,y$. Of the earlier pairs of two units, if there are none let $f=0$. If some such pair and
the current pair enclose an unbalanced interval let $f=2$. Otherwise let $f=1$. At the start
$f=2\mathbf{1}_{uv\ne0}$. Here and below all coordinates are ternary. The condition $xyuv=0$ protects the
original shore. A crossing cyclic set of boundary four uses both edges of the join. With one
joining edge its parts would have boundary three each and both would be singletons. With
two, both parts have boundary four. On the side of the original shore the two attachment
vertices must then be included. A proper part containing them would give either a split, a
bridge, or a singleton complement whose port count is inconsistent with the cut. At each rung
both vertices must be included. Hence the crossing sets to check are whole intervals.

Switch each rung and the upper joining edge positive. Let $t$ be the sign of the lower join.
A string of rungs is unbalanced precisely when it has a negative lower join internally, by taking
the circuits on consecutive rungs. In passing to a new pair, first change a positive flag to two
if $t=-1$, and then replace $f$ by $\max(f,1)$ if $xy\ne0$. For $j=1,-1$ take
\[
(x+j,ty-j,f)
\]
unless $f=2$ and both new coordinates are nonzero. Here $j$ is the nonzero even rung contribution in ternary coordinates. A change of parity at a join is common to all states. This
describes every transition used below.

We can now keep both intermediate positions odd throughout.
The step just derived is the one in Section~\ref{sec:grid}.
For either parity a single nonzero direction gives $L$ by
Lemma~\ref{lem:inputs}. Two directions in one parity give the
initial condition for $H$ by the same lemma.

For the equal-parity pairs of Proposition~\ref{r11.10} keep the
coordinates of its six linkages fixed. In each row substitute the
three choices $(1,0),(0,1),(2,2)$ for $(u,\varepsilon v')$ and place a bar
on a point only if it requires the last choice. The pair $4,5$
has just one hole, clean $O$, one clean point on each axis and
three clean corners. For $0,4$ or $0,5$, when used, the holes are
one axis and a corner in different rows and columns. Again $O$,
one point on each axis and three corners are clean. For example,
at $\varepsilon=1$ rows $0,4$ give
$00\,02\,11\,12\,20\,22\,\overline{01}$.
Finally, when $\varepsilon=-1$ and $z=1$, row zero with any of
$1,2,3$ gives the clean axes and three clean corners, together with
$\overline{00}$. These are the two initial conditions in Lemma~\ref{lem:grid}.

The degree bounds therefore follow at every length from
Lemma~\ref{lem:grid}. The two slopes at length zero were proved above. If the high entry
has only six points, the second slope supplies a seventh point in
the union. In the only cases using Lemma~\ref{lem:grid}(ii) we already have
three clean corners, so the seventh point persists in all cases. This proves the required slopes at every length.
Moreover the high parity has a clean point on each axis other than
the origin, a fact we shall use in Section~\ref{sec14}.
\end{proof}

%%%%%%%%%%%%%%%%%%%%%%%%%%%%%%%%%%%%%%%%%%%%%
\section{Two disjoint paths in a four-port shore}\label{sec12}
We give the structural argument for the ordinary four-port assertion. Its conclusion is Theorem~\ref{r15.1}, with the additional parity assertion of Lemma~\ref{r15.3}. The path constructions determine the inputs for the finite relation calculations. We specify the order in which the exterior
assignments and the paths are chosen.

A split is an internal two-edge-cut with at least two vertices on each side. First consider a
shore without a split. If it contains no proper unbalanced set of boundary four, the arguments
of Section~\ref{sec11} apply. Otherwise contract the maximal such sets. We shall need three extensions
at the resulting graph. In the first all four port values are odd, and a signed sum at two of
them is prescribed. In the other two, either two or all four of the values are even. The first
extension is needed when a split in a larger graph forces both edges of a joining pair to be
odd.

We use the protection convention of Section~\ref{sec4}. At an odd port, ternary coordinate zero means residue three. Simultaneous negation does not change the parity $h$.

Consider a simple connected bridgeless signed graph $D$, cubic counting four ports at distinct terminals. Require every nonsingleton set to have boundary at least four. Suppose every
internal two-edge-cut isolates a single terminal. Contract the maximal proper unbalanced sets
of boundary four to vertices called special, discarding their internal edges. Denote the graph
so obtained by $K$. Assume for now that at least one such set exists. At every special vertex assume the following two properties of the graph it represents. In each extension require
protection of all its proper unbalanced sets of boundary four.

\noindent\hangindent=2em\hangafter=1
\makebox[2em][l]{\normalfont(1)}Every prescription of four nonzero even residues extends.

\noindent\hangindent=2em\hangafter=1
\makebox[2em][l]{\normalfont(2)}Prescribe two odd positions and nonzero even residues at the remaining two. Let $L_{i}$
be the relation on the two odd positions allowed by extensions of parity $i$. The pair $(L_0,L_1)$ is admissible in the sense of Section~\ref{sec:grid}.

Admissibility is invariant under independent changes of sign at the ports and interchanging the parity
labels.

\begin{theorem}\label{r12.1}
Partition the ports of $D$ into $\{a,b\}$ and $\{c,d\}$. Require
all four to be odd, and prescribe
\[
p_c+\varepsilon p_d=s\ \text{in }\mathbb Z_6,\quad\varepsilon\in\{1,-1\},\quad s\in\{2,4\}.
\]
Require protection also at $D$ itself. The two parity relations on $a,b$ are admissible. The
assertion persists after appending at $a,b$ any sequence of signed single-edge pieces with one
incoming and one outgoing port at each end. Use odd values on both edges of each join. Retain
protection for every unbalanced set of boundary four, including unions of consecutive pieces.
\end{theorem}

Here the ports on the last piece take the place of $a,b$ for the conclusion. A single-edge
piece will be called a rung. In particular a rung has four ports, two at each end of the edge.
When the sequence is empty, the first assertion is meant.

\begin{lemma}\label{r12.2}
There are vertex-disjoint paths from $\{a,b\}$ to $\{c,d\}$ in $K$ such that one path
contains a special vertex. If only one path contains a special vertex, the even assignments off
the paths may be chosen so that the affine transition on the other path has nonzero constant
term.
\end{lemma}

\begin{proof}
A proper unbalanced set of boundary four contains at most one terminal. Otherwise
its internal boundary has size at most two, and the only possible two-edge-cut would isolate
one terminal outside it, leaving three inside and internal boundary one. Such a set is connected
and has internal minimum degree at least two, by the boundary lower bound and simplicity.
Here and below we assume $D$ simple, as in the application to a cubic graph without cuts
of size below four except vertex stars. If two maximal sets meet, their intersection has at
least two vertices, by cubicity. Their union omits at least two terminals. Submodularity gives
boundary four for their union, a contradiction. Thus the contractions are disjoint. The graph
$K$ is simple. Two edges from an ordinary vertex to a special one give boundary at most three
on their union, and two between special vertices contradict maximality. Every proper set of at
least two vertices of $K$ containing a special vertex has boundary at least five, by maximality.
Every internal two-edge-cut isolates an ordinary terminal. A cut vertex of $K$ would be special
with two components attached by two edges each. Both would have to be single ordinary
terminals, impossible with four distinct terminals. So $K$ is $2$-connected. Lemma~\ref{ext:menger}
now gives disjoint paths between the stated pairs.

If both paths contain only ordinary vertices, take a special vertex $v$ outside them. There
are three internally disjoint paths from $v$ to distinct points on their union, with no other points
on that union. Indeed, if there were a separating set of at most two vertices other than $v$, let
$C$ be the component of $v$ after its removal. The set $C$ has no ports since the four terminals
are on the two paths. Adjoin each separator vertex with at least three edges into $C$. The
boundary of the enlarged set has size at most four. Each omitted separator vertex accounts
for at most two edges, and each included one for at most one, including its port. The enlarged
set is proper as the paths contain at least four vertices. It cannot be the singleton $\{v\}$ by
simplicity and the four neighbours of $v$. This contradicts the previous boundary bound. Two
ends of the three paths are on the same original path. The corresponding detour through $v$
proves the first assertion.

If no pair of disjoint paths has special vertices on both, keep a path $P$ containing a special
vertex and choose the ordinary path $Q$ with distance to $P$ minimum. For distance one an
edge between the two paths may be given either nonzero even residue. Otherwise let $C$ be
the component off the paths through which a shortest joining path runs, and let $z$ be its first
vertex from $Q$. There is just one edge from $Q$ to $C$. If there were another, its end on $Q$
would be different, by cubicity counting ports. Replace the intervening segment of $Q$ by a
path through $C$ starting with the edge to $z$. Either the new path contains a special vertex or
its distance to $P$ decreases. Both are excluded.

Assign binary value one along the paths and use nonzero even residues on the other incidences at their vertices. More precisely, for the components off the paths remove also all special
vertices. Cap the resulting ordinary components at the exposed incidences to obtain modular
flows with all these incidences even, as in Section~\ref{sec2}. There are at least two attachments per
component, and each side of every internal bridge has an attachment, by bridgelessness. Edges
directly between removed vertices and outside the paths may receive arbitrary nonzero even
values. Restore any special vertex off the paths by (1). The choices on a whole component
off the paths, including its attachments, can be negated simultaneously. At $Q$ in the case of
distance greater than one this changes exactly one contribution by a nonzero amount modulo
three. The same freedom holds in the distance-one case. After switching the path positive,
the constant term of the ternary transition is the signed sum of the additional contributions
up to a fixed sign. At least one of the two choices makes it nonzero.
\end{proof}

\subsection{The calculation on relations}\label{sec12.1}
\begin{proof}[Proof of Theorem~\ref{r12.1}]
Apply Lemma~\ref{r12.2}. Along a path each ordinary vertex gives an
affine bijection on the ternary coordinates of its two odd positions. At a special vertex on a
path use (2). For clarity, consider a path meeting at least one special vertex with an admissible
pair of relations. Give each such vertex the parity with minimum degree at least two. Choose
a bijection of fixed parity at every other passage. The product of two relations of minimum
degree at least two on both sides still has this bound. In fact any two subsets of size two of
the middle class, which has size three, intersect. Keeping all choices except the parity at one
distinguished vertex gives the other total parity with no isolated vertex, since a composition
of relations without isolated vertices has none. Finally a relation of minimum degree at least
two on both sides contains a bijection. Its missing pairs form a matching which extends to
a permutation, and the complement of the permutation is a union of two disjoint bijections.
Every ternary bijection is affine. Use such fixed bijections away from the distinguished vertex
and both slopes in the union there. This gives both slopes in the union on the path. The
choice of parity at the distinguished vertex may depend on the point of the line when only
the union is specified.

The parity from off the paths and from joining edges is constant and can be included by
renaming the two parities. Every special vertex has received at least two even positions. Every
proper unbalanced set of boundary four in $D$ is contained in a maximal one. Its protection
follows from our hypotheses.

Order the paths from $a,b$ to the other two positions, absorbing signs into their coordinates,
so that the required sum at the far end is one in $\mathbb{F}_{3}$. This suffices modulo six by evenness.
Denote the two pairs of relations by $A,B$. They are admissible, except that one may consist
of a single affine bijection with nonzero constant term in one parity and the empty set in
the other. Use both the chosen exterior assignment and its negative. For each $h=0,1$ the
following set of states is therefore available, where all four letters are ternary coordinates.
\[
\left\{(gx,gy,2\mathbf1_{uv\ne0})\ \middle|\
\begin{array}{l}(x,u)\in A_i,\ (y,v)\in B_{h-i},\ i\in\mathbb Z_2,\\
g=\pm1,\ u+v=g,\ xyuv=0\end{array}\right\}.
\]
Here $xyuv=0$ protects $D$. The last coordinate is the flag of
Section~\ref{sec11.10}. With the same switches, the rung transition
there applies unchanged. In particular a negative lower join
interchanges the two parity labels for all states at once.

To see that the same interval test suffices, a cyclic set of boundary
four crossing a join uses both joining edges. Its parts have boundary
sum at most eight, and with just one joining edge both parts would be
singletons. With two joining edges both parts have boundary four.
Inside $D$ a proper such part would force a nontrivial two-edge-cut
or isolate one remaining terminal with an impossible boundary.
Thus the crossing sets are whole intervals, and those containing
$D$ are unbalanced.

Apply Lemma~\ref{lem:arms} with arms of length zero. The path
relations are initially clean. On whichever path supplies the second
arm one may keep a single line of nonzero intercept, either by
hypothesis or from the complement of a permutation in its high parity.
The joining condition of the lemma at length zero is exactly
$xyuv=0$. That argument gives both degrees, both slopes and the two
clean axial witnesses after every sequence of rungs.
\end{proof}

\subsection{One vertex with admissible relations is sufficient}\label{sec12.2}
The next extension allows the remaining vertices to
have exactly the transitions of unbalanced squares. For a square there are two possibilities
when the odd positions are specified. At adjacent positions one parity contains a relation of
minimum degree at least two. At opposite positions the two arcs give an affine bijection each.
In coordinates in which the first arc is positive, its constant term is, up to sign, the even
contribution at its internal vertex. Indeed the unused vertex has all three contributions equal,
and their contributions reaching the two ends of the first arc cancel in the addition of the
three equations along that arc, since the square is unbalanced. Thus, upon negating the even
prescription at the internal vertex of the arc, its constant term changes, independently of the
other even prescription. The assertion about adjacent positions follows by using the longer arc
and allowing either even value on the remaining edge. The two translations differ since this
edge is negative when the long arc is positive. In both cases the parity of each particular arc
choice is fixed independently of the odd input. Four even positions are also possible by using
odd values on the square, since the unbalanced closing equation determines the first ternary
value.
For adjacent odd positions the short arc is available precisely
when the ratio of the even contributions is minus the sign of
the edge joining their positions. Indeed each vertex off the
short arc must have three equal even contributions. We call this
relative sign \emph{good}. It gives both slopes and both parities.

Say a child permits the square assignments if it admits all assignments of an unbalanced
square with a protected boundary, including the four-odd assignments. Allow one fixed order
and fixed sign conventions on the four ports, with the two parity labels possibly interchanged
for each fixed pattern of odd positions. The conventions do not depend on the values within
that pattern. Protection of the proper unbalanced sets is always required.

Before prescribing odd values on the paths we need even
attachments off them. The following observation uses only local
information about the children.

\begin{lemma}[Even attachments from local data]\label{lem:attach}
Consider a graph with ordinary cubic vertices and four-valent
special vertices, counting ports. Suppose every nonempty set
has at least three exits. At each special vertex suppose that
the permitted lists, including the required internal protections,
are closed under negation and satisfy one of the following.
\begin{enumerate}[(i)]
\item Some all-even list is permitted. For any pair of odd
positions and any nonzero even entries at the other two,
the relation on the odd pair contains an affine line of each
slope $1,-1$ when parity is disregarded.
\item All sixteen even lists are permitted.
\end{enumerate}
There is a modular assignment with all ports even. One nonzero
even port value in each component may be prescribed.
\end{lemma}
\begin{proof}
Fix a type at each special vertex. Remove the vertices of
type (ii). As long as a circuit through a vertex of type (i)
remains, remove its vertices. Always keep severed ends as
ports, preserving the exit bound. After bridge deletion each
remaining special vertex is a singleton. Use one permitted
even list there and apply Lemma~\ref{r2.4} on each ordinary
block. Root each block tree arbitrarily and fit the bridges
outwards by negating the next block.

Restore the circuits in reverse order. Keep all attachments
already fixed, and give free chords and other free attachments
nonzero even values. Make the circuit odd. The ordinary vertices
and edge transmissions give affine bijections on $\F_3$.
At each special vertex either slope is available. Choose the
last such slope so that the return map is $x\mapsto h-x$,
with fixed point $h/2$. Finally assign any still free links
and ports even values and restore the vertices of type (ii).
A final negation on each component fits its prescription.
\end{proof}
\begin{theorem}\label{r12.3}
Retain the structural assumptions of Theorem~\ref{r12.1}. At
each special vertex suppose either that both mixed relations form an admissible pair for every
mixed prescription and some all-even list is feasible, or that the child permits the square assignments. If the first alternative holds at even one special vertex, the conclusion of Theorem~\ref{r12.1}
holds.
\end{theorem}

\begin{proof}
Require one path $P$ to contain a particular vertex of the first kind. The three-path
argument in Lemma~\ref{r12.2} works for this vertex even if other special vertices are already on
the paths. If necessary interchange the paths. Denote the other path by $Q$. Minimize the
distance between the two paths subject to the requirement on $P$.

For the exterior use Lemma~\ref{lem:attach}. Its two local
hypotheses hold by admissibility in the first case and the
all-even square calculation in the second. Retaining severed ends
as ports preserves the exit bound. We can still negate an entire
component off the two paths, including its attachments.

On $P$ the composition argument in Theorem~\ref{r12.1} gives an admissible pair. Every other
special vertex on the path supplies a bijection in some fixed parity, since a relation of minimum
degree two contains a bijection. When $Q$ has a vertex of the first kind we are done. It suffices
otherwise to obtain just one affine bijection on $Q$ with nonzero constant term at some parity.
If there is an adjacent square passage, its two distinct translations give this at once, using
fixed bijections elsewhere. Hence all special passages on $Q$ may be assumed opposite.

For distance one take a joining edge from $Q$ to $P$. For larger distance take the component
off the paths on a shortest joining path. All its attachments to $Q$ end at the same vertex $q$.
Otherwise rerouting $Q$ through that component from the first contact of the shortest path
to a distinct attachment reduces the distance, leaving $P$ unchanged. In the distance-one
case denote the end on $Q$ by $q$ as well. Negate the joining edge or the whole component,
respectively. If $q$ is ordinary its transition constant changes. If $q$ represents a square, choose
the arc whose internal vertex has one of the negated attachments. By the observation above
its constant changes even when both attachments are negated. Keep all other arc choices
fixed. Thus at least one of the two assignments gives a nonzero constant term on $Q$. The
composition on $P$ remains admissible in either case. The calculation of Theorem~\ref{r12.1} now
applies.
\end{proof}

\subsection{When every special vertex permits the square assignments}\label{sec12.3}
We finish the four-odd calculation also in the absence of a child with admissible relations.
Recall that the square assignments include the parity of the choice of arc. The two arcs have
opposite slopes and opposite parity labels since they differ on the unbalanced square.

\begin{theorem}\label{r12.4}
In Theorem~\ref{r12.1}, replace the two hypotheses on each
child by the availability of the square assignments of Section~\ref{sec12.2}. The conclusion still holds.
\end{theorem}

\begin{proof}
A linkage will mean disjoint paths $P,Q$ as in Lemma~\ref{r12.2}, using the ports at their
ends. We consider the passages at all special vertices of all linkages. There is at least one
such passage. Fixing one on $P$, we can always obtain on $Q$ an affine bijection with nonzero
constant term at some parity. Indeed minimize the distance to the fixed path $P$ by changing
$Q$ only and use the component negation in the proof of Theorem~\ref{r12.3}. On $P$ choose fixed arc
bijections at all other special vertices. These arguments are valid since we may use arbitrary
all-even lists off the paths.

Let $L(s,a)$ denote the graph of the map $x\mapsto  sx+a$ over $\mathbb{F}_{3}$, with $s=\pm1$. Permutations
of the two paths and interchanges of the two parity labels are allowed in all the calculations
below.

\textbf{Both kinds of passage occur.} Use two linkages, possibly the same one, with an adjacent
and an opposite passage, respectively. In each case $Q$ gives a line of nonzero constant term.
The adjacent passage gives at least
\[
(L(s,a)\cup L(s,b),\varnothing),\qquad a\ne b,
\]
using the long arc, and the opposite passage gives at least
\[
(L(t,c),L(-t,d)).
\]
Compose each with its own line on $Q$ by the sum construction in Theorem~\ref{r12.1}. Take the
union at each parity. The adjacent passage is an all-clean permutation
complement at one parity. Paired with the line on $Q$ it gives a high
entry by the permutation-complement argument in Lemma~\ref{lem:arms}. Each of the
two opposite-passage lines paired with its own $Q$ gives a low entry.
Indeed a single line is a matching, and its clean points meet the low
hypotheses in the proof of that lemma. These two lines also give both slopes
in the initial union. To see this, let the two path maps be
$u=\alpha x+a,\ v=\beta y+b$ with $b\ne0$. Choose the simultaneous
sign of the constants so that $b=-1$ after normalizing the prescribed
sum to one. If $uv\ne0$, then $u=v=-1$ and $y=0$. Thus the entire
line $\alpha x+\beta y=1-a-b$ is protected. The two choices on the
first path reverse its slope. Lemma~\ref{lem:grid} now gives all
the required bounds after further rungs.

\textbf{Every passage is opposite.} Fix a special vertex $v$ on $P$. Neither unused edge at $v$ can lead
to another vertex of $P$ along a path with interior off both paths. Such a detour would give an
adjacent passage at $v$. Thus the two edges lead to $Q$ directly or through components off the
paths, by $2$-connectivity. Minimize the length of a path from $v$ to $Q$ starting with an unused
edge and otherwise avoiding $P$, keeping $P$ fixed.

There must be an edge $e$ directly from $v$ to $Q$. Otherwise the component off the paths
used on the shortest route attaches to only one vertex of $Q$, since a second contact would
allow a shorter distance by rerouting $Q$. It has at most two attachments there. With just
one attachment at $v$ this gives boundary at most three, impossible even for a singleton by
simplicity. With two attachments at $v$ the component together with $v$ has boundary at most
four. This contradicts maximality of the child represented by $v$, since the union is proper and
contains a special vertex and at least one other vertex.

At the end of $e$ on $Q$, if special, use the arc with the contribution of $e$ at its internal vertex.
Thus changing the sign of the even value on $e$ changes the constant on $Q$. On $P$ the arc at
$v$ not using this contribution can be given a nonzero constant for the whole path. Indeed
negate the other unused edge if it leads directly to $Q$, or the component it enters with all
its attachments. That component has no other attachment on $P$. The constant of this arc
changes, by the square calculation. Fix this choice. The other arc at $v$ now varies with $e$. For
the two signs of $e$ the pairs of relations on $P,Q$ therefore include, respectively,
\[
(L(s,a+\epsilon r),L(-s,b)),\qquad(L(t,c+r),\varnothing),\qquad r=\pm1,\qquad b\ne0,\qquad\epsilon=\pm1.
\]
Here $a,c$ are arbitrary. Each coefficient of the varying value is nonzero, and the parameter $r$
includes its sign on $Q$. The parity conventions are the same for both choices since the edge
is even. Keep the parity with the fixed line $L(-s,b)$. The two
lines on $Q$ have distinct constants and form a permutation complement
at one parity. Exchange the two paths in the high-entry argument just
given, using $b\ne0$ on the fixed line. For a low entry choose a sign
of $r$ with $c+r\ne0$. With this same sign the two lines on $P$ supply
both slopes by the preceding argument. Apply Lemma~\ref{lem:arms} followed by Lemma~\ref{lem:grid}.

\textbf{Every passage is adjacent.} We find an adjacent passage at which the good relative sign
of its two even incidences can be prescribed without losing the nonzero constant term on the
other path.

Among all linkages with $v$ on $P$ minimize the distance from $P-v$ to $Q$ in $K-v$. It exists
by $2$-connectivity, since the two terminals of $P$ are distinct. Fix a shortest joining path $J$
from $p\in P-v$ to $q\in Q$. If $J$ has interior vertices let $A$ be their component off $P,Q$. It
has no attachment at $v$. Otherwise start at $v$, use this attachment and continue in $A$ to first
contact with the interior of $J$. Follow $J$ to $p$, replacing the segment $vp$ of $P$. This preserves
the passage through $v$ and shortens the distance from $P-v$ to $Q$. Likewise $A$ attaches to just
the vertex $q$ of $Q$, by the same detour argument at $Q$. When $J$ is one edge, that edge is itself
free of $v$.

An unused edge at $v$ directly to a path may be assigned either even value. Otherwise its
component off the paths can be negated. We claim that, retaining the minimum distance, the
two unused edges can be made independent in this way. The only difficulty is a component $C$
containing the other ends of both edges. It does not attach to $P-v$, since otherwise either
unused edge can begin a detour to the same vertex of $P-v$, and one of the two new passages
is opposite. The set $C\cup\{v\}$ has boundary at least five, so $C$ has at least three edges to $Q$
and at least two distinct contact vertices there.

All these contacts lie on one closed side of $q$ on $Q$. To see this denote the paths from the
first pair to the second by $P=a\cdots c$ and $Q=b\cdots d$, interchanging $c,d$ if necessary. If $p$ is
before $v$ along $P$, any contact before $q$ on $Q$ gives new paths from $a$ via $p,J,q$ to $d$ and from $b$
via the contact and $C$ to $v$ and then to $c$. The latter can enter $v$ by either unused edge, giving
an opposite passage in one choice. The paths are disjoint since $A\ne C$ when $A$ is present. If
$p$ follows $v$ the same argument excludes a contact after $q$ by reversing both paths.

Choose a shortest route from $v$ through $C$ to $Q$. Reroute $Q$
from that contact to a different one through $C$, using the last
interior vertex of the route. Both contacts are on the same closed
side of $q$, so $q$ and $J$ survive. If the two unused edges still
enter a common component, the initial part of the old route up to
its first new contact is shorter and lies in that component.
Repeating strictly decreases this distance while keeping the
distance from $P-v$ to $Q$ minimal. This proves the claim.

Choose the good relative sign at $v$. The passage on $P$ now gives an admissible pair, by
the two choices on the long arc and the single choice on the short one. If $Q$ passes through a
special vertex its long arc gives two distinct constants, so use a nonzero one. Otherwise $q$ is
ordinary and an edge $J$ or the component $A$ can be negated to change the constant term on
$Q$. This does not alter either of the two even values at $v$. The calculation in Theorem~\ref{r12.1}
applies again.

\end{proof}

%%%%%%%%%%%%%%%%%%%%%%%%%%%%%%%%%%%%%%%%%%%%%
\section{Arbitrary families of strong children and squares}\label{sec13}
We prove the mixed and all-even extension statements for any number of children of each
of two types. A strong child has admissible mixed relations and any two even prescriptions
extend to an all-even list. The other children permit the square assignments of Section~\ref{sec12.2},
including the four-odd assignments of an unbalanced square with at least one boundary residue
three. Call them squares. In both cases all the earlier protections inside the child are required.
We continue to work with $K$ from Section~\ref{sec12}, assuming at least one child. In particular $K$ is
simple and $2$-connected. Any edge-cut of size two, ignoring the ports, isolates one ordinary
terminal. Indeed the cut lifts to the original shore, and an isolated terminal of that shore
cannot represent a contracted unbalanced set. Thus the ordinary terminals are independent.
Every proper set with a special vertex and at least one other vertex has boundary at least
five, counting ports.
The input here is local to each contracted child. For a strong child we
use only mixed admissibility and extension at two even positions. In
particular we do not assume that every all-even list extends there.
Theorem~\ref{r13.8} proves this stronger conclusion for the parent $D$.

We use the square calculation of Section~\ref{sec12.2}.
An opposite passage offers both slopes and parities. An adjacent
passage always offers two parallel lines at one parity and, with
the good relative sign, a line of the other slope at the other parity.

As before, a block is a component after deleting the bridges,
with their ends retained as ports. An ordinary nonsingleton block
has at least four ports. Thus Lemma~\ref{r10.1} fits any two
nonzero even prescriptions on it with all other ports even.

\subsection{Two prescriptions off a path}\label{sec13.1}

\begin{lemma}\label{r13.1}
Partition the four positions of a square into two adjacent pairs. Use odd
residues throughout. Impose an arbitrary affine bijection between the ternary coordinates of
each pair. If at least one of the bijections has nonzero constant term, there is an extension
protecting the square itself.
\end{lemma}

\begin{proof}
Number the positions cyclically $0,1,2,3$, and switch all edges positive except $30$.
Denote the ternary contributions by $r_{i}$. The prescribed equations become
\[
r_{0}+\alpha r_{1}=A,\qquad r_{2}+\beta r_{3}=B,\qquad\alpha,\beta\in\{1,-1\}.
\]
Independent sign changes at positions preserve whether a constant is zero. Set $k=-\sum_i r_{i}$
over $\mathbb{F}_{3}$. The circuit residues in order starting at $30$ are
\[
k,\qquad k-r_{0},\qquad k-r_{0}-r_{1},\qquad k-r_{0}-r_{1}-r_{2}.
\]
We require two opposite entries to be nonzero. These may then be the even edges, the other
two being odd. We also require at least one $r_{i}=0$, giving protection.

If exactly one constant vanishes, use just one nonzero $r_{i}$. Otherwise negate throughout
to make $A=1$. If $B=\alpha$ take $(0,\alpha,B,0)$. If $B=-\beta$ take $(1,0,0,-1)$. In the remaining
cases $B=\beta=-\alpha$. For $B=-1$ take $(0,1,1,-1)$ and for $B=1$ take $(-1,1,0,1)$. Direct
substitution gives the requirements.
\end{proof}

\begin{lemma}\label{r13.2}
Delete any vertices of $K$, keeping severed incidences as ports. In any remaining
component prescribe at most two nonzero even port residues. There is an extension with all
ports even, with the only possible exception of two prescriptions joined by a chain of ordinary
singleton blocks after bridge deletion. Such a chain is allowed to have length zero when both
prescriptions are at the same ordinary singleton. Every child, including one traversed at all
four positions, is protected.
\end{lemma}

\begin{proof}
Lemma~\ref{lem:attach} applies with type (i) at strong vertices
and type (ii) at squares. This proves the assertion for at most
one prescription, including on branches cut off by a bridge.

\proofstage{Two prescriptions.} Take the tree path between their blocks after bridge deletion. Choose
any block on this path other than an ordinary singleton. Fit the branches carrying prescriptions first towards this block, leaving the others to the end. We now have at most two
prescribed values on the chosen block. A special singleton or an ordinary nonsingleton block
suffices by the hypotheses and the ordinary result. Thus consider a bridgeless block $B$ with
at least two vertices and at least one special vertex. If a prescription is at a square, remove it
and use the one-prescription assertion. We may exclude this case.

Suppose first $B$ is $2$-connected. Take a circuit through one prescribed position and a special
vertex $t$. Use odd residues on it. In the exterior at most one prescription remains. To close the
circuit a strong passage suffices, as does an opposite passage at a square or an adjacent passage
with a good relative sign. Two adjacent square passages also suffice, since the composition of
their degree-two relations with intervening bijections is full. We need only consider a single
square $t$ with adjacent passage. Its two unused incidences are freely adjustable relative to each
other unless both enter a common exterior component. Indeed at most one component has a
prescription, and a chord or an unprescribed port is free. A common component must also
contact the circuit away from $t$ by $2$-connectivity. Use either unused edge from $t$ to reach this
contact inside the component. Retain the arc containing the prescribed position, choosing the
new incidence at $t$ opposite to that on the retained arc. This solves the case.

Now suppose $B$ has a cut vertex. All its cut vertices are special, have degree four internally
and have two edges on each of their two sides by bridgelessness. Choose a maximal $2$-connected
subgraph containing a prescribed position and a cut vertex $t$ on it. Use a circuit on this side
through the position and $t$. If $t$ is strong or the passage is opposite, solve as above. Otherwise
$t$ is a square and the other two edges at $t$ also form an adjacent pair. Call their side the second
side. At most one prescription belongs to it.

Let $L$ be the maximal $2$-connected subgraph on the second side containing $t$. In $L$ there
is either a free port of $B$ or a cut vertex $v\ne t$ with no prescription on its branch outside $L$.
Indeed otherwise the boundary of $V(L)$ in $K$, counting all ports, consists of the two edges at $t$
to the first side, and at most two more edges. For any cut vertex other than $t$ in $L$ would have
to lead to the sole remaining prescription and contribute two edges, and a prescribed port on
$L$ itself would leave no such cut vertex. This is impossible since a proper set containing $t$ and
another vertex has boundary at least five by maximality.

Choose a circuit in $L$ through $t$ and the indicated free position or cut vertex. Give each
circuit odd residues and solve their exterior with even incidences at the circuits. There is at
most one prescription outside them. At every special passage other than $t$ choose a bijection
at an available parity. Thus the two circuits give two affine bijections between the respective
pairs of positions at $t$. On the second circuit we may make the constant nonzero. At an
ordinary free position change the free contribution. At a strong vertex or an adjacent square
passage use two distinct translations of the same slope in a degree-two relation. At an opposite
square passage use the arc whose internal vertex has the free incidence, and negate its value.
For a cut vertex negate the whole unprescribed branch, including both attachments. The arc
constant still changes by the observation in Section~\ref{sec12.2}. These variations preserve the other
transitions. For a degree-two relation the two translations exist because its complement is a
matching which extends to a permutation, leaving the other two translations of that slope
available. Now Lemma~\ref{r13.1} closes both circuits at $t$, including protection there. All other
special vertices have at least two even incidences. This proves the lemma.
\end{proof}

\subsection{Mixed prescriptions with arbitrarily many squares}\label{sec13.2}

\begin{theorem}\label{r13.3}
Under the hypotheses of Section~\ref{sec13}, all mixed prescriptions give admissible
pairs of relations at $D$, protecting every proper unbalanced set of boundary four.
\end{theorem}

\begin{proof}
Name the odd terminals $a,b$ and the even ones $c,d$. Use odd residues along an $a,b$-path $P$ and even incidences off it at its vertices. After solving away from $P$, the composition
of relations gives the following sufficient conditions, which may be realized on different paths.

\noindent\hangindent=2em\hangafter=1
\makebox[2em][l]{\normalfont(1)}A strong passage or an adjacent square passage gives minimum degree at least two at
one total parity.

\noindent\hangindent=2em\hangafter=1
\makebox[2em][l]{\normalfont(2)}A strong passage, an opposite square passage or a good adjacent square passage gives
minimum degree at least one at both total parities and both slopes in the union.

At all other passages it is enough to have a bijection at some fixed parity. Indeed a relation
of minimum degree two contains a bijection, and all ternary bijections are affine. Composing
with them on either side preserves the degree bounds and the availability of both slopes.
Exterior assignments and transmissions contribute a fixed parity in each construction. An
unused chord of the path is free. Each component off the path without a prescribed port can
be negated, including its attachments.

We first choose paths leaving aside the possible obstruction in Lemma~\ref{r13.2}. If a strong
vertex exists, take a path through it for both purposes. Otherwise all special vertices are
squares. For (1) use any path through a square. If its passage is opposite, an unused edge
there can start a detour to another point of the path, since deleting the square leaves a
connected graph. The new passage is adjacent. For (2) take an opposite passage on any path
if possible.

Suppose for the moment that all special passages on all $a,b$-paths are adjacent. Take a
path through $c$ and a special vertex. To see that this is possible, first take one through $c$. If it
is ordinary, join a special vertex to it by three edge-disjoint paths, possible since a two-edge-cut can only isolate an ordinary terminal. Their first contacts are distinct, and two are on the
same closed side of $c$. Follow the two routes back to their first meeting to obtain an ear. The
meeting vertex is special since the paths are edge-disjoint. The detour therefore retains $c$ and
visits a special vertex.

Let $v$ be a square on the chosen path. At most one prescription is outside the path, so
Lemma~\ref{r13.2} applies. If neither unused incidence at $v$ is a prescribed port, the two can be
given either relative sign unless both enter the same component off the path. This component
must also attach elsewhere along the path by $2$-connectivity. Either unused edge could then
begin a detour to the same other attachment, with one new passage opposite, a contradiction.

If $v$ carries a prescribed port, the other unused incidence is reversible unless it leads to a
component containing the other even terminal. In that case two internally disjoint paths from
this terminal to the chosen path with distinct ends can be taken, one ending at $v$. Indeed only
one edge joins $v$ to this component. Identifying the remaining path vertices to one vertex, no
single vertex separates the terminal from both this vertex and $v$, by $2$-connectivity. Apply
Lemma~\ref{ext:menger} in the component with these two vertices added. The resulting detour visits
both prescribed positions and leaves the new unused edge at $v$ reversible. This proves (2) in
the case under consideration.

It remains to handle the obstruction in Lemma~\ref{r13.2} for a path chosen above with a distinguished passage at $v$. For (1) this passage is strong or adjacent, and for (2) strong or opposite.
The obstruction requires ordinary singleton blocks
\[
c=w_{0},w_{1},\ldots,w_{\ell}=d
\]
joined by bridges off $P$, with $\ell\ge2$ by independence of the ordinary terminals. Each index has
a third incidence, apart from the chain and the possible port. It leads directly or through a
branch to one or more contacts on $P$ by bridgelessness. Distinct indices have disjoint branches
off $P$. A vertex of $P$ receives at most two such edges and only a special vertex can receive
two. A detour via distinct contacts of different indices, one an end index, visits $c$ or $d$. Its
exterior is therefore solvable.

\medskip\noindent\textbf{Bypassing the singleton chain.}
Use the branches at $0,1,\ell$. Any two of these indices include an
end index. Distinct contacts from two of them on one open side of $v$
therefore permit a detour retaining the passage at $v$. For (1), if a
contact $r$ is repeated, use either branch there with a contact of the
third branch. The two passages at $r$ share one incidence, so at least
one is adjacent if $r$ is a square. With three distinct contacts the only
case left has one at $v$ and one on either side. The two detours from
$v$ give the same choice.

For (2) exclude, among \emph{all} indices, distinct contacts on the same
open side from different indices, one an end index. Such a detour would
retain $v$. We use the following separation observation. After a detour,
the discarded edge at its starting point is reversible independently of
the other unused incidence if its open interval is cut off from that
incidence and any remaining prescription. Indeed an empty interval
leaves a chord. Otherwise negate the whole exterior component containing
the interval. To check separation, first delete the vertices of both
paths. The chain bridges separate the tails at the used indices. A tail
or a residual branch can reach the discarded interval only by one of
its own contacts there.

\emph{Distinct representatives.} If $0,1,\ell$ have distinct
representatives, one is at $v$ and one on either side. Let $i$ be the
index at $v$. For a strong $v$ either detour to an end index suffices.
Otherwise the old passage is opposite. Let $e$ denote the other unused
edge at $v$. On each side choose the nearest contact of the following
target index. For internal $i$ use the represented end on each side.
For an end $i$, reverse the chain if necessary to make $i=0$. Use $\ell$
on its represented side and the largest index $m>0$ occurring on the
other side as the second target.

For an end target the discarded open interval contains \emph{no} chain
contact. A different index gives the excluded pair and the same index
contradicts nearest choice. For $m<\ell$ the omitted tail has only
indices larger than $m$, hence no contact on that side. Thus either
detour separates the remaining prescription. If $e$ belongs to the chain
component, use an end target. If it is a chord, avoid its other end.
If it enters another component, use a side whose discarded interval
misses that component's contacts. If neither side works, detour through
that component on one side and through the chain on the other. Their
interiors are disjoint, the two old unused edges now form an opposite
passage, and the new path visits an end terminal of the chain.

\emph{No distinct representatives.} Lemma~\ref{ext:hall} gives two branches confined to a single contact $r$, or all three confined to two contacts. In the first case, if branch $1$ is one of the two, traverse the entire chain using the other branch at $r$. The unused branch at $w_1$ is then free. If both ends are confined to $r$, travel from $r$ through $w_0,\ldots,w_{\ell-1}$ to a contact of $\ell-1$. It differs from $r$ since both positions there are taken. The tail at $d$ touches the new path only at $r,w_{\ell-1}$, so the discarded edge at $r$ is free.

In the second case assume no two branches are confined to a common contact. The two contacts have four slots in all. Three nonempty contact sets of size one would force two equal singletons, while two sets of size two would require at least five slots. Thus precisely one branch uses both contacts and the other two are confined to different ones. If the shared branch is an end branch, traverse the entire chain between the two contacts. The unused branch at $w_1$ is free. Otherwise let $w_0$ attach only at $r$ and travel from $r$ through $w_1,\ldots,w_\ell$ to the other contact. The omitted tail at $c$ attaches only to $r,w_1$, so the discarded edge at $r$ is free. In each case the passage is strong or opposite, or its unused signs can be made good. All protections follow from Lemma~\ref{r13.2} and the two even incidences at each special passage.

\end{proof}

\subsection{The span of the boundary values}\label{sec13.3}
For a positive graph $Q$ cubic counting its ports, let $\mathcal{V}(Q)$ consist of the ternary port vectors of
all nowhere-zero modular $6$-flows having even values at the ports. Each nonzero ternary port
residue specifies a unique nonzero even residue modulo six. We count an outgoing incidence
on a vertex set for each edge to its complement and each of its ports.

\begin{lemma}\label{r13.4}
Let $Q$ be a connected bridgeless positive graph of order at least two, cubic
counting its ports. Assume that every vertex set containing a circuit has at least four outgoing
incidences. Then $\mathcal{V}(Q)$ spans the hyperplane of vectors of sum zero over $\mathbb{F}_{3}$.
\end{lemma}

\begin{proof}
We argue by induction on the order. The graph is $2$-connected and its port positions
are distinct. There are at least four positions. Give position $i$ a coefficient $a_{i}$ such that
$\sum_{i}a_{i}d_{i}=0$ for all $d\in\mathcal{V}(Q)$. We prove that all the coefficients agree.

Choose a circuit $C$ containing a maximum number $m$ of positions, at least two. In any
component $D$ outside $C$ count its attachments to $C$ as additional ports. In the ear argument
the positions of $D$ refer to the original ports of $Q$ in $D$, excluding these attachments. We may
choose any even port solution on each such component. Indeed take arbitrary nonzero even
values on chords of $C$, use binary value one on $C$ and choose the $m$ port residues there to
cancel the total on all the other original ports. Any ternary sum is possible with at least two
nonzero summands. Then solve the ternary equations on $C$. Each component outside $C$ has
an even port solution by capping as in Section~\ref{sec2}. Both sides of each internal bridge have an
attachment to $C$.

We recall two details of the ear argument. Call the components left on deleting the
bridges of $D$ its blocks. If no ear on $C$ through a specified position of $D$ and another position
there exists, then either that position is the only one in $D$ or all its positions lie in a single
nonsingleton block $U$. Indeed any two positions in different blocks can be joined on an ear. In
the tree of blocks extend the path between the two blocks to an attachment in each direction,
and use $2$-connectivity inside a nonsingleton block to pass through its indicated position.
Different exits of a block may be continued to $C$ by disjoint branches and their ends there
are distinct. If $U$ contains all the positions in $D$, its number $r$ of exits satisfies $2\le r\le$
$m$. The upper bound follows because any two exits can be joined through a position of $U$.
Two attachments in the same open arc between successive positions of $C$ would contradict
maximality of $m$.

Count the exits of $U$ as ports. The hypothesis on outgoing incidences is inherited by $U$.
Every even port solution on $U$ extends through the branches to $C$ by capping and negation,
since each branch needs to fit just one value. In particular, by induction, the sum on the
original positions of $D$ need not vanish, since the coefficients one on these positions and zero
on the exits of $U$ are not constant.

First all coefficients on $C$ agree. For $m\ge4$, take any two of its positions with opposite
port values and interchange these values. The other $m-2$ can cancel any required sum, so the
two coefficients agree. For $m\le3$ no ear through two outside positions is possible, since the
complementary arc retaining at least half of the positions on $C$ would give a larger number.
Thus each $D$ with positions admits a nonzero total on them, by the preceding argument or
because it has just one. For $m=3$ choose a nonzero total outside $C$, possible by negating
one component if needed. Any two positions of $C$ can now be given opposite values and
interchanged. For $m=2$ we need total zero outside $C$. With at least two components having
positions one may take a nonzero total on each and choose signs to give total zero. With only
one such component, its block $U$ contains at least two positions and has precisely two exits.
By Lemma~\ref{r10.1} prescribe opposite values on these exits. This gives the required zero total.
Again the two values on $C$ may be interchanged.

Subtract the common coefficient on $C$ from all coefficients. The resulting relation holds
separately in each $D$ on the original positions there, since a single component may be negated
and the positions on $C$ adjusted. Suppose a position $z$ of $D$ has nonzero coefficient. No ear
through $z$ and a second position in $D$ exists. For $m\le3$ this was shown above. For $m\ge4$,
closing such an ear by an arc containing at least half of the positions on $C$ would give a circuit
with at least four positions, including $z$ and a position of coefficient zero. The interchange
argument for four or more positions applies to any such circuit, a contradiction. Thus all
positions of $D$ lie in a single nonsingleton block $U$, since a lone position cannot have a nonzero
coefficient. The relation on $D$ now gives a relation on $U$ with coefficient zero at every exit.
By induction all its coefficients are zero, a contradiction. This proves the lemma.
\end{proof}

\subsection{Three even prescriptions in an ordinary block}\label{sec13.4}

\begin{lemma}\label{r13.5}
Let $U$ be simple, connected and bridgeless, cubic counting at least five ports,
with at least four outgoing incidences on every nonsingleton set. Any three prescribed nonzero
even port residues extend to a nowhere-zero modular flow with all ports even.
\end{lemma}

\begin{proof}
Call the prescribed positions marked and the other positions free. We use the two-prescription argument of Lemma~\ref{r13.2} on ordinary components. Recall also that in a component off a circuit, two positions in different blocks after bridge deletion belong to an ear on
the circuit. Indeed extend the path between the blocks at each end to an attachment to the
circuit, using bridgelessness of $U$. Inside a nonsingleton block use $2$-connectivity to visit the
designated position.

If $U$ is unbalanced, take an unbalanced circuit through one mark by the ear argument.
Off it the two-prescription argument suffices unless two remaining marks occur on a chain
of singleton blocks. In that case use an ear through both, completing it to an unbalanced
circuit. At most one mark now remains off the circuit. As usual use binary value one on the
unbalanced circuit and solve there last.

Suppose $U$ is balanced and switch it positive. We shall use the preceding span lemma both
on $U$ and on the blocks left after deleting a circuit.

We argue by induction on the order. A circuit with at least two marks and two free
positions suffices. Solve off the circuit with at most one mark, give chords nonzero even values
and use binary value one on the circuit. Two free positions there can cancel any ternary sum.
We may thus assume there is no such circuit.

Call a circuit mixed if it has positions of both kinds. Suppose some mixed circuit $C$ has at
least four positions. If it has just one mark, solve off it by the two-prescription argument unless
an ear is available through the other two marks. In the latter case complete the ear by the arc
retaining at least two of the three or more free positions, contrary to our assumption. Thus
the circuit can be solved as above. The case left is three marks and one free position on $C$.
No ear through two outside positions exists, since one arc retains two marks. Thus all original
positions of each component off $C$, when there are two or more, lie in a single nonsingleton
block. On that block their sum can be made nonzero by the span lemma, assigning coefficient
one to them and zero to the exits. The exits can be continued through the branches by
capping and negation. A single position already gives a nonzero sum. There is at least one
free position outside $C$, so we can vary the outside sum by negating one component. The
required contribution at the free position of $C$ can therefore be made nonzero. Here the sum
supplied to $C$ by each outside component equals the sum on its original ports by conservation.

Suppose instead a largest mixed circuit $C$ has three positions. If $C$ has one mark, fit the
other two off $C$. An obstruction would give an ear through both. Its completion by an arc
retaining at least two positions on $C$ would be mixed with at least four. Thus the two free
positions on $C$ suffice.

When $C$ has two marks, every pair of outside positions includes a free position and either
arc retaining two positions contains a mark. Thus there is no ear through two outside positions.
At least one free position lies outside $C$. In a component containing a free position but no
mark we can vary the sum as before. If all the outside free positions are in the component of
the remaining mark, its positions lie in a common nonsingleton block. With the mark fixed,
the sum of the free values is not constant. Otherwise by negation it would be a fixed multiple
of the marked value on all solutions of this block. This contradicts the span lemma, since
there are also exits with coefficient zero. Again the free position on $C$ suffices.

Finally suppose no mixed circuit has three positions. Take a circuit through two free
positions. It has no mark. An ear through any two marks would give a mixed circuit with at
least three positions, retaining a free position. In each component outside, all marks are thus
in a single block. A block containing three marks has at least two exits towards the circuit,
so induction applies there. For one or two marks use capping or the two-prescription lemma.
Extend through branches by negation and solve on the circuit.
\end{proof}

\subsection{Three even prescriptions in the presence of special vertices}\label{sec13.5}

\begin{lemma}\label{r13.6}
Let $B$ be a connected bridgeless induced subgraph of $K$ on at least two vertices,
with all missing incidences retained as ports. Suppose it has at least five ports. Any three
prescribed nonzero even port values can be fitted with all ports even and all children protected.
\end{lemma}

\begin{proof}
Argue by induction on the order. For an ordinary $B$ use Lemma~\ref{r13.5}. Call the
prescribed incidences marks. In the absence of squares take a circuit through a mark and a
strong vertex. Such a circuit exists within a maximal $2$-connected subgraph containing the
mark, since every cut vertex of $B$ is strong. By Lemma~\ref{r13.2} an obstruction off this circuit
requires an ordinary singleton chain joining the other two marks. Extend the chain in both
directions to contacts with the circuit. If the contacts are distinct, close by an arc retaining a
strong vertex. If they coincide, that vertex is itself strong. The new circuit contains two marks
and closes using both slopes at a strong vertex. This proves this case. Henceforth choose a
square $v$.

First try to use four even values at $v$, solving independently in the components of $B-v$.
Each component has at least two attachments to $v$ by bridgelessness. In particular if there
are two components then $v$ has no port and each component has exactly two attachments. By
Lemma~\ref{r13.2} a difficulty with two marks in a component requires an ordinary singleton chain
between them. In that event extend the chain in both directions to contacts with $v$, obtaining
a circuit through $v$ and both marks. The two continuations are disjoint by the bridge property
and exist by bridgelessness of $B$. If there is just one component, the third mark is at $v$ and its
remaining unused incidence is free or reversible, since all three marks are on the circuit. Thus
we can close using an opposite passage or the good relative sign. If there are two components,
the circuit closes immediately for an opposite passage. For an adjacent passage use the second
circuit through $v$ on the other side as in Lemma~\ref{r13.2}. That construction uses only that this
side has at most one mark. The two affine transitions, one with nonzero constant, close by
Lemma~\ref{r13.1}.

We may assume all three marks are in one component $H$ of $B-v$. Take the tree of blocks
of $H$ after bridge deletion. Let $M$ be the median of the three marked blocks with repetitions
allowed. Each branch at $M$ has at most one mark. Call the edges from $M$ to its branches and
the edges directly to $v$ its exits. There are at least two exits. Each branch leads to $v$, since
otherwise its edge to $M$ is a bridge of $B$. Thus a chosen exit can be continued to $v$ within the
corresponding branch. Routes from distinct exits are disjoint outside $M$ and $v$.

A branch can be solved with either prescribed even value at its exit unless it has a mark
connected to its exit by ordinary singleton blocks, by Lemma~\ref{r13.2}. Call such an exceptional
exit marked, whether or not its value is forced. Its route to $v$ can be chosen through the
mark, by continuing away from $M$ past the mark to an attachment to $v$. For each marked
exit first solve its branch towards $M$. Let $b$ be the number of marked exits and $r$ the number
of marks on $M$. Thus $r+b\le3$ values have been fixed before
solving $M$. All other exits are free at this stage. The branches lie
in distinct components of $H-V(M)$ because their first edges are
bridges, so the remaining branches can be fitted independently afterwards.

If $M$ is nonsingleton with at least five ports, apply induction and fit the four even positions
at $v$ last. If it has only four ports it is ordinary by maximality of the special children. In this
case two prescriptions can be fitted by Lemma~\ref{r13.2}, so the remaining case has $r+b=3$. For
a special singleton $M$ the only case left is a strong vertex with $r+b=3$. For an ordinary
singleton it is $r+b\ge2$. In every remaining case $b\ge1$, since there are at least two exits and
$r$ counts only marks directly on $M$.

Use routes from two exits to $v$, choosing them through their marks whenever the exits
are marked. If $r=0$ take two marked exits. If $r>0$ take one marked exit and any other
exit, preferring one marked. Join the two exits inside $M$, visiting a mark there when $r>0$.
This is possible for an ordinary nonsingleton $M$ by $2$-connectivity, since its ports have distinct
ends. At a singleton the joining path is trivial. We have a circuit through $v$ and at least two
marks. Solve its exterior by Lemma~\ref{r13.2}. At a strong singleton $M$ the two slopes already
suffice. When there is a second component of $B-v$, use the preceding two-circuit argument
if necessary. We can therefore suppose $B-v$ connected and $M$ ordinary.

If the passage at $v$ is adjacent, the two unused incidences can be given either relative sign
unless both enter a common exterior component, since $v$ has no mark and at most one mark
is off the circuit. In this exceptional case both unused edges go into the same used branch,
or both belong to routes from unused exits of $M$. Indeed a used branch meets $M$ by a single
edge with its end on the circuit, separating its remainder from every other branch.

In the first case change the route in that branch to the one starting at $v$ opposite the other
retained edge at $v$, keeping its exit at $M$ unchanged. At most one previously visited mark can
be lost. If lost, it lies in the changed branch and is separated from every other mark off the
circuit since its exit at $M$ is still on the circuit. Thus the new exterior can be solved.

In the second case, if $r>0$, retain a route through a marked exit. Use its opposite edge at
$v$ towards an unused exit and again visit a mark on $M$. If $r=0$ and $b=3$, choose one route
through each of the three marks. Among their edges at $v$ two are opposite, and these suffice.
The only remaining possibility is an ordinary singleton $M$ with $r=0$ and $b=2$. Retain one
of the two routes through a mark and take the opposite edge towards the third exit. The two
remaining marks are in different branches at $M$, separated off the circuit. In every case the
opposite passage closes the circuit and gives the required protection.
\end{proof}

\subsection{A path through a block}\label{sec13.6}
We choose a path so as to include as many prescriptions as
possible in the path equations. For three marks the only obstacle
outside it is a chain of singleton blocks. With four marks one
specific three-vertex chain survives this argument. We keep track
of its order because we can then change the chosen pair of ends.

\begin{lemma}\label{r13.7}
Let $B$ be a $2$-connected induced subgraph of $K$, with all missing incidences kept
as ports. Choose two ports at distinct vertices for odd values. Mark up to three other ports
with nonzero even prescriptions. There is a path between the two odd positions such that its
exterior can be solved with all remaining ports even and all attachments to the path even. The
path then gives an affine bijection on the odd coordinates.
The exterior assertion also holds for an $s,t$-path with interior in
a specified component $X$ of $K-\{s,t\}$, where $s,t$ are separating
special vertices and at most three original ports in $X$ are marked.
Here we solve only the part of $X$ off the path, leaving the equations
at $s,t$ until both passages have been chosen.

We also give a version for four marks. Let $s$ be a special vertex with no original port,
let $B=K-s$ be $2$-connected and suppose that no special vertex has an original port or is
adjacent to an original terminal. Let $A$ denote the positions in $B$ of the original ports and $T$ those of
the four edges to $s$. Mark all four $A$-positions. Choose two of the $T$-positions, opposite at
$s$ if it is a square. Then the four marks can be fitted in $K$ with all children protected, with
the following only possible exception. The maximum number of marks on a path between these
two $T$-positions is two, and off every maximum path the other two marks are joined by a path
of three ordinary vertices of types $A,T,A$.
\end{lemma}

\begin{proof}
Choose a path $P$ through as many marks as possible. At least one is visited if there
are any, by $2$-connectivity. If at most one remains off $P$, use Lemma~\ref{r13.2}. Each special
passage on $P$ gives an affine bijection for any values of its remaining two even incidences. In
the four-mark setting close such a path by the two chosen edges at $s$, using both slopes there.
In this setting we may also use any other circuit through $s$ and another special vertex if we can
solve its exterior. Two special vertices always allow closure by the argument of Lemma~\ref{r13.2}.

In a component off $P$ take the tree of blocks after bridge deletion, with the edges to $P$ as
additional exits. Each block has at least two exits, counting incident bridges, by bridgelessness
of $B$. Each branch at a block leads to $P$. Further the component has contacts with at least
two vertices of $P$, by $2$-connectivity. At most two edges from outside $P$ end at one vertex of
$P$, and two are possible only at a special vertex.

Suppose $P$ visits just one mark. For a component with exactly two
marks, Lemma~\ref{r13.2} leaves only a chain of ordinary singleton
blocks between them. Its ends are distinct since an ordinary vertex
has at most one port in $B$. Extend both end branches to $P$. Distinct
contacts allow a detour gaining two marks at the cost of at most one.
Otherwise the two branches exhaust the two slots at a common special
vertex $v$. For at most three marks take the last internal index, in
chain order, with a contact different from $v$. It exists since the
component has two distinct contacts. Detour from $v$ through the
first end to that index and out to its other contact. The unused tail
has contacts only at $v$, and both $v$ and the last chosen index are
on the new path. Thus the mark on the tail is separated from any
discarded old mark. Lemma~\ref{r13.2} now applies componentwise.

For the assertion restricted to $X$, both $s,t$ have neighbours in
$X$ by $2$-connectivity of $K$. A fan from any mark in $X$ to
$\{s,t\}$ stays in $X$ up to its ends. Every component of $X-V(P)$
has two distinct contacts on $P$, since a sole contact would separate
$K$. Each branch of its bridge tree reaches $P$ for the same reason,
or by bridgelessness of $K$. Thus the preceding argument applies with
the two ends fixed. The endpoint equations play no part in the detour.

For four marks we use the following observation, also useful later. Suppose one end $z$ of
a singleton chain has only one contact $v$ and a different index of the chain also has a contact
there. Then $v$ is special, and there is a route from $s$ to $z$ through its end branch. Indeed $v$ has
just one edge to this branch including $z$, as it receives another edge from the different index.
In the absence of a $T$-position in the branch the set consisting of $z$ and its branch would have
only two edges out in $K$, ignoring original ports. In our use the set does not contain any other
mark, and the other three original terminals are outside. Thus the two-edge-cut condition
would force the set to be the singleton $z$, making it adjacent to a special vertex, contrary to
hypothesis. In the present case use the route from $s$ to $z$, the whole chain, the route from its
other end to $v$ and the portion of $P$ from $v$ through the old mark to an end, returning to $s$.
This visits three marks and passes through two special vertices.

Suppose instead three marks belong to one component off $P$. This requires the four-mark
setting $B=K-s$. Take the median block $M$ of the three marked blocks, so that each branch
at $M$ has at most one mark. If $M$ is nonsingleton with at least five ports, solve the branches
containing a mark towards $M$, leaving the other branches until after applying Lemma~\ref{r13.6} to
$M$. Thus we can assume $M$ is a singleton or an ordinary nonsingleton with four ports. In
either case $M$ itself bears at most one mark. Indeed all marks are distinct original terminals,
and a nonsingleton block with four ports bearing at least two of them would have at most two
edges out in $K$, ignoring the original ports. This is impossible since the complement contains
$s$ and $P$.

Each branch containing a mark has a route from its exit at $M$ through the mark to a
contact on $P$. Indeed after identifying $M$ to one vertex and $P$ to another, no single vertex
other than the mark separates it from both in the branch with these two vertices attached.
Deleting an internal separator would contradict $2$-connectivity of $B$, and deleting either of the
two added vertices still leaves a path to the other. The two-fan from the mark therefore gives
the route. Different branches have disjoint interiors.

If $M$ bears no mark, choose such routes from all three marked branches. Two have distinct
contacts. Join their exits inside $M$ to obtain a detour visiting two marks. If $M$ bears one
mark, choose the two routes through the other marks. If their contacts coincide, choose a
route to any other contact of the component and keep a marked route from a different exit.
In either case join inside $M$ through its mark, possible by $2$-connectivity in the nonsingleton
case. Again the detour visits at least two marks, contradicting maximality.

Finally suppose $P$ visits two marks and two others remain outside. This requires the four-mark setting. Let $a,b$ denote the two marks along $P$. By Lemma~\ref{r13.2} only a chain of ordinary
singleton blocks $z=w_{0},\ldots,w_{\ell}=t$ between the other two marks can cause difficulty. Here
$\ell\ge2$. If the end branches have no pair of distinct contacts, use the same construction through
$s,v$ and the whole chain, retaining at least one of $a,b$. Otherwise take distinct contacts $l,h$
of $z,t$. They must be strictly before $a$ and after $b$, respectively, up to reversing the chain.
Indeed the detour through the whole chain would otherwise retain an old mark, contradicting
maximality. In particular no contact of $t$ can be strictly between $l$ and $b$, since it could be
used with $l$.

Every internal chain vertex without a port has a contact, since its third edge is either
directly to $P$ or leads to a branch with such an attachment. Suppose such a contact $q$ is
strictly before $a$. If $z$ has a different contact before $a$, use it and $q$ to retain both marks.
Otherwise $l=q$ and the two attachments at $q$ are used up. Any other contact of $z$ must equal
$h$, by considering its detour with $h$. In that case every contact of $t$ must be $h$, since any other
one must be $l$, where no edge remains. We can again use the route from $s$ through the branch
of $t$, the whole chain to $z$, the contact at $h$ and the portion of $P$ through both marks back to
$s$.

Thus we can suppose all contacts of $z$ equal $q$. Use the observation above at $v=q$. Go
from $s$ through the end branch to $z$, along the chain to the indicated internal vertex, then
to $q$ and along $P$ through $a,b$ to an end, returning to $s$. This again gives three marks and
two special vertices. The same argument applies after $b$. Neither $a$ nor $b$ can itself receive a
contact. Thus every internal contact must be strictly between $a,b$. If any exist, choose the
last internal index with one and use the detour through $z$ from $l$ to that contact. It retains
$b$. The omitted tail towards $t$ has no attachment to the discarded open segment since the
subsequent internal vertices have no contacts and no contact of $t$ is strictly between $l$ and $b$.
The two omitted marks are separated off the new path, as required.

Consequently the only possible exception has all internal chain vertices carrying $T$-ports.
Two ordinary $T$-positions are not adjacent, since together with $s$ they would form a proper
set of boundary four containing a special vertex. The original ordinary terminals too are
independent. Hence the chain is the stated triple. Every argument applied to an arbitrary
maximum path, proving the assertion.
\end{proof}

\subsection{The all-even lists in general}\label{sec13.7}

\begin{theorem}\label{r13.8}
Under the assumptions of Section~\ref{sec13}, every prescription of nonzero even
values at the four ports of $D$ extends, protecting every proper unbalanced set of boundary four.
Consequently it is the resulting shore $D$ that satisfies conditions
(1) and (2) of Section~\ref{sec12} for use in a subsequent contraction.
\end{theorem}

\begin{proof}
We use Theorem~\ref{r13.3} for (2). For the all-even conclusion call the original prescribed
positions marks. A circuit with two special vertices closes after its exterior is solved, as in
Lemma~\ref{r13.2}.

First suppose two special vertices $s,t$ separate $K$. Every component $X$ of $K-\{s,t\}$ contains
a mark. Indeed otherwise, with $d_{s},d_{t}$ denoting its numbers of edges to $s,t$, respectively, the
sets $X\cup\{s\}$ and $X\cup\{t\}$ would have boundaries $4-d_{s}+d_{t}$ and $4-d_{t}+d_{s}$, one at most
four. Both must have boundary at least five, a contradiction.
Choose two components with the most marks. Each has at most three
marks, since every other component has at least one. Each unchosen
component has at most one, since there are only four marks in all.
Use the restricted exterior assertion of Lemma~\ref{r13.7} in the two
chosen components and Lemma~\ref{r13.2} in all the others. Give any
unused edge $st$ an even value. The two paths now form a circuit with
both special vertices, and we close it as above, keeping any marks at
$s,t$ on their unused incidences.

Henceforth no two special vertices separate $K$. Take a special vertex $s$ and let $R=K-s$.
Call the original ports of $R$ positions of type $A$ and the attachments to $s$ positions of type $T$.
There are $p$ of each, with $p=3$ or $4$. In the tree of blocks of $R$ after bridge deletion, each block
has equal numbers $k$ of each type, and its tree degree $d$ satisfies $k+d\le p$. Recall the reason.
For a nonempty proper set $X$ of $R$, maximality at $s$ applied to $X\cup\{s\}$ and $(V(R)\backslash X)\cup\{s\}$
gives
\[
|\delta_{R}(X)|\ge1+|a_{X}-t_{X}|,
\]
where $a_{X},t_{X}$ count the positions in $X$. Thus the two counts are equal on either side of a
bridge, and positive there by bridgelessness of $K$.

A nonsingleton block has $2k+d\ge4$ and is $2$-connected. Indeed a cut vertex in a bridgeless
block of maximum degree four must be special, and would separate $R$, contrary to the present
assumption. No singleton block is special either, since a special singleton has $2k+d=4$ and
$k\le1$, and so also separates $R$. An ordinary singleton has either $k=d=1$ or $k=0,d=3$.

Choose two $T$-positions opposite at $s$, using any cyclic order there when $s$ is strong. Prefer
a pair in different blocks. Follow the path of blocks joining them. Each branch off this path has
at most two $A$-positions, since its $T$-positions are among the at most two unused ones. Solve
such a branch with a free even value at its attaching edge. By Lemma~\ref{r13.2} an obstruction
requires a chain of ordinary singletons joining two $A$-positions. Both are leaves carrying one
position of each kind. Since these exhaust the positions in the branch, every other block of
the branch has degree at least three, counting the attaching edge. Thus there is exactly one
such block, an ordinary singleton of degree three. We call this branch a fork.

If an obstructing fork occurs, then $p=4$ and both unused $T$-positions are in this fork. Use
this opposite pair instead. The only remaining branch has two $A$-positions, so we are done
with the branches unless it too is a fork. For two forks joined at their centres use one leaf from
each. The even values at the two omitted leaves are fixed by their respective prescriptions,
and the same is true of every leaf when omitted. At a strong $s$ every passage closes. At a
square $s$ we can choose the omitted pair with the good relative sign. Indeed both sibling
pairs are opposite, so the possible omitted pairs are exactly the four adjacent pairs. In square
coordinates a bad ratio on an adjacent pair equals the sign of their intervening edge. The
product of four such signs is negative whereas the product of the four successive ratios is
positive. The good choice again closes the circuit.

After fitting the branches, a visited block has two odd ends and at most $k+d$ even prescriptions, namely its own $A$-positions and the values received from the branches. A singleton
gives an affine bijection. In a nonsingleton block the two odd ends are distinct. A bridge end
there is ordinary, since a special end would separate $R$, and cannot bear another port of the
block. Two $T$-positions are distinct by simplicity. If the path of blocks is nontrivial, each
visited block has at most $k+d-1\le3$ prescriptions. For a single visited block with $p=3$
we have $k+d\le3$. When $p=4$ and neither opposite pair is split between blocks, either all
positions are in a single block or the two pairs belong to two adjacent blocks with $k=2$ each.
Indeed all leaves carry positions and an internal block with $k=0,d=2$ is impossible. In the
latter case again $k+d=3$. Thus except when $R$ is a single block with $p=4$, the first part of
Lemma~\ref{r13.7} gives affine bijections through all the required blocks. Their composition closes
at $s$ because both slopes are available there.

We can run this argument with any special vertex as $s$. Consequently we may assume
all special vertices have no original port and deleting any of them leaves a single $2$-connected
block. In particular no special vertex is adjacent to an original terminal, since that terminal
would become a leaf upon deletion of the special vertex.

Apply the four-mark part of Lemma~\ref{r13.7} to both opposite pairs at $s$. Suppose both give
exceptions. Let $P$ denote a maximum path for the first pair and $a,b$ for its two marks in order.
Its omitted triple is $z,r,t$ of types $A,T,A$. Let $r^{\prime}$ be the other end of the second opposite
pair. Extend $z,r,t$ in both directions to $P$. The two routes in the exterior are disjoint by
the singleton chain property. Choose them with distinct contacts $l,h$. Otherwise both end
branches would have only the same contact, and $r$ has no other edge in $R$. The component
would then attach only at one vertex, contrary to $2$-connectivity. As in the lemma, we can
label the ends so that $l$ precedes $a$ and $h$ follows $b$.

Deleting $z,r,t$ leaves $R$ connected, since the three vertices have degree two in $R$ and $R$ is
$2$-connected. In fact any component left after deleting this path must attach to both ends of the path, since otherwise one end is a cut vertex. Each end has only one edge to spare. Join $r^{\prime}$ to the union of $P[l,h]$ and the two remaining parts of the routes from
$z,t$, stopping at first contact. This can be a trivial path. A contact on the route to $l$ or
on $P[l,a]$ gives a path from $r$ via $t,h,b,a$ to $r^{\prime}$ with at least three marks. The symmetric
argument excludes the route to $h$ and $P[b,h]$. Thus the contact lies strictly between $a,b$ on $P$.
In taking first contact, the target includes both remaining route segments as well as $P[l,h]$.
The new approach from $r^{\prime}$ has interior disjoint from all three. Thus the two paths obtained by
approaching its endpoint via $t,h,b$ and via $z,l,a$, respectively, are simple and have the same
prescribed ends. The assumed exception applies to each of them, since each visits two marks
and no path between those ends visits three.

Take the path from $r$ through $t,h,b$ to this contact and then to $r^{\prime}$. It visits two marks,
so it is maximum for the second pair. The omitted marks $z,a$ must therefore be joined by an
$A,T,A$ triple. The middle position is the only neighbour of $z$ other than $r$ in $R$. It is also
a neighbour of $a$, both of whose neighbours lie on $P$ since $a$ is ordinary of degree two in $R$.
Hence it is $l$, directly adjacent to $z,a$. Using the other route through $z,l,a$ in place of $t,h,b$
shows likewise that $h$ is a $T$-position adjacent to $t,b$. The seven ordinary vertices
\[
a,l,z,r,t,h,b
\]
form a chain with exactly two edges out in $R$. Its nonempty complement has just the one
additional port at $r^{\prime}$, so is the singleton $r^{\prime}$ by the boundary bound. Thus $R$ is an alternating
circuit of order eight.

Choose two consecutive $T$-positions among the four around this circuit and use their longer
arc. Its interior contains both unused $T$-positions, whose even values towards $s$ can be chosen
freely. The remaining short arc has a single internal vertex with its even prescription. Thus
if $s$ is a square and its passage is adjacent we can arrange the good relative sign. Otherwise
either slope is already available. This closes the circuit. All constructions use Lemma~\ref{r13.2} or
its extensions in the exterior, and at least two even incidences at the special vertices of the
final circuit. These facts give all the required protections.
\end{proof}

\subsection{Intervals and changes of partition}\label{sec13.8}
A sequence is obtained by linking consecutive pieces at their two
facing pairs of ports. Its leftmost and rightmost pairs give its
original partition. A crossing partition has one position of each
original pair on each side.

\begin{lemma}\label{r13.9}
Suppose every piece is a rung or a four-port shore in which no
internal two-edge-cut separates its facing pairs. A set of boundary four containing a circuit and meeting more than one piece is an interval
of whole pieces. If the resulting sequence is a four-port shore
and no two-edge-cut separates a new partition, the same conclusion
holds on appending further rungs in that partition, with the old
sequence treated as one piece.
\end{lemma}
\begin{proof}
Consider a join crossed by such a set. If $j$ joining edges are
internal to the set, the two parts have boundary sum $4+2j$.
Each side has at least three exits, with equality only at a
singleton. Indeed the bound holds for a single piece. At a join the
boundary of a crossing set is the sum of the two boundaries minus
twice the number of internal joining edges. With at most one such
edge this is at least four. With both, each part has at least two
vertices because the attachment vertices are distinct, so the sum
before subtraction is at least eight. This proves the bound for
every subchain by induction.

Thus $j=2$, since $j=1$ would give only two singletons joined by
a single edge, with no circuit. The set is connected, as two components would
require at least six exits.

For $k$ pieces met the boundary sizes of their individual parts
sum to $4+4(k-1)=4k$. Each part contains both vertices of a joining
pair, so all sizes are four. An interior part contains all four
ports and hence all vertices by connectedness. In an end piece
a proper part containing $s$ ports at the far end has $2-s$ edges
to its complement. A rung is already whole. Bridgelessness
therefore forces $s=0$ and gives a forbidden two-edge-cut.
For the new partition apply the same proof to the old sequence and the appended rungs.
\end{proof}

\section{Arbitrary sequences and changes of the port pairs}\label{sec14}
We prove the concatenation step by induction on the order of the shore. This is the step in which a piece that has already
been obtained by joining two pairs may be used in another order. Merely retaining the two
mixed relations would lose information when a later joining pair is forced to be odd.

\subsection{The statements to be retained}\label{sec14.1}
A four-port shore is simple and bridgeless, with four distinct terminals, cubic counting its
ports, and has boundary at least four on every nonsingleton set. All assignments in this
section must protect every unbalanced subset of boundary four, including the entire shore if
unbalanced. We use the following conditions on an unbalanced piece.
\begin{description}[leftmargin=3em,style=multiline]
\item[$(\mathrm{E}_4)$] Every prescription of the four nonzero even values is possible.
\item[(M)] For two odd positions and fixed nonzero even values at the other two, the two parity
relations are admissible, as in Section~\ref{sec12}.
\item[(I)] The two mixed relations have a common point for every such
prescription.
\item[$(J^+)$] Fix a partition into pairs. Prescribe a nonzero even
signed sum on one odd pair, exposing the other odd pair. The relations
are admissible before and after any number of appended rungs at the
exposed end, using odd values on every join. At each length the parity
giving the degree-two bound contains a clean $x0$ and a clean $0y$,
with $x,y\ne0$. A witness is clean if the prescribed pair contains
a three and no intermediate pair consists of two units.
\item[$(J^*)$] For the same prescription before appending rungs,
a common exposed pair is realized in both parities with a three
at the prescribed end. Its position may differ between the witnesses.
\end{description}
Both signed-sum assertions are required in either direction. They
arise when a terminal rung has equal even inputs. Its transmitted
pair cannot be even, since the only even pair of that sum would
force a zero rung edge. Conversely any odd pair of the required
sum fits, with a fixed contribution to parity. Signs on the two
joining edges account for both choices of signed sum.

\begin{lemma}\label{r14.1}
Under the assumptions of Theorem~\ref{r11.5}, or of
Theorem~\ref{r12.3} or~\ref{r12.4}, each partition has $(J^+)$.
\end{lemma}
\begin{proof}
For Theorem~\ref{r11.5}, Lemma~\ref{lem:inputs} and the
equal-parity calculation in Section~\ref{sec11.10} supply
the initial states of Lemma~\ref{lem:grid}. For the two-path
constructions of Section~\ref{sec12} use Lemma~\ref{lem:arms}
and its proof for the individual degree bounds. In both cases
the high parity retains a clean nonzero point on each axis at
every length.
\end{proof}

\subsection{The decomposition}\label{sec14.2}
We first split at some internal two-edge-cut with neither shore a singleton, if it exists. Both
sides have two original ports since each side needs four boundary positions. In each piece
continue to split cuts separating its left and right pair. The pieces at any stage are connected.
If a piece has a bridge, both sides have at least two of its ports, and then each has just three
outgoing incidences and hence consists of one vertex. This piece is a rung. A bridgeless piece
has distinct terminals. A rung obtained in a split has one port of each pair at each vertex.
Indeed repeated ends on one side of the split would give a bridge in the piece before the split.
A rung cannot be split further. In a larger piece, a nontrivial cut of two edges still present
after the splitting necessarily gives a different partition of its ports. Decompose that piece
recursively with the new partition. Orders decrease, and the case without such a cut has been
isolated in the previous lemma.

By Lemma~\ref{r13.9}, a set of boundary four containing a circuit and meeting
both sides of a join must use both edges of that join. It is an interval of whole pieces, since
the pieces have no cut separating their left and right pairs. Hence, within each level of the
decomposition, it is enough to impose protection inside the pieces and on complete intervals.
On changing the partition at the next level the internal conditions are already satisfied, and
we may forget the individual joins of the old sequence. For intervals meeting the new piece
and another one the entire new piece is used. In particular if it is unbalanced, every such
interval is unbalanced.

Call a piece $S$ for its working partition if it has the following
properties. It admits at least fourteen even lists, has (M) and (I) for
every mixed prescription, and has $(J^+),(J^*)$ in both directions for
that partition. Its missing even lists, if any, are opposite by negation.
In particular it can accept at least three of the four even pairs at
one end when the other is fixed. This slight relaxation of the all-even
condition lets us use the same induction after every change of partition.

\paragraph{Reduction to three kinds of pieces.}
Switch a balanced piece positive. By Lemma~\ref{r9.6} a bridgeless one
admits every assignment of a positive rung $R$. Use either consistent
ordering of its two ends. A square with adjacent positions at each end
is exactly two rungs with joining signs different. Replace it by those
rungs, retaining its given port order and sign corrections. Let $U$
denote a square with opposite positions at each end. The remaining pieces
are of type $S$. For use in a sequence we retain a stronger form of the
square convention of Section~\ref{sec12.2}. For one permutation $\pi$,
signs $s_i$ and one constant $c\in\Z_2$, the represented assignment
for square data $(p,h)$ has entries $s_i p_{\pi(i)}$ and parity
\[
      h+c+\sum_{i:s_i=-1}p_{\pi(i)}\pmod2.                 \tag{S}
\]
The sum is reduced modulo two. A vertex
switch gives just this correction, since the binary incidence sum
at each vertex vanishes. When a port is joined, changing its sign
changes the parity contribution of the joining edge by exactly its
binary value. The two corrections cancel. Thus signed permutations
compose by (S), with one harmless constant shift. Allowing unrelated
parity interchanges for different binary patterns would be insufficient
in a product where the pattern varies. In the square alternative below
we always prove (S). The unsplit case uses the weaker convention
only internally and returns a strong piece.

For a positive rung with input $a,b$ let $c,d$ denote its output with
signs reversed. Its equations are
\[
             c+d=a+b,\qquad c\ne a\pmod 6 .
\]
After following the rows through the sequence, switch to make the upper
joining signs positive. Coalesce each run of rungs with identical signs
on the two edges at every internal join into a single rung. Indeed any
assignment of that rung extends through the run with no internal pair
of two units. In each fiber of the sum there are at least three available
pairs with no two units. For zero take the two opposite even pairs and
$(3,3)$. For a nonzero even sum take the equal even pair and both odd
pairs containing a three. For an odd sum all four nonzero pairs work.
Choose successive intermediate top entries different from the preceding
one and, at the last step, also from the final one. This preserves parity.
Consequently consecutive $R$'s now have different joining signs, denoted
by $R-R$. The symbol $+$ between pieces denotes two positive joins.

It suffices to protect the resulting intervals. A cut at a suppressed
join has a nonunit pair. An old interval containing an entire expanded
square still contains its negative join. A run of balanced pieces is
unbalanced exactly when it contains a join of unequal signs, as is seen
by joining the ends of its two links on either side. Thus the only new
conditions imposed by the expansion are harmless extra restrictions.
In particular we lose no necessary protection when we use the more
restrictive model. In an unbalanced sequence arising from a split at
least two letters remain. A reduction to one $R$ would give a balanced
sequence, and a $U$ or $S$ cannot be coalesced with another letter.

\subsection{Rungs and opposite squares}\label{sec14.3}
The long sequences reduce to two calculations. A square
usually allows a choice of two pairs with the same sum. The next
rung forbids only one of them. When no square occurs, sum and
difference instead separate the sequence into two walks on a
triangle. We keep the short runs separate since the end conditions
can then restrict a walk of length one.
\begin{lemma}\label{r14.2}
An unbalanced sequence of $R$'s and $U$'s has one of the following
alternatives, with all unbalanced intervals protected.
\begin{enumerate}[(1)]
\item It admits all sixteen even lists and has (M) and (I).
\item It admits at least fourteen even lists and has (M) and (I).
For every mixed prescription the union has a vertex of degree three.
\item It admits every protected assignment of one fixed unbalanced
square, with the fixed permutation and correction \textup{(S)}.
\end{enumerate}
In the first two alternatives it also has $(J^+),(J^*)$ for either
crossing partition, in either direction, whenever no two-edge-cut
separates that partition.
\end{lemma}

\begin{proof}
We give the two elementary transitions explicitly. In the rest of this
proof record \emph{actual} contributions, including at the output.
For two odd entries use their ternary digits as in Section~\ref{sec:grid}.
For even pairs let $e=(2,2)$, $d=(2,4)$, with a bar denoting their
negatives. Let $\mathcal E=\{e,\bar e,d,\bar d\}$,
$\mathcal A=\{10,20,01,02\}$, $\mathcal D=\mathcal E\cup\mathcal A\cup\{00\}$
and $\Omega=\mathcal E\cup\F_3^2$, where the grid denotes odd pairs.
Thus $\mathcal D$ consists of the nine equal-parity pairs that are not
two units. In particular $O=00$ denotes $(3,3)$, and $X_s,Y_s,C_s$
denote $(s,0),(0,s),(s,s)$ in odd ternary coordinates as in
Section~\ref{sec:grid}. Negation of both entries preserves parity.

Use the square in cyclic order $(a,c,b,-d')$ for the input $a,b$
and the output $c,d'$, with the last edge negative. The external
change of sign at the last position is included in its parity. The
following table lists outputs. Juxtaposed entries stand for a set.
A blank set is denoted by a dash. The remaining inputs follow by
negation.
\[
\begin{array}{c|l|ll}
 & R_0 & U_0& U_1\\ \hline
00&12\,21\,d\,\bar d&\mathcal A&\mathcal A\\
10&11\,02\,\bar e&00\,01\,12\,22\,e\,d&00\,10\,21\,22\,e\,\bar d\\
01&20\,11\,\bar e&00\,10\,21\,22\,e\,d&00\,11\,21\,02\,\bar e\,d\\
e &20\,11\,02&10\,01\,22&10\,21\,02\ \cup\mathcal E\\
d &00\,21\,12\,d&10\,01\,22&20\,01\,12\ \cup\mathcal E\\
11&10\,01\,e&20\,02\,\bar e\,\bar d&20\,01\\
12&00\,12\,d\,\bar d&10\,02&20\,02\,\bar e\,d
\end{array}                                                    \tag{14.1}
\]
For $R$ use $a+b+c+d'=0$ and $a+c\ne0$. For $U$ the ternary
edge values for a cyclic list $r$ are
$k,k-r_0,k-r_0-r_1,k-r_0-r_1-r_2$ with $k=-\sum r_i$.
For column $h$ the first edge has binary value $h+d'$ modulo two.
Continue the binary equations around the square. Each even edge must
have nonzero ternary value, and four external units are forbidden.
Equivalently, to read the two $U$ columns in the odd--odd case, discard
the two zero lines for the even edges in that parity, then discard the
unprotected corners. These rules give (14.1) by substitution. Reflection
interchanges the two input positions and negates the second output,
with the corresponding parity correction. The reverse reflection
interchanges the outputs and negates the second input. Interchanging
the two ends preserves the model. These identities also follow by
reflection of the cyclic list and switching. Thus on the short segments
below we may take the joins at $U$ positive. For $RUR$ a reflection
that exchanges rows on one side is absorbed by exchanging both rows
of that outer rung. In $URU$ use the two outer reflections separately.
For $URR$ the first reflection exchanges the free positions of $U$.
The same operations work on a subsegment since its exterior signs and
orders are free conventions.

\paragraph{Odd positions at different ends.}
Use one odd entry at every join. Through a rung, change the row of
the odd entry. Either nonzero even contribution at the next position
is then allowed, and the odd coordinates are related by a bijection
of fixed parity. At $U$ any such passage is adjacent. One of the two
relative signs of its even values gives the short arc and two long-arc
lines, hence (M) and a common point. The other always gives a fixed
bijection. If the sequence contains a $U$ and another letter, choose
an even value on a join at this $U$ to get the good sign. The odd row
can be chosen as needed at $U$ and propagated by row changes along
each run of rungs. Composition with the other fixed bijections
preserves both assertions.

For three rungs take the left odd position on top. Let
$\lambda_i=1$ or $-1$ according as the odd output of rung $i$ is
on top or below. Let $b,i,j,f$ be the successive even entries at the
left, the two outputs at the joins, and the right, in ternary
coordinates. Each is a sign. For outer odd entries $\alpha,\beta$
let $s=-\alpha-b$ and $r=\beta+f$. The sum of an output pair equals
the difference of the preceding output pair. A pair of sum $s$
with even entry $i$ has difference $\lambda_1(s+i)$ over $\F_3$.
Consequently
\[
 r=\lambda_1\lambda_2(s+i)+\lambda_2 j,\qquad
 h=\mathbf1_{\lambda_1\ne\lambda_2}.                         \tag{14.2}
\]
A row change automatically gives a nonzero rung. With no change
the two actual even contributions at that rung must be equal.
Thus the only restrictions are
\[
 \lambda_1=1\ \Rightarrow\ i=b,\qquad
 \lambda_2=\lambda_1\ \Rightarrow\ j=\lambda_1 i,\qquad
 \lambda_3=\lambda_2\ \Rightarrow\ f=\lambda_2 j .
\]

In parity zero set $\lambda_1=\lambda_2=-1$. This gives $r=s-i$,
with both choices of $i$ when $\lambda_3=1$ and $i=f$ otherwise.
In parity one choose $\lambda_2=-\lambda_3$ and
$\lambda_1=\lambda_3$. Then $j$ is free and $i$ may always be $b$,
so we have two parallel lines transverse to the first line.
They give the higher degree bound, their intersections give (I),
and the first line adds a seventh point. Every join is mixed.
For a longer run read the remaining rungs backwards by row changes,
so the same conclusions hold.

\paragraph{Sum classes at a square.}
For $s\in\F_3$ let $\Omega_s$ denote the pairs in $\Omega$ of
ternary sum $s$ and let $\mathcal D_s=\Omega_s\cap\mathcal D$.
Each $\mathcal D_s$ has three members. Let $K_h(p)$ denote the sums
attained in $\mathcal D$ from $p$ at parity $h$ through $U$.
For $p\in\mathcal D$ each represented $\mathcal D_s$ contains exactly two
available members, by (14.1). In the notation of
Section~\ref{sec:grid}, and with $a$ an actual even residue,
\[
\begin{aligned}
 K_h(O)&=\{1,-1\},&
 K_h(X_s)&=\{0,s\},&
 K_h(Y_s)&=\{0,(-1)^h s\},\\
 K_0((a,b))&=\{-a\bmod3\},&
 K_1((a,b))&=\F_3 && (a,b\text{ even}).
\end{aligned}                                                 \tag{14.3}
\]
Two different pairs of one sum give the whole output class at a
following positive join to $R$. Indeed their first entries differ,
and a given output forbids just its own first entry. In all products
below keep joins in $\mathcal D$, except where specified.

\paragraph{Two letters with a rung.}
A single $U$ needs no construction and $R-R$ is a protected square.
For $U+R$ we can realize the assignments of $U$ with the last two
positions exchanged. For unequal target entries take the swapped
pair at the square output. The rung then fits by the inequality
of these entries. This also covers a mixed pair, which is absent
from (14.1). For a target $(k,k)$ use a pair
in $\mathcal D$ of the same sum and parity with first entry different
from $k$. For an input in $\mathcal D$, (14.1) shows that even a
diagonal corner has its sum in (14.3), so there are two choices
before excluding $k$. For a corner input the only diagonal outputs
up to negation are $\bar e$ in the last two rows of (14.1), each
accompanied by $20,02$. The old square and full interval are protected.
The interchange has the same parity correction for all assignments.

\paragraph{A square followed by a rung.}
From $p\in\mathcal D$, $U+R$ gives every member of $\Omega_s$ for
$s\in K_h(p)$ in parity $h$. Consider two extensions.
\begin{enumerate}[(a)]
\item In $U+R-R$ fix the final sum $t$. For each $s$ there is a
unique pair in $\mathcal D_s$ of difference $t$. It is odd exactly
when $s,t$ are both zero or both nonzero. To obtain final parity
$h$, take all nonzero $s$ in $K_{h+[t\ne0]}(p)$ and also $s=0$
if it lies in $K_{1+h+[t\ne0]}(p)$, using indicators modulo two.
There are at least two choices by (14.3). Indeed, if $p=O$, both
nonzero sums are available. For an axial point one nonzero sum and
zero are available. For an even pair the two sets of sums are a
nonzero singleton and $\F_3$, so again at least two choices are
available. The corresponding pairs have distinct
first entries, so every final pair is available. Here $[t\ne0]$
is one for $t\ne0$ and zero otherwise.
\item In $U+R+U$ read the last square backwards from any target
in $\Omega$. Each of its parities offers a noncorner pair, some
parity offers a nonzero sum, and some parity offers sum zero
unless the target is $O$, by (14.1). An even initial pair permits
all intermediate sums in parity one. An axial initial pair permits
zero in either parity and $O$ permits either nonzero sum in either
parity. Hence the two readings can be matched at either total
parity, negating the intermediate pair at the join.
\end{enumerate}

\paragraph{Two squares.}
For $U+U$ with both ends in $\mathcal D$ we obtain either parity.
Choose parities with the required total and a sum offered on one
side whose negative is offered on the other. An even end can use
parity one. Two axial ends have zero in common, and $O$ offers both
nonzero sums in either parity. The two sets of two available pairs
intersect after negation in a class of size three.

We also get both equal corners in parity one from every input in
$\mathcal D$. Let $d_+=d$ and $d_-=\bar d$. Reading $U$ backwards
from $C_s$ in parity zero and negating gives
$\mathcal D_s\cup\{d_s\}$. This meets the first square's outputs
in parity one. Indeed an axial input with nonzero offered sum $t$
also gives $d_{-t}$, and every other input offers both nonzero sums.
From $O$ every corner occurs in both parities, since the reverse
reading always offers an axis. Thus for each input in $\mathcal D$
the odd outputs contain $\mathcal A\cup\{O\}$ in both parities
and both $C$'s in one, proving the required degree, slope and
intersection bounds.

\paragraph{A square between two rungs.}
In $R+U+R$, from an input in $\mathcal D$ of sum $s$, parity one
gives all of $\Omega$. In parity zero we obtain both nonzero sums
if $s=0$ and the sums $0,s$ otherwise, in each case with their
full classes. For $s=0$ the first rung can give opposite even
entries and for $s\ne0$ it gives two of the three members of
$\mathcal D_{-s}$. Feed their negatives to (14.3). In the latter
case the two axes of sum $s$ offer opposite nonzero sums in parity
one, and an even pair offers every sum there. These observations
also give (M) and (I) for a fixed even input.

\paragraph{Extending the short segments.}
A segment $U+R-R$ or $U+R+U$ can join any input in $\mathcal D$ to
any output in $\Omega$ in either parity. This property persists on
adding arbitrary letters on either side in the same direction.
Indeed any pair of equal parity can be sent to $\mathcal D$ through
one letter in either reading direction. For $U+U$ with a further
letter on one side, orient that side last and use only the two
$\mathcal D$ ends at $U+U$. This gives the same property. Every
sequence with a $U$ and at least three letters contains one of these
segments or its reverse, except for $R+U+R$. Indeed if no two
squares are consecutive and no two rungs occur next to a square,
the letters alternate. This proves the even assertion and the
same-end mixed assertion with the even input at the indicated end.

For a crossing sum normalize the prescribed entries to satisfy
$l+\epsilon r=1$, and call the exposed entries $\alpha,\beta$.
Take $l=0$ on the input side. The segments with the preceding
property then give both full grids. For $U+U$ this choice gives
the column $\beta=0$ in both parities and $\beta=\epsilon$ in
parity one. Reading from the other end with $r=0$ adds the row
$\alpha=0$ in both and $\alpha=1$ in parity one. For $R+U+R$
the input sum is $\alpha$ and the output sum is $\beta+\epsilon$. Parity one is full. In parity zero, as $\alpha$ runs through
$0,\epsilon,-\epsilon$, the possible $\beta$ include respectively
$\{0,\epsilon\},\{-\epsilon,0\},\{-\epsilon,\epsilon\}$, by the sum
rule above. These clean starts give $(J^+)$ by Lemma~\ref{lem:grid}
and give $(J^*)$ by intersection.

\paragraph{Reading from the other end.}
If an extra letter precedes a segment that requires an input
in $\mathcal D$, that letter takes any pair into $\mathcal D$.
Thus the segment works in both directions. If the odd end starts
with $U+U$, read that pair of squares backwards from any noncorner
supplied by the remaining letters, using the two-square argument
above. If it starts with $U+R+U$, reverse that segment. If it
starts with $U+R-R$ and another $U$ occurs later, the next $U$
has two preceding rungs, so use that triple from the other end.
Only $U$ followed by $n\ge2$ rungs remains.

Through $n\ge2$ rungs any even input can reach two distinct even
pairs of the same parity, with all joins in $\mathcal D$. For
$n=2$ use the two axial choices from $e$ and the choice $00$ from
$d$ in (14.1), giving respectively $\pm e$ and $\pm d$ after the
negative join and second rung. Negation covers the other inputs.
For three rungs an opposite even input can stay even for the
first step. From $e$ the two axial choices give $\pm e$ after
two rungs and hence $\pm d$ after three, with identical binary
patterns. Longer runs reduce by two rungs. Finally the two odd
lines at $U$ from even input $(a,b)$ have equations $x+y=-a$
and $x-y=-b$ over $\F_3$ in parities zero and one by (14.1).
The two different even inputs vary at least one constant, with
the same outside parity. Two parallel lines in one parity and a
transverse line in the other give (M) and (I).

\paragraph{A sequence consisting entirely of rungs.}
There is a convenient way to separate the two coordinates of a run
$R^n$. Record the actual output $(p,q)$ of rung $i$
by its ternary sum and difference
\[
     (s_{i-1},s_i)=(p+q,p-q)\quad\text{in }\F_3^2,
        \qquad 1\le i\le n .
\]
This is consistent because the next input is $(-p,q)$. Initialize
$s_{-1}=b-a,\ s_0=-a-b$ for input $(a,b)$. Let $[z]$ denote the
indicator of $z\ne0$ in $\F_3$.

The nine pairs of $\mathcal D$ are in bijection with the nine
sum--difference pairs. Inverting the two coordinates gives the
ternary digits. Use the odd lift if at least one digit is zero and
the even lift otherwise. Thus the binary value is
$1+[s_{i-1}]+[s_i]$ modulo two. A corner is the other lift and
is available exactly when just one of these coordinates vanishes.
For a rung with both pairs in $\mathcal D$ the only restriction is
\[
                  s_i\ne s_{i-2}.                           \tag{14.4}
\]
Indeed, let $c_i=1$ if the $i$th output uses the corner lift
and $c_i=0$ otherwise. Let $c_0=0$ for the initial input, which
we take in $\mathcal D$. Twice the sum of the top entries at rung
$i$ is $s_i-s_{i-2}$ in $\F_3$, including at $i=1$. When this
vanishes, the binary values of the underlying $\mathcal D$ lifts
agree, so the exact condition at the rung is
\[
           s_i\ne s_{i-2}\qquad\text{or}\qquad c_i\ne c_{i-1}.
\]
In particular a final corner removes the inequality at the last
rung only if its predecessor is a noncorner. Interval protection
is imposed separately. Summing the binary values of the internal
pairs, $1+[s_{i-1}]+[s_i]+c_i$ for $1\le i<n$, gives
\[
 h=n-1+[s_0]+[s_{n-1}]+m\pmod2,                             \tag{14.5}
\]
where $m$ is the number of internal corner lifts.

For $n\ge4$ use $m=0$. The two subsequences of even and odd indices
in (14.4) are independent walks on the triangle, of lengths
$\lfloor n/2\rfloor$ and $\lceil n/2\rceil$. Any two ends admit
a two-step walk, since a third vertex is available. For any longer
length take arbitrary initial steps and reserve the last two.
Thus, even if the output is a corner, we can impose all the
inequalities and reach every output in $\Omega$ at the parity in
(14.5). In particular
all even lists occur. For a fixed even input the odd outputs split
into the line of sum zero and its complement, proving (M).

\paragraph{Three rungs.}
Let $(s_{-1},s_0,s_1,s_2,s_3)=(u,v,w,x,z)$. With no internal corner
we can take any $x\ne v$ and any $z$, since $w$ need only avoid
$u,z$. Two further choices suffice.
\begin{enumerate}[(a)]
\item Use a corner at the first join only, with a final pair in
$\mathcal D$. Choose $w$ so exactly one of $v,w$ is zero and
$w\ne z$. There is no restriction on $x$.
\item Use a corner at the second join only. Choose $w\ne u$ so
exactly one of $w,x$ is zero. For a final corner also require
$w\ne z$.
\end{enumerate}
Indeed the inequalities next to a single corner lift disappear
when its neighbours are in $\mathcal D$. A first-join corner and
a final corner are never used together. Two consecutive corners
enclose just one balanced rung, so all intervals are protected.

For an even input with $v=0$, the two nonzero output sums occur in
parity one. Choice (a), taking a nonzero $w\ne z$, supplies
the four axes in parity zero and $00,d,\bar d$ in parity one.
The axes meet every row and column and also occur in parity one,
which has at least seven odd points.

For an even input with $v\ne0$ we have $u=0$. The output sum $-v$ occurs in parity zero and sum
zero in parity one. Choice (b) with $x=0$ and nonzero $w\ne z$
also gives sum zero in parity zero. Choice (a) with $w=0$ adds the
axial outputs of sum $v$ in parity one. Thus parity zero contains
two parallel lines and parity one contains the line of sum zero.
The union has at least seven odd points.

In both cases (M) and (I) follow. For every mixed prescription,
including those with odd positions at different ends, seven points
force a full row. We have supplied all even lists except possibly
the two with $x=v\ne0$.

For any input in $\mathcal D$, including an axial input or $00$,
there is a common odd output. When $v=0$ take an axial output and
use (a) as well as the choice without corners. When $v\ne0$ use
$00$ and (b), with nonzero $w\ne u$. For longer runs keep a prefix
of $n-3$ rungs in $\mathcal D$ and apply this construction to the
last three. This proves (I) for the same-end prescriptions.

\paragraph{Changing the partition of a run.}
Let the prescribed equation be $l+\epsilon r=1$ with $l,r$ on the
left and right, and call the free left and right coordinates
$\alpha,\beta$. Take $(l,r)=(0,\epsilon)$ or $(1,0)$, reading from
the end with the zero. Reversal preserves the sum of the binary
values on the lower joins.

For $n\ge4$, after removing the common shift $n-1$, formula (14.5)
gives either of the following parities for every point:
\[
             [\alpha]+[\beta+\epsilon],\qquad
             [\alpha+1]+[\beta] .                           \tag{14.6}
\]
Each expression takes both values on each row and column. The
zero sets together meet every row and column at least twice. Indeed
the first gives two entries for $\alpha\ne0$ and the second for
$\alpha=0$, with the analogous argument for columns. At
$(0,\epsilon)$ the expressions differ.

For $n=3$ read first from the left, so $v=-\alpha$, $x=\beta+\epsilon$
regardless of the row order. Parity one contains the line $\alpha=0$
and the line $\beta=-\epsilon$ except possibly their intersection,
by the choice without corners. At the intersection $u=x=0$, so
(b) with nonzero $w\ne z$ supplies it as well. Reading from the right
adds the lines $\beta=0$ and $\alpha=-1$. Hence at most one point is
missing in parity one. In parity zero the choice without corners
gives $(\epsilon,0),(-\epsilon,\epsilon)$ and, on reading from the
right, $(0,1),(1,-1)$. These meet every row and column. At $(0,0)$
choice (a) gives parity zero as well, since $v=0$ and the output is
axial.

All these starts are clean in the new partition. The interval
argument of Lemma~\ref{r13.9} applies whenever no cut separates that
partition. Lemma~\ref{lem:grid} gives $(J^+)$ and the common
point gives $(J^*)$. This proves the lemma.
\end{proof}

\subsection{Sequences with a strong piece}\label{sec14.4}

\begin{theorem}\label{r14.3}
A sequence of length at least two containing an $S$ has all sixteen
even lists, (M) and (I). For either crossing partition not separated
by a two-edge-cut it also has $(J^+),(J^*)$ in both directions.
\end{theorem}

\begin{proof}
We shall use certain elementary consequences of (14.1). A run of rungs
can carry any even input to an even output with no unit pair, except
for one rung with equal inputs. For two or more rungs there are at
least two even outputs, by the transmission argument in
Lemma~\ref{r14.2}. The exceptional rung requires an odd pair of given
nonzero signed sum. At $U$ the two mixed lines supply an axial solution
of that sum for an arbitrary other even pair. At $S$ the mixed
relations supply a solution of any signed sum, including zero, since
one of the two slopes makes the sum nonconstant. If the other even
pair may be negated, we can insist on an axial solution for a nonzero
sum. Take a clean axial point from a degree-two relation, then fit
the sign by negation. Here cleanliness simply refers to the absence
of a unit pair on the other boundary.

\paragraph{Even lists.}
Call the occurrences of $S$ and $U$ the distinguished pieces.
First assume that at each end the prescribed even pair passes through
its run of rungs to an even pair. If there is only one distinguished
piece, it is an $S$. A run of length at least two gives two choices
at that piece, at most one of which is forbidden with the other end
fixed. If every nonempty run is a single rung, choose one such rung
and have $S$ supply the odd pair of sum zero instead. The two outside
values on that rung are opposite, so no rung edge vanishes. Only that
one join could consist of two units.

With two or more distinguished pieces, proceed from the left up to
the last two. With one even pair fixed every piece has at least three
even choices for the next pair. One can choose an opposite pair in
the coordinates of the following rung if necessary. At the last
two pieces a direct join has intersecting lists of sizes at least
three. A run of length at least two has two possible outputs from any
allowed input, so at least one fits. With one intervening rung and a
$U$ on either side, choose the opposite pair starting from the more
restricted side. If both pieces are $S$, take two different axial
points from one high mixed relation. The rung maps each to the other
two points of its sum line. The two output sets together have at
least three points, even if the two sum lines coincide. The union
at the other $S$ has at most two holes, so a point fits. Only the
last join may be a unit pair.

Suppose now that an outer run is a single rung with equal prescribed
inputs. If there is only one distinguished piece, use (M) there when
the other pair is even. If both ends force an odd pair, use $(J^+)$
for the first prescribed sum and the two slopes for the other.
For several distinguished pieces remove the forced end pieces
temporarily. Fit the intervening even pairs with no unit pair. More
explicitly, start from the nonforced end, if present, and move towards
a forced end, choosing an opposite pair before a single rung. With
both ends forced start with any suitable free even pair. This includes
a direct join of two forced end pieces. Restore each forced end by
the mixed assertion. If both ends force odd pairs, make one axial by
negating the whole intervening assignment if needed before solving
the other. There is never a forbidden interval.

\paragraph{Odd positions at distinct ends.}
As before, use a mixed pair on every join, changing row on a rung.
Use (M) and (I) at one $S$ and fixed affine bijections at all other
passages. At that $S$ the two odd positions may be chosen independently
on its two sides, so any external positions can be fitted. This gives
(M) and (I), with no unit pair on a join.

\paragraph{Odd positions at the same end.}
Take the odd end first, and let $S_0$ be the first $S$. Work inwards
from the opposite even end. At every $U$ or $S$ other than $S_0$
keep the next pair even. An exceptional terminal rung can be met
with an axial pair at the next distinguished piece, using the freedom
of sign on its inward even pair. Thereafter at least three even
choices are available at each distinguished piece receiving an even
pair. When choosing the first inward even pair after fitting an
exceptional rung, select the required relative sign before the
simultaneous negation. Thus one reaches $S_0$ with an even pair,
unless a single exceptional rung is directly against $S_0$.
Use (M) and (I) with that even pair, or $(J^+),(J^*)$ for the
exceptional rung.

It remains to transmit these relations outwards through $R$ and $U$.
For an ordinary start all witnesses are clean. For a forced start
use $(J^+)$ up to the first $U$. In either case at each stage of
the rung run the high parity has a clean axial point of each
orientation, by Lemma~\ref{lem:grid}. At a $U$ these two points
alone give an all-clean admissible pair with a common point. In fact,
from $10,01$ in (14.1) the outputs are
\[
 \{00,10,01,21,12,22\},\qquad \{00,10,11,21,02,22\}.
\]
For $10,02$ they are
$\{00,20,01,11,12,22\}$ and $\{00,10,01,21,12,22\}$.
Negation covers the other two inputs. Hence the same proof restarts
after each $U$.

A common point can be transmitted separately with the same assignment
in both witnesses. At the start its opposite boundary is even or
axial. At a $U$ take an axial output, possible for every odd input
by (14.1). At a rung use the following elementary rule.
At a join transmit an actual outgoing contribution $z$ as $-\sigma z$, applying the prescribed order of the
two edges. Thus an output recorded with reversed sign is multiplied by $\sigma$ on reading it as the
next input. In positive coordinates let the input be $(x,y)$ and the transmitted pair, with the
outgoing signs reversed, be $(x^{\prime},y^{\prime})$ over $\mathbb{F}_{3}$. We need $x+y=x^{\prime}+y^{\prime}$ and $x^{\prime}\ne x$. The following
choices work, with $a\ne0$.
\[
\begin{array}{cccccc}
(x,y)&(0,0)&(0,a)&(a,0)&(a,a)&(a,-a)\\
(x^{\prime},y^{\prime})&(1,-1)&(a,0)&(0,a)&(0,-a)&(-a,a)
\end{array}
\]
The rung edge is even and nonzero, and the tuple never consists of four threes. An axial pair
remains axial indefinitely. Before the first unit pair there is no restriction. Once a unit pair
occurs, the only possible outputs are axial or another unit pair. Two unit pairs can therefore
enclose only balanced pieces in this rule. Indeed a unit output has opposite coordinates. At
the first intervening join with differing signs the next input has equal nonzero coordinates, so
its output is axial. An unbalanced piece also forces an axial output. Thus any interval between
unit pairs has only balanced pieces and equal signs at its internal joins and is balanced. This
argument also proves propagation of the intersection assertion in $(J^{\ast})$ through arbitrary rungs.

\paragraph{Changing the partition.}
If there are two or more $S$ pieces, use the first and last. Give
their inward pairs even values and solve everything strictly between
them with no unit pair, by the even transmission just proved. There
is no outer prescription in doing this. One starts with any convenient
pair, choosing an opposite input to a single rung, and continues
using the freedom of at least three choices. A direct join needs
just an arbitrary even pair. Both outward relations then have (M)
and (I). With only one $S$ take it and any immediate neighbor. If
the neighbor is $R$, make its inward pair equal and even, so its
odd outputs give one $F$ line. If it is $U$, fix an arbitrary even
pair and use one such line. In each case the $S$ supplies (M) and (I).

Carry the two arms independently outwards. On the second arm only
one $F$ line with clean axial points is needed. The line argument of
Lemma~\ref{lem:grid} and the two axial inputs of (14.1) preserve
this assertion. On the first arm the preceding argument gives the
ordinary arm hypotheses of Lemma~\ref{lem:arms}, since the most
recent $U$, if present, resets the two parities to all-clean sets.
The join in Lemma~\ref{lem:arms} therefore proves $(J^+)$.
The restriction requiring a clean noncorner on one arm protects
every interval between the arms. The interval argument for a new
partition justifies restarting the flags.

For $(J^*)$ take the common point of the first arm and let $u$ denote
its prescribed coordinate. On the second arm choose a clean axial
point with prescribed coordinate nonzero if $u=0$, and zero otherwise.
Use exactly the same second assignment in both witnesses. The two
prescribed coordinates have nonzero signed sum and one is zero.
Negating both complete assignments if necessary fits the requested
sum. All old protections persist and the exposed pairs agree.
\end{proof}

%%%%%%%%%%%%%%%%%%%%%%%%%%%%%%%%%%%%%%%%%%%%%
\section{The ordinary four-port assertion and the two parities}\label{sec15}
We now close the induction begun in Section~\ref{sec11}.
A split calls for a sequence of smaller shores. In the absence
of a split we contract smaller shores instead. In both cases the
choice of a square model has to precede all prescriptions. We
also need one pair of odd residues that can be held fixed while
the parity changes. The two degree bounds alone cannot give
this pair. A permutation and its complement are disjoint and
meet both bounds, even though their union is the full grid.

\begin{theorem}\label{r15.1}
Let $D$ be any unbalanced four-port shore. It admits all
the assignments in at least one of the three alternatives of Lemma~\ref{r14.2}, with every unbalanced
subset of boundary four protected. In particular it admits at least fourteen all-even lists, and
one fixed strong or square alternative holds for all placements of the two even entries and all
choices of their signs. When $D$ has no split, all sixteen even lists extend and (M) holds.
\end{theorem}

\begin{proof}
We prove simultaneously that for each partition not separated
by an internal two-edge-cut the shore either has type $S$ for that
partition or permits one fixed square model satisfying \textup{(S)}. The unrestricted
alternative in the theorem is included in the induction. In the
strong cases the full row assertion follows from the seven-point
bound, and negation pairs any missing even lists.

First suppose that there is no split. In the absence of a proper unbalanced subset of
boundary four, apply Lemma~\ref{r11.1} and Theorem~\ref{r11.2}. Otherwise take all maximal proper
unbalanced subsets of boundary four. By the first paragraph of the proof of Lemma~\ref{r12.2} they
are disjoint, connected, and of minimum internal degree at least two. Thus each has four
distinct terminals. An internal bridge would have nonsingletons on both sides, each requiring
at least three of the four terminals. Each maximal set therefore gives a smaller four-port shore.
Apply the induction hypothesis to each, fixing its strong or square alternative before any
assignments are made. In the second alternative of Lemma~\ref{r14.2} at most two even lists are
missing. Fixing two entries leaves four lists, hence at least two feasible lists. These children
meet the hypotheses of Theorems~\ref{r13.3} and \ref{r13.8}, which yield (M) and $(\mathrm{E}_4)$. In either case
Lemma~\ref{r14.1} supplies $(J^+)$. We verify (I) and $(J^*)$ here
before passing to a split.

\textbf{The initial shore without a proper unbalanced four-boundary.} For (M), the last
assertion of Theorem~\ref{r11.2} suffices. If the two relations are disjoint, the lower bounds on their
sizes are three and six. Equality holds in both bounds. The smaller relation is a permutation
and the other is its complement. Every permutation of $\mathbb{F}_{3}$ is affine. A line of slope opposite
to this permutation meets it in exactly one point. Hence such a line cannot occur entirely at
either parity. This proves (I) in the initial case.

For $(J^{\ast})$ use the linkage conclusions of Lemmas~\ref{r11.8} and \ref{r11.9}. With a nonzero exterior
contribution vector, both products of path signs occur and both total parities occur. These
statements need not hold for the same two linkages at the outset. The occupied cells of a
two-by-two table meeting both rows and both columns contain a transversal. Thus two choices
differ in both respects.

Order the paths from the two exposed positions. After absorbing the prescribed signs and
normalizing the far sum to one, the two path equations become
\[
u+\alpha x+ga=0,\qquad v+s\alpha y+gb=0,\qquad(u,v)\in\{(1,0),(0,1)\}.
\]
Here $g=\pm1$ negates all exterior contributions together, $\alpha=\pm1$, and $s=\pm1$ takes opposite
signs for the two choices. The restriction on $(u,v)$ enforces the extra three in $(J^{\ast})$. The order
of the far ports can be reversed without affecting the two permitted choices.

Here is a check that the two exposed pairs are compared in the same coordinates. In the
original prescription $p_{c}+\varepsilon p_{d}=w$, let $\lambda$ be the inverse of the image of $w$ in $\mathbb{F}_{3}$. For paths
$P,Q$ in exposed order, let $e_{P},e_{Q}$ be their far coefficients $1,\varepsilon$ in the corresponding order. Use
$u=\lambda e_{P}p_{\operatorname{end}(P)}$ and $v=\lambda e_{Q}p_{\operatorname{end}(Q)}$ in ternary coordinates. The exposed coordinates $x,y$ stay
in the original order and signs. Their coefficients in the two path equations are $\lambda e_{P}\sigma(P)$ and
$\lambda e_{Q}\sigma(Q)$. The product is $s=\varepsilon\sigma(P)\sigma(Q)$ irrespective of the pairing. The parities must be
those in the original graph, including the negative path edges. Merely comparing the parities
after two different path switchings would not suffice. Negating the exterior preserves the
original binary support and the original parity.

The nonzero direction $(a,b)$ is specified up to simultaneous negation.
For $s=\alpha=1$ the following are precisely the sets $Z_{i}$ of exposed pairs. In this display $12$
means $(1,2)$.
\[
\begin{array}{ccc}
i&(a,b)& Z_{i}\\
1&(1,0)&00,10,12,22\\
2&(0,1)&00,01,21,22\\
3&(1,1)&01,10,12,21\\
4&(1,-1)&02,11,20
\end{array}
\]
Let $T_g(x,y)=(gx,-gy)$, $g=\pm1$. Changing $\alpha$ negates both coordinates and changing $s$
negates the second one. Thus we need $Z_i\cap T_gZ_j\ne
\varnothing$ for both signs. Since $T_g$ is an involution, we may
interchange the indices. Two sets among $Z_1,Z_2$ share $00$.
For $i=3$, each $T_gZ_3$ contains $22$ and one of $10,01$, so
this also settles all pairs among the first three sets. Finally
$T_-Z_4=\{10,02,21\}$ and $T_+Z_4=\{20,01,12\}$ each meet all four
sets. Thus the exposed pair can be held fixed with a three at the
prescribed end in each solution. This proves $(J^*)$ before
appending rungs.

\textbf{Contracted children and the order of choices.} A common pair through one passage
remains common after composition on either side with fixed bijections of fixed parity. Indeed
the inverse of the first bijection gives the same input and the last bijection gives the same
output. All external contributions to the two parities are equal. This argument requires the
unused even values to have been fixed before selecting the two extensions.

At a strong child use the strengthened mixed assertion by induction. At an opposite
passage of an unbalanced square, the two arc lines have opposite slopes and opposite parities.
Their intersection supplies the common pair. The same holds for an adjacent passage when
the relative sign allows the short arc, by using any one long-arc line against the short one.
Thus the route in Theorem~\ref{r13.3} proves (I) for the mixed case. Use the exterior chosen for that
route in both witnesses. A different route used only to get the larger degree bound causes no
problem.

For $(J^{\ast})$ take the two paths of Section~\ref{sec12} with a distinguished passage of one of these
three kinds on the first path. Fix the exterior and the other passages. The first path now
has a common pair $(x,u)$. The second gives some bijection from $y$ to $v$, at a fixed parity. If
$u=0$, choose $v=1$. If $u\ne0$, choose $v=0$. In either case invert the second bijection to
find $y$. The sum $u+v$ is nonzero. Negate both entire assignments if needed to obtain the
prescribed sum. Negation leaves all binary values unchanged. Both witnesses have the same
exposed pair, and exactly one far port is a three. The unbalanced shore is protected by this
three, and every proper unbalanced four-boundary is protected inside a child. In particular
no nonzero constant term is needed on the second path for this intersection argument.

For clarity, the passage required here is obtained as follows. If some child is strong, take
a linkage through that child with the exterior used in Theorem~\ref{r12.3}. This is the version that
permits a strong child to lack some all-even lists. If all children permit the square assignments
and some linkage has an opposite passage, use it. Otherwise take a linkage with a square
$v$ on its first path $P$, and call the other path $Q$. Both unused incidences at $v$ can be given
either relative sign unless they go to the same component $C$ off the paths. Such a component
cannot meet $P-v$ by an attachment. Otherwise either unused edge could begin a detour to
the same attachment and one resulting passage would be opposite. The proper set $C\cup\{v\}$
has at least five exits in the contracted graph, two along $P$. Hence $C$ has at least three edges
to $Q$ at two or more distinct vertices. Reroute $Q$ between a nearest contact from $v$ through
$C$ and a distinct contact, using the neighbour in $C$ of the first contact on a shortest route.
The distance to $Q$ through the unused edges decreases if the obstruction persists. In fact the
old initial route up to its first meeting with the new $Q$ is shorter. Eventually one edge goes
directly to a path or the two go to different components. Negation in a component, or varying
a direct edge, gives the good sign. The first path remains fixed.

Now choose a split. If a working partition has been specified, it is not
separated by any two-edge-cut, so it crosses this split. Continue splitting as in Section~\ref{sec14} until no piece has
a cut of two edges separating its left and right pairs. Every piece is smaller than the original
shore. For a bridgeless unbalanced piece the induction hypothesis applies to just these
two pairs. Use the resulting $S$ or the fixed square model, and use the positive assignments on
balanced pieces and rungs.

By Lemma~\ref{r13.9}, only intervals of whole pieces need protection
in addition to the internal conditions. The lemma applies again
whenever the resulting shore is used in a new partition not separated
by a two-edge-cut.

Expand adjacent square models, coalesce positive runs and apply
Lemma~\ref{r14.2} or Theorem~\ref{r14.3}. Their interval conditions
include every one just identified. When a working partition was
specified it crosses the original split, so in the strong cases
both additional assertions for that partition apply. The fixed
square case is already sufficient by itself. This proves the
simultaneous induction.
\end{proof}

\begin{corollary}[Closing a terminal]\label{r15.2}
Suppose an unbalanced shore misses an even list. Fix any two even entries and make the other two positions odd. Any affine bijection between the two odd coordinates meets the union of the parity relations.
\end{corollary}
\begin{proof}
Both the square and the first alternative have every even list. In the remaining case the union has a vertex of degree three. Every bijection uses an edge at that vertex.
\end{proof}

\subsection{A common mixed assignment at the two parities}\label{sec15.1}
For two ternary relations $R_{0},R_{1}$ we use the condition
\[
R_{0}\cap R_{1}\ne\varnothing .\tag{I}
\]
This condition means that the two odd values can be kept unchanged when changing the
parity. For $(J^*)$ this concerns only the two exposed values.

\begin{lemma}\label{r15.3}
The alternative in Theorem~\ref{r15.1} can be chosen so that in
either of the first two cases of Lemma~\ref{r14.2}, condition (I) holds for every mixed prescription
in addition to (M). The same choice of alternative works for all prescriptions.
\end{lemma}

\begin{proof}
This is the assertion (I) retained in the simultaneous induction in
Theorem~\ref{r15.1}. For the two strong cases on a split shore it was
proved with the same even alternative in Lemma~\ref{r14.2} and
Theorem~\ref{r14.3}.
\end{proof}

\subsection{Two prescribed odd entries}\label{sec15.2}
For use below let $J$ be a simple graph with ports. Each vertex is ordinary of degree three or
special of degree four, counting its ports. Each special vertex represents an unbalanced four-port shore with the assignments in Theorem~\ref{r15.1}, including protection. Each nonsingleton
set in $J$ has at least four outgoing incidences, and at least five if it contains a special vertex.
Assume that every ordinary set of boundary four is balanced. Missing incidences in an induced
subgraph are retained as ports. For an odd entry its type records whether it is three or a unit.

For even attachments off a path we use Lemma~\ref{lem:attach}.
By Theorem~\ref{r15.1}, at each special vertex we have either
both slopes in every mixed passage and at least fourteen even
lists, or all the lists of a square. Any missing even lists
come in opposite pairs.

\begin{lemma}\label{r15.4}
Let $F$ be loopless, $3$-edge-connected, of maximum degree four, with three distinct
edges $e,f,g$ which do not form a cut. Then there is a circuit through all three edges, or, after
possibly exchanging $f,g$, there is a circuit through $e,f$ such that the component outside the
circuit containing the midpoint of $g$ has an attachment to a vertex of degree four on the circuit.
Here we subdivide $g$ at its midpoint to interpret the second conclusion.
\end{lemma}

\begin{proof}
For cubic graphs use Lemma~\ref{r10.5}. We give the reduction to that case. The graph
has no cut vertex since its maximum degree is four. For a vertex $v$ of degree four, split it into
two adjacent vertices of degree three with a pair of its old edges at each. A new cut of size at
most two would have to use the new edge, together with a bridge of $F-v$ separating the two
chosen pairs. All bridges of $F-v$ separate the same pairing, if there are any. Indeed each
of their two sides needs at least two edges to $v$, and bridge partitions cannot cross. Choose
a different pairing. The three original edges still do not form a cut, since the new edge joins
the two copies of $v$. Apply induction on the number of vertices of degree four.

Let $C$ be the resulting circuit through $e,f$, exchanging $f,g$ if necessary. If identifying
the two copies of $v$ gives a circuit after deleting the new edge, the conclusion persists. In
particular, if the circuit uses just one of the two copies, a path from the midpoint of the
missing edge to a vertex of degree four on the circuit might pass through the unused copy. In
that case stop at the first visit to this copy. After identification this gives an attachment at $v$
itself, now of degree four. In the remaining case $C$ uses both copies but misses the new edge.
It becomes two circuits $A,B$ meeting just at $v$, with $e$ on $A$. All four edges at $v$ are used. If $f$
is also on $A$, take $A$. A missing $g$ either belongs to $B$, or has an exterior component reaching
a vertex of degree four on $A$ or on $B$ by induction. A contact on $B-v$ gives access to $v$ off $A$.

Thus $f$ is on $B$. Take a path joining $A-v$ to $B-v$ with interior off both circuits, possible
since $F-v$ is connected. Use the arc from $v$ to its first end containing $e$ and the arc from its
last end to $v$ containing $f$. If $g$ was on either circuit, we either retain it or its discarded arc
gives a contact at $v$. Otherwise let $Q$ be the component off $A\cup B$ containing the midpoint of $g$.
If $Q$ attaches to both circuits we can take the joining path through that midpoint. Indeed in
$Q$ add two vertices for the attachments to $A-v$ and $B-v$, respectively. The midpoint has two
internally disjoint paths to these vertices with distinct ends, by Lemma~\ref{ext:menger}. Deleting
either target still leaves access to the other, and an internal separator would contradict $2$-connectivity in the original graph with $g$ subdivided. If $Q$ attaches to only one circuit, the
joining path avoids it. Its attachment to a vertex of degree four given by induction either
remains or belongs to a discarded arc leading to $v$. This proves the lemma.
\end{proof}

At a vertex on a path with two odd incidences, we can use an affine bijection on their
ternary coordinates for any fixed even values of the unused incidences. We say a path allows
a variation at a vertex if two such bijections of the same slope and different constants can be
chosen there independently of the rest of the path. This is automatic at a strong vertex or an
adjacent square passage, as in Section~\ref{sec13}. It is also possible at any vertex with a free even
port. For an opposite square passage choose the arc using that port at its internal vertex. Its
constant changes on reversing the port even if the other unused contribution is reversed as
well. Two independent variations at different vertices suffice for arbitrary odd values at the
ends, by addition in $\mathbb{F}_{3}$.

\begin{lemma}\label{r15.5}
In any connected induced subgraph of $J$, retain missing incidences as ports.
Prescribe odd values at two ports at distinct vertices $r,s$. There is an assignment with all other
ports even, protecting every special vertex. In particular the types at $r,s$ can be prescribed
independently even if one other port must take a specified nonzero even value.
\end{lemma}

\begin{proof}
Use an odd path from $r$ to $s$. All other incidences at path vertices are even. Components off a chosen path can be fitted by Lemma~\ref{lem:attach}, with the signs of their assignments
reversible. The final assertion will follow by negation.

Let $L$ be the union of all simple $r,s$-paths. An edge or component outside $L$ cannot attach
to two distinct vertices of $L$. Indeed adding a new edge $rs$ produces a $2$-connected subgraph on
$L$ and adding such an ear preserves $2$-connectivity. Every edge of a $2$-connected graph lies on
a circuit with the new edge. Thus each vertex of $L$ having an incidence outside $L$ other than
the two prescribed ports allows a variation when visited. This includes ports and attachments
whose signs can be reversed together by negation. Call such a vertex free. Variations from
distinct free vertices are independent.

To make the independence precise, fix an odd path visiting two vertices at which the
indicated variations are possible. Choose the assignments off this path first. At a free vertex
the component to be negated meets the union $L$ only there. It therefore changes no other
passage. A second variation supplied by a strong or adjacent passage uses the two translations
with all its even contributions fixed. With fixed bijections elsewhere, the final ternary value
for a fixed initial value has the form
\[
b+\alpha u+\beta v,\qquad\alpha,\beta\in\{1,-1\},
\]
where each of $u,v$ ranges over two distinct elements independently. This gives all of $\mathbb{F}_{3}$,
since two subsets of size two in this field always intersect after any reflection and translation.
Consequently the two odd residues themselves can be fixed when all other ports are free in
sign. If one additional even sign is prescribed, first realize any representatives of the two odd
types and then negate the entire solution if necessary. This last operation fixes a three and
may interchange the two units. Only the types are asserted in this case.

For a set in $L$ count as exits the edges leaving the set in $L$ and the prescribed ports it
contains. A set with two exits can be traversed by any route between those exits in place of
its visit on an $r,s$-path, and each of its vertices is on such a route. Indeed each vertex is on
some $r,s$-path, and any visit to the set uses both exits. A nonsingleton set of this kind has
at least two free vertices. Otherwise its boundary, including all other incidences, is at most
three for an ordinary free vertex, or at most four with a special free vertex.

Take a smallest two-exit set $B$ with at least two free vertices, allowing $V(L)$ itself. Its
exit ends are distinct and neither is free, since otherwise we can visit another free vertex and
finish. Join the ends by a new edge $e$ in place of the exits. Every vertex and edge of this graph
lies on a circuit through $e$. Suppress vertices of degree two to obtain $F$, leaving $e$ unchanged.
The exit ends are not suppressed. The graph is loopless, bridgeless and of maximum degree
four. A two-edge-cut would yield a smaller two-exit set containing an unsuppressed vertex.
Take the side away from $e$, or either side if $e$ is in the cut, restoring the subdivided edges up
to a single crossing. This side cannot be a singleton since its unsuppressed vertex has degree
at least three. Thus $F$ is $3$-edge-connected.

In this argument, if $e$ is in the cut, either side has one exit replacing an end of $e$ and one
exit along the second cut edge. If $e$ is outside the cut, the side away from it has precisely the
two cut edges as exits. In both cases these exits are counted in $L$.

No two suppressed free vertices can occur on the same edge, since a circuit through that
edge and $e$ would suffice. For two free vertices choose their corresponding edges $f,g$ in $F$,
using an incident edge for an unsuppressed free vertex. These edges may be assumed distinct,
since a common edge suffices. Suppose $e,f,g$ do not form a cut. Apply Lemma~\ref{r15.4}. A
circuit through all three gives the required route. Otherwise we have a route through one
free vertex and a vertex $v$ of degree four with an attachment to the component off the route
containing the other free vertex. Here we may already finish if both free vertices were visited.
The attachment assertion lifts on restoring the suppressed vertices, since the unused marked
edge leads to its chosen free vertex.

A strong or adjacent passage at $v$ already suffices, as $v$ differs from the free vertex. For an
opposite passage take a detour from $v$ through the other free vertex to another point of the
route. Such a detour exists by $2$-connectivity of $B$ with the new edge added. In the component
off the route add $v$ and a single target for all other attachments. As in the previous proof no
one vertex separates the other free vertex from both targets. This gives the detour, and the
new passage at $v$ is adjacent. More precisely, the two ends of the detour divide the circuit into
two arcs. Use the arc containing $e$ to close the detour. It is immaterial whether the old free
vertex is retained, since the new route contains the other free vertex and the adjacent passage
at $v$. These give two independent variations.

Thus all choices of $e,f,g$ form cuts. No free vertex can be unsuppressed, since changing its
chosen edge would give two cuts with symmetric difference of size two. For the same reason
there are just two free vertices. Removing them and $e$ leaves two sides with three outgoing
incidences each. Both are singletons by the boundary bound. Indeed the suppressed free
vertices account for all unused incidences of $B$, so that the remaining three incidences on
each side are its full boundary. Hence $B$ is a square with the two free vertices on different
paths between the exit ends. If ordinary, it is balanced. Switch it positive, using an odd
path through one free vertex and three equal even contributions at the other. The latter
contributes twice the same nonzero symbol, up to sign, to the sum along the path. It gives a
second independent choice of constant.

If one free vertex is special, use the odd path through the other. The special vertex can
fit arbitrary even values on its two edges to the path. Indeed its two other contributions can
be negated together and at most one of these two choices is excluded, since the missing lists
form at most one opposite pair. Thus an incidence at an ordinary exit end supplies the second
variation. This proves the lemma.
\end{proof}

\medskip\noindent\textbf{Transmission along unmarked pieces.}
Consider any sequence of ordinary four-port shores and rungs, with
arbitrary signed joins. From a prescribed even pair we can reach
an even pair with a nonunit on every join, except for a single
rung with equal inputs in positive coordinates. We may also start
with a three and a unit, with no exception for a nonempty sequence.
All choices within shores respect the required protections.

Indeed, call the two input types $E$ and $M'$ respectively.
An unbalanced shore permits an even output of either relative sign
from either type. For $E$, at most two opposite lists are missing,
and at fixed input the two outputs of a given relative sign cannot
both be missing. For $M'$, fix the relative sign of the output.
The three has a unit neighbour by the degree bound, or by the
nonzero constant of an opposite square arc. Negate this local
assignment if necessary to fit the prescribed unit. This fixes the
input without changing the relative output sign.

For a positive rung the output is $(-a-z,-b+z)$ from input
$(a,b)$, where $z$ is the nonzero contribution at one end of its
edge. Up to negation and row exchange the following choices suffice.
\[
\begin{array}{c|l}
(a,b)&\text{possible outputs}\\ \hline
(2,4)&(2,4),\ (3,3)\\
(2,2)&(3,5),\ (5,3)\\
(3,1)&(4,4),\ (5,3)\\
(3,3)&(2,4),\ (4,2)
\end{array}
\]
A balanced shore in positive coordinates admits these choices by
Lemma~\ref{r9.6} and can always finish with an even pair of the
required sum. An equal even input on a single rung would force
zero on its edge for an even output.

With at least two pieces, keep $E$ or $M'$ up to the last two.
These types are invariant under signed transmission. If the last
piece is unbalanced, continue the same way and finish there.
If only the penultimate one is unbalanced, choose the relative
sign giving opposite inputs at the last piece. If both are
balanced, the table permits an odd pair containing a three
between them, followed by an even output. This proves the rule.
\begin{corollary}\label{r15.6}
In a four-port shore fix a port $p$ for value three and designate two other
ports as candidates for a second three. For at least one candidate the two threes extend with
the remaining ports even and every unbalanced set of boundary four protected. A particular
even value may also be required at the fourth port. Furthermore, any two unit values at any
two ports can be fitted when both remaining ports are even and free in sign.
\end{corollary}

\begin{proof}
The assertion on the fourth port follows by negation. For a balanced shore switch
positive and use even values cancelling the sum of the two odd values, by Lemma~\ref{r9.6}.

First suppose the shore is unbalanced with no nontrivial internal two-edge-cut. Contract
its maximal proper unbalanced sets of boundary four and use the graph of Section~\ref{sec12}, allowing
no contractions. The resulting graph is $2$-connected, the four ports are at distinct vertices,
and the boundary hypotheses of Lemma~\ref{r15.5} hold on proper sets. The same exterior argument
applies here. In fact we need only the zero-prescription case off a path. Apply the proof of
that lemma to any pair of odd positions. The whole graph has two distinct free vertices even
when it contains a special vertex. In the final square case, if it is the entire graph and all four
vertices are ordinary, it may be unbalanced. This is the only new exception, and the odd ends
would have to be opposite. At least one candidate avoids it. Even in this case any two units
can be fitted, since for two given nonzero ternary coordinates one of the two slopes requires a
nonzero constant, and either nonzero constant is available by the free signs.

Suppose there is a nontrivial internal two-edge-cut. Use a candidate across it from $p$.
Both sides have two original ports and are either rungs or four-port shores, as in Section~\ref{sec14}.
Use one odd and one even link across the cut. Within each shore require protection. Any
unbalanced set of boundary four meeting both sides must use both links internally, by the
boundary bound. Indeed a single link would require two singleton parts. With both links
used, there are two remaining boundary incidences on each side and precisely one of each such
pair is even, by parity. Thus protection across the cut is automatic.

Temporarily fix the even link value. If exactly one side is a rung, choose the odd link at
the vertex opposite its prescribed three. Otherwise, when both sides are shores, either choice
of the odd link is possible. Here is the matching argument with the signs retained. With a
fixed odd residue $x$ at an original port and a fixed nonzero even contribution $u$ at the even
link, let $Y$ be the possible contributions at the odd link. The remaining even port $v$ on this
side is free. For a rung place the odd link at the end opposite $x$. In positive coordinates the
internal contribution at the end of $x$ is $-x-u$, necessarily odd, and
\[
Y=\{-x-u-2,-x-u+2\}\pmod{6}.
\]
The same formula holds on a positive shore. For a strong or adjacent passage the degree
bound gives $|Y|\ge2$ even with $v$ fixed. For an opposite passage the arc using $v$ at its inner
vertex gives two distinct constants as $v$ changes sign. Thus on both sides $|Y|\ge2$. The
transmission $y\mapsto-\sigma y$ on the odd link permutes the three odd residues, so the two sets meet
after transmission. No negation of a prescribed unit is used. Two rungs can require different
choices of the odd link, which is why the square is treated directly.

Two rung sides form a square. Choose an adjacent candidate. In the unbalanced case use
the long arc for the two odd positions. To see that both threes fit, switch the long arc positive
and give its two intervening vertices equal even contributions. Their sum is nonzero modulo
three and can be cancelled by twice a suitable nonzero even contribution on the negative short
edge. The balanced case follows from Lemma~\ref{r9.6}.

For the unit assertion first suppose a split separates the units. Use one odd link as before.
On each side fix the even link, allowing the remaining even port either sign. At least two
values for the odd link are possible, by (M), the adjacent square passage, the opposite square
arc using the free port, or the positive sum equation. For a rung choose the odd link at the
other vertex from the prescribed unit. Thus the two sides can agree. For two rungs use the
square argument. At opposite positions either nonzero constant is available on either arc. At
adjacent positions the two unused ports together have arbitrary ternary sum on the long arc.

Otherwise split repeatedly between the pair of units and the remaining pair as in Section~\ref{sec14}.
Call the end with the two units the left end. Every unbalanced set of boundary four crossing
a join is an interval of whole pieces. We shall avoid pairs of two units at every join, which
therefore suffices for protection across joins. In the first piece the left units can be fitted with
some even output. This was proved above for pieces having no nontrivial two-edge-cut, or
having one across the pairs. For a rung take the even output cancelling their sum, with odd
internal edge.

We give also a second choice in the first piece. The units can be fitted with odd output
containing a three. For a rung choose its nonzero even edge to cancel the first unit modulo
three. For a balanced bridgeless piece prescribe a three on the right
and determine the last odd output by the positive sum equation
of Lemma~\ref{r9.6}. For an unbalanced piece with no nontrivial
two-edge-cut use a linkage from the left ports to the right ports
as in Sections~\ref{sec11} and~\ref{sec12}. We explain why one of
the two affine maps can have
nonzero constant. A strong passage permits two translations of the same slope, and a strong
vertex can be included by Theorem~\ref{r12.3}. With only square children the nonzero constant on
the other path is obtained at the start of the proof of Theorem~\ref{r12.4}. Without children take a linkage minimizing the distance
between its two paths, which exists by $2$-connectivity. If the distance
exceeds one, the component containing the interior of a shortest
joining path attaches to both paths. If it has another attachment
to either path, reroute that path through the first neighbor on the
shortest joining path, ending at the other attachment. This reduces
the distance. Repeated attachment vertices can be avoided because
each vertex on a path has only one unused incidence. Otherwise the
component is port-free with just two exits, which is impossible.
Thus there is an edge between the paths. Varying its even value
changes both constants. Simultaneous negation of the chosen maps' constants is
possible by negating assignments. Hence on the path with nonzero constant the prescribed
unit can give a three. The other map accepts either unit.

If the first piece has a nontrivial two-edge-cut across the pairs, split it there. One original
unit is on each side. Take such a split with the first side minimal and use even values on both
links. On the first side fit its unit and a three with suitable even link values, using the mixed
assertions or the positive sum equation. Indeed, in the strong or adjacent case a relation of
minimum degree two has a unit adjacent to zero, and simultaneous negation fits its sign. For
an opposite passage take a nonzero arc constant of the required sign. A rung works too, since
its two original ports are at different vertices. The second side can fit the other unit with an
odd output for these fixed even links, by a bijection, the positive sum equation or the rung
equations. A boundary of size four crossing this split must include the first side in full, so is
protected by its three. Indeed the part on that side contains the two linking ends and has just
two remaining boundary incidences. If a proper part, omitting one original port would give
a bridge and omitting both would give a smaller split. In a rung both linking ends already
exhaust the side.

Use the even output and the transmission rule above on the remaining
pieces. In the sole exceptional case use the second choice in the
first piece. Any odd pair can be followed by an even pair on a
rung, since at most two of the three odd values on its internal
edge would give a zero output. The three on the join protects
the crossing intervals.
\end{proof}

The following consequence will be used whenever we have selected
an odd path and still have to fit its attachments.

\begin{lemma}[Even attachments]\label{lem:exterior}
Let every nonempty set of a graph with ports have at least three
exits. Its vertices are ordinary cubic vertices or contractions of
unmarked unbalanced four-port shores with the alternatives of
Theorem~\ref{r15.1}. Count severed ends as ports. There is a modular
assignment after expansion with all ports even, fitting one specified
nonzero even port value in each component. Every unbalanced four-boundary
within a contracted shore is protected.
\end{lemma}
\begin{proof}
Apply Lemma~\ref{lem:attach} after classification by
Theorem~\ref{r15.1}. The first two alternatives of
Lemma~\ref{r14.2} give (i) by mixed admissibility, and the
square alternative gives (ii). Negation preserves the
protections, which are required only within each contraction.
\end{proof}
%%%%%%%%%%%%%%%%%%%%%%%%%%%%%%%%%%%%%%%%%%%%%
\addtocontents{toc}{\protect\tocnext}
\addtocontents{toc}{\protect\contentsgroup{IV. Realizing the local lists}}
\section{Prescribing three even residues at a leaf}\label{sec16}
Let $W=H-x$ be a leaf with terminals $a,b,c$ and $\nu(W)\ge2$.
We fix three nonzero even residues. To apply Proposition~\ref{r7.2}
we need both parities, with few disjoint unprotected sets.
There are two ways to get control of the parity.

\begin{itemize}[leftmargin=1.6em]
\item With three disjoint unbalanced four-port shores away from
the terminals we can route a circuit through two of them. Its
local choices, together with those in its exterior, give the
protected conclusion of Corollary~\ref{r16.10} under the stated
condition on parallel links.
\item Without three disjoint unbalanced squares away from the
terminals we can instead maximize a packing of negative circuits.
Sections~\ref{sec16.7} and~\ref{sec16.8} prove
Theorem~\ref{r16.14} directly from Section~\ref{sec10}, without
the four-port induction.
\end{itemize}
The two ranges can overlap. Proposition~\ref{r17.1} explains how
to choose between the conclusions and how to bound the remaining
critical sets.

\subsection{A weighted parity in the exterior of a circuit}\label{sec16.1}
The exterior of a circuit can have several even attachments.
Changing their signs may change which parity closes the circuit.
The weighted expression below anticipates that dependence.
We use the common pair of Lemma~\ref{r15.3} when we need to
change parity with the two odd values fixed.

A solution is a nowhere-zero modular $6$-flow with all ports even and nonzero. Its parity is
the number modulo two of negative internal edges carrying odd residues. A set of boundary
four is protected if at least one of the four boundary residues belongs to $\{2,3,4\}$.

\begin{theorem}\label{r16.1}
Let $D$ be a simple signed graph, cubic counting the ports. Suppose every vertex
set containing a circuit has at least four outgoing incidences, counting the ports. Protect every
unbalanced set of boundary four. Allow one arbitrary nonzero even port prescription in each
connected component.

Both parities are available if and only if some unbalanced block is not a circuit of even
length. Otherwise the parity is the number of unbalanced blocks modulo two. If both parities
are available, then for every set $M$ of ports both values of
\[
h+\sum_{i\in M}[p_i=2]\pmod 2
\]
are available, where $h$ is the parity, $p_{i}$ is the contribution of port $i$ and the brackets denote an
indicator.
\end{theorem}

The two solutions need not have the same values on the unprescribed ports. This distinction matters when restoring a circuit. We count all edges severed by deleting a circuit as ports
of its exterior.
\begin{proof}
We first treat a single bridgeless block with no prescriptions. We shall see below how
to fit one prescription in each connected component without losing the choice of the weighted
parity. In a bridgeless block without a proper unbalanced four-boundary the unweighted
assertion follows from Theorem~\ref{r10.4}. A four-boundary consisting of the ports is automatically
protected.

For the assertion with the additional sum, first allow all even port values to vary freely.
Given a nonempty set $M$ in an unbalanced bridgeless block as above, take an unbalanced
circuit through the vertex of a port in $M$. Indeed an ear through that vertex on an unbalanced
circuit has an unbalanced completion. Set the circuit odd. Solve the exterior with free nonzero
even ports as above and give the chords arbitrary nonzero even values. The chosen port can
take either even sign, with all the other ports fixed. The ternary equations on the circuit
are solvable by unbalance, so the additional sum can be varied with no change of the binary
support.

\textbf{A four-port block with an internal split.}

Suppose a bridgeless block has four ports and a nontrivial internal two-edge-cut. Split at
such a cut with the first side minimal. Each side has two original ports, since each has at least
four outgoing incidences. A side may itself contain bridges. In that case it is a single edge,
called a rung. Indeed a bridge in the side divides its four ports into two groups, each of size
at least two because every nonempty set has boundary at least three. Each group together
with one end of the bridge gives boundary three, possible only on a singleton. If there is no
bridge, internal minimum degree two gives distinct positions and the side is a four-port shore.
Each unbalanced set of boundary four meeting both sides uses both joining edges internally
and contains the first side in full. In detail, using one joining edge would force two singleton
parts. With two joining edges, each part has two further outgoing incidences. A proper part
of the first side containing exactly one original port would give a bridge. If it contains neither,
separating the two original ports from it gives a smaller side. Thus the even original ports
already protect every crossing set.

If neither side is unbalanced there are no internal protections, so the preceding argument
applies. Otherwise use two odd joining edges. On each side use the local parity plus the
contributions of the ports of $M$ on that side. Changing sign conventions at any ports adds
only a constant to this sum. As above, the original even signs are allowed to vary.

For an unbalanced side let $R_{0},R_{1}$ be the resulting ternary relations at the odd pair. Use
all internal protections. Both relations have minimum degree at least one in both parts, and
one has minimum degree at least two. For a strong passage this follows by fixing any two
even signs and using Section~\ref{sec15}. A pair lies in both relations by Lemma~\ref{r15.3}. At an adjacent
square passage fix the good relative sign and use the long arc for degree two. The two slopes
again give a common pair. At an opposite square passage both relations have minimum degree
two. Indeed at each of its two original parities a different arc gives an affine bijection whose
constant is, up to sign, the single even contribution interior to that arc. When neither or both
ports belong to $M$, negate both to obtain two constants for each resulting parity. When just
one belongs to $M$, use the arc through the other position. First fit the required parity at the
marked port and then vary the unmarked one.

If the other side is balanced, switch it positive. Its original parity is constant by the
fixed binary port values. At odd joining contributions $x,y$ in ternary coordinates its two free
even signs $u,v$ must satisfy $u+v=-x-y$. This suffices by the positive four-port result
of Lemma~\ref{r9.6}, or by using the odd internal edge of a rung. With neither port in $M$ we can
therefore fit every pair at one parity, as needed. With one port in $M$, at either resulting parity
the relation has minimum degree two. Use the line $x+y=0$ and one parallel line obtained
from $u=v$. Their union meets any relation of minimum degree two on the unbalanced side.
With both ports in $M$ the two relations are the line $x+y=0$ and its complement. A missing
total parity would force the two unbalanced relations to lie in disjoint parts. This contradicts
their common pair or, at an opposite square, minimum degree two in both.

Suppose both sides are unbalanced. Incorporate the fixed transmissions and parity contribution of the join into the conventions. On each side call a relation of minimum degree two
high and the other low. The two high relations intersect. If the other total parity is missing,
on each side the low relation must lie in the complement of the opposite high relation. Since
it has minimum degree one and this complement is a matching, it is exactly that matching,
a permutation. Negating both even positions preserves each relation when the number of
marked ports on that side is even, and interchanges the two otherwise. In the latter case
both relations have minimum degree two, already sufficient. Thus both low permutations are
invariant under simultaneous negation and each has the form $y=\pm x$. On each side the high
relation misses the matching given by the other low relation. By Corollary~\ref{r15.6} the union on
that side contains every pair of units. If the low permutations $L_1,L_2$ differed, choose a nonzero ternary $x$ with $L_1(x)\ne L_2(x)$. Then $(x,L_2(x))$ is a pair of units missed by both relations on the first side. Hence the two low permutations agree. This would
make the high and low relations on one side disjoint. For a strong passage this contradicts
Lemma~\ref{r15.3}. At a square an opposite passage has no permutation as its whole low relation,
and the adjacent passage at the good relative sign has a common point from its two slopes.
This proves both parities.

\textbf{Contraction within a block.}

We give the reduction to an individual block. Every bridge carries an even residue by
the binary equation. No unbalanced four-boundary requiring protection can span a bridge
and have a circuit on one side. Indeed the two parts would have boundaries at least four
and three, respectively, counting the bridge twice. The same argument excludes disconnected
sets. We can therefore solve blocks independently. If some component has an odd number
of ports in $M$ and no prescription, its negation gives both values of the sum with parity. If
it has one prescription, toggle the membership of that port to change the sum by a known
constant. Since negation preserves $h$, for the unweighted assertion this step is unnecessary.
Thus assume each component has an even number of ports in $M$. Mark both severed ends
of every bridge separating an odd number of marked ports on each side. Now each block
has evenly many marks and its local sum with parity is invariant under negation. The two
terms at a bridge add to a constant depending only on its edge sign. Thus we may negate
assignments along the tree of bridges, followed by negating the entire component to fit its
one possible prescription, preserving the required sum. Consequently we need the weighted
assertion only for an unbalanced block other than a circuit of even length, with all port values
free. We can choose arbitrary solutions on the other blocks first. Balanced blocks have parity
zero and admit a solution by capping. A circuit block has no proper unbalanced subset.
This settles also the claimed necessity. In particular the argument with $M=\varnothing$ first gives
solutions on every block. Thus in the case of a component with an odd number of marks and
no prescription the solution which is to be negated exists.

Consider a remaining unbalanced bridgeless block $B$ with a proper unbalanced set of
boundary four. If $B$ has four ports it now has no nontrivial internal two-edge-cut. In the
remainder of the proof we shall obtain two solutions of opposite parities with one common list
of port values, which suffices for every choice of $M$. Contract the maximal proper unbalanced
sets of boundary four to special vertices in $K$. If $B$ has more than four ports these sets are
disjoint by submodularity. Indeed each has minimum internal degree two, so intersecting sets
share an edge and their union, of boundary at most four, cannot be all of $B$. When there are
four ports, a proper set to be contracted has at most one port. Two ports there would leave
a cut of size at most two which cannot isolate a singleton on either side, as the four positions
are distinct. The two sets therefore miss at least two ports in their union, so the same union
argument applies. Every required protection on a proper subset is internal to a contraction. A
set to be contracted is bridgeless, since an internal bridge would give two parts of boundary at
least three each, with one cyclic part of boundary at least four. Minimum internal degree two
also implies distinct terminals. Thus each contraction represents a four-port shore. The graph
$K$ is simple and bridgeless. Parallel links to an ordinary vertex violate the boundary bound,
and parallel links between contractions contradict maximality, or the absence of a nontrivial
two-edge-cut when they exhaust $B$.

Every proper nonsingleton subset of $K$ has at least four outgoing incidences, at least five
when it contains a special vertex. An ordinary proper set of boundary four is balanced. Thus
on every proper induced subgraph the proof of Lemma~\ref{r13.2}
applies with severed ends as ports. For a connected such subgraph,
take the subgraph itself as $J$ in Section~\ref{sec15.2}. Its incidence
bounds are inherited, and an unbalanced ordinary four-boundary
would have been covered by a contraction. Lemma~\ref{r15.5} therefore
allows arbitrary odd values at two distinct port vertices, leaving all
other ports even. We need neither assertion for the whole quotient.

In every passage with two odd values at a special vertex, for fixed unused even values
one can choose a ternary bijection of fixed parity. A strong passage offers a pair common to
the two parities by Lemma~\ref{r15.3}. So does an opposite square passage, or an adjacent square
passage with the good relative sign. At a vertex carrying a free port on a circuit we can vary
the constant of a chosen affine map in two ways, with the same slope and parity. This follows
directly at an ordinary vertex, by two translations in a relation of minimum degree two for a
strong or adjacent passage, and by the arc using the free port for an opposite passage.

\textbf{A cut vertex.} A cut vertex $v$ of $K$ is special, with two links to each of two components of
$K-v$. On either component we may prescribe the two odd values at the links arbitrarily by
the preceding two-port assertion. Use a mixed passage at $v$ with a common pair, giving the
links on the other side even values by the exterior assertion. This works unless $v$ is a square,
the passage is adjacent, and neither component can supply the good relative sign with its links
even. In this exceptional case the two neighbours of $v$ on either side are joined by a chain
of ordinary singleton blocks by Lemma~\ref{r13.2}. Every bridge on either side separates its two
neighbours of $v$, by bridgelessness of $K$. Thus each side is just such a chain. The two chains
have at least two vertices each by simplicity, and all their unused incidences are free ports.
Use four odd positions at $v$. Both parities occur with a protected list on the square, and the
chains fit any such list with fixed parity by their free ports. Indeed in square coordinates
with negative edge $30$ take the four odd contributions $(1,3,3,3)$. Starting on edge $30$, the
two successive residue sequences $(2,1,4,1,4)$ and $(5,4,1,4,1)$ end at the negative of their first
terms and give opposite parities.

\textbf{A special vertex without a port.} Suppose $K$ is $2$-connected and $v$ is a special vertex
of internal degree four. There is a circuit $Q$ through $v$ and at least two distinct vertices
carrying ports. To see this, choose a circuit through two port vertices $x,y$, possible since $K$
is $2$-connected, every vertex has at most two ports and there are at least four ports. If every
such circuit misses $v$, minimize the number of port vertices in the component $C$ of its exterior
containing $v$. Two disjoint paths apart from $v$ to distinct vertices on the same closed $x,y$-arc,
stopped at the first contact, suffice by a detour through $v$.

For each closed arc use only $C$ and its edges to that arc, stopping at the
first contact. If both fans fail, Lemma~\ref{ext:menger} gives respective single
separators $p,q$ other than $v$, possibly on the circuit. A fan to the whole
circuit exists by $2$-connectivity. Its ends must be on opposite open arcs,
since $x,y$ belong to both closed arcs. Its two paths therefore use distinct
separators, one each. The component $U$ of $K-\{p,q\}$ containing $v$ lies in
$C$. The tails after the separators miss $U$, since a tail from $U$ would
reach the circuit avoiding both separators.

If $U$ has no port, all its exits lead to $p,q$. Include each separator with
$j\ge3$ edges into $U$ when counting its boundary. This replaces $j$ by at
most $4-j$, so the resulting boundary has size at most four. The enlarged
set misses $x,y$ and is nonsingleton since $v$ has four distinct neighbours.
This contradicts the bound five. From a port vertex of $U$ take a fan to
$\{p,q\}$, stopping at first contact. Concatenate with the two tails
(possibly trivial) and close along an arc containing $x$ or $y$. If the new
circuit misses $v$, its exterior component at $v$ lies in $U$ and loses the
chosen port vertex, contrary to minimality.

Name two port vertices $a,b$ on $Q$. If the passage at $v$ offers a common pair, fix it and
fit the rest of $Q$ by independent variations at $a,b$. Indeed two sets of two possible constants
with nonzero coefficients sum to $\mathbb{F}_{3}$. All unused exterior data may be fixed first. This gives
both parities. It remains to obtain such a pair at an adjacent square passage. Choose the
exterior first. In using two port vertices to fit a prescribed pair at $v$, keep the parity of each of
the other passages fixed during its variation. At an opposite square vary the free port on the
chosen arc and keep this arc. At a strong or adjacent passage keep its free port unchanged
and use the two bijections within one relation.

If the two unused edges at $v$ have independent even signs, take the relative sign admitting
the short arc. The only other possibility is that they enter a single component off $Q$. Take a
path in that component joining the unused edges to give a return from $v$ to $v$. Take this return
odd and solve the remaining exterior first, with unused incidences even. Choose fixed bijections
on the return. In square coordinates with negative edge $30$ we have a list $(x,y,z,\gamma z+d)$ on
the four positions, where $x,y$ are on $Q$. Take $z=0$ and choose $(x,y)=(0,1)$ if $d=0$, or
$(0,0)$ otherwise. Just one entry of the list is nonzero modulo three. Thus all four ternary edge
coordinates of the square are nonzero, by the equations around the square. Either alternating
binary pattern is possible, giving both parities at this same pair. The boundary contains a
three, so is protected. The two variations on $Q$ again finish this case.

\textbf{All special vertices have a port.} The graph $K$ is now subcubic. Suppose first there is a
nontrivial two-edge-cut. Choose a side with a special vertex $v$. The two ends on either side are
distinct by $2$-connectivity. In the chosen side there is a path between the two ends through $v$.
Indeed adding an edge between the ends makes the side $2$-connected, allowing the two-vertex
case directly. Take the path odd, solve its exterior with even attachments, and use the free
port at $v$ for the good relative sign if necessary. The common pair at $v$ propagates by fixed
bijections to a pair of odd values at the cut. The other side accepts this pair by Lemma~\ref{r15.5},
as above. Keeping its solution fixed gives both parities.

Suppose no such cut exists. Mark the vertices carrying ports. There are at least three
of them. Indeed with only four ports all their ends are distinct by the irreducible four-port
construction, and otherwise a vertex has at most two ports. A circuit through three marks, at
least one special, suffices by the common pair and the variations at the other two. If a circuit
through three marks misses all the special vertices, detour through one by $2$-connectivity and
retain the arc containing at least two of the old marks.

We may suppose no circuit through three marks exists. Suppress the vertices of degree
two. The case of a circuit is already covered. The resulting cubic graph is loopless and
$3$-edge-connected, since a smaller cut would restore to a nontrivial cut before suppression.
Represent a suppressed mark by its edge, and an unsuppressed mark by any incident edge.
Two marks cannot be represented on the same edge since a circuit through that edge and
the edge of a third mark would suffice. Every three representing edges must form a cut by
Lemma~\ref{r10.5}. Consequently all marks were suppressed, and there are exactly three. Indeed
changing a choice, or using a fourth edge instead of the third, would give two cuts whose
symmetric difference has size two.

The cut sides each have three outgoing incidences and no ports before restoring the three
suppressed marks. Thus each is an ordinary singleton. The graph $K$ is the union of three
paths of length two with common ends. Choose a special middle vertex $v$. Use the two links
there as the odd pair, with a common pair of values by the two free ports. In $K-v$ the two
ends accept this odd pair by Lemma~\ref{r15.5} as before. This gives both parities and finishes the
proof.
\end{proof}

\begin{corollary}\label{r16.2}
Let $W=H-x$ be as at the beginning of this section. Contract the maximal
unbalanced sets of boundary four avoiding the three terminals. A turn on a circuit means a
strong passage or an adjacent square passage. Suppose a circuit $Q$ in the contracted graph
visits at least two special vertices. Delete its vertices, including all vertices of the shores it
visits, from $W$. Suppose each remaining component contains at most one original terminal
and some unbalanced block remaining is not an even circuit. Then every prescribed nonzero
even triple extends with either parity and protection of all unbalanced sets of boundary four.
\end{corollary}

\begin{proof}
Give $Q$ odd residues and all unused incidences at its vertices even residues. Fix any
even values on chords. For each pair of unused signs at a turn choose a parity offering minimum
degree two in both parts. The choice can be made the same for opposite lists, by negation. It
is therefore an affine function over $\mathbb{F}_{2}$ of the two sign bits, since it depends only on their sum.
At ordinary vertices we have affine bijections, and the parity contribution of the links of $Q$ is
constant.

With at least two turns choose any fixed arc at each opposite square passage. For fixed
exterior data these relations always close. Two relations of minimum degree two separated
by bijections give the full relation, since two subsets of size two of $\mathbb{F}_{3}$ intersect. Any further
relations used have full projections.

Otherwise there is an opposite square passage. If there is one turn, choose in its degree-two relation a bijection whose slope is the same for opposite lists. Its slope bit is again affine
in the two unused sign bits. Choose fixed arcs at all but one opposite square passage, then
choose the remaining arc to make the total slope negative. This gives a fixed point. The
parity of the last choice is affine in the unused sign bits, as the two arcs have opposite slopes
and opposite parities. In both cases the total parity is precisely a constant plus the exterior
parity and a sum of sign bits of exterior ports. Every cyclic set of the exterior has at least four
outgoing incidences by expansion to $H$. Here the marked exterior ports are determined by
the coefficients of the sign bits before an exterior solution is chosen. Each exterior component
has at most one prescribed port. The remaining port values may differ in the two solutions.
Apply Theorem~\ref{r16.1} with this set of ports. All protections are internal to one of the contracted
shores or automatic at an original terminal. This proves the assertion.
\end{proof}

\subsection{Circuits through two contracted shores}\label{sec16.2}
Let $W=H-x$ have terminals $a,b,c$, where $H$ is simple, cubic and $3$-edge-connected and
has only trivial three-edge-cuts. Contract a family of at least three pairwise disjoint four-port
shores missing the terminals, deleting the internal edges of the shores. Denote the resulting
graph by $K$, and call the new vertices special. The next statement does not require maximality
or a condition on the signatures.

\begin{lemma}\label{r16.3}
For any specified terminal $a$, there is a circuit of $K$ containing $a$, at least one
of $b,c$ and at least two distinct special vertices.
\end{lemma}

\begin{proof}
In this proof the size of a cut in $K$ counts internal edges only. Every cut of size
at most two in $K$ isolates a terminal. Indeed expand the contractions and restore $x$ on the
side of the majority of its neighbours. The graph is $2$-connected. A cut vertex would have
to be quartic, with two edges to each of two components. Both would have to be singleton
terminals, which is impossible.

For each of the pairs $a,b$ and $a,c$ take a circuit through the pair and at least one special
vertex. To see that this is possible, start with a circuit through the pair. If it misses all
special vertices, use three edge-disjoint paths from a special vertex to the circuit, stopped at
first contact. These exist by the cut bound. The three contacts are distinct and ordinary, and
two are on a common open arc between the chosen terminals. Follow the two paths back from
their contacts to a first meeting. This gives a detour whose meeting vertex is special, since
four incidences are needed at any meeting other than the original special vertex.

Suppose the required conclusion is false. Let $C$ be the chosen circuit for $a,b$, containing
just one special vertex $s$. For each special vertex $t$ outside $C$, there exists a set $U$ containing $t$ and disjoint from
$C$ such that $|\delta_{K}(U)|=3$. Indeed otherwise take four edge-disjoint paths from $t$ to $C$. Only $s$ can be
a repeated contact, at most twice. Two distinct contacts lie on one closed arc determined by
$s,a,b$. If $s$ is repeated, either some further contact lies on an arc incident with $s$, or both other
contacts are on the opposite arc. Following the two paths back as before gives a detour adding
a special vertex and retaining $s,a,b$, a contradiction. The set $U$ contains $c$, since otherwise
expansion gives a nontrivial three-edge-cut in $H$.

The analogous assertion for the other circuit, through $a,c$, gives for each special vertex
absent from it a set $V$ with $|\delta_{K}(V)|=3$, containing $b$ and missing that circuit. If some
special vertex is absent from both circuits, take $U,V$ for this same vertex. The intersection
contains that vertex and misses all terminals. Thus its cut has size at least four by expansion
to $H$. The union misses $a$ and both of its neighbours, since both circuits use both edges at $a$.
Consequently
\[
6=|\delta_{K}(U)|+|\delta_{K}(V)|\ge |\delta_{K}(U\cap V)|+|\delta_{K}(U\cup V)|\ge4+3.
\]
This is impossible. Thus every special vertex is on at least one of the two circuits, for every
choice of these circuits.

Each of the two circuits contains just one special vertex under the contrary assumption.
Their union cannot contain three special vertices. This contradiction proves the lemma.
\end{proof}

\subsection{Local calculations on a circuit}\label{sec16.3}
In $W$ contract the maximal unbalanced sets of boundary four missing all three terminals. Such
sets have internal minimum degree two, since deletion of a vertex of smaller internal degree
would leave a nontrivial set of boundary at most three. If two such sets meet, they share an
edge and their union and intersection both have boundary at least four. Hence maximality
and submodularity give disjointness. They are four-port shores by the argument above and
no two can have parallel links. Every unbalanced set requiring protection is contained in a
contracted shore, since a terminal carries a nonzero even port.

Call a circuit $Q$ in the quotient eligible if it contains at least two terminals and at least
two special vertices. Throughout the construction give all three ports their prescribed nonzero
even values. Give $Q$ odd values, and all other incidences at its vertices even values except on
explicitly specified additional paths. The exterior of $Q$, or of its union with the additional
paths, has at most one prescription. Expand all the shores off this union before applying
Theorem~\ref{r16.1}. Every cyclic set in that exterior has at least four exits. This proves existence
of the required protected assignment off the paths. Take any nonzero even values on chords.
A component without a prescription may be negated with all its attachments. A chord is
treated as a separate component for this purpose.
Choose the additional odd paths, including any return, before solving the
exterior. Fix their interior bijections before comparing the two binary
assignments at a square, so the return constant is unchanged. A square
off these paths with all four incidences even may be deleted first and
restored with all four circuit edges odd. Its ternary equation has
coefficient $\pm2$, so the four signs are free at parity one. A return
through that square instead uses its mixed relation from the start.

\begin{lemma}\label{r16.4}
Suppose a passage admits an odd pair at both parities with the rest of its data
fixed. If another passage is a turn and some ordinary vertex of $Q$ has a free even incidence
whose sign may be varied independently, then both parities are possible on $W$ with all the
required protections.
\end{lemma}

\begin{proof}
Use ternary coordinates on the odd incidences. At ordinary vertices we have affine
bijections. Denote the vertex with the free incidence by $v$. The two choices at $v$ give two
different constants with the same slope. At a strong passage or an adjacent square passage,
called a turn, we have a relation of minimum degree at least two on both sides at one parity. It
contains an affine bijection. Indeed the missing pairs form a partial matching, which extends
to a permutation, and all permutations of $\mathbb{F}_{3}$ are affine. At an opposite square passage each
arc gives an affine bijection of fixed parity.

If one passage has a pair common to both parities and a different passage is a turn, fix the
common pair. Take fixed bijections elsewhere, apart from the turn and the choice at $v$. The
two arcs from the first passage to the turn determine the two entries there. One entry is fixed
and the other has two choices by varying this incidence at $v$. Hence the turn can be fitted.
Now change only the parity at the common pair. A strong passage always offers such a pair.
So does an opposite square passage since its two lines have different slopes.
\end{proof}

\textbf{A return at a square.} Suppose the two unused edges at a square $s$ enter the same component
off $Q$. Join them by a simple path there, and take this return from $s$ to $s$ odd, giving all its
unused incidences even values. Solve the remaining exterior as before. Any terminal on the
return has its prescribed even port. Fix bijections along the return, so that its two odd
contributions at $s$ are related by $w=\gamma z+d$, with $\gamma=\pm1$.

We record the small square calculation. Number the positions $0,1,2,3$, switching all edges
positive except $30$. For adjacent and opposite passages respectively take the lists
\[
r=(x,y,z,w)\quad\text{and}\quad r=(x,z,y,w).
\]
Here $x,y$ are the coordinates on $Q$. Let $k=-\sum_i r_{i}$ in $\mathbb{F}_{3}$. The four successive ternary edge
values starting at $30$ are
\[
k,\qquad k-r_{0},\qquad k-r_{0}-r_{1},\qquad k-r_{0}-r_{1}-r_{2}.
\]
The even edges are either the first and third or the second and fourth, and both must have
nonzero ternary value. This gives the two parities. Require also some $r_{i}=0$ to protect the
square. Fixed changes in the conventions for the labels do not affect the two conclusions
below.

For adjacent positions take $z=0$ and $(x,y)=(0,1)$ if $d=0$,
$(0,0)$ otherwise. Exactly one ternary entry is nonzero, so all
four edge coordinates are nonzero. We will also use a stronger
observation when $\gamma=1$. Each parity admits at least four
pairs. For the first and third edges take $z=d$ and any of the
four axial pairs, giving edge values $-x-y,x+y$. For the second
and fourth we need $x-y+z-d\ne0$ and $x+y-d\ne0$. If $d=0$ use
the same four axes with $z=0$. Otherwise take any $x+y\ne d$ and
choose $z=0$ or $-d$ to satisfy the first inequality. In each case
some boundary coordinate vanishes.

For opposite positions the edge test reduces to
\[
 L\ne z+w,\qquad R\ne w-z,\qquad
 (L,R)=
 \begin{cases}
 (-(x+y),x-y)&\text{first and third edges},\\
 (x-y,x+y)&\text{second and fourth edges}.
 \end{cases}
\]
For $d=0$ take $z=w=0$. All four axial pairs work in both
parities. For $d\ne0$ use just $z=0$ or $w=0$. If $\gamma=1$,
$w-z=d$ is fixed and $z+w$ takes two distinct values. If
$\gamma=-1$, $z+w=d$ is fixed and $w-z$ takes two distinct
values. Thus in each parity we obtain the complement of a line.
The two omitted lines have different slopes. In particular, for any
fixed slope at most one intercept can fail to meet both relations.
For $d=0$ the four axial points give both nonzero intercepts for
each slope.

If the unused edges of an adjacent passage go to separate components, at most one component has a prescription. Negation in the other component gives the relative sign admitting
the short arc. The short and long arcs then have opposite slopes and opposite parities, giving
a common pair.

\textbf{Coordinates at opposite passages.} Consider a segment of $Q$ with only opposite square
passages. Orient $Q$ and fix an exterior assignment. In square coordinates as above, with
contributions $(x,u,y,v)$ and $u,v$ even, the two lines are
\[
y=-x-u,\qquad y=x-v.
\]
Indeed the complementary even pair has two nonzero ternary entries. Applying the same edge
list test forces $x+u+y=0$ on the first arc or $x-y-v=0$ on the other. The two lines
intersect at
\[
(X,Y)=\big((v-u)/2,-(u+v)/2\big).
\]
In particular each unused contribution occurs with nonzero coefficient in both coordinates and
the two coefficient columns are independent. These facts persist under all changes of sign and
order at the ports.

At the $i$th passage subtract $X_{i},Y_{i}$ from its two coordinates. The passage is now multiplication by $1$ or $-1$, with the two choices at opposite parities. On the segment to the next
passage the resulting transition is
\[
z\longmapsto\epsilon_{i}z+D_{i},\qquad D_{i}=\epsilon_{i}Y_{i}+q_{i}-X_{i+1},
\]
where $q_{i}$ is the original constant on the segment. It is a linear combination of the unused
contributions at its ordinary vertices, all coefficients nonzero. Include the edge transmissions
in these formulas.

If all passages on $Q$ are opposite, the parity for fixed exterior data is determined by the
product of all the slopes, and the two products give opposite parities. For product $-1$ the
composite has a fixed point. For product $1$ the closing condition is a signed sum of the $D_{i}$
equal to zero. All its signs except one may be chosen freely. Indeed the coefficients are the
products of the slopes following the respective terms, and the first passage can be chosen last
to fix the total product. Thus this condition is possible unless exactly one $D_{i}$ is nonzero. Two
or more nonzero summands can always be given signs summing to zero over $\mathbb{F}_{3}$.

\subsection{Two turns with all three port values prescribed}\label{sec16.4}
Two turns already give every input--output pair between them.
The problem is to change parity while keeping a compatible pair.
A third passage does this immediately. With just two passages
we shall use the attachments of an unvisited shore instead.
Retain the conventions of Section~\ref{sec16.3}. When the shore is an actual unbalanced square, use
its own cyclic order and square assignments. In this subsection suppose that $K$ has at least
three special vertices, and prescribe all three even port values.

\begin{lemma}\label{r16.5}
If an eligible circuit has two turns, both parities are possible with all protections.
\end{lemma}

\begin{proof}
If a third passage occurs, the two turns give the full relation, through any intervening
fixed bijections. At the third passage we require just a pair common to both parities. This is
immediate at a strong or opposite passage. At an adjacent square use either the good relative
sign or the return in Section~\ref{sec16.3}. In all cases the exterior has at most one prescribed port to
fit.

Suppose the assertion fails. An eligible circuit $Q$ with two turns therefore has just two
special vertices $s,t$. Let $p$ be a special vertex off it. By Corollary~\ref{r16.2} every unbalanced block
after expansion off $Q$ is an even circuit. In particular $p$ is an actual unbalanced square and no
circuit off $Q$ in $K$ goes through $p$. Indeed the four-port shore at $p$ is bridgeless and therefore
contained in a single such block. Being itself bridgeless it is the whole circuit, with four ports.
A circuit through $p$ in the exterior would enlarge this block.

The four links of $p$ now lead separately to $Q$. Call each a branch, including in it the whole
component it enters off $Q$ after deleting $p$. A direct link to $Q$ is also a branch. The branches
are disjoint off $Q,p$ and each contacts $Q$ by bridgelessness. A branch without a prescription
can be negated independently since $p$ accepts any four even contributions at fixed parity. A
single contact of a \emph{free} branch forces a direct link, since a cut of size two isolates a terminal.
A free branch with just two contacts cannot have both at the same special vertex. Indeed
the branch interior would have boundary three, so would be one ordinary vertex, contrary to
simplicity.

Choose two terminals on $Q$. The four open arcs between them and $s,t$ will be called gaps.
Choose $Q,p$ minimizing the number of vertices internal to the four branches in total. In any
gap at most one ordinary vertex can receive a branch contact. Indeed contacts from two
branches allow insertion of $p$ without losing either turn. For two successive contacts of one
branch, reroute through that branch avoiding $p$. This still retains the two turns. The discarded
open segment has no branch contact. Thus none of its vertices can rejoin any branch, while
vertices of the old branch have moved onto the circuit. This contradicts minimality.

We next exclude three local arrangements.

\noindent\hangindent=2em\hangafter=1
\makebox[2em][l]{\normalfont(1)}A free direct link from $p$ to an ordinary vertex of $Q$ gives two choices of the constant
there. At $s$ use a common pair and at $t$ use minimum degree two, as in Lemma~\ref{r16.4}.
For a common pair at an adjacent square, treat $p$ as deleted with all four incidences free.
The two unused edges of the adjacent square are then either independently adjustable
in relative sign, or give a return avoiding $p$. The one possible exterior prescription never
prevents the former choice in separate components. The direct link remains free.

\noindent\hangindent=2em\hangafter=1
\makebox[2em][l]{\normalfont(2)}A free direct link to an adjacent turn, say $s$, also suffices. Use a common pair at $t$ by the
preceding argument. At $s$ the long arc with a choice of this unused sign gives the full
relation at a fixed parity. Indeed, with contributions $(x,y,u,v)$ as in Section~\ref{sec16.3}, the
only exclusion on the long arc is $x-y-u-v=0$, from the short even edge. Changing
either $u$ or $v$ removes this exclusion.

\noindent\hangindent=2em\hangafter=1
\makebox[2em][l]{\normalfont(3)}Suppose the two unused edges at an adjacent turn $s$ are contacts of branches opposite
at $p$. Use a return at $s$ through $p$, all its edges odd. Choose the arc at $p$ so that the
return equation is $w=z+d$. This is possible by the opposite slopes, fixing all remaining
bijections. The adjacent calculation in Section~\ref{sec16.3}
gives at least four pairs in each parity. The degree-two relation at $t$,
transported to $s$, misses at most three pairs. Thus both parities are attained. Here it is
essential that the coefficient of $z$ is one in the coordinates of the adjacent square. After
all other transmissions on the return have been fixed, the two arcs at $p$ have opposite
slopes, so exactly one of them gives this coefficient. Use that arc in both comparisons.

We finish by counting the contacts. Distinguish one of the four branches, taking the one
carrying a prescription if there is such a branch. All other branches are free. Use one position
in each open gap and the two unused positions at each of $s,t$. Each of the eight positions
receives at most one contact. Each of the four branches occurs. By the preceding exclusions,
a free branch occurring just once meets a strong vertex, and at most one such branch meets
each strong vertex.

Suppose an open gap has a contact at $z$ and both unused positions at an end $s$ of this gap
have contacts. All three contacts must be from the same branch. Indeed, if $s$ is strong, joining
different branches at $s,z$ through $p$ would retain both turns. If $s$ is an adjacent square, one
of its two unused positions keeps the passage adjacent on replacing the edge into this gap. Its
contact must belong to the branch at $z$. The other position, if used by a different branch,
would make $s$ opposite. But the two branches at $s$ cannot be opposite at $p$ by (3). Thus the
insertion of $p$ would give a turn at $p$ as well as the retained turn at $t$. In each case the new
circuit would retain both chosen terminals and have three special vertices and at least two
turns, a contradiction. The same argument applies at $t$.

Suppose first that every free branch occurs at least twice. At least seven positions are
occupied. If all four positions at $s,t$ are occupied, each of $s,t$ is incident with a nonempty
open gap. By the preceding paragraph the positions at either vertex and all contacts in the
gaps incident with it belong to one branch. At most one gap is incident with neither $s$ nor
$t$, giving at most three branches in all. Otherwise all four gaps are occupied and one of $s,t$
has two contacts. These contacts and those in its two incident gaps give one branch with at
least four occurrences. The other three branches need at least five further positions, which is
impossible.

Suppose exactly one free branch occurs just once, say at $s$. Both open gaps incident with
$s$ are empty, since $s$ is strong and a contact there would allow insertion of $p$ retaining both
turns. At most six positions are occupied, and the four branches need at least $1+1+2+2=6$.
Hence both positions at $t$ and at least one gap incident with $t$ are occupied. This gives three
contacts of the same branch, contrary to equality in the count.

Finally, if two free branches occur just once, they meet distinct strong vertices $s,t$. All gaps
incident with either are empty. Since at least five positions are needed, one gap is incident
with neither. Thus $s,t$ are consecutive among the four marked vertices. Join the two distinct
single contacts through $p$, replacing the segment between $s,t$ in their common gap. This
retains both turns and again gives the contradiction.

\end{proof}

\subsection{One turn and two opposite passages}\label{sec16.5}
Continue with the same hypotheses and all three even values prescribed. We first give a
calculation also useful when there is no turn.

\begin{lemma}\label{r16.6}
Let $u,v$ be consecutive opposite square passages on an eligible circuit $Q$. If two
different components off $Q$, including chords, meet both $u,v$, then both parities are possible.
\end{lemma}

\begin{proof}
Take a path from $u$ to $v$ through each component. Use odd edges on the two paths
and the circuit, with the unused incidences at all their vertices even. Fit the exterior and
choose fixed bijections everywhere except at $u,v$. Their four positions are all odd.

The two arcs of $Q$ and the two additional paths give four independent bijections between
the ternary coordinates at $u$ and those at $v$, in some order. On each path the chosen bijections
have fixed parity contribution. We use the following two observations on a square with all
four ports odd.

First, if exactly one ternary coordinate is nonzero, both parities occur, since all four edge
coordinates in Section~\ref{sec16.3} are nonzero. Second, for any four ternary coordinates we can
change exactly one of them to obtain a protected list admitting at least one parity. Indeed, if
at most two are nonzero, insert, negate or remove a nonzero entry so as to leave exactly one.
If just three are nonzero, number the zero position $0$ and switch the edges positive except $30$.
Negate one nonzero entry so that the three are not all equal. Then $k=-\sum_i r_i\ne0$. The first
two edge coordinates are both $k$, and the last two differ, so one pair of opposite edges has
nonzero coordinates. Finally, if all four are nonzero, some square edge $ij$ satisfies $r_{j}\ne\sigma(ij)r_{i}$,
by unbalance. Change an entry distinct from $i,j$ to zero. Number and switch as before. The
three remaining entries are already not all equal since $ij$ is now positive. The same argument
applies.

At $v$ consider the image of the all-zero ternary list at $u$. By the second observation some
list differing from it in exactly one coordinate is feasible at $v$. Its preimage at $u$ has just
one nonzero coordinate. Fix the assignment at $v$ and use the first observation at $u$ to obtain
both parities. Both lists have a ternary zero, so both squares are protected. In this argument
the order of attachment of the four paths is immaterial. The induced map consists of a
permutation of the positions followed by a bijection in each position. Thus it preserves the
number of coordinates in which any two lists differ.

\end{proof}

\begin{lemma}\label{r16.7}
If an eligible circuit contains at least three special vertices and a turn, both
parities are possible.
\end{lemma}

\begin{proof}
Suppose a prescribed parity is missing. By Lemma~\ref{r16.5}, no eligible circuit has two
turns. Let $Q$ be an eligible circuit with one turn $s$ and at least two other passages, all opposite.
No opposite passage has both unused edges in the same component off $Q$. Otherwise use the
odd return there. In either parity Section~\ref{sec16.3} gives at
least four points, so both relations meet the transported
degree-two relation at $s$.

Let $u,v$ be two consecutive opposite passages and $A$ their intervening segment. The
complementary arc $B$ contains $s$. The shift $D$ on $A$ in the coordinates of Section~\ref{sec16.3} must
vanish for every exterior assignment. Indeed take a degree-two relation at $s$. Fix the other
passages except $u,v$ and choose the product of the two slopes there for the required total
parity. Reversing both slopes preserves that parity. The two bijections induced on the rest of
the circuit differ by a nonzero translation if $D\ne0$. They cannot both lie in the at most three
missing places at $s$.

Every free component $L$ on an unused edge at $u$ must therefore have a further contact
on $A$, possibly $v$. Negate $L$ to see this, since its contribution to the coordinate of $u$ on $A$ is
nonzero. It must also have a further contact on $B$, again allowing $v$. Otherwise this negation
preserves $D=0$ and all the other data on $B$, except for the coordinate at $u$ there, which
changes. The same fixed slopes at $u,v$ would again give two different parallel bijections at $s$.
The assertions hold symmetrically for $v$. At least one unused edge at each end is in a free
component.

If $A$ contains no terminal or contains just one of three terminals on $Q$, a detour through
such a component from $u$ to its contact on $A$ gives a second turn. The old turn $s$ remains.
Hence every segment between successive opposite passages has at least one terminal.

\textbf{At least two terminals on} $A$\textbf{.} No component meets both $u,v$, since a path through it
together with $A$ gives two turns. Choose one free component at each end. They are distinct.
Join $u$ and $v$ through them to contacts on the interior of $B$. Take these two paths, the segment
of $B$ between their contacts and the whole of $A$. If the contacts coincide at a special vertex,
the intervening segment is empty. This circuit contains both turns and at least two terminals,
a contradiction.
\textbf{One terminal on $A$.} Exactly two terminals occur on $Q$, say $a$ on $A$ and $b$ on $B$. Orient $A$ from $u$ to $v$. Suppose free components at $u$ and $v$ each miss the other end. They are distinct. Let their contacts on the interior of $A$ be $r_u,r_v$. A contact $r_u$ before $a$ or $r_v$ after $a$ permits a detour retaining $a,b,s$ and adding a turn. Otherwise their order is $u,r_v,a,r_u,v$. Travel through the first component from $u$ to $r_u$, backwards along $A$ to $r_v$, then through the second component to $v$. Together with $B$ this gives a circuit through $a,b,s$ turning at $u,v$. Therefore some component meets both ends. Two such components are
excluded by Lemma~\ref{r16.6}. Hence exactly one component is common to
the two ends. The two remaining components cannot both be free, by the
detour just proved. Only one prescription, at $c$, is left. Thus the common
component is free, one remaining component $L$ at, say, $u$ is free, and
the other $N$ at $v$ contains $c$.

Choose a path from $v$ through $c$ to some other contact $q$ of $N$. Indeed adjoin one target for
all contacts other than $v$ and use two disjoint paths from $c$ to $v$ and the target. A separator
would contradict $2$-connectivity of $K$. If $q$ lies on $A$ the detour retaining $B$ keeps $s,b,c$ and
turns at $v$. Otherwise choose a contact $r$ of $L$ on $B$. Use the two disjoint paths from $u$ to $r$ and
from $v$ through $c$ to $q$, the intervening segment of $B$, and the whole of $A$. Again the segment
can be empty. The new circuit contains both turns and the terminals $a,c$. This proves the
lemma.
\end{proof}

\subsection{An arbitrary even list with three contracted shores}\label{sec16.6}

\begin{lemma}\label{r16.8}
If an eligible circuit contains at least three special vertices, both parities are
possible.
\end{lemma}

\begin{proof}
Suppose one parity is missing. By Lemma~\ref{r16.7}, on every such circuit $Q$ all special
passages are opposite. Take consecutive ones $u,v$ for which the intervening segment $A$ can
be discarded while retaining two terminals. Indeed some segment contains no terminal, or
there are three segments and each contains one. No component off $Q$ meeting $u$ can contact $A$
elsewhere, including $v$. Otherwise a detour gives a turn at $u$ and retains all the special vertices
and at least two terminals. The same holds at $v$. Thus the components on the unused edges
of $u$ are distinct from all those at $v$.

Suppose first the two unused edges at each end enter different components. At least three
of these four components can be negated independently. Use the shifts $D_{i}$ of Section~\ref{sec16.3}.
Each of the three negations has a nonzero effect on the shift on $A$, since its component has
only one contact on $A$ including the ends. The shift vector therefore takes all values
\[
d+\epsilon_{1}d_{1}+\epsilon_{2}d_{2}+\epsilon_{3}d_{3},\qquad\epsilon_{i}=\pm1,
\]
for three nonzero vectors $d_{i}$. Each value must have precisely one nonzero coordinate, since
otherwise both parities would be possible.

Here is a count that works for any three nonzero coefficient
vectors, even when they have no common nonzero coordinate.
Suppose each of the eight values of the vector has exactly one nonzero
coordinate. Every coordinate that is not identically zero is
nonzero at least four times. Indeed, for a nonconstant affine
form fix all signs except one with nonzero coefficient. Thus
at most two coordinates occur. If two occur, each is nonzero
exactly four times and their supports are complementary.

In either case one coordinate depends on all three signs. This is
immediate for a single coordinate. With two, take any sign having
a nonzero coefficient in one of them. Flipping it at a zero of
that coordinate changes its support indicator, hence also the
other indicator. So this sign occurs in both. After absorbing
coefficient signs the coordinate is
$a+\epsilon_1+\epsilon_2+\epsilon_3$. Before adding $a$ the
multiplicities of $0,1,-1$ are $2,3,3$. Hence it is nonzero five
or six times, contradicting both possibilities.

If the two unused edges at both $u$ and $v$ admit returns, take the two disjoint returns odd.
Fix all remaining bijections. By the opposite-position test of Section~\ref{sec16.3}, each relation at
$u,v$ in either parity contains six points or the four axial
points. The two connecting bijections permute the rows and columns.
The two sets intersect by size unless both are crosses with their
centres removed. If their centres differ in both coordinates,
the two off-diagonal intersections belong to both sets. If they
share a row or column, a third point on that line belongs to both.
This gives either parity.

Finally suppose only $u$ has a return. Take it odd, and fix the exterior data and return
bijection. Let $L$ be a free component at $v$. It is disjoint from the return component, so we
may still negate it independently. Number the passages $1,\ldots,k$ starting at $u$ and continuing
through $v$. Centre the coordinates at all passages other than $u$ as in Section~\ref{sec16.3}. At $u$ keep
the original coordinates, setting $X_{1}=Y_{1}=0$ in the formulas for $D_{i}$. Thus $D_{1}$ corresponds to
$A$.

The rest of $Q$ gives a line at $u$. For each fixed slope the constant must be the unique
exceptional one in the return test of Section~\ref{sec16.3}, since any other constant gives both parities.
For either exterior choice this forces $D_{2}=\cdots=D_{k-1}=0$. In fact reversing the two passage
slopes on either side of any one of these shifts preserves the line slope and changes its constant
unless that shift vanishes. The two possible slopes $m$ therefore give constants $D_{k}+\lambda mD_{1}$ in a
common order of the two coordinates at $u$, where $\lambda=\pm1$ accounts for the fixed first segment
transmission. The exceptional constants are unchanged by negating $L$ since the return is
unchanged. Subtract the two equations for $m=1,-1$. It follows that $D_{1}$ cannot change
under this negation. But $L$ has just one incidence on $A$, at $v$, a contradiction.
\end{proof}

\begin{theorem}\label{r16.9}
Let $H$ be simple, cubic and $3$-edge-connected with only trivial three-edge-cuts. In $W=H-x$ suppose there are at least three maximal unbalanced sets of boundary four avoiding the terminals. Every nonzero even triple extends at both parities, protecting every unbalanced set of boundary four.
\end{theorem}
\begin{corollary}\label{r16.10}
Suppose $\nu(W)\ge2$. One may instead contract any family of at least three disjoint unbalanced four-port shores missing the terminals and require protection of the unbalanced four-boundaries within those shores. The conclusion holds if no strong vertex is incident with parallel edges in the quotient. In particular parallel edges between squares are allowed.
\end{corollary}

\begin{proof}[Proof of Theorem~\ref{r16.9} and Corollary~\ref{r16.10}]
Fix the alternatives and port orders once, using actual square assignments at genuine squares. In the maximal case the quotient is simple by Section~\ref{sec16.3}. More generally a two-edge-cut isolates a terminal, and no ordinary vertex can have two links to one contracted shore, by expansion in $H$. For the exterior, expand all unvisited shores before applying Theorem~\ref{r16.1}. Thus every required set in an unvisited shore is covered by the exterior argument. Visited shores use their local protections. Thus the proof of Corollary~\ref{r16.2} works here with protection
restricted to the prescribed shores. No statement about a four-boundary
straddling two nonmaximal shores is needed.

Lemma~\ref{r16.3} supplies an eligible circuit. Lemmas~\ref{r16.5}--\ref{r16.8} apply also in the stated parallel case. In the count in Lemma~\ref{r16.5} a strong vertex cannot receive two direct links from the same square by hypothesis. The exclusion for a free branch with two contacts at a single special vertex uses simplicity only at the ordinary neighbour. Elsewhere treat an unused parallel edge as a chord and allow a return of length two. The arguments for contacts and reversal use distinct edges and permit coincident contact vertices where indicated.

Suppose one parity fails. By Lemma~\ref{r16.8} each eligible circuit $Q$ meets exactly two special vertices $s,t$. As in Lemma~\ref{r16.5} any special vertex $p$ off $Q$ is an actual square with four separate branches to $Q$. Fix two terminals on $Q$ and minimize the total number of internal branch vertices over these choices. The terminals and $s,t$ delimit four gaps. Each open gap has at most one ordinary contact. Two different branches there allow insertion of $p$, and two successive contacts from one branch give the shortening in Lemma~\ref{r16.5}. More generally, distinct vertices of one closed gap cannot receive contacts of different branches. Inserting $p$ between them would keep both terminals and both $s,t$, contradicting Lemma~\ref{r16.8}.

\emph{Counting the four gaps.} Select one contact of each branch. An ordinary contact occupies its unique gap. A special vertex with any selected contacts occupies both incident gaps and receives at most two selections. Distinct selected vertices occupy disjoint sets of gaps by the preceding observation. If $m(x)$ branches select $x$ and $I(x)$ is the set of closed gaps containing $x$, then, summing over the distinct selected contacts,
\[
4=\sum_x m(x)\le\sum_x |I(x)|\le4.
\]
Thus every selected special vertex receives two selections. This holds for \emph{every} choice. A branch selected at such a vertex cannot also contact another vertex, since replacing just its selection would leave a singly selected special vertex. Nor can an ordinary selection move to another gap, since all four are occupied. Each open gap has at most one contact, and a special vertex receiving two selections has no further free incidence. Thus every branch has exactly one contact.

A branch with just one contact is a direct link or the two-edge path through the remaining terminal $c$. Indeed otherwise its internal vertices are separated by a two-edge-cut that does not isolate a terminal. Suppose two branches meet $s$ and one goes through $c$. Insert the path from $s$ through $c,p$ and a further branch ending at $y$. If $y=t$, discard the arc containing fewer of the two chosen terminals. Otherwise discard the $s,y$-arc missing $t$ if it costs at most one terminal. In either case $c$ supplies a second terminal if needed. Failure requires $y$ to lie beyond both chosen terminals on an $s,t$-arc from $s$. At most one open gap has this property, and it cannot contain contacts from both remaining branches. This contradiction proves that a repeated contact consists of parallel direct links. At most one branch uses $c$, leaving at least three direct links. Their even signs are independent because the square at $p$ accepts any four even entries at fixed parity with all its circuit edges odd.

If $s,t$ are opposite passages, each of the three signs affects the shift vector of Section~\ref{sec16.3} with nonzero coefficient. At an ordinary contact this is the coefficient in the segment constant. At a square contact it follows from the formula for $(X,Y)$. The count for three nonzero coefficient vectors in Lemma~\ref{r16.8} gives both parities. If a turn occurs and there is an ordinary direct free link, use Lemma~\ref{r16.4}. The common pair at the other passage is obtained, if needed, by deleting $p$ first and using the relative sign or return of Section~\ref{sec16.3}.

It remains to consider a turn with no ordinary direct free link. Any ordinary contacts would occur in pairs, and at most one could use $c$. Thus both $s$ and $t$ receive two branches. Both pairs consist of parallel direct links, so $s$ and $t$ are squares by the hypothesis on parallel links. Name the turning square $s$. At $t$ first choose a common pair, arranging the relative sign of its two free even links if needed. At $s$ the long arc and the variation of a free even link give the full relation as in Lemma~\ref{r16.5}. The circuit therefore closes at either parity. This proves both statements.
\end{proof}

\subsection{When three disjoint unbalanced squares are absent}\label{sec16.7}
Here we dispense with the four-port results. We retain $H,W$ and assume $\nu(W)\ge2$. We
first record the structure of the exterior after deleting disjoint circuits. Every cut of size
at most two in $W$ isolates a terminal and has size two. Indeed in $H$ add $x$ to the side
with at least two terminals. Also $H$ has no triangle, since $|V(H)|\ge8$, so the terminals are
independent. Consequently $W$ is bridgeless and $2$-connected. In a graph obtained by deleting
a nonempty family of circuits from $W$, every nonsingleton set has at least four outgoing
incidences, counting missing incidences as ports. By a block we mean a component after
bridge deletion, possibly a singleton. For each remaining component, contract its blocks and
add a leaf for each attachment to a deleted circuit. These trees have no other leaves. Every
nonsingleton block has at least three exits in $W$, by placing $x$ on the majority side. Every
internal vertex of degree two in a tree is thus a singleton terminal.

By Theorem~\ref{r10.4} both parities are available in the exterior $D$ unless every unbalanced
block is an even circuit, when the parity is $\nu(D)$ modulo two. One nonzero even prescription
can be fitted in each component by negation. When an unbalanced circuit has been removed,
give its edges binary value one and its chords nonzero even values. The ternary equations
on the circuit are solvable for arbitrary even contributions on the other incidences, since the
closing equation has coefficient $\pm2$ over $\mathbb{F}_{3}$. Thus restoring a family of $q$ disjoint unbalanced
circuits in this way adds $q$ to the parity.

\begin{lemma}\label{r16.11}
If $W$ contains three disjoint unbalanced circuits, then some two disjoint
unbalanced circuits together contain at least one terminal.
\end{lemma}

\begin{proof}

Suppose the conclusion fails. Contract three disjoint unbalanced circuits into vertices
$u,v,w$ and discard loops, obtaining a bridgeless multigraph $G$. The three terminals are unaffected. Every two-edge-cut in $G$ still isolates a terminal, since it lifts to $W$.

Every circuit in $G$ containing a terminal and at least one of $u,v,w$ must contain all three.
Otherwise expand the circuit in $W$, choosing between the two arcs of one contracted circuit
to make the expansion unbalanced. The unused contracted circuit then gives the required
disjoint pair. Here the two attachments at a contracted circuit are at distinct vertices by
cubicity.

Each terminal lies on a circuit of $G$ containing at least one of $u,v,w$. Indeed every other
vertex has degree at most three and is not a cut vertex by bridgelessness. On a shortest path
from the terminal to $\{u,v,w\}$ there is no internal cut vertex, so its ends lie in a common
$2$-connected block in the usual vertex sense, allowing a pair of parallel edges. Take one such
circuit $C$. It contains all of $u,v,w$.

The three vertices split $C$ into three closed arcs, each with two of the vertices as ends. The
attachments of each component off $C$ lie in one closed arc, and likewise the ends of each chord.
In fact if one attachment is internal to an arc and another is outside its closure, both open arcs
between the attachments contain one of $u,v,w$. An ear between the attachments, closed on
the side retaining the chosen terminal of $C$, gives a forbidden circuit. The terminal has degree
two and is not an attachment. If the attachments are all in $\{u,v,w\}$, they cannot include
all three, since joining the ends of the arc containing that terminal again gives a forbidden
circuit.

Assign each exterior component with its attaching edges, and each chord, to an arc containing its attachments. This splits $G$ into three connected graphs meeting only at their
common ends. In each such graph $J$, with ends say $u,v$, every bridge separates $u$ and $v$, since
otherwise it is a bridge of $G$. If there is a bridge, the tree of blocks after bridge deletion is
therefore a path. Every block not containing an end has just two exits in $G$, so it is a single
terminal. A block containing an end cannot contain a terminal. Indeed in a nonsingleton such
block a shortest path from a terminal to the nearer available end has no internal cut vertex
of that block, by its degree bound and bridgelessness. Thus there is a circuit through the
terminal and that end in $J$, missing $w$. This is impossible. The same argument applies when
$J$ is bridgeless.

Consequently both edges at every terminal are bridges of the graph $J$ to which it belongs.
If two terminals are in one such graph, the two outer bridges of their segment of the block
path separate a shore containing both terminals from $u,v,w$. If two are in different graphs,
a bridge at each separates their common end from the other two ends. Each case contradicts
the fact that every two-edge-cut in $G$ isolates a single terminal.
\end{proof}

\textbf{The detour argument.} Fix $q\in\{1,2\}$ disjoint unbalanced circuits and mark one or two
terminals on them, with a mark on each circuit. Open each circuit at its marked terminals,
obtaining one path per mark. Let $D$ be the exterior. We consider families with $q$ and the
marks fixed, closed under replacing a segment between any two contacts on the same path
by a detour in its exterior, provided the new circuit is unbalanced and the same marks are
retained on the same circuits.

\begin{lemma}\label{r16.12}
Suppose all these exteriors have packing numbers of the same parity and
each unbalanced block in any exterior is an even circuit. Choose a member maximizing
$k=\nu(D)>0$. Let $B$ be an unbalanced block with at most one branch of its tree leading to
another unbalanced block. Label a contact of a path with $B$ or a branch of $B$ containing no
other unbalanced block by the corresponding vertex of $B$. No path contains three distinct labels.
\end{lemma}

\begin{proof}
An unbalanced block $B$ is an end if at most one branch at $B$ in its tree contains
another unbalanced block. Include in $T$ the block $B$ and all branches at it containing no
unbalanced block. Label each contact of $T$ on the chosen circuits by the vertex of $B$ from
which it is reached. Each vertex of $B$ supplies a label except for vertices carrying terminals
and the possible exit to the excluded branch. In fact every branch without another unbalanced
block reaches a deleted circuit by bridgelessness. No opening position is a contact.

Two consecutive contacts of $T$ on one path with different labels allow a detour along their
attachment paths and one arc of $B$. Choose the arc making the changed circuit unbalanced.
The exterior retains the other $k-1$ unbalanced blocks, so by parity and maximality again has
packing number $k$. Let $I$ be the discarded open interval. The $k-1$
retained circuits already occupy distinct blocks, since all unbalanced
blocks of the new exterior are circuits. The additional unbalanced
circuit $N$ avoids $T$. Indeed the remainder of $T$ is balanced,
has no edge to $I$ by consecutivity, and has at most one edge to
$D-T$. No circuit can cross this last edge. Since the only
unbalanced circuits of $D-T$ are the retained ones, $N$ meets $I$.

Suppose three labels occur at $u,v,w$ in this order on a path,
all distinct. In each of $[u,v]$ and $[v,w]$ choose consecutive
contacts with unlike labels. The two separate detours give
distinct new circuits. Each avoids $T$ and meets the old chosen
circuits only in its own discarded open interval. Now detour
directly from $u$ to $w$. Both new circuits survive in this
one exterior, as do the $k-1$ retained circuits. They are
disjoint because every unbalanced block there is a circuit.
This contradicts maximality.
\end{proof}

\subsection{The packing number of a maximizing exterior}\label{sec16.8}
Cover two \emph{designated} terminals $a,b$ by one unbalanced
circuit through both or by two disjoint unbalanced circuits,
one through each. Let $q$ be the number of chosen circuits and
$D$ the graph left after deleting them. We maximize
\[
                 q+\nu(D)
\]
over both choices of $q$ and all designated pairs. This counts
the chosen circuits together with a maximum packing in their
exterior. We shall use the missing parity twice. It restricts
the blocks of \emph{every} exterior, and it prevents a detour
from a maximum from decreasing this count by just one.

\begin{lemma}\label{r16.13}
Suppose there are no three pairwise vertex-disjoint unbalanced squares missing
the terminals. Suppose some fixed even list misses one parity. Then
\emph{every} family maximizing $q+\nu(D)$ over all choices of the designated
pair has $\nu(D)=0$.
\end{lemma}

\begin{proof}
\proofstage{What holds for every family.}
At most one prescribed terminal lies outside. By
Theorem~\ref{r10.4} and the restoration in Section~\ref{sec16.7},
every unbalanced block of $D$ is an even circuit. Otherwise both
parities would extend. The available parity is $q+\nu(D)$ modulo
two, independent of the family. In particular no unbalanced circuit
of $D$ has an ear in $D$. Such an ear lies in the same block and
gives degree three at its ends.

\proofstage{What maximality adds.}
Fix any maximizing family with $k=\nu(D)>0$. Opening its circuits
at $a,b$ gives two paths $P_1,P_2$. For these marks and this $q$
the exterior packing number is maximal, so Lemma~\ref{r16.12}
bounds the number of labels at an end unbalanced block $B$ by
two per path. Only the branch towards another unbalanced block
and the third terminal $c$ can prevent a vertex from supplying a label. Hence
\[
 |V(B)|\le 4+\mathbf 1_{\{k\ge 2\}}+\mathbf 1_{\{c\in B\}} .
\]
Thus $B$ is a square if $c\notin B$ or $k=1$, since its length
is even and at least four. In either case it supplies at least
three labels.

\proofstage{At least two exterior circuits.} Suppose $k=\nu(D)\ge2$. The terminal $c$ cannot be on an unbalanced block $C$ of $D$. Indeed
choose an end $B$ different from $C$, so that all the routes giving labels at $B$ avoid $C$. For $q=1$,
designate the old circuit through $a$ and the new one $C$ through $c$. This gives a maximizing
family since the other $k-1$ unbalanced blocks survive. The block $B$ is still an end. Its three
or more original labels now all occur on the old circuit opened only at $a$, a contradiction.
For $q=2$, at least two labels at $B$ occur on one of the chosen circuits $A$. Replace $A$ in the
designated pair by $C$. In the new exterior the two labels give
an ear of $A$ through $B$, contradicting the first paragraph.

There are at least two ends $B,F$, both squares missing all terminals. Make a single detour
at $B$ using consecutive contacts of different labels on one path, possible since there are at
least three labels in total. This gives another maximizing family with the same $q,k$. The
one new unbalanced circuit avoids $B$ by the consecutive contact argument of Lemma~\ref{r16.12}.
Hence every unbalanced circuit in the new exterior avoids $B$. There are again at least two
ends, each a square missing the terminals by the preceding paragraph. One is different from
$F$ and disjoint from it, since $F$ survives in the new exterior. Together with $B,F$ this gives
three disjoint unbalanced squares, a contradiction.

\proofstage{One exterior circuit.}
Let $k=1$. The unique unbalanced block $B$ is a square. If it
contains $c$, detour between consecutive unlike labels on one
path. The exterior still has packing number one. Its unique
unbalanced circuit is again a square and misses the old $B$
by Lemma~\ref{r16.12}. Replacing the family by this one if
necessary, we may assume $c\notin B$.

Let $T$ be the component of $D$ containing $B$. All four labels occur.
Each path therefore has two labels, with none shared. Choose consecutive
contacts $u_i,v_i$ of different labels on each $P_i$, and let $I_i$
denote the open interval between them. The four attachment paths are
disjoint, since different labels belong to different branches at $B$.
Detouring on $P_i$ alone gives another maximizing family with the
same $q$ and a unique exterior unbalanced circuit $N_i$. The preceding
length bound applies again. Thus $N_i$ is a square and, by the
consecutive-contact argument,
\[
 V(N_i)\subseteq I_i\cup (V(D)\setminus V(T)),\qquad
 V(N_i)\cap I_i\ne\varnothing .
\]

\proofstage{The two squares in the same exterior.}
So far $N_1,N_2$ belong to different exteriors. To prove they
are disjoint we make a third deletion. Remove both path segments
between the contacts but retain their endpoints. Complete the
remaining paths by the four routes to $B$ and a perfect matching
of $B$. Switching between the two matchings multiplies the product
of circuit signs by the sign of $B$. Choose the negative product. If two
circuits result, each uses one of the matching edges, and the two unused square edges join
them. Thus there is one unbalanced circuit and possibly a balanced circuit with two free links
to the unbalanced one. The latter links supply two independent nonzero even summands for
the ternary equation on the balanced circuit. Solve on the unbalanced circuit last. Since both
designated terminals are retained, at most one prescription lies off these
circuits. Neither unused link meets the exterior $D^{\ast}$. If it admitted
both parities, the restoration just described would add one to each and
give both parities on $W$. Thus every unbalanced block of $D^{\ast}$ is
an even circuit by Theorem~\ref{r10.4}. This argument does not require the
simultaneous change to be an admissible maximizing family.

By the above inclusions, both $N_1$ and $N_2$ lie in $D^\ast$. Only $N_1$
meets $I_1$, so they are distinct. They must now be disjoint, since
each unbalanced block of this \emph{same} exterior is a single circuit.
Neither square contains $a$ or $b$. If both missed $c$, then
$B,N_1,N_2$ would contradict the hypothesis. Relabel so that
$c\in N_2$. We finish according to the original value of $q$.

\emph{One original circuit.} The maximum is two. If the simultaneous
change gives one circuit, it is unbalanced, contains $a,b$, and leaves
$N_1,N_2$ outside, giving at least three. If it gives two circuits, each
closes one of the two retained paths, one through $a$ and one through $b$.
Take the unbalanced one and $N_2$, designating its old terminal and $c$.
They leave $N_1$ outside, again giving at least three.

\keepstart{13}
\noindent\begin{minipage}{\linewidth}
\centering
\begin{tikzpicture}[x=1cm,y=1cm,line cap=round,font=\small]
\coordinate (X) at (0,0); \coordinate (Y) at (5,0);
\coordinate (U) at (1,1.15); \coordinate (V) at (4,1.15);
\coordinate (B) at (2.5,1.84);
\draw[sectionink,line width=.85pt] (X) .. controls (1,.55) and (4,.55) .. (Y)
 .. controls (4,-.55) and (1,-.55) .. (X);
\node at (2.5,0) {$B$};
\draw[accentink,line width=1.6pt] (X)--(U) .. controls (1.52,1.58) and (2,1.84) .. (B)
 .. controls (3,1.84) and (3.48,1.58) .. (V)--(Y);
\draw[gray,line width=.58pt] (U) .. controls (1.9,.68) and (3.1,.68) .. (V);
\foreach \p in {X,Y,U,V,B} {\fill[sectionink] (\p) circle (1.65pt);}
\node[above] at (B) {$b$};\node[above left] at (U) {$u_2$};
\node[above right] at (V) {$v_2$};\node[above,inner sep=1pt] at (2.5,.81) {$I_2$};
\node[anchor=west,align=left,text width=.45\linewidth,inner sep=0pt] at (5.55,.9)
{The heavy path is the ear after $A_2$ is replaced by $N_2$.
Of the two arcs of $A_2$, only the thin one can meet $N_2$.
The two ends on $B$ need not be adjacent.};
\end{tikzpicture}
\end{minipage}\par\smallskip
\emph{Two original circuits.} Let $A_i$ denote the original circuit
opened to give $P_i$, with $a$ on $A_1$ and $b$ on $A_2$. Replace
$A_2$ by $N_2$, designating $a,c$. This is a valid family because
$N_2$ misses $A_1$. In its exterior, $B$ has an ear. Take the two
attachment paths from distinct vertices of $B$ to $u_2,v_2$ and the
$u_2,v_2$-arc of $A_2$ through $b$. The attachment paths lie in $T$
apart from their contacts, and the arc misses $I_2$. Thus their union
avoids $A_1\cup N_2$ and meets $B$ only at its ends. This is
the forbidden ear from the first paragraph. No maximality of
the replacement family is needed.
\end{proof}

\begin{theorem}\label{r16.14}
Suppose $\nu(W)\ge2$ and no three disjoint unbalanced squares miss the
terminals. Then every prescription of three nonzero even residues on $W$ extends to nowhere-zero modular $6$-flows of both parities.
\end{theorem}

\begin{proof}
Fix a list missing one parity. \emph{We show that the maximum above is one.} First some unbalanced circuit contains two terminals.
Suppress the three terminals and mark the three resulting edges. The cubic graph so obtained
is $3$-edge-connected, since in $W$ only terminal cuts have size at most two. The three edges are
not a cut. Otherwise one side has at least two vertices and would give a nontrivial three-edge-cut of $H$ with all terminals on the other side. By Lemma~\ref{r10.5} there is a circuit through the
three terminals. If it is balanced, switch it positive and take a negative ear, possibly a chord.
Indeed, a negative edge joining vertices of the circuit already suffices. For any unbalanced
component outside, two vertex-disjoint paths from an unbalanced circuit there to the given
circuit yield two ears of opposite signs. If all components outside are balanced, switch each
positive. Unless two attachments of one component have opposite signs, one switch of the
entire component makes its attachments positive as well. Doing this for each component
contradicts unbalance of $W$. This proves existence of the required ear. One of the two
unbalanced completions contains at least two terminals. Among the families of Lemma~\ref{r16.13}
let $r$ be the maximum of $q+\nu(D)$. The lemma gives $r\le2$, and all
families have the same parity of this sum. If $r=2$, the single circuit
just found has a positive even sum at most two. It therefore maximizes
the sum with $\nu(D)=1$, contrary to the lemma. Thus $r=1$, parity one
is available, and no disjoint pair of unbalanced circuits covers two terminals.
Indeed, terminals on different circuits would give $q=2$, while two
on one circuit would give $q=1$ with a further circuit outside.

Some disjoint pair covers one terminal. For $\nu(W)\ge3$ use Lemma~\ref{r16.11}. For $\nu(W)=2$
take a disjoint pair. If neither member contains a terminal, the exterior is balanced. Some
component contains two terminals, as otherwise we already have parity zero. Colour each
added leaf in its tree by the circuit it meets. If a terminal lies in a nonsingleton block, two
of its at least three exits lead to leaves of one colour. Join them through the terminal by
$2$-connectivity. If both terminal blocks are singletons, extend the path between them to a leaf
at either end. If the colours differ, an internal node on the path has a third exit. Otherwise
there would be adjacent terminals. Continuing this exit to a leaf gives a pair of leaves of the
same colour with a terminal between them. In each case the ear so obtained has an unbalanced
completion on the corresponding circuit, preserving the other circuit.

\proofstage{Separating the remaining terminals.} Choose $a$ among the terminals covered by such pairs. For the separation argument we
allow the names of the terminals to be permuted. Let $A$ be any unbalanced circuit containing
a terminal $a$ and with unbalanced exterior $D$. Neither of the other terminals $b,c$ is in an
unbalanced block of $D$, since an unbalanced circuit can be taken through any specified vertex
of a $2$-connected unbalanced graph. We recall two restrictions on the trees of $D$.

\noindent\hangindent=2em\hangafter=1
\makebox[2em][l]{\normalfont(1)}No ear on $A$ through $b,c$ misses an unbalanced circuit of $D$. One completion would be
unbalanced.

\noindent\hangindent=2em\hangafter=1
\makebox[2em][l]{\normalfont(2)}No leaf-to-leaf path through a terminal block and an unbalanced block misses another
unbalanced block. Expand through a terminal in the first block and choose the sign in
the second so that the completion on the arc containing $a$ is unbalanced. Either sign
between distinct exits of an unbalanced block is available by joining them disjointly to
an unbalanced circuit and using either arc.

If $b,c$ are in different components, parity one in $D$ would suffice by independent negations.
It follows that the unbalanced blocks are even circuits and their number is positive and even.
We prove that $b,c$ must always be in different components.

Suppose they belong to one tree. If there are two or more unbalanced blocks and at least
one in this tree, then by (2) a leaf-to-leaf path from a terminal block through an unbalanced
block contains them all. There cannot be two on the same side of the terminal block, since
the nearer one has a third exit. Thus there are just two, and each terminal block lies between
them. No internal node of this segment has a third exit, by (2) again. The only internal nodes
are therefore the two singleton terminals and they would be adjacent.

If no unbalanced block is in the tree, distinct terminal blocks immediately give an ear
forbidden by (1). For a common block take a circuit $S$ through $b,c$ in that block. There are
three disjoint paths from $S$ to $A$, by the cut bound in $W$ and cubicity. Two start on the same
open arc between $b,c$. With the complementary arc they again give an ear forbidden by (1).

Consequently there is just one unbalanced block $U$. If the terminal block path passes
through $U$, let $r,s$ be the two positions of the exits there. They are distinct by the internal
minimum degree two of $U$. Each $r$--$s$ path in $U$ extends to an ear on $A$ through $b,c$. Indeed
extend the terminal block path in both directions to attachments on $A$, passing through the
indicated terminal in each nonsingleton terminal block by $2$-connectivity. The two extensions
are disjoint off $U$ and have distinct ends on $A$ by cubicity. Thus (1) implies that every $r$--$s$
path in $U$ meets every unbalanced circuit in $U$. Propagate from the terminals towards $U$,
fitting one prescription at each balanced block by negation. Use Lemma~\ref{r10.6} on $U$ to fit the
two incoming prescriptions with parity one. If instead the path has any nonsingleton block
and misses $U$, work towards such a block and use Lemma~\ref{r10.1} there after switching it positive.
The block has at least four ports including all severed incidences, so both prescriptions can be
fitted. This includes the case of a common terminal block. Work outwards on all remaining
branches. The block $U$ with one incoming prescription admits parity one by the residual
parity criterion. Both alternatives give parity one in $D$, a contradiction.

There remains a path of singleton blocks $b=w_{0},w_{1},\ldots,w_{m},w_{m+1}=c$ with $m\ge1$. By (1)
an end branch, say at $b$, leads to $U$, and $b$ is adjacent to $U$. Any intervening node would have
a third exit, giving an ear through $b,c$ missing $U$. Use the further exits at $w_{1},c$ to obtain an
ear containing $w_{1},\ldots,c$ and avoiding $U$. Its unbalanced completion $A^{\prime}$ contains $c$ and misses
$a$, by the disjoint pair restriction. Off $A^{\prime}$ the terminal $b$ has only its edge to the unbalanced
block $U'$ containing $U$, which may have grown. If $a,b$ are together,
their path contains $U'$, a case already settled. If they are separate,
the positive even count gives another unbalanced block $V$. At $U'$
exclude the exit towards $b$ and the exit towards $V$ if it is in the
same tree. At least one exit remains. Continue from the leaf of $bw_1$
through $b,U'$ along this exit to a leaf. This contradicts (2) and proves
the separation assertion also for $m=1$.

\proofstage{The last detour.} We can now apply Lemma~\ref{r16.12} with $q=1$ and a single marked terminal $a$, over all unbalanced circuits containing $a$. Whenever its exterior is unbalanced, the preceding separation
gives even packing number and only even circuits as unbalanced blocks. Balanced exteriors
also meet these requirements. At least one exterior is unbalanced, by our choice of $a$. At an
end unbalanced block no vertex can be a terminal, since this would give a disjoint pair covering
two terminals. The circuit has length at least four and at most one branch is excluded, so at
least three distinct labels occur on the one path. This contradicts Lemma~\ref{r16.12} and proves
the theorem.
\end{proof}

%%%%%%%%%%%%%%%%%%%%%%%%%%%%%%%%%%%%%%%%%%%%%
\section{The even assertion at a leaf}\label{sec17}
There is a useful distinction here. The two parities need
only a bound on the number of critical sets. Complete protection
is required at just one parity, and can be obtained independently
by deleting a terminal. This lets us choose the contractions for
the first task without having to solve the second at the same time.
\begin{proposition}\label{r17.1}
Let $W=H-x$ be a leaf with $\nu(W)\ge2$. Each nonzero even triple admits modular extensions of both parities with $\beta\le2$. At one of these parities one may take $\beta=0$.
\end{proposition}
\begin{proof}
By Theorem~\ref{r15.1} and Corollary~\ref{r15.2}, the shore obtained by deleting a terminal satisfies one of the hypotheses of Lemma~\ref{r8.1}. Thus we can obtain $\beta=0$ at one parity. It remains to bound $\beta$ at both parities, replacing one extension by the one just obtained if necessary. Let $T$ be the three terminals, and let $\mathcal U$ consist of the unbalanced subsets of $W-T$ with four exits. Every critical set is in $\mathcal U$. Each member is connected by the exit bound. Its internal minimum degree is two, since removing a vertex of smaller degree leaves a nonsingleton set with at most three exits. A bridge would give two nonsingleton sides with just six exits between them. Thus these are four-port shores.

If there is no disjoint nonadjacent triple in $\mathcal U$, the bound on $\beta$ is automatic. Apply Theorem~\ref{r16.14} if there are no three disjoint negative squares missing $T$. Otherwise contract three such squares, using their actual cyclic orders, and apply Corollary~\ref{r16.10}.

Suppose now that $Y_1,Y_2,Y_3$ form such a triple. We find at most two vertices outside their union meeting every member containing at least two of them. For each pair $i,j$ let $D_{ij}$ be the intersection of all members containing $Y_i\cup Y_j$, when any exist. Submodularity gives boundary four for each successive intersection and union, as each contains $Y_i$ and misses $T$. Hence $D_{ij}\in\mathcal U$ and connectivity gives a vertex outside the three $Y_i$.

Two vertices suffice unless all three $D_{ij}$ exist and no two share an outside vertex. In this last case $D_{ij}\cap D_{ik}$ is connected by the same argument. It lies in the union of three nonadjacent sets and contains $Y_i$, so it equals $Y_i$. Consequently the sets $B_{ij}=D_{ij}-(Y_i\cup Y_j)$ are nonempty, disjoint from one another and from all $Y_i$. With $m_{ij}$ edges from $B_{ij}$ to $Y_i\cup Y_j$ we have
\[
4=8+d_H(B_{ij})-2m_{ij}.
\]
Thus $m_{ij}\ge4$. The three $Y_i$ have just twelve exits in total, forcing equality and $d_H(B_{ij})=4$ for every pair. All six sets together have no exit, contradicting connectivity since $x$ is outside.

Let $P$ be the resulting set of at most two vertices. Contract the maximal members of $\mathcal U$ missing $P$. Two intersecting members share an edge by cubicity and the internal minimum degree, so their union also has boundary four by submodularity. Thus the maximal members are disjoint. Each $Y_i$ lies in a different one. Two links to an ordinary vertex would give a nontrivial cut of size at most three by adjoining that vertex. Two links between contracted shores would merge them into a larger member missing $P$. Hence the quotient is simple. Corollary~\ref{r16.10} now gives both parities, protecting every member missing $P$. Each critical set meets $P$, proving the bound.
\end{proof}

\begin{theorem}\label{r17.2}
Every leaf has the replacement in (L)(i) or satisfies (7) for every even triple.
\end{theorem}
\begin{proof}
If switching leaves at most one negative edge, use Theorem~\ref{r9.14}. If no such switching exists and $\nu(W)=1$, Proposition~\ref{r9.17} gives a replacement in the exceptional case and otherwise every signed permutation of $(2,2,2)$ and $(2,2,4)$. These include the unchanged list and every single change. For $\nu(W)\ge2$ combine Propositions~\ref{r17.1} and \ref{r7.2}.
\end{proof}

%%%%%%%%%%%%%%%%%%%%%%%%%%%%%%%%%%%%%%%%%%%%%
\section{A three and a second odd value at a leaf}\label{sec18}
We need mixed prescriptions on the leaves through which the odd edges pass. The prescribed
three allows us to leave one possible unit terminal outside the protection argument. No
prescribed parity is needed in the modular assertion.

Let $H$ be simple, cubic and $3$-edge-connected, with every three-edge-cut trivial. Let $W=H-x$ have terminals $p,q,k$. Throughout this section the four-port result is Theorem~\ref{r15.1},
including the three alternatives of Lemma~\ref{r14.2}. We require only their union over parities. In
particular, for a strong shore and two prescribed nonzero even entries the relation between the
two odd entries has minimum degree at least two on both sides and contains an affine bijection
of each slope on $\mathbb{F}_{3}$. A shore of square type allows every protected assignment of an unbalanced
square, in its fixed cyclic order and sign coordinates. At least fourteen all-even lists extend
on any unbalanced shore, and all sixteen do when there is no nontrivial internal two-edge-cut.
In each case the extensions protect every unbalanced four-boundary in the shore.

\begin{theorem}\label{r18.1}
Suppose no switching of $W$ leaves at most one negative edge. At $p,q,k$ in
order prescribe
\[
3,u,b,\qquad u\in\{1,3,5\},\qquad b\in\{2,4\}.
\]
There is a modular flow with these residues protecting every unbalanced set of boundary four
disjoint from $\{p,q,k\}$.
\end{theorem}

\begin{corollary}\label{r18.2}
Take the modular flow in Theorem~\ref{r18.1}. Prescribe integer representatives
of its port contributions with total magnitude $A\le10$, satisfying (1) for this flow. Then the
flow lifts with these prescribed integers.
\end{corollary}

\begin{proof}
A failed lift would require at least $(12-A)/2$ disjoint unbalanced sets of weight
four by Corollary~\ref{r3.3}, counting a prescribed value with its actual magnitude. Each proper
nonsingleton set has at least four exits, so the four exits must all have magnitude one in that
count. By the protection in Theorem~\ref{r18.1} each set must meet a terminal, necessarily $q$, and
its prescribed magnitude must then be one. But $A\le3+1+4=8$ in this case, requiring at
least two disjoint sets containing $q$, a contradiction.
\end{proof}

\par\keepstart{8}
The next example explains the cutoff at ten in the integer
statement. The proof of the modular assertion resumes in
Section~\ref{sec18.1}.
\refstepcounter{theorem}\label{r18.3}\par\medskip\noindent\textbf{Remark \thetheorem.} The bound on $A$ cannot be raised to twelve for the lift of a given modular flow.
Let $W$ have vertices $1,\ldots,7$, terminals $3,4,5$ and the edges in the following table. The signs
and contributions refer to the first end of each edge.
\[
\begin{array}{cccccccccc}
e&14&15&25&16&26&36&27&37&47\\
\sigma(e)&-&+&-&+&+&+&-&+&+\\
f\bmod6&2&3&1&1&4&1&1&2&5\\
g&-4&1&5&3&-2&-1&-3&-2&-1
\end{array}
\]
Adjoin $0$ adjacent to $3,4,5$. The resulting cubic graph is triangle-free of order eight. A set
of two, three or four vertices spans at most one, two or four edges, respectively, so every
nontrivial cut has size at least four. The circuit $041630$ has length five, excluding the cube.
Suppressing the terminals of $W$ gives $K_{4}$ with precisely the triangle on $1,2,7$ negative. All
four triangles are unbalanced, so no switching leaves at most one negative edge. Deleting the
terminals leaves a path, so protection away from them is automatic.

Prescribe $3,5,-4$ at $3,4,5$, respectively. The row $f$ gives a modular extension of parity
zero, compatible with these prescriptions. In any lift, denote the first-end contribution on $ij$
by $a_{ij}$. The equations
\[
5+a_{14}+a_{47}=0,\qquad-4-a_{15}+a_{25}=0
\]
force $a_{14}=-4$ and $a_{15}=-3$ by their residues. The equation at $1$ would give $a_{16}=7$. The
row $g$ is an integer $6$-flow for the same prescription, with different residues.

\begin{proposition}\label{r18.4}
For a modular flow as in Theorem~\ref{r18.1}, let the fixed magnitudes be $3,5,4$
and assume (1). A lift fails if and only if for some nonempty $X$ and some switching on $X$ the
following conditions hold.

\noindent\hangindent=2em\hangafter=1
\makebox[2em][l]{\normalfont(1)}All edges of $W[X]$ are positive, and all fixed contributions in $X$ are negative.

\noindent\hangindent=2em\hangafter=1
\makebox[2em][l]{\normalfont(2)}Each component $C$ of $W-X$ satisfies $\omega(C)=6$ and $\eta(C)=1$ in the notation of
Lemma~\ref{r3.2}.
\end{proposition}

\begin{proof}
A positive term in the last sum in the proof of Lemma~\ref{r3.2} would require an unbalanced
set with four unit exits. None of them can be a fixed port, so this is impossible by protection.
With all ports fixed, the calculation gives the identity
\[
6q(X,T)-B(X,T)=12-2L_X-2\sum_{i:\ v_i\in X,\ p_i>0}p_i+\sum_{C\text{ in }W-X}\big(6\eta(C)-\omega(C)\big),
\]
where $v_{i}$ is the vertex of port $i$ and the first sum uses its switched contribution $p_{i}$. Each $C$ has
positive exit weight. The right side attains twelve precisely under the two stated conditions.
Now apply Theorem~\ref{r3.1}. For the row $f$ of Remark~\ref{r18.3}, take $X=\{1,4,5\}$ and $T=\{4\}$.
The three crossing contributions at $X$ are all one. Its switched prescriptions are $-5,-4$. The
remaining component $\{2,3,6,7\}$ gives $q=1$, and $B=-6$.
\end{proof}

\subsection{Paths and two prescribed even positions}\label{sec18.1}
The graph $W$ is connected and bridgeless. Indeed every component needs three ports and
each side of a bridge would need at least two. Every internal two-edge-cut isolates a terminal,
since its sides together have seven outgoing incidences. A bridgeless connected subcubic graph
of order at least three is $2$-connected. The completions $K_{4},K_{3,3}$ are excluded by the switching
assumption, by considering respectively the triangle and the three paths between the two
vertices of degree three in $W$. A triangle would now give a nontrivial three-edge-cut. Since
the only triangle-free simple cubic graph on six vertices is $K_{3,3}$, we have $|V(H)|\ge8$. In
particular the terminals are independent.

A block is a component after deleting all bridges. Its ports include the incidences of those
bridges. The tree of blocks is obtained by shrinking each block to one vertex in its connected
component. Each block of a proper induced subgraph of $W$ has at least three ports, and
at least four if nonsingleton. Lemma~\ref{r2.4} therefore gives
even values at all ports and fits one prescription by negation.
On a tree of blocks start at the block carrying that prescription.
This also applies after contractions to ordinary blocks with these
bounds.

On a path with two designated odd end incidences, give the other incidences at its vertices
nonzero even values. These may come from a capped exterior, from chords or from ports.
Taking all path edges odd makes the binary equations automatic. The ternary equations
determine the other odd end from either end by an affine bijection. After switching the path
positive the only condition on the two ends is that all the external contributions, counting
the two ends and both ends of each chord, sum to zero modulo three. The corresponding
construction works around a balanced circuit with even attachments of total zero. On an
unbalanced circuit arbitrary even attachments work, since the ternary return map has slope
$-1$ and a fixed point.

For two even prescriptions Lemma~\ref{r10.1}(i) applies unless the
two positions are joined by a chain of singleton blocks.

We will use two ordinary modular extensions. On a positive four-port shore use Lemma~\ref{r9.6}
for lists of sum zero other than four threes. On a connected bridgeless positive graph cubic
counting five ports, any nonzero list of sum zero with exactly two odd entries extends. This
is the modular part of Lemma~\ref{r9.2}, which uses no bound on integer representatives.

\begin{lemma}[Links of a block]\label{lem:links}
Let $U$ be a nonsingleton block with ports at distinct positions
$r,s$. There is a loopless $3$-edge-connected cubic multigraph $F$
with an edge $e=rs$ such that $U$, ignoring ports, is obtained from
$F-e$ by replacing its edges by links with disjoint interiors.
Each link is a single edge or has a connected interior with two
attaching edges. The interiors contain all port positions other
than $r,s$. Each interior vertex is on some $r,s$-path in $U$,
and each link can be avoided by such a path.
\end{lemma}
\begin{proof}
Ignore the ports, add $e=rs$ and suppress the other
degree-two vertices. A loop cannot occur at this step, since its base would be a cut vertex
in the original graph or $U$ would be a circuit with just one retained vertex. While there is a
two-edge-cut, replace its side away from $e$, together with the two attaching edges, by a single
edge. Such a side always exists at a step of the construction because deletion of $e$ leaves a
bridgeless graph, as verified next. The graph minus $e$ stays bridgeless. Suppression preserves
this property. In a replacement, a surviving edge separating two sides would give a bridge
before replacement, and a bridge on the new edge would give bridges on the two attaching
edges. Thus every such cut avoids $e$ and the process ends in a loopless $3$-edge-connected cubic
multigraph $F$. A loop would give a bridge at its degree-three vertex. Every edge of $F-e$
stands for a link, either a single edge of $U$ or a connected interior with two attaching edges.
Each replacement preserves this description, since the replaced side of a two-edge-cut in a
bridgeless graph is connected. The interiors are disjoint and contain all port positions other
than $r,s$. Every vertex in a link interior can be visited on a route between its ends since it lies
on an $r,s$-path in $U$. For the latter assertion use a two-fan to $r,s$ in the $2$-connected block.

The path must enter and leave the interior by its two attaching edges. Thus any internal
route between those attachments may be substituted independently when expanding a path
of $F-e$. Moreover the link can be avoided by an $r,s$-path as $F-e$ is bridgeless.
\end{proof}

\subsection{When a four-port shore misses an even list}\label{sec18.2}
Here are the elementary square relations used below. Four even positions can be fitted on an
unbalanced square by assigning odd values to its edges. For two adjacent odd positions use
odd values on the long arc between them. After switching this arc positive, the remaining
edge is negative and either even sign gives a different translation. Thus the relation on the odd
positions has minimum degree two. At opposite odd positions use either arc with odd values,
the other with even values. At the unused vertex all three even contributions are equal. Their
transmissions to the ends of the positive odd arc cancel, since the square is unbalanced. The
resulting affine map has constant equal up to sign to the even value at the internal vertex of
the used arc. The two arcs give opposite slopes. In particular changing one even sign changes
one constant and preserves the other. At any relation of minimum degree two we may use two
parallel affine bijections. Indeed its complement is a matching, extendible to a permutation
on the three symbols, and every permutation of $\mathbb{F}_{3}$ is affine.

\begin{lemma}\label{r18.6}
In an unbalanced four-port shore missing a protected all-even list, the four
ports can be partitioned into two pairs such that either pair can take any two odd values while
the remaining pair takes any prescribed nonzero even values, with protection.
\end{lemma}

\begin{proof}
By Theorem~\ref{r15.1} the shore has a nontrivial internal two-edge-cut. Split at a nontrivial
two-edge-cut, taking one side $A$ minimal for its pair of external ports. Each side is a four-port
shore or a rung, that is, two vertices joined by one edge, with one original port and one joining
link at each vertex. Indeed each side has at least four outgoing incidences and so exactly four.
At a bridge the two parts would therefore be singletons. The two joining links have distinct
ends on each side by bridgelessness of the original shore.

A set of boundary four containing a circuit and crossing the join must use both joining
edges internally. With just one, both parts would be singletons. With both, its part in $A$ has
two remaining exits. It must contain all of $A$. Otherwise $A$ is bridgeless and those exits are
both internal to $A$, so the complementary part of $A$ would be a smaller side with the same
two external ports. Thus it suffices to protect within the sides whenever an external port of
$A$ is even.

Try arbitrary all-even external values. For a balanced four-port shore in what follows use
Lemma~\ref{r9.6} after switching positive. If both sides are unbalanced, each accepts at least three
of the four possible even pairs on the join, since at most two opposite even lists are missing.
Thus they have a common choice after transmitting across the two joining edges. If both
are balanced, switch each positive. The joining signs then differ, so the two sum equations
prescribe the sum and the difference of the two joining values, both even. They can be met
by two odd values by solving modulo three. A rung with one even and one odd contribution
at each end has nonzero internal value automatically.

If one side is balanced and the other strong, again use two odd joining values. Of the two
affine slopes one makes the required signed sum nonconstant, hence surjective. This works
also for an opposite passage on a square. For an adjacent passage on a square and a balanced
side other than a rung, use all even values. The two joining values can cancel the prescribed
even sum in positive coordinates, and the square accepts every even list.

There remains a rung joined to adjacent positions of a square model. In square coordinates
the resulting model is a ladder with three rungs. Absorb the fixed port signs of the square
into the joining signs and into the two right external coordinates. Switch so the middle rung is
negative and every other edge is positive except possibly the lower left horizontal edge of sign
$\sigma$. Denote the external contributions in the left and right columns, from top to bottom, by
$a,b$ and $c,d$, respectively.
Let $g,h$ be the contributions at the tops of the two outer rungs. The four incoming horizontal
contributions at the middle column are $a+g,c+h,\sigma(b-g),d-h$. Thus the middle rung must
have contribution $-t$ at both ends, where
\[
t=a+g+c+h=\sigma(b-g)+d-h.
\]
If $\sigma=-1$, any four even values fit. Choose odd $h$ with $2h=d-c-a-b$ and then an odd $g$
making $t\ne0$. All four horizontal edges are odd. This excludes the case.

For $\sigma=1$ pair the diagonally opposite ports. Take $a,d$ odd and $b,c$ even. Choose odd
$t$ with $2t=a+b+c+d$ and odd $g,h$ with $g+h=t-a-c$. Of the three choices of $g$ at
most two are forbidden by $a+g=0$ or $d-h=0$. The other two horizontal values are odd.
Interchanging the rows deals with the other diagonal. In each case both sides have an even
external port, so all required protections hold.
\end{proof}

\subsection{Contractions away from the terminals}\label{sec18.3}
Contract all inclusion-maximal unbalanced sets of boundary four in $W$ avoiding $p,q,k$. Erase
their internal edges and call their images special vertices in $K$. The sets are connected, since
two components require at least six exits. Each has minimum internal degree two, since
removing a vertex of smaller degree would give a proper nonsingleton set of boundary at most
three. At a bridge both sides would be nonsingletons requiring at least eight exits in all,
whereas there are only six. Thus each is a four-port shore. Two intersecting sets share an
edge by cubicity, and by submodularity their union would again have boundary four. The
maximal ones are therefore disjoint.

The contracted graph is simple. Two links to one special vertex from an ordinary vertex
would make the union have boundary at most three. Two links between special vertices would
contradict maximality. Cuts lift and each internal two-edge-cut still isolates a terminal. A
cut vertex would have internal degree four with two links to each of two singleton terminals,
which is impossible. Hence $K$ is $2$-connected. Also any nonsingleton set of $K$ avoiding $p,q,k$
and containing a special vertex has at least five exits, by maximality.

Whenever we choose paths or circuits in $K$, the pieces left
off them retain their original exit counts. Lemma~\ref{lem:exterior}
therefore fits all attachments with even values and respects
the possible remaining prescription at $k$. Chords may take
either even sign.

\begin{lemma}\label{r18.7}
With at least two special vertices the conclusion of Theorem~\ref{r18.1} holds.
\end{lemma}

\begin{proof}
Call a strong passage or an adjacent square passage a turn. On a simple $p,q$-path
give the path edges odd values and the unused incidences even values. Fit the exterior as
above, with arbitrary even values on chords. Two turns suffice. Indeed we can use bijections
elsewhere. Propagating from the prescribed input up to and through the first turn gives two
values. Propagating backwards from the prescribed output up to and through the second turn
also gives two. They meet after transport by the intervening bijection on $\mathbb{F}_{3}$. Suppose no such
path has two turns.

There is a $p,q$-path with one turn and a second special vertex. Add $e=pq$ and suppress
$k$. The resulting multigraph is $3$-edge-connected. A cut of size at most two separating $p,q$
would lift to a side avoiding $k$ with boundary at most two in $K$. A cut keeping them together
would lift on the opposite side to a set of boundary at most three, forcing that side to consist
of $k$ alone, impossible after suppression.

Give the strong vertices arbitrary cyclic orders and the squares
their specified orders. Lemma~\ref{r20.1} gives a circuit
through $e$ turning at one special
vertex and meeting another. Restore $k$ if its edge was used and
delete $e$. This gives the claimed path.

Orient the path $P$ so that an opposite square $s$ occurs before a turn $t$. Consider routes
from $s$ back to a different vertex of $P$, starting with an unused edge and internally off $P$.
Every such route ends at or after $t$, since a detour ending before $t$ would create a turn at $s$
and keep the turn at $t$. At most one unused edge at $t$ can be the last edge of such a route.
Indeed replacing the segment from $s$ to $t$ must give an opposite passage at $t$, so the new edge
there must be opposite its outgoing edge.

Suppose the two unused edges at $s$ go to the same component $C$ off $P$. We obtain an
odd return through $C$ whose affine map has nonzero constant. Let $N$ be the union of simple
paths in $C$ between the two ends of these edges, distinct by simplicity. Every component of
$C-N$ attaches at a single vertex of $N$. If $N$ is a single edge this is immediate. For larger $N$,
adjoining an edge between its two ends makes $N$ $2$-connected. Indeed it becomes a union of
circuits sharing this edge. An ear would preserve this property. Every edge in such a graph is
on a circuit through the added edge. The same argument shows that $N$ is induced.

There is an attachment at $N$ other than the two edges to $s$ whose sign is free, possibly by
negating a whole branch. In fact $d(N)\ge4$. At most one further incidence is the port at $k$
or leads to a branch containing $k$, unless this branch has two attachments at one vertex of $N$.
In that case the vertex is special and $N$ avoids all terminals, so $d(N)\ge5$. There are at most
two attachments to that branch, since its vertex is on a path already using two incidences.

Choose the return through the vertex of a free attachment. Solve off its union with $P$
first. At an ordinary vertex reversing the attachment changes the translation. At a turn
two translations are available, and at an opposite square choose the arc using the varying
attachment. Even if two attachments from one branch are reversed, the chosen constant
changes. The other contacts of the branch on $P$ only affect even signs, which can be fixed
before solving along $P$. No other return passage is affected, so a nonzero constant is possible.
More explicitly, an edge from $N$ straight to $P$ can be negated separately. For an attachment
to a branch of $C-N$, all its contacts on $N$ occur at the chosen vertex, which is now on the
return. Thus after deleting the return and $P$ we can negate this branch with all its contacts,
preserving the prescription at $k$ and changing the required even sign.

Fix one such return and the corresponding exterior signs. Use three at one end of the
return, giving a nonzero ternary value $v$ at the other. At $s$ the four positions are now odd.
In square coordinates let their ternary contributions in cyclic order be $x,0,y,v$, with only the
last edge negative. Number the positions $0,1,2,3$. Take minus the contribution of edge $30$ at
$0$, then the contributions of $01,12,23$ at their initial vertices. The ternary equations give
\[
h,\qquad h-x,\qquad h-x,\qquad h-x-y,\qquad h=-(x+y+v).
\]
The first and last cannot both vanish. When $h-x\ne0$, one opposite pair has nonzero ternary
coordinates. Make this pair even and the other pair odd, so the binary equations also hold.
Only one $y$ is excluded at fixed $x$ and conversely. This gives minimum degree two at $s$ with
protection by the three. Together with $t$ this suffices.

It remains that the two unused incidences at $s$ are chords or lead to separate components.
Suppose that one is a chord ending strictly after $t$, or goes to a component avoiding $k$ with
no attachment at $t$. Reverse that even sign or negate that whole component. All its other
contacts are strictly after $t$. Thus the input at $s$, the intervening bijections and the relation at
$t$ can be kept fixed. One square arc at $s$ gives the same output under the reversal, the other
gives two different outputs. Solve back to $t$ from the far end in each case. If the two required
values there differ, use the unchanged arc. If they agree, use the changing arc. The minimum
degree at $t$ gives a fit in either case.

Otherwise, one unused incidence at $s$ leads to the component of $k$ and the other leads to
$t$, since just one attaching edge at $t$ is possible. Replace the $s,t$-segment by this latter route
and reverse the path. Now $t$ is opposite and $s$ is a turn. The component of $k$ stays unchanged,
since its contacts were at $s$ and strictly after the old $t$. In particular it had no contact at
$t$, since that would supply a second possible last edge of an $s,t$-route. Neither unused edge
of the new opposite passage enters it. Thus either the common-component argument or the
reversal of a free sign applies.
\end{proof}

\begin{lemma}\label{r18.8}
Suppose the only special vertex $s$ represents a shore missing an even list. Then
Theorem~\ref{r18.1} holds.
\end{lemma}

\begin{proof}
In $K-s$ denote the four neighbours of $s$ by contacts. For one of the pairs in
Lemma~\ref{r18.6} there are disjoint paths from $p,q$ to its contacts, allowing paths of length zero.

To see this, attach a source to $p,q$ and a sink to the desired contacts. By connectivity of
$K-s$ failure of two edge-disjoint paths requires a bridge separating both contacts from $p,q$.
In $K-s$ edge-disjoint paths are vertex-disjoint by subcubicity, counting the new attachments
and absorbing the port or removed edge at each endpoint.

Let $X$ be the far side at an obstructing bridge and let $a\le1$ count original ports there
and $b\ge2$ count contacts there. In $H$ the preimage of $X\cup\{s\}$ has boundary $5+a-b\ge4$,
since $p,q,x$ are outside. Thus $X$ contains $k$ and exactly two contacts. All such bridge sides
are nested as they contain $k$ and avoid $p,q$. They cannot exclude both pairs, since the larger
of two such sides would contain four contacts.

Use the two paths and their links to $s$ as one odd path. Fit the exterior and solve from
the ends up to $s$. Lemma~\ref{r18.6} now fits the two odd values.
\end{proof}

\subsection{An avoided shore or circuit}\label{sec18.4}

\begin{lemma}\label{r18.9}
Prescribe three at $p$, any odd value at $q$ and a nonzero even value at $k$. Let $S$
be either an unbalanced circuit or an unbalanced four-port shore accepting every all-even list
with protection. Suppose some $p,q$-path avoids $S$ and every unbalanced set of boundary four
missing the terminals is contained in $S$. In the circuit case suppose there is no such set, and
in the shore case take $S$ induced. Then the prescribed residues extend with protection of all
unbalanced sets of boundary four disjoint from $\{p,q,k\}$.
\end{lemma}

\begin{proof}
In the component of $W-V(S)$ containing $p,q$, let $L$ be the union of all $p,q$-paths. It
consists of the blocks on the path between the two end blocks in the tree of blocks, together
with the intervening bridges. Indeed every nonsingleton block is $2$-connected and each edge
in it lies on a path between its two end incidences. In particular $L$ is induced. Every subset
$X$ of $L$ containing $p,q$ has boundary at least five in $H$, or at least seven if it also contains $k$.
Adjoining $x$ reduces the boundary by one or three and leaves $S$ outside.

Apart from the two ends, each incidence out of $L$ is available for either sign of a nonzero
even value, with at most one exception $z$. The exception is the prescribed port at $k$ or a bridge
into a branch containing $k$. For a branch use capping and negation, first fitting $k$ if present.
All other components off $S$ are fitted in the same way. The links into $S$ are free, since an
unbalanced circuit accepts all even attachments by using odd values on the circuit and even
values on its chords. In the shore case we use the hypothesis on $S$.

Call a position with this freedom a free position. An odd $p,q$-path visiting two free positions
suffices. Switch the path positive, fit its exterior with even attachments and give all chords
nonzero even values. The two free nonzero ternary contributions can cancel any sum of the
other contributions. All edge values along the path are odd and so cannot vanish. We may
therefore suppose no such path exists.

For a nonsingleton block $U$ traversed between end positions $r,s$, use the graph $F$ and the
links of Lemma~\ref{lem:links}. Consequently at most two links can contain free positions. Otherwise
some two of their edges in $F$ together with $e$ do not form a cut, since two three-edge-cuts
with two edges in common would give a two-edge-cut. By Lemma~\ref{r10.5} a circuit through these
three edges exists. Expanding it and omitting $e$ gives the excluded path.

Five incidences at $L$. Here $k$ lies outside $L$ and $V=W-V(L)$ is an unbalanced four-port
shore, with the port at $k$ and three links to $L$. Indeed $V$ contains $S$, and the four-incidence
bound excludes a disconnection, an end of degree one or a bridge on this side. With $k$ fixed
at most one even triple on the links can fail, since at most two opposite even lists fail. For the
calculation on $L$ only, call all three links to $V$ free. This includes a possible former exception
$z$ leading towards $k$. It suffices to realize two distinct ordered triples of nonzero even residues
at these links. Indeed transmission through the links is a bijection on the triples, and at least
one transmitted triple therefore extends on $V$.

Every required set lies in $V$.

Suppose $L$ is bridgeless. Use the reduction of Lemma~\ref{lem:links} with ends $p,q$. If a $p,q$-path
visits two free positions, prescribe either even sign at the third. When it is off the path fit it
by capping and negation. After solving off the path, choose the two free contributions on the
path to give the required total and solve along the path. This gives two distinct triples. In
particular it suffices if the three positions are in three distinct links, by Lemma~\ref{r10.5} and the
preceding observation.

Now let a link interior $Z$ contain $m\ge2$ free positions. The two edges from $Z$ to $L-Z$
give
\[
d_{H}(L-Z)=5-m+2=7-m.
\]
Since $p,q$ lie in $L-Z$, this excludes $m=3$ but allows $m=2$. In the latter case $Z$ has four
exits, two to $L-Z$ and two to $V$. It is balanced, since it misses $p,q,k$ and is disjoint from $S$,
which contains every unbalanced four-boundary missing the three terminals. If $Z$ has a bridge,
both of its sides are singletons by the exit bound. Both vertices are visited on a traversal of
the link, since each belongs to a $p,q$-path in $L$. The previous path argument applies.

Otherwise $Z$ is a balanced four-port shore. Take a $p,q$-path traversing $Z$ and retain its
two portions outside $Z$. Prescribe either even sign at the third free position in $L-Z$. Solve
off the two portions in $L-Z$ with even attachments, using capping and negation to fit this
position if it is off both portions. Each component so treated retains its exit bound. Give
chords and extra edges between the two portions nonzero even values. Starting at $p$ and $q$,
solve along the portions to obtain odd contributions at the two exits of $Z$, using the signs of
the attaching edges. Switch $Z$ positive. Its two free even entries can cancel the sum of the
two odd ones, since $\{2,4\}+\{2,4\}=\{0,2,4\}$ modulo six. Lemma~\ref{r9.6} extends the list. Undo
the switches. The two choices at the third free position give distinct triples as required.

At a bridge of $L$ the two sides have at least three incidences each and seven altogether.
Thus one side is an end singleton and the other a four-port shore or a single edge. Indeed
its four incidences rule out a bridge unless both parts are singletons. A single edge gives a
three-vertex path and we are done as above. On the four-port shore use odd positions at its
original odd terminal and the bridge. Fix either of the two free positions there and prescribe
its even sign. At least two values are possible at the bridge. For a balanced shore use the
sum equation and vary the other sign. For a strong or adjacent square passage use minimum
degree two. For an opposite square passage vary the sign at the internal vertex of one arc,
changing its constant term. At the singleton the third free sign also gives two bridge values,
so the sides agree for either sign at the fixed position. This proves the claim about two triples,
giving protection also within $V$.

At least six incidences at $L$. Now at least three positions are free in the original sense. In
the block path all free positions lie in one nonsingleton block $U$, since positions in different
blocks could be visited together. Every other block uses two incidences to continue from $p$ to
$q$, counting the two original end ports. At least one further incidence is required, and two for
a nonsingleton. Since only $z$ is left, there can be at most one further block, a singleton with
$z$. Use the graph observation on $U$.

First consider a link interior with at least two free positions and no $z$. In it choose a
smallest subset $B$ with two edges out in $U$ and at least two free positions. It is connected
by bridgelessness, and its two exits can be joined through any vertex of $B$ since every vertex
belongs to an $r,s$-path. In particular every route between the exits can replace the visit to $B$
on such a path. A bridge in $B$ separates its exits and gives two smaller traversable parts. If
both contain free positions we can visit one in each part, and otherwise one part contradicts
minimality. Thus $B$ is bridgeless. Apply the graph observation to $B$ with its two exits. Every
nonempty new link interior lies strictly inside $B$ and has just two edges out in $U$. Thus it
contains at most one free position by minimality. Three such links with free positions would
give a route visiting two of them, by Lemma~\ref{r10.5} applied to the reduced graph of $B$. Hence
$B$ has exactly two free positions.

It is therefore a four-port shore. It misses $p,q,k$ and is disjoint from $S$, so it is balanced.
After switching positive it accepts any two odd values at the exits, by choosing the two free
even signs to cancel their sum and using the balanced four-port result. Fit a path visiting $B$
up to its two exits from the two ends, then use this assignment inside $B$.

It remains that a link interior $Z$ contains $z$ and at least two free positions. In particular
$U=L$ and $r=p,s=q$. If $m^{\prime}$ counts the free positions outside $Z$, the exits of $L-Z$
are the two prescribed odd positions, the two edges to $Z$ and the $m^{\prime}$ free positions. Thus
$4+m^{\prime}=d_{H}(L-Z)\ge5$, so $m^{\prime}\ge1$. There is just one, say $f$, by the graph observation and
the previous case. Indeed all the free positions outside $Z$ must belong to a single other link,
since three distinct links containing free positions admit a route visiting two. That other link
does not contain $z$, so the preceding argument excludes two free positions in its interior. Its
link interior is just the vertex of $f$, since it has boundary three in $H$ and the opposite side
contains $p,q,x$. The two edges representing $Z,f$ and the edge $e$ form a cut, or a path visits
two free positions. Removing the three edges from $F$ leaves precisely two components, since
each component requires at least three exits. The edge $e$ joins them. Expand all other links
and omit $Z$ and the vertex of $f$. Each side has its original end port at $p$ or $q$ in place of $e$, and
two edges to the omitted vertices. The resulting boundaries in $H$ have size three and thus
both sides are singletons. In particular $F$ has just the vertices $p,q$. Each of its three edges
joins these vertices, so the two links other than $e$ can be traversed in either order around the
circuit obtained on deleting $e$.

Thus one route is $p,f,q$ and the other runs through $Z$.

Switch $p,f,q$ positive. We need the even contributions from $Z$ at the two ends together
with the prescribed odd values there to have nonzero ternary sum, which the free incidence at
$f$ will cancel. Every bridge of $Z$ separates its two exits, since an exit-free side of a bridge would
also be cut off by that bridge in $L$. Its block path has a nonsingleton block, since otherwise
the route through $Z$ visits two free positions. If $q$ has a unit, at least one of the two even
contributions can take either sign while $z$ is fitted. Indeed Lemma~\ref{r10.1}(i) applies between $z$ and
at least one exit. The path of blocks from the first exit to the second passes through
the block at $z$, so one of the two subpaths from that block contains a nonsingleton block. Just
one ordered pair of nonzero ternary contributions can cancel the nonzero sum at $p,q$. We can
avoid that pair. For two threes leave the sign at $k$ free until the end. Both exit contributions
can now be prescribed by Lemma~\ref{r10.1}(i), so give them equal signs in the coordinates at $p,q$. Fit
the remaining branches and $S$, then negate throughout if necessary to fit $k$.
\end{proof}

\subsection{Two disjoint unbalanced circuits}\label{sec18.5}
For the remainder of the proof with no contracted shore, there is no protection to check. We
first show that the contribution at one end of a block can be varied even in a linear combination
with the free entries on its other ports.

\begin{lemma}\label{r18.10}
Let $U$ be an unbalanced nonsingleton block in a proper induced subgraph of
$W$. At distinct positions $r,s$ use odd values, prescribing the value at $s$. Allow one prescribed
even port and give all other ports nonzero even values. Suppose the complement in $U$ of every
$r,s$-path is balanced. Let $d_{i}$ denote the ternary contribution at port $i$. Then for arbitrary
$\alpha_{i}\in\mathbb{F}_{3}$ the expression
\[
d_r+\sum_i\alpha_i d_i
\]
takes at least two values, where $i$ ranges over the free even ports.
\end{lemma}

\begin{proof}
Use the cubic graph $F$ with $e=rs$ constructed in Lemma~\ref{lem:links}. The interior of each
link is balanced since some $r,s$-path avoids it. Give each edge of $F-e$ the sign of its link
between the two ends. Then $F-e$ is unbalanced, since a positive switching would extend to
the links. Mark the edge of the link containing the prescribed even position, if any.

We claim that some $r,s$-path in $F-e$ has an unmarked chord making an unbalanced
circuit with its subpath. For order two the two parallel edges of $F-e$ form an unbalanced
digon. Use an unmarked one as the chord and the other as the path.
Otherwise $F$ is simple and $3$-vertex-connected by cubicity and
$3$-edge-connectivity. Apply the circuit construction in the proof
of Lemma~\ref{r11.4} directly in $F$, with $e=rs$. We spell out
why it works here with an arbitrary single mark. Interchanging the
ends for this argument if needed, $F-r$ is unbalanced. The maximizing
chordless unbalanced circuit $C$ avoiding $r$ has connected
complement. If $s$ lies on $C$, at least one incident edge of $C$
is unmarked. Otherwise label $C$ by the sides of the bridge $e$
in the complement, or by projections to its block, as in that
proof. The labels change at least twice in cyclic order, so an
unmarked edge with different end labels exists. In both cases
the two paths to its ends, together with the rest of $C$, give
the desired $r,s$-path.

Expand the resulting path to a path $P$ in $U$ and resume the original order from $r$ to $s$, with
chord ends $u,v$ in this order. Let $T$ be the link of the chord. Switch $P$ positive and switch $T$
positive except at the edge to $v$. The coefficients and given values are adjusted accordingly,
normalizing the coefficient at $r$ to one.

Suppose the expression is constant. For each free port $i$ inside $T$, replace $P[u,v]$ by a route
through $i$ along $T$. Use odd values on this new path, fitting its exterior with even attachments.
Varying the sign at $i$ changes $d_{r}$ by the negative of the change at $i$, since the path up to $i$ is
positive. All other port values except $d_{r}$ can be kept fixed. Thus $\alpha_{i}=1$ for every such port.

Return to $P$ and fit the interior of $T$ by capping. It contains no prescription, since the
chord is unmarked. Let $y,z$ be the contributions from $T$ at $u,v$. Summing on its interior gives
$-y+z+\sum_{i\text{ in }T}d_{i}=0$. For a single negative edge this means $y=z$. With all other exterior
data fixed, the varying part of the displayed expression is
\[
-y-z+\sum_{i\text{ in }T}d_i=-2z.
\]
It changes on negating the assignment on $T$, as $z$ is nonzero modulo three. This proves the
lemma.
\end{proof}

\begin{lemma}\label{r18.11}
Suppose $W$ has two disjoint unbalanced circuits and every $p,q$-path meets
every unbalanced circuit. Then the prescribed residues extend.
\end{lemma}

\begin{proof}
Start with disjoint unbalanced circuits $A,B$. Keeping $B$ fixed, choose $A$ maximizing
the order of the component $Q$ of $W-V(A)$ containing $B$, then minimizing the length of $A$. As
in Lemma~\ref{r18.10}, $A$ is chordless and each other component would attach in a single open arc
between consecutive contacts of $Q$. In this application an ear through a component different
from $Q$ avoids both $Q$ and $B$, and the unbalanced completion retains disjointness from $B$
while enlarging $Q$. There are at least two contacts. Each nonempty open arc together with
its attached components has two edges to the rest of $W$, so it is a singleton terminal, since
the other side contains $B$. Thus no such open arc contains a vertex of a further component,
proving $W-V(A)=Q$.

Exactly one of $p,q$ lies on $A$. Otherwise there is a path avoiding $A$ or one avoiding $B$. Call
this terminal $i$ and the other $j$. A neighbour $u$ of $i$ on $A$ is not a terminal, so it has an edge
$ut$ to $Q$. Also $t\ne j$. If $t=j$ the terminal $j$ could not lie on $B$, since it has degree two in $W$
and one edge to $A$. Then $i,u,j$ avoids $B$.

Take the odd path along $A-iu$, then $ut$, then from $t$ to $j$ in $Q$. Switch the first two parts
positive, so $iu$ is a negative chord. At $Q$ let $d_{t}$ denote the ternary contribution on $ut$ and $d_{f}$
those on the other edges $f$ between $A$ and $Q$, of signs $\sigma_{f}$. All $d_{f}$ come from nonzero even
entries. It suffices to vary
\[
d_t+\sum_f\sigma_f d_f.
\]
Indeed the contributions transmitted to $A$ from $Q$ sum to the negative of this expression. We
can then arrange a nonzero total on $A-iu$ apart from the chord, including its prescribed
ports. The chord with either even sign contributes twice its nonzero ternary value and can
cancel this total.

Every $t,j$-path in $Q$ meets $B$, so the block $U$ containing $B$ lies on the block path between
$t,j$. Let $r,s$ be the two end incidences used in $U$ in that order. In all the other visited blocks fix
odd paths. Cap off them and give their chords even values, fitting the possible prescription at
$k$. Solving from $j$ fixes the odd value at $s$, and $d_{t}$ is an affine bijection of $d_{r}$. The incidences $r,s$
are distinct positions by the degree bound on a nonsingleton block. A branch at $U$ containing
$k$, if present, gives one even prescription upon being solved first. Each other branch can be
fitted by a fixed solution or its negative. Its contribution to the sum is then a fixed multiple
of the bridge contribution at $U$. Thus up to a constant and a nonzero factor the displayed
expression has the form of Lemma~\ref{r18.10}. Every $r,s$-path in $U$ extends to a $p,q$-path meeting
no other vertex of $U$, so the balanced-complement hypothesis holds. This gives the required
variation. For either choice of the assignments in $U$, solve towards $t$ on the remaining fixed
paths, with the branches at $U$ negated as required. All prescribed residues stay fixed.
\end{proof}

\subsection{Completion of the proof at a leaf}\label{sec18.6}
\begin{proof}[Proof of Theorem~\ref{r18.1}]
Use the contractions away from $p,q,k$ described above. Each unbalanced four-boundary missing the terminals lies in a contracted shore. Its boundary after
restoring the shore agrees with the one used inside that shore, since all severed incidences are
retained. Hence protection inside the shores gives exactly the required guarantee.

For two or more special vertices apply Lemma~\ref{r18.7}. For one special vertex whose shore
misses an even list use Lemma~\ref{r18.8}. Otherwise, if exactly one remains, its shore $S$ can be
avoided by a $p,q$-path since the contracted graph is $2$-connected. Apply Lemma~\ref{r18.9}.

When there is no special vertex there is no remaining protection condition. If a $p,q$-path
avoids an unbalanced circuit, use Lemma~\ref{r18.9} with this circuit as $S$. If none does and there are
disjoint unbalanced circuits, apply Lemma~\ref{r18.11}. In the remaining case $W$ has no two vertex-disjoint unbalanced circuits. Proposition~\ref{r9.17}(2) applies, including when $H$ is the exceptional
cube. Its modular extension suffices here because no protection condition remains.
\end{proof}

%%%%%%%%%%%%%%%%%%%%%%%%%%%%%%%%%%%%%%%%%%%%%
\section{A marked terminal in a three-port block}\label{sec19}
We consider a terminal at which one odd entry is a unit. The only list required there has a
three and a nonzero even contribution on its remaining incidences. The sign of the unit is
independent of both of them. This freedom will allow us to choose the sign at the ordinary
even port after fitting the three.

A port is an edge end counted in the degree of its vertex. The boundary of a vertex set
counts all its ports and all internal edges leaving it. Denote its size by $d(X)$. Contributions
are nonzero modulo six and across an edge of sign $\sigma$ they are $f,-\sigma f$. At an ordinary vertex
the sum is zero. A unit is $1$ or $5$. At the only marked vertex we prescribe a unit at its port.
The two internal contributions there must be a three and a nonzero even value in either order.
Thus the mark satisfies the binary equation. Its list takes the place of the ordinary ternary
equation. In particular, the sign of the prescribed unit can be reversed independently.

A set is cyclic if it contains a circuit. A cyclic set of boundary four is required if it
contains the mark or an unbalanced circuit. To protect it is to have at least one nonunit on
its boundary. All assignments below must protect all required sets unless we explicitly specify
which are protected already.

\begin{theorem}\label{r19.1}
Let $W$ be simple, connected and bridgeless, cubic counting three ports at
distinct terminals $r,s,t$. Suppose every proper nonsingleton set has at least four outgoing
incidences. Mark $r$ and prescribe either unit there, three at $s$ and leave the even entry at $t$
free. Then the prescriptions can be fitted with protection. The even sign can be chosen last.
\end{theorem}

In particular the theorem applies with $s$ also marked if its mixed lists include the permutations of $(3,\text{unit},\text{even})$. An ordinary vertex with a three has precisely this form. The three
protects every set containing $s$. The last assertion follows by negating the whole assignment
and then restoring the prescribed unit at $r$. The interior values can change when the sign at
$t$ changes.

A four-port shore is simple, connected and bridgeless, cubic counting four ports at distinct
vertices, with at least four outgoing incidences at every nonsingleton set. A split is an internal
two-edge-cut with both sides nonsingletons. The four-port results proved above give the
following facts.

\noindent\hangindent=2em\hangafter=1
\makebox[2em][l]{\normalfont(1)}In a balanced ordinary four-port shore switched positive, every nonzero modular list of
sum zero extends by Lemma~\ref{r9.6}. For an unbalanced ordinary
shore use Theorem~\ref{r15.1}, with protection of all unbalanced four-boundaries. At least
fourteen of the sixteen all-even lists extend. Identify odd entries with $\mathbb{F}_{3}$ by reduction
modulo three, so zero means three. With two odd positions and the other two entries
fixed even, a strong passage or an adjacent square passage offers two affine bijections
of the same slope with distinct constants. At an opposite square passage there are two
bijections of opposite slopes, each with constant equal up to a fixed sign to a different
one of the unused even entries. At a strong passage both slopes are available when parity
is unrestricted. A square accepts all even lists. The cyclic order and sign conventions
at each square are fixed. Indeed, minimum degree two in both classes of a relation on
three symbols leaves at most a matching missing. Enlarge the missing matching to a
permutation. The other six pairs give two parallel affine maps, since every permutation
of three symbols is affine. For adjacent positions on a negative square use the long arc
for the odd path. The unused edge joins its ends with the sign opposite to the arc,
so changing its even contribution changes the ternary sum by a nonzero amount. For
opposite positions use either two-edge arc. Switch it positive. At the unused vertex the
three even incidences must be equal, and their two transmissions to the arc cancel by
the negative circuit sign. The constant thus depends on just the even contribution at
the middle vertex of the chosen arc.

\noindent\hangindent=2em\hangafter=1
\makebox[2em][l]{\normalfont(2)}In an ordinary four-port shore with one specified three, nominate two other positions
as candidates for a second three. At least one of these two choices extends with both
remaining entries even and free, with protection by Corollary~\ref{r15.6}.

Off the paths we shall have only ordinary vertices and unmarked
unbalanced contractions. All severed ends are retained. Thus
Lemma~\ref{lem:exterior} fits the attachments with even values,
including a possible single prescription in each component.
Chords may take either even sign.

\subsection{Routes at a contracted terminal}\label{sec19.1}
We record elementary properties of the quotients used below. For a four-port shore without
a split, contract its maximal proper required sets. For $W$ of Theorem~\ref{r19.1}, contract its
maximal required sets missing $s,t$. Call a contraction a special vertex. An original terminal
in a contraction will be represented by that vertex. A contracted set has minimum internal
degree two, since deleting a vertex of smaller degree would leave a nonsingleton set of boundary
at most three. It is connected and bridgeless, since a disconnected set needs at least six exits,
and a bridge would require at least three ports on each side. Hence each contracted set is
a four-port shore. For the four-port problem it contains at most one original port by the
absence of a split. For the four-port assertion, observe that a set containing two of the ports
and having just two internal exits would indeed give a split, since the remaining two ports
are at distinct vertices. A set containing more ports would contradict bridgelessness. In the
three-port problem only the terminal $r$ can lie in a contraction.

Intersecting sets share an edge by cubicity, so submodularity gives a union of boundary
four. It is proper in the four-port problem since the two sets together meet at most two original
ports. Thus the maximal sets are disjoint. In either quotient a parallel pair contradicts the
boundary bound on preimages or maximality. For the latter possibility both vertices must be
contractions, so the union remains eligible in both problems. The quotient is bridgeless by
expansion. Each internal two-edge-cut isolates a single ordinary terminal. For the three-port
problem this follows because one side has at most one original port. For the four-port problem
use the absence of a split before contraction. Thus no cut vertex exists. It would need degree
four with two edges to each side and force parallel edges at a singleton. In particular the
quotient is $2$-connected.

\begin{lemma}\label{r19.2}
In one of these quotients let $q$ be an unmarked special vertex. Let a connected
set $V$ have precisely three internal edges to its complement, one denoted by $e$ and two to $q$.
Suppose $e$ has its outside end different from $q$, and $V$ contains two distinct terminals $j,k$ but
no mark. Fix an incidence at $q$ outside $V$. One can enter $V$ along $e$ and reach $q$ through $j$ or
$k$, using the fixed incidence to continue, with a strong or adjacent square passage somewhere
on this route, counting $q$. Only the portion inside $V$ and the arrival at $q$ are needed to be
simple. We treat the initial edge and the specified continuation as separate incidences at the
two ends.
\end{lemma}

\begin{proof}
Induct on $|V|$. Of the two links to $q$ choose one giving a strong or adjacent passage
with its fixed incidence. Let $z,c$ be the ends in $V$ of $e$ and this preferred link, respectively.

If a $z,c$-path in $V$ visits either terminal we are done. A path of length zero is allowed when
$z=c$.

Otherwise let $L$ be the union of all such paths, just $\{z\}$ if $z=c$. Each component off $L$ in
$V$ attaches to a single vertex of $L$. Indeed adjoining a new edge $zc$ to the union of the paths
makes it $2$-connected when it has at least three vertices. An ear between different vertices
preserves this property, so each edge of the ear would lie on a circuit with $zc$ and hence on a
$z,c$-path. For a union of just one edge the same conclusion is immediate.

Every such component must contain the inner end of the other link to $q$, by $2$-connectivity
of the quotient. Thus there is just one component $V^{\prime}$ and it contains both $j,k$. Let $v$ be its
single contact with $L$. There are at least two links from $v$ to $V^{\prime}$ since an internal cut of size
two cannot separate two terminals on this side and a special vertex $q$ on the other. At $v$ two
further incidences are used by a route from $e$ to the preferred link through $v$, including the
two external incidences if $z=c$. Consequently $v$ is an unmarked special vertex with precisely
two links to $V^{\prime}$.

Keep the initial route from $e$ to $v$. Apply induction in reverse order, entering $V^{\prime}$ at the
remaining link from $q$ and finishing at $v$, using its kept incidence. Reversing this route and
appending it gives the desired route, since the internal vertices of the two parts are disjoint.
In this induction the edge entering $V^{\prime}$ has outside end $q$ and the new terminal vertex of the
route is $v$, which is different from $q$. The two vertices $j,k$ are still in $V^{\prime}$. The two links from
$v$ to $V^{\prime}$ and the remaining link from $q$ account for all three exits of $V^{\prime}$. These observations
verify the induction hypotheses even when $z=c$.
\end{proof}

Here is a useful description when a quotient contains a special vertex $d$ at the marked
terminal. It has three internal links. Omit any one link $e=dz$. The result $F$ is connected.
For each cut vertex $q$ of $F$, the graph $F-q$ has just two components, containing $d,z$ separately,
since the original quotient is $2$-connected. Thus the ordinary decomposition into maximal $2$-connected subgraphs and bridges is a chain of blocks from $d$ to $z$, with bridges counted as
two-vertex blocks. In any block one can route between its entry and its exit through any
further specified vertex by $2$-connectivity. The same holds for a route ending at a vertex of
the block in place of the exit. This observation includes the first block entered at $d$.

\subsection{Two choices at regular positions}\label{sec19.2}
In a four-port shore with a single marked terminal $d$ bearing a unit, call the three other
positions regular. For a regular position $i$ prescribe even nonzero entries at the other two
regular positions. Call $i$ good if, for every such prescription, there are at least two possible
odd entries at $i$ with protection.

\begin{lemma}\label{r19.3}
Suppose a four-port shore has no split and no proper cyclic set of boundary
four contains the marked terminal. Then all three regular positions are good.
\end{lemma}

\begin{proof}
Make the contractions of Section~\ref{sec19.1}. Let $K$ be the quotient and denote the marked
terminal by $d$. It is still a cubic vertex. Name its neighbours $u,v$ and the other terminals
$i,j,k$, where $j,k$ have fixed even contributions. We may name $u,v$ so that $u\ne i$.

The graph $K-d$ is $2$-connected. A bridge would have to separate $u,v$. Each side would
have two internal exits in $K$, forcing each to be a singleton, which leaves no room for three
other terminals. A cut vertex $w$ in $K-d$ would be special with two links into each of two
components, with $u,v$ on opposite sides. Take the side containing at most one of $i,j,k$ and
adjoin $w$. Its boundary in $K$ has size at most four, counting the link to $d$. Its preimage would
enlarge the proper required set at $w$, contrary to maximality. Indeed, a cut vertex of $K-d$
cannot itself be $u$ or $v$, since in that case some component would still be separated on restoring
$d$. Thus the cut vertex uses all four incidences inside $K-d$ and has no original port. The
chosen side together with the cut vertex has two exits to the other side, one to $d$, and at most
one original port. It is proper and still contains the unbalanced shore represented by the cut
vertex.

Take a $u,i$-path $P$ through $v$, allowing $v=i$. On the path starting at $d$ along $du$ use
a three on $du$. The unused edge $dv$ is even. Its sign is free, independent of the three, and
supplies two translations at $v$. At an opposite square use the arc affected by $dv$. Thus we are
done if the exterior can be fitted. This is true if $P$ meets $j$ or $k$, or if they lie in different
components off the path.

Let $V$ be the component off $P$ in $K-d$ containing both $j,k$. We will change the path
to visit one of these terminals, either retaining $v$ for the free sign or obtaining a strong or
adjacent passage. In each case the exterior has at most one even prescription and the two
choices propagate to $i$.

Call each vertex of $P$ incident with $V$ a contact. In the graph induced on $V$ add a separate
copy of each contact and all its links to $V$, without edges between the copies. Call the resulting
graph $H$. Each vertex of $V$ lies on a path between two distinct copies, by the two-fan form
of Lemma~\ref{ext:menger} in the $2$-connected graph $K-d$, stopping at the first visits to $P$. Each
copy has degree at most two in $H$, since its original on the extended path already uses two
incidences, counting the port at $i$.

Order the contacts along $P$ and place those up to and including $v$ on the left, the others
on the right. If a path through $j$ or $k$ with interior in $V$ joins two copies on the same side,
it gives a detour retaining $v$. Hence assume there is no such path. Each side has at least one
contact, since $j$ lies on a path between distinct contacts.

In the subgraph consisting of $V$ and the left copies let $L$ be the union of all paths joining
distinct left copies. Include the copies themselves, so a single left copy gives a singleton $L$.
Define $R$ in the same way using $V$ and the right copies. Neither union contains $j$ or $k$, since a
path through such a terminal can be shortened at the nearest copies on either side of it. We
record two properties of $L$ and likewise of $R$.

\noindent\hangindent=2em\hangafter=1
\makebox[2em][l]{\normalfont(1)}Each component of $V-L$ has only one contact vertex in $L$, counting links to left copies.
Indeed if there are at least two left copies, add a temporary vertex joined to each of
them. Its union with $L$ is $2$-connected, being the union of circuits through that vertex in
a graph connected after its deletion. More explicitly, after deletion of any other vertex,
each surviving vertex of $L$ can still reach the temporary vertex along one of the two
directions of a circuit containing both. For deletion of the temporary vertex itself, $L$ is
connected because all pairs of left copies are linked. An ear between distinct vertices of
$L$ would enlarge this $2$-connected subgraph. Each edge of the ear would then belong to
a circuit through the temporary vertex, hence to a path defining $L$.

\noindent\hangindent=2em\hangafter=1
\makebox[2em][l]{\normalfont(2)}With at least two left copies, every neighbour of each in $V$ belongs to $L$. Just continue
from that neighbour through $V$ to a different left copy. Furthermore $L\cap V$ is connected.
Otherwise a path in $V$ between different components, chosen with its interior off $L$,
would contradict the first property.

The sets $L,R$ are disjoint. Otherwise take the component $C$ of $V-L$ containing $j$. A
path through $j$ with distinct contact ends and interior in $V$ must have one end on each side.
It follows that $C$ has a link to a right copy. The sole attachment vertex $a$ in $L$ of $C$ belongs
to $R$ since $R\cap V$ is connected, meets $L$ and contains the end in $C$ of that link. Thus the
path from $a$ through $j$ to the right copy would be a path between distinct vertices of $R$, with
interior in $V$. By the first property for $R$, it lies in $R$, a contradiction.

Each component of $V-L$ has a link to a right copy, since its only other exit vertex is its sole
attachment in $L$ and $K-d$ is $2$-connected. With at least two right copies these components
form just one, by the connectedness of $R\cap V$ and disjointness. If there is one right copy and
$V-L$ is disconnected there are exactly two components, each with a single link to that copy.
In this case there are at least two left copies since $V$ itself is connected.

We explain the variation used here and below. If a component containing both $j,k$ has
only a single link to the right and attaches to $L$ at $a$, it needs at least two links to $a$ since
there is no nontrivial internal two-edge-cut. When there are at least two left copies, $a$ must
be an actual vertex of $V$, since each copy already has all its neighbours in $L$. It has two more
incidences on a path joining distinct left copies. Hence $a$ is special. On a route through $j$ to
the right, the part from the left up to $a$ can be replaced by either half of that path, stopping
at the nearest copy on each half. The two choices differ at $a$, so one gives a strong or adjacent
passage. The same works with left and right interchanged. This argument uses only the two
links into $L$ at $a$ and a continuation through $j$ towards the right which avoids $L$.

This handles the disconnected case if both terminals are in one component. If the terminals
are in different components, either link at the one right contact can be used for a detour
through one of them, by taking the path through the corresponding terminal between distinct
contacts. These two alternatives give a strong or adjacent passage at that right contact, which
has degree four. The same reasoning applies if $V-R$ is disconnected.

We may therefore assume both $V-L$ and $V-R$ connected. Let $a$ and $b$ be their respective
sole attachments in $L$ and $R$. Let $C=V-(L\cup R)$. Its internal exits in $K$ all lead to $a$ or $b$,
interpreting copies as their contacts. There are at least three such exits since $j,k\in C$. There
is at least one exit to each side by the path through $j$ between distinct contacts. If two exits
go to $a$ and there are at least two left copies, use the variation at $a$ just proved, and similarly
at $b$. In this use take the part of a path through $j$ from $a$ to the right, which cannot revisit $L$
because $a$ is its sole attachment.

In the remaining case an end receiving two exits is a single copy, so its actual contact has
degree four. If there are exactly three exits in all, $C$ is connected since a disconnected set
needs at least four internal exits. Apply Lemma~\ref{r19.2} entering by the single exit and reaching
the degree-four contact by the other two, fixing its continuation along $P$. Use the part of a
path through $j$ up to the single entrance, reversing directions when needed. This again gives
a detour between contacts on different sides with the required variation.

Finally there may be one contact on each side, both with two links into $V$. Let $w$ be the
left contact. It cannot be $v$ since $dv$ already uses an extra incidence there. Take a detour
through $j$ between the two contacts. We can arrive at $w$ either from $d$ via $u$ along $P$ or from
$d$ via $v$ backwards along $P$. Either choice is disjoint from the suffix after the right contact.
At least one gives a strong or adjacent passage at $w$. As always use three on the first edge at
$d$. This proves the lemma.
\end{proof}

\begin{lemma}\label{r19.4}
At least two regular positions are good. In the absence of a split all three are
good. In a shore of order greater than four, every regular position separated from the mark by
some split is good. At every position $i$, including any exception, there is at least one odd entry
for every even pair, and at least two odd entries for some even pair. Equivalently, if $N_{i}(b,c)$
denotes the number of possible odd entries at $i$ when $b,c$ are fixed nonzero even contributions
at the other regular positions, then
\[
\min_{b,c}N_i(b,c)\ge1,\qquad\max_{b,c}N_i(b,c)\ge2
\]
at every position, and the minimum is at least two at a good position.
\end{lemma}

\begin{proof}
Induct on the order, using the assertions for smaller shores including the assertion on
every position separated from the marked terminal by some split in a shore of order greater
than four.

No split. If no proper required set contains $d$, use Lemma~\ref{r19.3}. Otherwise make the contractions described above, retaining $d$ as the name of its special vertex. By induction two of its
three links are good. Omit the remaining link $e=dz$ for the choice of a path. Name the other
terminals $i,j,k$, with fixed even signs at $j,k$.

If there is a $d,i$-path avoiding $e$ through $j$ or $k$, make the path odd. The exterior has at
most one prescription. The first link is good for the resulting fixed even signs at $d$, and all
further maps may be taken to be bijections. Thus two odd values are possible at $i$.

Otherwise take the first block of $F$ containing $i$ in the chain just described. Neither $j$ nor
$k$ is in that block or any earlier block, by the route observation. Let $q$ be the exit of this
block towards $z$. Removing $q$ from $F$ leaves the side $V$ towards $z$ containing both $j,k$. There
are at least two links from $q$ into each side, since a side with just one link would be isolated
by an internal two-edge-cut of the quotient. The side of $d$ contains a special vertex and the
side of $z$ contains both $j$ and $k$, so neither can consist of one ordinary terminal. Thus $q$ is a
special vertex with no port, in particular $q\ne i$. The block containing $i$ in question cannot be
a bridge. Otherwise $i$ would be its entry, contrary to the choice of the first block containing $i$
and the fact that $i\ne d$. Take a $q,i$-path in that block avoiding $d$, by $2$-connectivity if $d$ also
belongs to it.

Use Lemma~\ref{r19.2} on $V$ starting along $e$ at $d$, with the kept incidence at $q$. There is again
at most one even prescription off the new path. At $d$ the induction provides at least one odd
entry on $e$ for the resulting fixed even pair. A strong or adjacent passage on the path gives
two choices and all other passages admit bijections. This proves goodness at $i$.

The pieces at a split. Every split has two original positions on either side. Name the two pairs
$d,a$ and $b,c$. Split along all the cuts separating these pairs. They are nested from the $d,a$ end.
Indeed the differences of two incomparable shores have no original ports, and the sum of their
boundaries is at most four by posimodularity of the internal cut function. This contradicts
the boundary bounds. A link cannot skip a nonempty piece, since then that piece would have
at most two exits. In detail, the boundary of the difference of two nested shores is the sum
of the sizes of their internal cuts minus twice the number of links from the smaller shore to
the far side of the larger. The difference contains no original ports. Thus we have an ordered
sequence of pieces, with two links at each join. Each piece is connected by its four incidences.
A bridge forces two singleton sides. The two links of an internal two-edge-cut ending at one
vertex would leave at most one edge from that vertex to the rest of its own nonsingleton side,
which is impossible by bridgelessness. Consequently each piece is a four-port shore or a rung,
an edge with one position of each pair at each endpoint. The same assertions hold for a whole
side of a split.

Any cyclic set of boundary four meeting both sides uses both links internally. With only
one link the two portions would have boundary three each and hence be singletons. With both
links they have boundary four each, since each contains the two distinct link ends. Within a
bridgeless side a proper such portion omits both original outer positions, since at least two of
its exits are internal to the side. It then exhibits a further split separating the original pairs.
On a rung the two link ends already exhaust the piece. Thus a cyclic four-boundary crossing
a join is an interval of whole pieces. Indeed at any interior piece all four join ends are used
and an additional internal exit is impossible. At an end piece a proper portion would give the
further split just excluded. The same observation applies to any other specified order of the
positions.

A choice with four odd positions. We first prove an auxiliary assertion for a smaller marked
shore $A$ with positions $d,a,p,q$, or a marked rung with these end pairs. Suppose there is no
split separating $d,a$ from $p,q$. With all four entries odd, any nonzero signed sum of $p,q$ in $\mathbb{F}_{3}$
can be fitted, leaving $a$ free. We can arrange that $p$ or $q$ is three.

For a rung take three on the link at the mark and the determined unit on the other link.
A nonzero even value on the rung edge gives an odd value of $a$. For a shore without a split,
contract maximal proper required sets as above. Take disjoint paths from $\{d,a\}$ to $\{p,q\}$ by
$2$-connectivity and name them $d$ to $p$ and $a$ to $q$, interchanging names if necessary. Give all
other incidences on these paths even values, fitting all exterior components. The first path
allows at least one odd value at $p$, by induction if $d$ is a contraction and by using a three on
its first edge otherwise. The other path gives a bijection between $a$ and $q$. All even incidences
are fixed first, so these passages can be chosen independently. Negate all data except the
independent unit at $d$ if needed. If $p$ is nonzero in $\mathbb{F}_{3}$, its signed contribution can thus be
made equal to the required sum, so $q$ is zero in $\mathbb{F}_{3}$. Otherwise $p$ already has value three. In
either case $q$ determines an admissible $a$.

If $A$ has a split it separates $d,p$ from $a,q$ up to interchanging $p,q$. Use the ordered sequence
for this partition. Use even joins next to the two end pieces.
Apply the transmission rule preceding Corollary~\ref{r15.6} to the
intervening unmarked pieces. For a single intervening rung choose
opposite inputs in positive coordinates. With no intervening piece
choose the even pair freely. No join has two units.

On the first piece take any possible $p$ by induction or by giving the internal edge of the
marked rung value three. On the last piece use a bijection between $a,q$, also available on a
rung since its internal edge is odd. Use the same negation as before. Proper crossing intervals
have a nonunit on a join, and the whole shore has a three. This proves the auxiliary assertion.

An odd output across a split. Return to the original split into $d,a$ and $b,c$. Let $A$ be its first
piece and $B$ the entire remaining side. We show that $b,c$ are good, with a possible exception
only when both sides are rungs. Take $b$ odd, with $a,c$ fixed even. Take one odd link and one
even link at the split. Any required set crossing the split then has an even exit on each side
by the binary equation on each of its portions.

If $A$ is a four-port shore, choose a good link as the odd one by induction. For every value
of the even link this offers two odd inputs to $B$. On an ordinary shore $B$ use a mixed bijection.
If $B$ is a rung, an odd link at the end opposite $b$ gives a bijection through the odd rung edge.
When the odd link is at $b$, choose the even link sign before invoking goodness of the first piece,
so the three entries at the other end are equal in positive coordinates. The edge is then even
and the two odd positions at $b$ are still related by a bijection.

If $A$ is a rung, take its edge to be three. The link at $a$ is a fixed unit, and the other link
at the mark is even and free. For a bridgeless $B$ this gives at least two odd values at $b$. Use
minimum degree two, the opposite arc affected by the free sign, or the balanced sum equation.
This also works on a rung $B$ when the odd link lands at $c$.

For two rungs the graph is a square. Thus both positions adjacent to $d$ are good by the
preceding choice, using either ordering of the two rungs around the square. For the opposite
position $b$ name the neighbours of $d$ by $a,c$. Switch positive except possibly at $ab$, of sign $\sigma$.
The two routes $dab$ and $dcb$, with value three at the first edge and equal even contributions
at the unused neighbour of $d$, give respectively
\[
3-\sigma a+c,\qquad3+\sigma a-c\pmod{6}
\]
at $b$. Both are odd, and the two are distinct for $c\ne\sigma a$. This proves all assertions for the
square. Since the split was arbitrary and $b,c$ may be interchanged, every regular position
separated from $d$ by a split is good in a shore of order greater than four.

An odd output on the marked side. We still need a value at $a$ for each fixed even pair $b,c$,
and two values for some fixed pair. The choice of the first piece $A$ ensures that it has no split
separating $d,a$ from its links $p,q$ to $B$.

Here one must keep track of the joins inside $B$. A required interval may include $A$ and
just a proper initial part of $B$. If $a$ is a unit, we must prevent a pair of two units at the far
end of this interval even when the two links at $A$ are even.

Starting with $b,c$ apply the transmission rule through the pieces of $B$, ending with even
$p,q$ and avoiding two units at every join. For these even links use induction on $A$, or take
three on the marked rung edge. The only exception is a single rung $B$ with equal even inputs.
Its two links can instead be any odd pair having the required nonzero signed sum. Indeed in
positive coordinates they sum to $-b-c$, and the internal edge is odd, so cannot vanish. Apply
the auxiliary assertion to $A$. The outer even ports $b,c$ protect every crossing interval in this
last case. This proves nonemptiness.

To obtain two values at $a$ with one fixed pair $b,c$, suppose first that $A$ is a four-port shore
and $B$ is not a single rung. Choose the even link pair giving two values by induction on $A$.
Use the transmission rule through $B$ in the other direction this time, obtaining some even $b,c$
while again avoiding two units at every join.

Suppose $A$ is a rung. Take three on its link at $d$, a unit on the link at $a$, and either even
sign on its internal edge. These give two distinct odd values at $a$. We show that the chosen
pair of links can be followed by even $b,c$, avoiding two units
throughout. This is the three-and-unit case of the same transmission
rule. All these choices are independent of the even sign inside $A$.

Now suppose $B$ is a rung and $A$ a shore. If $a$ is good in $A$, take opposite $b,c$ and use
even links. Otherwise $A$ must be a square with $a$ opposite $d$. Indeed the no-split case has
no exception, and any split in $A$ separates $a$ from $d$, so the previous clause of the induction
hypothesis on separated positions applies to $A$ whenever $|V(A)|>4$. Take equal $b,c$ in positive
coordinates on $B$. On the two links choose a three at $p$ and the determined unit at $q$. In the
square $A$ the neighbours of $d$ are the terminals of $p,q$. Give the edge towards $q$ value three
and the edge towards $p$ either even sign. At the endpoint of $q$ the edge to $a$ is fixed even. At
the endpoint of $p$ the edge to $a$ takes two distinct odd values. Thus the port at $a$ has two odd
choices. The three at $p$ protects $A$, and $b,c$ protect the whole graph, the only interval crossing
the split. This finishes the induction.
\end{proof}

\subsection{Fitting the three-port block}\label{sec19.3}
\begin{proof}[Proof of Theorem~\ref{r19.1}]
First suppose no required set missing $s,t$ contains $r$. Deleting $r$ leaves
a connected piece with four ports including the two links to $r$. Indeed a cut vertex in the
bridgeless subcubic graph $W$ would require degree at least four. Each nonsingleton in the
remainder has at least four exits. Thus a bridge requires two singleton sides by the count of
six exits on its two sides. In the absence of a bridge each vertex has internal degree at least
two, so the four terminals are distinct. The remainder is therefore a four-port shore or a rung.
In the first case use input (2) with the three at $s$ and the two links to $r$ as candidates for the
other three. This gives the mixed list at $r$. Both unmarked prescribed nonunits are on the
boundary of any set containing their respective terminals. In a triangle use a three on $rt$, a
unit on $st$ and determine the even entries at $s,t$ by their equations. Any required set missing
$s,t$ in this case misses $r$ as well. It is unbalanced and retains its original boundary in $W-r$.
This proves protection throughout.

Otherwise form the quotient of $W$ specified in Section~\ref{sec19.1}. Let $D$ be the contracted shore
containing $r$, with vertex $d$ in the quotient. In every use of $D$ the only mark is $r$, bearing
the prescribed unit. All other contractions are ordinary unbalanced shores. No required set
missing $s,t$ is lost, since it lies inside one of the contractions.

Keep two good links of $d$ by Lemma~\ref{r19.4}, and denote the third by $e=dz$. If a $d,s$-path
avoiding $e$ goes through $t$, choose it as the odd path. The exterior, including the even value
on $e$, is fixed first. The first link has two choices for every fixed pair of even entries on the
other links of $d$. The free even sign at the ordinary vertex $t$ supplies a second, independent
choice. More precisely the two choices at $t$ give parallel affine maps with different constants.
The images of a fixed two-element set under these maps together exhaust $\mathbb{F}_{3}$. Indeed for
two-element sets $X,Y$ and $u\ne0$ in this field, $uX+Y=\mathbb{F}_{3}$ since $uX$ meets $w-Y$ for every
$w$. Thus the value three at $s$ can be fitted using bijections everywhere else.

We can therefore assume that in $F$, obtained by omitting $e$, the terminal $t$ lies strictly
after the first block containing $s$. A bridge of $F$ must isolate $z$, an ordinary terminal, since
together with $e$ it gives an internal two-edge-cut and $d$ cannot be the isolated terminal. If such
a bridge occurs, the only possibility with $t$ after the block of $s$ and $z$ an ordinary terminal is
$z=t$, since the only ordinary terminals are $s,t$.

Suppose first that $e$ goes directly to $t$. Remove $D$ and $t$ from the original $W$. The nonempty
remainder has four positions, namely the other two links of $D$, the port at $s$ and the remaining
link to $t$. It is connected by the boundary bound, and either a four-port shore or a rung. In
the latter case the two links to $D$ are at different vertices by simplicity of the quotient, so
the two other positions are at different vertices as well. Choose the two even signs at $D$ for
which $e$ has at least two odd options by Lemma~\ref{r19.4}. On the remainder the three at $s$ gives
an odd value on the link to $t$ by a mixed bijection, also valid on a rung. At $t$ at most one of
the choices on $e$ would force the even port to vanish. This proves the assertion in this case.

In the remaining case $F$ is bridgeless. Let $q$ be the exit towards $z$ of the block containing
$s$. Then $q$ has two internal links to each side and is an unmarked special vertex with no port.
Let $V$ be the component of $F-q$ containing $t,z$. Expand $q$ and $V$ in $W$. Their union $B$
has four outgoing incidences, the port at $t$, the link $e$, and the two links of $q$ on the side of
$s$. The set is cyclic and unbalanced because it contains the entire contraction at $q$. The same
minimum degree and boundary arguments as in Section~\ref{sec19.1} show that it is a four-port shore.
No mark lies in $B$.

Within $F$ take a $d,s$-path through $q$ in the chain of blocks ending with the block containing
$s$. Its two incidences at $q$ are the two links of $B$ on the side of $s$. Replace $q$ on the path by
a passage through $B$. Give $e$ an even value. The odd path leaves $d$ by a good link, so two
outputs are available at its start. At $B$ the other even position is the free port at $t$. A strong or
adjacent square passage already supplies two parallel bijections, while for an opposite passage
use the arc affected by $t$ and vary that sign. Again the two independent choices suffice at $s$.
Here the first choice uses the two outputs of $D$ with the sign on $e$ already fixed. The second
uses different constants for the same slope, without changing the value on $e$. Every earlier
contraction is wholly inside $B$ or disjoint from it. Thus internal protection in $B$ and the other
contractions gives all required protections.
\end{proof}

%%%%%%%%%%%%%%%%%%%%%%%%%%%%%%%%%%%%%%%%%%%%%
\section{Opening an edge common to the nontrivial three-edge-cuts}\label{sec20}
A chain needs three facts about an opened edge. We can carry an
even value forward, start an odd cycle of pieces with two units,
and fit a three opposite a unit with either integer sign. The
last assertion requires control of the parity in (1). The next
observation will also handle the single remaining port in
Section~\ref{sec23.2}.

\begin{lemma}[A parity-reversing involution]\label{lem:toggle}
Prescribe all the ports of a signed graph modulo six. Suppose
that no choice of signs makes the sum of their contributions zero
modulo six. Then the nowhere-zero modular extensions admit a
parity-reversing involution that preserves the set of internal
edges of residue three. In particular the two counts agree.
\end{lemma}
\begin{proof}
Fix an order on the negative circuits. Given an extension $f$,
delete the internal edges of residue three. The remaining graph
is unbalanced. Otherwise switch it positive and sum the original
vertex equations in these coordinates. The retained edges cancel,
and each deleted edge contributes $3+3=0$ modulo six. This gives
a forbidden signed sum of the prescribed ports.

On the first negative circuit still present add three at both ends
of every edge. This preserves transmission and conservation, since
$3=-3$ modulo six. It interchanges $1$ with $4$ and $2$ with $5$,
so no zero is introduced and the set of edges of residue three
is unchanged. We therefore choose the same circuit on repeating
the operation. This involution reverses parity, as the circuit
has an odd number of negative edges.
\end{proof}

\begin{theorem}\label{r20.2}
Let $H$ be a simple cubic $3$-edge-connected graph. Suppose that $e=uv$ belongs
to every nontrivial three-edge-cut. Let $Y=H-e$ have a signature making it unbalanced, and
retain the two severed ends as ports. Then the following hold.

\noindent\hangindent=2em\hangafter=1
\makebox[2em][l]{\normalfont(1)}Any two signed integers of magnitudes $3,1$ or $3,5$ extend to a $6$-flow, in either order.

\noindent\hangindent=2em\hangafter=1
\makebox[2em][l]{\normalfont(2)}There is a $6$-flow with two unit ports. In fact one can prescribe either sign of magnitude
one at either specified port, leaving the other integer in $\{\pm1,\pm5\}$.

\noindent\hangindent=2em\hangafter=1
\makebox[2em][l]{\normalfont(3)}Either port can be prescribed any of $\pm2,\pm4$, leaving the other integer in this set. Moreover, for some fixed $\epsilon\in\{1,-1\}$ and some permutation $\pi$ of $\{2,4\}$ all pairs
\[
(a,\epsilon\operatorname{sgn}(a)\pi(|a|)),\qquad a\in\{\pm2,\pm4\},
\]
extend.
\end{theorem}

\begin{proof}
Set $D=H-\{u,v\}$, retaining its four ports. A nonsingleton subset of $D$ has at least
four exits. Indeed a cut of size three there would be nontrivial and miss $e$. The graph $D$ is
connected since two components would require six exits. A bridge would force each of its sides
to have three exits, hence to be a singleton. Thus $D$ is either an edge with two ports at each
end or a four-port shore. In the latter case no vertex has two ports, since its only internal
edge would be a bridge.

Every nonempty proper subset of $Y$ has at least three exits. When precisely one terminal is
present count $e$ in $H$, and otherwise use the side without a terminal. For two fixed integers of
total magnitude $A$, a failed compatible lift therefore gives at least $(12-A)/2$ pairwise disjoint
nonadjacent connected unbalanced proper sets with boundary weight four by Corollary~\ref{r3.3},
counting the fixed magnitudes in that weight. Such a set cannot meet a fixed port of magnitude
at least three, since it would have at least two further exits. A set missing both ports lies in
$D$ and has four unit exits.

First consider (3). When $D$ is balanced, take a modular flow on $Y$ with even ports by
Lemma~\ref{r2.4}. Indeed $Y$ is bridgeless by $3$-edge-connectivity of $H$. When $D$ is unbalanced,
use Theorem~\ref{r15.1}. At each of $u,v$ choose three equal nonzero even contributions modulo
six. The two independent choices give four distinct all-even lists at $D$, of which at most two
can fail. Select one which extends with all unbalanced sets of boundary four in $D$ protected.
Either construction precludes a member missing both terminals. Negate if necessary to fit a
prescribed even residue. Choose the representative of the other residue to give compatibility,
which is possible since the two choices differ by six. For $(2,2),(2,4),(4,4)$ in absolute value
at least four, three, two members respectively would be necessary, but at most two, one, zero
can occur. This proves the lift. Use this same modular flow up to negation for all inputs. The
number of magnitudes equal to two has parity $h$ by (1), so $\pi$ is the identity for $h=0$ and
an interchange for $h=1$. If $r_{1},r_{2}\in\{\pm2\}$ are the nearest representatives of its original port
residues, the sign ratio is $\epsilon=(-1)^{h}r_{2}/r_{1}$, as claimed.

For (2) designate the input terminal as $u$. If $D$ is unbalanced, take one odd and one
even link on each side from the terminals to $D$. For arbitrary even entries use a bijection of
the odd symbols at $D$. Such a bijection exists at a strong passage by (M), since a relation
of minimum degree two on three symbols contains the complement of a permutation, hence
contains a permutation. At a square passage one can use either arc for opposite positions, or
the long arc for adjacent positions. For balanced $D$ switch it positive and solve by the sum
condition of Lemma~\ref{r9.6}. In the single-edge case take the odd positions at distinct ends so the
edge is odd. In every case the equations at $u,v$ and link transmissions are also bijections of
the odd residues. Some unit is therefore sent to a unit. By negation arrange the prescribed
unit residue at $u$. Choose the representative at $v$ for compatibility. If the magnitudes are $1,1$
or $1,5$, at least five or three members respectively would be necessary, but only two or one
can meet the terminals. Protection in $D$ excludes every other member. This proves (2).

For (1) let $u$ have the prescribed three. Suppose first that $D$ has no two disjoint nonadjacent
connected unbalanced sets of boundary four. We need a modular flow with a three and a unit.
If $D$ is unbalanced, take one odd link at each side and choose the two odd positions consecutive
in the square case. Fix the two even entries arbitrarily. The relation at one parity has minimum
degree two by (M) or the long arc of a square. The induced outputs at $v$ include a unit, since
the ordinary vertex equations with one fixed even entry and link transmissions are bijections.
If $D$ is balanced, switch it positive. At one terminal the signs of its two links to $D$ differ, since
otherwise $Y$ is balanced. Again make one link at each side odd, using distinct ends in the
single-edge case. Eliminate the two odd links by the equations at $u,v$ in the sum condition
on $D$. The even link at the terminal with unlike signs has coefficient $\pm2$, and the output at
$v$ has coefficient $\pm1$. The two choices on that even link give two distinct odd outputs, one of
them a unit. Extend as in (2).

Negate to fit the prescribed unit residue. No signed sum of a
three and a unit is zero modulo six. Lemma~\ref{lem:toggle}
therefore gives extensions of both parities, so we may impose (1).

Finally suppose there are two such sets $Y_{1},Y_{2}$ in $D$. Let $D^{\prime}$ be the intersection of the
subsets of $D$ of boundary four containing $Y_{1}\cup Y_{2}$. This family contains $D$ itself. It is closed
under intersection by submodularity, since each intersection and each union is a nonsingleton
subset of $D$. Thus $D^{\prime}$ has four exits. It is connected, since two components would require at
least six exits. As no edge joins $Y_{1}$ to $Y_{2}$, there is a vertex $w\in D^{\prime}-(Y_{1}\cup Y_{2})$. Exclude this
vertex. Take all maximal unbalanced subsets of $D$ with four exits avoiding the exclusion. Each
is a four-port shore by the argument for $D$. Distinct members are disjoint, since a common
vertex gives a common edge by minimum internal degree two and cubicity, so submodularity
gives boundary four for their union. The two chosen sets are in different members.

Contract the maximal shores in $H$, keeping the old signs on the surviving edges. The
quotient is loopless and $3$-edge-connected. Fix the alternative of Theorem~\ref{r15.1} on each shore,
giving the strong vertices any cyclic order and the other vertices their square order. By
Lemma~\ref{r20.1} take a circuit through $e$ turning at one special vertex and passing another. We
shall assign odd residues on the path from $u$ to $v$ obtained by deleting $e$. Except for a possible
return below, use even contributions for all unused incidences of this path. Solve off it as in
Lemma~\ref{lem:exterior}, since every nonempty remaining set has
at least three exits with severed ends counted. Give all chords
nonzero even values. This protects the unbalanced four-boundaries
inside every selected shore off the path.

If the path uses opposite positions at some square, the two arcs there give a bijection at
either parity. At a turn retain minimum degree two at one parity. At all other passages fix
bijections at fixed parities. Thus we can prescribe total parity and still obtain two distinct
outputs at $v$ for any odd input. Suppose instead that all passages are strong or adjacent
squares. Use the first special vertex along the path to prescribe parity, and at the second
retain minimum degree two at one parity. Keep fixed bijections at all later passages. At a
strong first vertex (M) gives a partner for every input at either parity.

At an adjacent square first vertex, the short arc is available when the two unused contributions have one specified relative sign. Indeed the two vertices off that arc need three equal
even residues each. The long arc is available in any case. If one unused edge is a chord or
they lead to different components, choose the chord sign or negate one component to obtain
the required relative sign before making the other passage choices.

If both unused links lead to one component, join them there by a simple path, possibly
a single vertex. Give this return odd values too. Solve off the entire union first, with even
attachments and even unused chords. On the return take an ordinary or mixed bijection of
fixed parity at every vertex. Start it with a three at one of the two unused positions of the first
square. This fixes the two return incidences and protects that square. To check the remaining
two entries, use square coordinates with just edge $30$ negative and let the four outside ternary
contributions in cyclic order be $r_{0},r_{1},r_{2},r_{3}$. The negative of the contribution on $30$ at $0$, and
then the contributions at the initial ends of $01,12,23$, are
\[
k,\quad k-r_0,\quad k-r_0-r_1,\quad k-r_0-r_1-r_2,\qquad k=-\sum_{i=0}^3r_i\ \text{in }\mathbb F_3.
\]
All four outside contributions are odd. Thus the two opposite pairs of even internal edges
give the two parities. Each displayed expression has coefficient $1$ or $-1$ at each variable.
For a fixed input at most two output values are forbidden by nonvanishing on the two even
edges. At either parity a partner therefore exists. The protected square assignments admit
this calculation also after the fixed coordinate and parity changes of the square alternative.

All passages after the first are chosen after the exterior choices are fixed. Odd joining edges
contribute a fixed parity, so the choice at the first special vertex gives the required parity. The
second special vertex gives at least two odd outputs, distinguished by the remaining bijections.
One output at $v$ is a unit. Simultaneous negation fits its residue, preserving the three at $u$
and the chosen parity.

In both cases of (1) at most one disjoint nonadjacent member missing both terminals can
occur. In the last construction it would have to contain the single excluded vertex, since
otherwise it lies in one of the protected maximal shores. With magnitudes $3,5$ two such
members would be required. With magnitudes $3,1$ four members would be required, at most
one meeting the terminals. Both are impossible, completing the proof.
\end{proof}

%%%%%%%%%%%%%%%%%%%%%%%%%%%%%%%%%%%%%%%%%%%%%
\section{The local conditions at a small cut}\label{sec21}
We collect the precise consequences of the preceding results which we shall use in the remaining
sections. A link is an edge between two vertices, as opposed to a port. Its transmission from
one end to the other is $a\mapsto-\sigma a$. A contribution at a port may be negated on switching its
vertex.

\subsection{Two alternatives at a leaf}\label{sec21.1}
For a leaf $W$ as in Section~\ref{sec4}, choose one of the following alternatives once and for all.

\noindent\hangindent=2em\hangafter=1
\makebox[2em][l]{\normalfont(1)}Use a vertex with fixed changes of sign at its incidences if $W$ switches to at most
one negative edge, or is the exceptional subdivision of the negative triangle in $K_{4}$ of
Proposition~\ref{r9.17}. Any list satisfying the equation over the integers at the vertex, with
magnitudes at most five and none zero, extends after the prescribed changes of sign.
Moreover $\nu(W)\le1$ in this alternative.

\noindent\hangindent=2em\hangafter=1
\makebox[2em][l]{\normalfont(2)}Otherwise, for every list of three nonzero even residues we have the extensions in (7).
For each list of residues consisting of three, an odd entry and a nonzero even entry, fix
the nearest representatives, breaking ties arbitrarily. There is a parity $p\in\{0,1\}$ such
that each choice of changes of parity $p$ whose resulting total magnitude is at most ten
extends to an integer $6$-flow.

Indeed the first alternative and the even assertion in the second are the choices made in the
proof of Theorem~\ref{r17.2}. A single negative edge meets every negative circuit in that signing. In
the exceptional graph the suppression of the three terminals gives $K_{4}$, which has no disjoint
circuits. For the mixed assertion take a modular extension from Theorem~\ref{r18.1}. If the nearest
representatives sum to $s$ and the extension has parity $h$, choose $p$ by $2h+s+2p\equiv0\pmod{4}$.
Changing a representative adds two modulo four. Apply Corollary~\ref{r18.2}.

\subsection{The four-port relations}\label{sec21.2}
An unmarked four-port shore has the lists of Lemma~\ref{r9.6} if balanced, and the alternatives
of Theorem~\ref{r15.1} if unbalanced. In particular an unbalanced shore permits at least fourteen
all-even lists. Choose the strong or square alternative there before assigning the entries. With
two fixed even entries a strong passage allows affine bijections of both slopes in the union over
the two parities. A strong or adjacent square passage offers two parallel bijections. At an
opposite square passage either arc gives a bijection with a nonzero constant determined, up
to sign, by the unused even entry on that arc. In all cases every unbalanced four-boundary
within the shore is protected.

Off a chosen path, Lemma~\ref{lem:exterior} supplies the even
attachments once every nonempty remaining set has at least three
exits, with severed ends counted. The contractions there must be
unmarked. The lemma allows one prescribed even sign in each
component.

%%%%%%%%%%%%%%%%%%%%%%%%%%%%%%%%%%%%%%%%%%%%%
\addtocontents{toc}{\protect\contentsgroup{V. Fitting the pieces together}}
\section{The components left after the two-port pieces are removed}\label{sec22}
Let $\mathcal{R}$ be a family of disjoint connected cubic graphs with ports. In each member $R$ suppose
\[
d_{R}(X)\ge3\qquad(\varnothing\ne X\subseteq V(R)).\tag{11}
\]
In particular $R$ has at least three ports. In each $R$ designate an even number of ports to be
odd. Pair all the designated ports of the family, allowing pairs in the same member. Label
each pair by a bit. At a pair labelled one require different types, and at a pair labelled zero
require the same type. There is no condition on the signs. The other ports are even.

\begin{theorem}\label{r22.1}
The required types on the designated ports can be chosen so that each $R$ has
a nowhere-zero integer $6$-flow. The choices can be made before a prescription of magnitude
two or four at any one even port of each $R$. Each such prescription can subsequently be fitted
without changing any of the odd types.
\end{theorem}

There are two reasons for the order of choices in Theorem~\ref{r22.1}. On a circuit of two-port
pieces the odd types have to agree simultaneously. On a tree the integer at the next even port
is known only after the preceding component has been fitted.
The modular and integer arguments use the same forest.
In Section~\ref{sec22.5} a vertex visited twice may leave a
four-boundary unprotected. Section~\ref{sec22.6} assigns disjoint,
pairwise nonadjacent failures to distinct degree-four vertices
of the forest. In Section~\ref{sec22.7} every such vertex can
account for at most two units of matching deficiency. A nonempty
set of internal vertices containing $c$ of these vertices
has at least $2c+2$ exits in the forest.
This is the inequality that makes the two arguments fit.

\subsection{Three-edge-cuts and the odd ports of a block}\label{sec22.1}
By Lemma~\ref{r2.3} the minimal nonsingleton three-exit sets are disjoint leaves. This is the only uncrossing of three-edge-cuts needed here.
First perform any vertex replacements furnished by the first case of the leaf result in
Section~\ref{sec21}. Retain the signs specified by the replacement, including changes of coordinates
at ports. This preserves (11) by taking preimages. A required integer at a port is changed
only in sign. The order decreases, so we may assume that all current leaves have the second
alternative. Contract these leaves simultaneously. Denote their vertices by $M$ in the resulting
graph $J$. Every nonsingleton set of boundary three in $J$ contains a mark from $M$, by taking
preimages. The boundary bound excludes loops and parallel edges.

Choose an inclusion-minimal set $A\subseteq M$ such that all designated ports survive on deleting
$M-A$ and each component of
\[
K=J-(M-A)
\]
has an even number of designated ports. The choice $A=M$ is possible. We call the members
of $A$ active. The remaining marks are inactive. Retain severed incidences of $K$ as free even
ports. Edges between inactive marks may be given arbitrary nonzero even residues. If $K$ is
empty, every mark is inactive and no designated port is present. Assign arbitrary nonzero
even residues also at all ports of $J$. In this case the construction below gives the empty forest,
and the integer argument still applies.

A block here is a component left on deleting the bridges of $K$. Give a bridge odd parity
if either side in its component has an odd number of designated ports. This is forced by the
equations modulo two. Regard both ends of each bridge as ports of the corresponding blocks.
Each block has an even number of odd ports. Each has at least three ports in all, by (11) on
preimages.

\begin{lemma}\label{r22.2}
In a nonsingleton block every active mark is incident with an odd port of the
block. In a singleton block an active mark has exactly two odd incidences.
\end{lemma}

\begin{proof}
A nonsingleton block is bridgeless and subcubic, hence $2$-connected. A vertex has at
most one port there. If an active mark bears no designated port, its deletion must leave a
component with an odd number of designated ports. Otherwise we could remove it from $A$.
The rest of its block remains connected. Thus a bridge at the mark must separate an odd
number of designated ports from the block. In a singleton the only possibilities by parity are
zero and two. In the former case the mark could again be removed.
\end{proof}

At an active mark use two odd incidences, at least one of residue three, and an arbitrary
nonzero even residue at the third. These are precisely the mixed lists just obtained. At
an inactive mark take arbitrary nonzero even residues. In either case the choice of integer
representatives will be made later.

In a block call a nonsingleton set of boundary three a three-port shore. For each proper
such shore there are at least two internal exits in the block, so there is at most one port of the
block in it. The shore contains an active mark. Consequently it has exactly one such port, at
the mark, and that port is odd. The proper three-port shores at a fixed mark form a chain,
by the noncrossing assertion. The chains at different marks are disjoint. Indeed the shores
are sets of boundary three in $J$ and no one of them can contain a second active mark.

Contract the largest shore at each such mark, retaining it as a marked terminal. A proper
nonsingleton set of the resulting block has at least four exits, and the block is still bridgeless.
It is simple by the boundary bound. The following observation specifies what is retained on
expansion. We require a nonunit on a boundary of size four whenever the set contains a circuit
and contains an active mark or an unbalanced circuit. We call this protection. At this step
and below a nonunit is a residue in $\{2,3,4\}$.

\begin{lemma}\label{r22.3}
At the contracted terminals prescribe mixed lists, each with its
designated port odd and at least one of its two odd entries equal to
three. All these lists can be retained on restoring the chains. Every
proper three-port shore then has a three on its boundary. Every required
cyclic four-boundary inside a chain is protected, and one crossing a
restored shore partially cannot have four unit exits.
\end{lemma}

\begin{proof}
Between consecutive three-port shores, counting the marked vertex as the innermost
one, there are two links on each side. A link passing straight through would leave at most two
exits at the nonempty difference, which is impossible. Every nonsingleton set in the difference
has at least four exits, as it misses all active marks. Thus the difference is connected, and
a bridge would require two singleton sides. In the latter case we have a rung, an edge with
a link of each pair at each end. Indeed each pair of links has distinct ends in the difference.
A common inner end could be added to the smaller shore, or a common outer end removed
from the larger one, to give a set with two exits. If the difference is bridgeless it is a four-port
shore.

\emph{Restoring the triples.} Work from the outside in on each chain. At consecutive shores $D_{0}\subset D$, consider the entire three-port graph $D/D_{0}$, retaining a mark $r$ at the image of $D_{0}$. Its terminals are $r$ and the two
outer link positions. It is bridgeless. Every proper nonsingleton set has at least four outgoing
incidences. Indeed a smaller three-port shore missing $r$ would have no active mark, and one
containing $r$ would lie strictly between $D_{0}$ and $D$. Its completion by a vertex is simple, cubic
and has only trivial three-edge-cuts. The triangle is allowed.

If the designated port at $r$ is a unit, the other prescribed odd position carries three. The
hypotheses of Theorem~\ref{r19.1} hold for $D/D_{0}$, with its sole mark at $r$, the outer link of value
three as the second terminal, and the even outer link as the third. Apply that theorem
directly. It gives a three and an even value on the two links at $r$ and protects the required
sets in the quotient. Its free even sign may be fixed by negation, since the three is unchanged
and the designated unit can be reversed independently at $r$. This last reversal preserves every
required protection. If the designated port is three instead, any odd value on the inner odd
link suffices. Use an affine bijection of the mixed relation with fixed even positions on the
four-port difference, or the sum equation after switching in the balanced case. On a rung take
the two odd positions at different vertices and its internal edge odd. Every set through $r$ is
then protected by the designated three. In both cases the next inner triple is of the required
form.

Complete this step on \emph{all} chains before checking crossing sets.
Every proper three-port shore belongs to one of these chains by
Lemma~\ref{r22.2} and the preceding cut argument. Thus each now has
a three. This fact uses only the triples produced at successive steps.

\emph{Partial intersections.} Let a cyclic set of four unit exits meet
both a proper restored shore $D$ and its exterior, without containing
$D$. Let $X$ and $Z$ denote the parts of this set inside and outside $D$, respectively, and let $j$ be the
number of links between these parts. The designated port is a port
of the block, so $j\le2$. Counting in the block gives
\[
       6\le d(X)+d(Z)=4+2j.
\]
If $j=1$, both boundaries have size three. Each consists of two units
and the joining link, which is even by the binary equation. Neither
part can be nonsingleton by the triple assertion just proved, and two
vertices joined by one edge contain no circuit.
If $j=2$, bridgelessness of $D$ gives $d(X)\ge4$. Also $d(Z)\ge4$,
since otherwise $d(D\cup Z)=3+3-4=2$, contrary to (11).
Both sizes are therefore four. The two links at $D$ have opposite
parities. The binary equation forces one even exit among the two
remaining exits on each side, again impossible.

\emph{Containment and projection.} For a required set inside a chain
take the smallest shore $D$ containing it and the next smaller $D_0$,
allowing the innermost marked vertex. If the set misses $D_0$, the
assignment on the difference protects it. Otherwise, by the partial
intersection argument, a four-unit example must contain $D_0$.
Contract $D_0$ to $r$. Its image retains the same exits and a mark.
A cyclic image is protected by Theorem~\ref{r19.1} in the unit case
and by the designated three otherwise. A tree with four exits in a
cubic graph has two vertices. Of the two exposed incidences at $r$
at least one is a nonunit. This also shows that contracting a whole
restored shore inside any larger four-unit set preserves cyclicity.
Using the marked quotient in the unit case is essential. Removing
$D_0$ from a set containing both inner links can leave five exits
on the difference, outside the four-boundary test there.
\end{proof}
\subsection{The blocks with three incidences}\label{sec22.2}
An ordinary singleton with two odd positions gives an affine bijection between their ternary
coordinates as soon as the third residue is chosen. Here odd residues are identified with $\mathbb{F}_{3}$
by reduction modulo three. The constant of this map is nonzero. At a marked singleton the
relation consists of all pairs with at least one coordinate zero. The latter assertion also suffices
for a nonsingleton block with just three ports after contraction of terminal chains.

\begin{lemma}\label{r22.4}
Let a nonsingleton block have three ports, two of them odd. After contracting
the terminal chains it admits each of the pairs
\[
(3,\text{unit}),\quad(\text{unit},3),\quad(3,3)
\]
in the odd positions, with arbitrary unit sign and the even sign free. The assignment protects
all required four-boundaries and uses only the mixed lists at the marks.
\end{lemma}

\begin{proof}
The entire block has boundary three, so it contains an active mark and that mark
bears an odd port. Name a terminal with prescribed three $s$, the other odd terminal $r$, and
the even terminal $t$. When both odd positions carry three choose a marked one as $s$.

Suppose $r$ is marked and bears a unit. Apply Theorem~\ref{r19.1} before deleting $s$. If $s$ is
also marked, the ordinary equation there with a three at its port gives a unit and a nonzero
even value on its two links. This is an allowed mixed list, and the port three protects all sets
containing $s$.

In the remaining cases delete $s$. The remainder is connected by $2$-connectivity and every
nonsingleton set in it has at least four outgoing incidences. Its four terminals are distinct
unless the block was a triangle. Indeed a bridge requires two singleton sides, and a vertex
with two ports in a larger remainder would yield such a bridge. All sets containing $s$ are
protected by its three.

If $r$ bears a unit and is ordinary, $s$ is marked. Give one position towards $s$ a unit, leaving
the other and $t$ even and free. In a four-port shore fix both even signs arbitrarily and take a
bijection on the odd positions, using the sum equation in the balanced case. A bijection of
three symbols sends some unit to a unit. Simultaneous negation fits the required unit at $r$. In
a triangle take the unit link towards $s$ at $t$ and use three on $rt$. Both ordinary vertices then
have a unit and a three, which determine the even values. The marked $s$ accepts the two link
signs.

Finally let both odd terminals bear three. Treat $r$ as ordinary and give one position
towards $s$ a unit, leaving the other and $t$ even and free. A four-port shore gives a mixed map
of nonzero constant. In the balanced case take two equal even contributions after switching.
At a strong or adjacent square passage two different constants are available, and at an opposite
square either arc suffices. Thus the input three has a unit output. For a triangle take the unit
link at $t$. Choose a unit on $rt$ and take the contribution at $t$ from the link to $s$ equal to that
from $rt$. Both remaining even values are nonzero. In all cases an ordinary terminal with a
three receives a unit and an even residue on its other two edges. This proves the lemma.
\end{proof}

A three-port block with no odd position has no active mark by Lemma~\ref{r22.2}. It can only
be a singleton. We next prepare the other blocks.

\subsection{Blocks with at least four incidences}\label{sec22.3}
Work after the contractions in Lemma~\ref{r22.3}. In a block with at least four ports every nonsingleton set has at least four exits. Contract the maximal cyclic sets of boundary four which are
unbalanced or contain an active mark. Here a set is cyclic if its induced subgraph contains
a circuit. Each such set is connected, has minimum internal degree two and induces a four-port shore. For example, a vertex of internal degree at most one could be deleted to leave a
nonsingleton set of boundary at most three. A bridge would need three ports on each side,
and a disconnected set cannot have boundary four. Two intersecting sets share an edge by
cubicity. The boundary bound and submodularity now give boundary four for their union,
proving disjointness of the maximal sets. The whole block may be one contracted shore.

At an unmarked contraction use the strong or square assignments of Theorem~\ref{r15.1}. At a
contraction containing a mark, every mark in it is at one of the designated odd positions, by
Lemma~\ref{r22.2}. For two odd positions we shall use a full row and a full column in the relation
on their ternary coordinates.

We give a separate argument below. When there are four odd positions we shall use
two paths, allowing a limited number of unprotected sets. At no point do we require a flow
equation at the contracted vertex of a four-port shore.

\subsection{A four-port shore marked only at odd terminals}\label{sec22.4}
Let $D$ be a simple bridgeless four-port shore. As usual, the terminals are distinct, the graph
is cubic counting ports, and every nonsingleton set has boundary at least four. At a mark
we permit an arbitrary mixed list in which at least one odd entry is three. A cyclic set of
boundary four must be protected if it is unbalanced or contains a mark. This means that
at least one boundary value is a nonunit. Let $x,y,u,v$ denote the contributions at the four
positions, with a nonempty set of marks among the terminals of $x,y$ and no other marks. We
use the same letters for ternary coordinates at odd positions. A cross in a ternary relation is
the union of a full row and a full column.

\begin{lemma}\label{r22.5}
The following two assertions hold with all the required protections.

\noindent\hangindent=2em\hangafter=1
\makebox[2em][l]{\normalfont(1)}For any two fixed nonzero even residues $u,v$ the relation on odd $x,y$ contains a cross.

\noindent\hangindent=2em\hangafter=1
\makebox[2em][l]{\normalfont(2)}Suppose no internal two-edge-cut separates the positions of $x,y$ from those of $u,v$. With
all four positions odd, prescribe any nonzero signed sum of $u,v$ in $\mathbb{F}_{3}$. The relation on
$x,y$ contains a cross.
\end{lemma}

\begin{proof}
We prove (1) and (2) together by induction on $|V(D)|$. The recursive
calls are on proper marked contractions before shrinking, or on marked
pieces of a split. Rungs and single vertices are treated directly.

Composition on either side
with a relation of minimum degree one on both sides preserves a cross. A mixed passage at
a mark gives the cross with centre $(0,0)$ for every allowed even sign. A balanced ordinary
four-port shore, switched positive, accepts every list of nonzero residues of sum zero
by Lemma~\ref{r9.6}. An unbalanced ordinary shore admits at least fourteen
all-even lists and has the strong or square mixed relations of Theorem~\ref{r15.1}. In particular at a
fixed even pair the mixed relation contains a line of nonzero constant. For a strong or adjacent
square passage use the two parallel lines given by minimum degree two. For an opposite square
use either arc.

We need one elementary calculation. Suppose $(x,u)$ ranges over a cross $P$ and $(y,v)$ over a
cross or a line $Q$ of nonzero constant, independently. Allow simultaneous negation. Prescribing
a nonzero signed sum of $u,v$ and requiring at least one of $x,y,u,v$ to vanish in $\mathbb{F}_{3}$ leaves a
cross on $x,y$. Absorb the signs in $u,v$ and reduce the sum to one. Let $P$ be given by $x=a$ or
$u=b$. It suffices to obtain a full row and a full column in
\[
T=\{(gx,gy):(x,u)\in P,(y,v)\in Q,g=\pm1,u+v=g,xyuv=0\}.
\]
If $Q$ is the cross $y=c$ or $v=d$, take $x=a$ and $v=d$. Choose $g=d$ if $d\ne0$, and either sign
otherwise. With $u=g-d$ this gives a full row since $uv=0$. Interchanging the roles gives a
full column. For a line $v=\epsilon y+d$ with $d\ne0$, take $x=a$ and $g=-d$. If $y\ne0$, then $v$ is zero
or $g$, so $u=g-v$ again gives the full row. To obtain a column take $u=b$. If $b\ne0$ choose
$g=b$, and otherwise choose either sign. Then $v=g-b$ determines $y$, and $x$ is arbitrary since
$uv=0$.

No nontrivial internal two-edge-cut. Contract the maximal proper cyclic four-boundaries
enclosing a mark or unbalanced. These shores are disjoint, each with at most one original
port. Indeed a proper cyclic four-boundary containing two or more original ports would give
a nontrivial split, or have fewer than two internal exits. Thus no two of these sets can exhaust
the shore. Intersecting sets share an edge by the minimum internal degree, so their union
and intersection have boundary four, contradicting maximality. The quotient is simple and
$2$-connected. Two parallel links would violate the incidence bound or maximality, or give an
excluded split if the two vertices exhausted the quotient. A cut vertex would have to be a
contraction, with two links to each of two components. No ordinary singleton can have two
links to that contraction, and a larger side would give an excluded split.

For (1) take a path between the two odd terminals through one specified even terminal.
Such a path exists by $2$-connectivity, by joining that terminal to the ends with disjoint paths.
Give the path odd values and the other incidences along it even values. There is at most one
even prescription off the path. All remaining contractions are
unmarked, and every nonempty set still has at least three exits
by expansion. Thus Lemma~\ref{lem:exterior} gives the even
attachments directly. A chord is
free in sign. At a contraction with a mark the induction in (1) gives a cross, since the mark
is at the original odd end. At ordinary unmarked contractions use the mixed bijections. At
least one passage on the path gives a cross, as required.

For (2) use two disjoint paths from $\{x,y\}$ to $\{u,v\}$, which
exist by $2$-connectivity. Relabel within the pairs so that a marked
end lies on the first path. We record a fact for \emph{each feasible pairing}.
Fix the pairing and minimize the distance between the paths. If it
exceeds one, let $C$ be the component off the paths containing the
interior of a shortest connection. A second contact on either path
allows a detour through the first vertex of the connection in $C$ on
that side. Join this vertex inside $C$ to a neighbour of the second
contact and return there. This shortens the distance while preserving
the ends. Hence $C$ has just one contact vertex on either path.
It has no port. A singleton is impossible by simplicity and minimum
degree three. A larger $C$ needs at least four attachments. The two
contacts must be contractions with two links each. Adjoining $C$ to
either gives a proper required four-boundary, contrary to maximality.
Thus there is a joining edge. In an uncontracted cubic shore the same
argument ends earlier, since neither contact can take two links.
Use odd values on both paths and fit the exterior with even attachments. The first path gives
a cross for any fixed even assignments. If the other path gives no cross, choose its affine map
to have nonzero constant. A strong or adjacent square passage allows this directly. Otherwise
vary the sign at the joining edge, using the arc affected by this edge at an opposite square.
This variation is made before fixing the cross on the first path. The preceding calculation
proves (2), protecting the entire shore as well.

Decomposition along a split. An internal two-edge-cut with both sides nonsingletons has two
original ports on each side. Either side is a four-port shore or a rung, namely two adjacent
cubic vertices with one outer and one joining position at each vertex. We use the usual
ordered decomposition along all cuts separating a given partition into pairs of Section~\ref{sec14}. For
clarity, the cuts are nested from one end. For two incomparable such cuts each difference has
no original port and their boundaries sum to at most four by posimodularity, contradicting
bridgelessness and the four-incidence bound. The successive pieces have four ports each. No
link skips a piece, since a single through link would leave the intervening nonempty piece
at most two exits. The bounds on nonsingleton sets give connectedness, and a bridge in a
piece forces two singleton sides. At a rung the two incidences in the same direction must be
at distinct vertices, by bridgelessness of the original shore.
The pieces have no further split separating their facing pairs, by
construction. Lemma~\ref{r13.9} therefore identifies every crossing
cyclic four-boundary as an interval of whole pieces.

For (1), if a split separates $x$ from $y$, take one odd link and one even link across that split.
Use induction on each marked side and the ordinary mixed maps on the others. On a rung
prefer the odd link at the vertex opposite the odd outer end. The intervening edge is then
odd and the two even signs are arbitrary. If the two rungs disagree, choose the odd link as
required at one of them. On the other, at the vertex with two even positions, choose the even
link sign fitting the prescribed even entry. Its internal edge is even. The odd passage at the
other vertex still gives a bijection or a cross. Every cyclic four-boundary spanning the split
has two remaining exits on each side. The odd and even links force one of each parity among
these exits on each side. Thus all such sets are protected.

For the remaining cases we use the transmission rule preceding
Corollary~\ref{r15.6}. Starting with a fixed even pair at either end
of a sequence of unmarked pieces, we may finish with an even pair
and keep a nonunit on every intermediate join. The only exception
is a single rung with equal inputs in positive coordinates.

The signed sum when a different partition separates. For (2) suppose a split exists, necessarily
separating $x,u$ from $y,v$ up to relabelling, with a mark on the $x,u$ end. Decompose for this
partition. On the first piece a fixed even pair towards the next piece gives a cross on $x,u$
by induction, also immediate on a marked rung. If the last piece has a mark, it too gives a
cross on its outer pair for arbitrary even inputs. Otherwise choose the even inputs there for
a line of nonzero constant. For an unbalanced piece every even pair works, and for a positive
piece or rung use equal contributions in positive coordinates. On a rung its internal edge is
odd, so the line is attained. Fit the intervening sequence from that end by the transmission
observation. All internal joins have a nonunit, so only the full interval needs attention.

The sole exception to this construction is a single intervening rung unable to fit the chosen
relative sign. This case requires the last piece to be unmarked and balanced or a rung. Use
equal even contributions at the intervening rung on the side of the first piece. This supplies a
three and a unit in either order towards the last piece. In positive coordinates on the latter,
if the two links have the same transmission sign, the resulting odd pair has a fixed nonzero
sum, giving the required line on $y,v$. If their transmission signs differ, opposite even inputs
there correspond to equal signs on the intervening rung, and equal even inputs correspond
to opposite signs. The latter choice was available in the original construction. Thus in the
exceptional case the two transmission signs agree. On a last rung use either order of the three
and unit to avoid zero on its internal edge. For a prescribed outer value just one choice at its
vertex could force zero. Again only the entire interval needs protection. Apply the calculation
with $P,Q$ to conclude (2).

Both odd positions at the same end. Finally for (1) the remaining partition separates $x,y$ from
$u,v$. Starting at $u,v$ transmit through all pieces except the last, which contains the marks.
An even input there gives the desired cross by induction or by the marked rung rule. The only
exception is a single ordinary rung forcing an odd pair with a prescribed nonzero signed sum.
For equal even inputs $a,a$ the three choices $z=1,3,5$ give every odd pair $(-a-z,-a+z)$ of
sum $-2a$. Signs at the next piece merely change coordinates.
The marked piece remaining after removing this rung is strictly
smaller than $D$ and has no split separating these pairs. Thus (2)
applies by induction. If it is itself a marked rung use
the same elementary calculation with one cross at the marked vertex and a cross or a line
of nonzero constant at the other vertex, taking their internal edge even. The entire original
shore already has two even values. This proves both assertions.
\end{proof}

\subsection{Choosing the odd types along circuits}\label{sec22.5}
A formal edge either preserves or exchanges the two odd types.
To close a circuit we need only one segment that allows three of
the four ordered pairs of types. We first choose the support,
then pair the passages at its repeated vertices. There are two
kinds of signs to choose. Exterior signs may couple several
circuits. Inside a shore visited twice only its two passages can
be affected.

We allow odd port incidences at a contracted four-port shore. During the
modular construction first separate the two ends of each even bridge. The even signs at those
ends need not yet agree. All remaining internal bridges have their odd status forced by the
parity of the prescribed odd ends on each side. A nonsingleton three-port block with two odd
ends can be represented by a cubic vertex offering the three type pairs
\[
(3,3),\quad(3,\text{unit}),\quad(\text{unit},3)
\]
with arbitrary unit signs. Its single even incidence is free at this stage. Its value is determined
only when the assignment inside that block is chosen. Thus it need not be independent of the
odd values. This vertex always belongs to the support and always counts as a turn. The same
rule holds at a marked singleton with two odd positions. An ordinary singleton instead uses
its affine bijection and does not count as a turn.

Retain each odd end as a distinct incidence when contracting a shore. For the support
construction join the odd ends in the prescribed pairs by formal edges, allowing loops. Let $S$
consist of all these edges and $S_{1}$ of the edges labelled one. An edge in $S$ is only a requirement
on the types. It has no transmission sign. Every component of the graph before adjoining
$S$ has at least three port incidences by expansion, counting the separated even links and
incidences towards deleted vertices. Odd ends number an even quantity in each component.

A spanning tree therefore gives an even subgraph $U$ containing $S$. Indeed, in each component
choose a tree and take a tree edge precisely when one side of its deletion has an odd number
of the designated ends. Counting ends with multiplicity gives even degree at each vertex on
adjoining $S$, including a loop when a pair has both ends at one vertex. Two choices differ by
an even subgraph away from $S$, so in particular no choice or later detour changes the status of
an internal bridge. At every active mark the designated odd incidence is an end of $S$ or is on
such a bridge. This applies also when the mark belongs to a contracted shore. In particular
a contracted shore containing a mark must be visited. No vertex off the support contains a
mark.

\proofstage{Choosing the support.}
We call a mixed marked passage, a strong passage or an adjacent
square passage a turn. An exceptional component of $U$ has no
turn, no vertex of degree four and an odd number of edges of $S_1$.
It would fail to close if each segment could only preserve type.
Minimize first the number of degree-four vertices and then the
number of exceptional components. Discard components missing $S$.
We will refine these two choices below using only incidences,
before fixing any signs.

Now $U-S$ is a forest. Deleting a circuit in it would lower the
first minimum if it met a vertex of degree four. Otherwise it would
have been discarded. Call a vertex of degree four a \emph{double
visit}. Pair its four incidences into two passages. A \emph{segment}
runs between successive formal edges after these pairings. Cutting
the formal edges into separate pendant ends makes each segment a
trail in a forest, hence a path. Thus the two passages at a double
visit lie on distinct segments, even if they lie on the same
circuit. Every resulting circuit uses a formal edge. Additional
odd edges in an exterior solution play no part in this forest.
\proofstage{The closing criterion.}
Each segment will supply a cross or an affine bijection. A cross
still contains a cross after composition with relations of full
projection on both sides. Each cross gives at least three type
pairs, since a type specifies whether the ternary coordinate is
zero. A bijection $y=mx+b$ preserves type for $b=0$. For $b\ne0$
it gives exactly three type pairs, omitting only $(3,3)$.

Thus every segment permits a permutation of the two types. Reserve
one segment offering at least three pairs if there is one. Choose
permutations on all the others and compose with the required
exchanges on the formal edges. The inverse permutation has two
pairs and the reserved segment misses at most one. Hence the
circuit closes. If all segments preserve type, it suffices that
the number of exchanges be even. Choices on opposite sides of
a formal edge agree only in the prescribed relation of their
types, so unit signs can be fitted independently.
The following distinction will guide the rest of the construction.
A turn gives a choice within one segment. A double visit may tie
two segments together. In the absence of both, we must look
outside the circuit for a sign that can be varied.
\[
\begin{array}{ll}
\text{Source of a choice}&\text{Where it can affect the calculation}\\[2pt]\hline
\text{A passage at a turn}&\text{One segment}\\
\text{A join inside a double visit}&\text{Two segments, possibly on different circuits}\\
\text{An exterior component}&\text{Every segment to which it attaches}
\end{array}
\]
\proofstage{Which passages can be paired?}
For a given support we may solve off it by Section~\ref{sec21}.
Every unvisited contraction is unmarked. All unused attachments
are even. A link outside $U$ between visited vertices may take
either even sign. A represented three-port block determines its
own even value at a port or a separated bridge end. We keep the
exterior signs free and retain the full mixed relations until
those signs have been chosen.

Inside a contracted shore $D$ refer to a cyclic four-boundary as required if
it is unbalanced or contains a mark. Consider the maximum number of disjoint pairwise
nonadjacent required sets in $D$. When it is at most one, leave $D$ uncontracted for its internal
paths. Otherwise, if there is no nontrivial internal two-edge-cut, contract its maximal proper
required sets. In the latter case each contraction has at most one outer port and all proper
required sets are protected within the contractions. A mark at an outer port belongs to one of
the two paths, possibly in a contraction carrying that port. Its mixed relation contains a full
row and column by Lemma~\ref{r22.5}(1), or by the rule at a cubic mark. In either construction at
most one member of a disjoint pairwise nonadjacent family of required sets may lack protection.

In the second case the contractions are disjoint and the quotient is simple and $2$-connected
by the argument for Lemma~\ref{r22.5} without an internal split. In either case use two disjoint
paths as in the proof of part (2) of that lemma and solve off them with even attachments. At
least two of the three pairings are available. Indeed the graph in which the paths are sought is
$2$-connected. For each partition into pairs, two disjoint paths
from one pair to the other give a pairing different from that
partition. In the presence of a mark the full row and column on
at least one path suffice. Otherwise the fixed-pairing distance
argument of Lemma~\ref{r22.5}(2) applies both in the maximal
quotient and in the uncontracted cubic shore. Varying the even
value on the joining edge varies the constant on one segment,
using the affected arc at an opposite square. A strong or adjacent
square passage gives the variation directly.

\emph{A prescribed split.} The remaining case has a nontrivial
internal two-edge-cut and at least two disjoint nonadjacent
required sets. Split at the cut, pairing the outer positions
on each side. Each side is a four-port shore or a rung. Each
now has two odd outer positions. The two joining edges will be
even, with independent signs $\epsilon_1,\epsilon_2$.

Suppose that all other maps on one of these segments have been
chosen. A cross suffices. Otherwise we want a nonzero constant
in the composite affine map. Count the sign pairs for which this
is impossible.
\begin{itemize}[leftmargin=1.6em]
\item A marked side gives a full row and column for all signs by Lemma~\ref{r22.5}(1) or composition along a marked rung. A strong or adjacent passage has two parallel maps with distinct constants. These cases impose no exclusion.
\item On an opposite square the two available constants are $a+b\epsilon_1$ and $c+d\epsilon_2$, with $bd\ne0$, so at most one sign pair fails.
\item On a balanced side or ordinary rung the constant is $a+b\epsilon_1+c\epsilon_2$ with $bc\ne0$, so at most two pairs fail.
\end{itemize}
Composition with fixed bijections preserves these bounds. At least
one side is marked or unbalanced. Otherwise every required set
would use both joins, contrary to disjointness. Indeed a cyclic
four-boundary using just one join would split into two
three-boundaries, necessarily singletons. Thus even when both
segments need a nonzero constant, together they forbid at most
$1+2=3$ of the four sign pairs. Only a set using both joins
can remain unprotected, so at most one member of a disjoint
family is lost.

\proofstage{Pairing the passages.}
Make the prescribed splits first. At any other double visit at
most one pairing disconnects the current component. To see this,
subdivide incident loops twice and delete the vertex. Each
remaining component has a positive even number of ends there.
There are either four ends in one component or two in each of
two components. Only in the latter case can a pairing disconnect,
and then only by pairing within each component.

Choose a connectivity-preserving pairing from the at least two
available, and continue. Each component left by the prescribed
splits becomes a single circuit. The joining-edge variation at
any other double visit therefore affects two distinct segments
of the same circuit. Only the prescribed splits can couple two
circuits through their internal choices.
\proofstage{Signs on exceptional circuits.}
We need one nonzero constant on each exceptional circuit. The
difficulty is that a sign used by one circuit may also occur on
another. We first show how the signs can be shared.

At an ordinary vertex count its third incidence. At an opposite
square fix an arc and count only the unused incidence on it.
A free port, an unused link between support vertices, or an
exterior component supplies one independent sign, the last by
negating its entire solution. A represented three-port block is
a turn and its even incidence is a port or a separated bridge
end. It cannot couple two choices. With arcs fixed, each segment
constant is a homogeneous linear form in the signs over $\F_3$.

\emph{Why the incidence graph is a forest.} Choose at most one
segment from each exceptional circuit. Join it to each object
supplying a counted sign. Retain a single adjacency even if the
coefficient cancels. We claim this graph is a forest for every
support attaining the first two minima.

Suppose it has a cycle. On each selected segment of the cycle
the two contacts are distinct, since at most one incidence per
vertex is counted. Realize successive connections by direct links
or paths through distinct exterior components. On each old circuit
keep the path complementary to the interval between its contacts.
It contains all the formal edges of that circuit. The connections
join the retained paths in cyclic order into one circuit. Their
interiors are disjoint and off the old support, so they introduce
no double visit. At least two exceptional circuits have become at
most one. This contradicts the second minimum.

An opposite passage always supplies a nonzero coefficient.
If its counted object meets a different vertex of the same
segment, replace the intervening interval by the link or a path
through that object. The new passage uses one old and one unused
position at the square, hence is adjacent. The new path is
internally off the support and removes no formal edge. This
lowers the second minimum. Thus the counted sign occurs just
once in this segment, even when both unused positions at the
square meet the same object, since only one arc was counted.

\emph{Finding a nonzero coefficient on an ordinary segment.}
On an exceptional circuit with only ordinary passages call a segment
suitable if it has a free port, a direct unused link to another
segment, or a component meeting it just once. Each supplies a
nonzero coefficient. Subject to the first two minima, maximize the
number of exceptional circuits with an opposite passage or a
suitable segment.

Suppose some remaining circuit has neither. Take a segment $P$
of it. In the component before adjoining $S$, choose a port
other than the two ends of $P$. Such a port exists by the
three-exit bound. Take a shortest path from $P$ to that port,
stopping if another segment is reached first. A free port on
$P$ or a direct link to another segment would make $P$ suitable.
Thus some exterior component $T$ meeting $P$ has a free port
or a contact on another segment. Minimize $|V(T)|$ over all
such choices, varying the support subject to the three preceding
extrema.

Since $P$ is unsuitable, $T$ meets it at least twice. Replace the
interval between consecutive contacts by a path through $T$. The
omitted open interval $O$ has no contact with $T$. Hence no
surviving part of $T$ can merge through $O$ with another component.

\emph{Why another circuit keeps its witness.} Let $H$ be a suitable
segment on a different exceptional circuit. Its free port persists.
A direct link cannot be lost, since a direct unused link from $H$
to $P$ would already make $P$ suitable. A unique contact to $T$
becomes direct or stays unique in one piece.

If instead a unique contact of $H$ to $A\ne T$ loses uniqueness,
a second old component $B$ meeting $H$ must have merged with $A$.
Indeed only vertices of $O$ are newly exterior, and a direct link
from $H$ to $O$ was excluded. Neither component can be a residual
part of $T$. Both $A$ and $B$ therefore had contacts on $O\subset P$.
Before cancellation the old incidence graph would contain the cycle
$P,A,H,B,P$. This is impossible by the forest property, since
$P$ and $H$ belong to different exceptional circuits.

A new turn would lower the second minimum, and a new opposite
passage would improve the maximum. If the path stays ordinary,
the extra port or contact is either on the new segment or in a
smaller piece of $T$ still attached to it. The first case makes
the segment suitable, and the second contradicts the last
minimum. Thus each exceptional circuit has a segment with a
nonzero coefficient.

\proofstage{Choosing the signs and closing the circuits.}
Fix the support and its pairings. Retain one such linear form
per exceptional circuit. Only now erase edges of coefficient
zero from the incidence forest. No form is isolated. Root each
nontrivial tree at a sign variable and choose its sign arbitrarily.
At a form with children, assign their signs in turn, choosing the
last to avoid zero. A form with only its parent is already
nonzero. This settles all exceptional circuits. These exterior
signs leave the internal choices at a double visit free, since
all four of its ends are odd.

\emph{Prescribed splits.} Fix the choices private to individual
circuits, retaining any cross. Order the prescribed splits
arbitrarily. Assign each circuit meeting a split to the last
split it meets in this order. Process the splits in order.
For each circuit assigned to the current split choose a segment
using it. A cross needs no restriction. Otherwise require a
nonzero composite constant. All other maps on this segment
are fixed, since the split occurs only once there and no later
split meets the circuit.

At most two circuits impose a condition at a step. If there are two,
one uses each side and together they forbid at most three of the
four sign pairs by the preceding count. If both sides occur on the
same circuit only one condition is needed. Thus each step is possible.
At each step retain compatible maps on both sides of that split,
keeping a cross wherever available. No later choice changes a
circuit already settled.

\emph{Other circuits.} A cross suffices. At a turn
one can vary between parallel maps after fixing the other maps, and
at a remaining double visit the variation on the joining edge affects
two different segments of this circuit only. In either case make one
segment constant nonzero. A circuit with none of these options either
has an even number of exchanges or is one of the exceptional circuits
already treated. Finally fit the separated even bridges in tree order by
negating whole components. This preserves all types, since a formal
edge does not constrain the two unit signs.

\subsection{The four-boundaries left by the construction}\label{sec22.6}
It is useful to state precisely the protection obtained in $K$. Restore every shore in the construction, retaining only the original marks in $J$. Every nonsingleton subset of $K$ of boundary
three has a nonunit odd entry. Indeed such a set cannot contain a bridge separating it into
two nonempty parts, as these parts would have at least three exits apiece. It therefore lies in
one block. The assertion follows from Lemmas~\ref{r22.3} and \ref{r22.4}. The same argument shows that
a cyclic set with four unit exits cannot meet two blocks. If it used a bridge internally, the two
parts would each have boundary three and the bridge would be even. Both parts would have
to be singletons.

Consider a disjoint pairwise nonadjacent family of connected cyclic sets in $K$ having four
unit exits, each containing an active mark or an unbalanced circuit. They give such a family
after restoring the chains in reverse, that is, on contracting the three-port shores again. In
detail, the crossing argument in Lemma~\ref{r22.3} excludes a partial intersection with vertices on
the other side as well. A member inside a chain is protected there. A member containing an
entire three-port shore projects to a set containing a mark, still cyclic by the last observation
of that lemma. No two members become adjacent, since any edge joining their images already
joined them. Thus each member belongs to the preimage of a four-port shore visited twice,
and no two members belong to the same such preimage.

Separate the edges of $S$ again, giving each end its own pendant vertex. Let $T_{R}$ be the part
belonging to $R$ of the forest obtained in this way from the chosen subgraph $U$, with isolated
vertices omitted. The construction uses only this subgraph, even if the resulting modular
assignment has additional odd edges. Its nonpendant vertices have degree two or four. Indeed
separating the formal edges leaves the degrees at the old vertices unchanged, so all pendant
vertices are the added port ends. The preceding assertion assigns the members of the family
to distinct vertices of degree four in $T_{R}$. In particular it is not necessary to protect all the
four-boundaries at a double visit. Take the disjoint full preimages of the nonpendant vertices
of $T_{R}$ before assigning labels. Use one charge per such preimage. In particular no charge
is made separately inside a three-port shore already included in the preimage of a four-port
shore. A four-port preimage is bridgeless. Indeed each inserted three-port graph is bridgeless,
and a circuit containing an old link lifts to a circuit by joining the relevant ends in each
inserted graph.

All subsequent choices of representatives are made in each original $R$ separately. We first
give the matching argument, including the additional groups of three incidences which will be
needed in Section~\ref{sec23}.

\subsection{A weighted matching lemma for the residual components}\label{sec22.7}
We give the integer argument independently of the construction of the odd paths. Throughout
this subsection a port is counted in the degree of its vertex. A vertex set has as exits its ports
and the edges with just one end in it. A mark stands for a graph with three ports which is to
be restored at the end. It need not satisfy the ordinary vertex equation. The links retain their
signs. Each end has a specified nonzero residue modulo six, with the usual signed transmission
along links. Equation modulo six holds at each ordinary vertex.

Let $J$ be cubic, with at least three exits at every nonempty set. Join any number of disjoint
triples of even ports to new marks by links of arbitrary signs, obtaining $J^{+}$. Every new mark
is inactive and is incident with just its three new links. Both $J$ and $J^{+}$ are loopless, since a
loop at an old vertex would give a singleton of boundary one in $J$ and each new link has one
new and one old end. No exit condition on sets containing new marks is needed.

Use the following conditions on the marks. For each specified residue the two possible
integers are those of magnitude at most five. Take the nearest integer initially, breaking a tie
at three arbitrarily. A change replaces this integer by its other representative.

\noindent\hangindent=2em\hangafter=1
\makebox[2em][l]{\normalfont(1)}At an inactive mark every entry is even. The unchanged triple extends. Either every
single change extends, or two specified single changes and all double changes extend.

\noindent\hangindent=2em\hangafter=1
\makebox[2em][l]{\normalfont(2)}At an active mark the nearest magnitudes are $(3,1,2)$ or $(3,3,2)$, in some order. For
some parity $p$ every list with that parity of the number of changes and total magnitude
at most ten extends.

For a leaf in alternative \textup{(L)(ii)}, the inactive lists
are exactly those required by (7), and the active lists follow
from the parity calculation in Section~\ref{sec21.1}. The argument
below uses only these list conditions on a mark.

Let $K$ be the graph obtained from $J$ by deleting the inactive marks, retaining severed
ends as even ports. Suppose each nonsingleton set of three exits in $K$ has a three on its
boundary. Let $T$ be a forest on the odd paths with the following
properties.
\begin{itemize}[leftmargin=1.6em]
\item Each nonpendant vertex of $T$ represents a connected set
in $K$, either a single vertex, a three-port set or a bridgeless
four-port set. Use disjoint full preimages under all contractions.
\item Edges represent distinct odd links between these sets or
odd ports, with one extra pendant vertex per represented port.
These are all the pendant vertices. Every other vertex has degree
two or four. A vertex of degree four represents a set with four
odd exits.
\item Consider any disjoint, pairwise nonadjacent family of
connected cyclic sets in $K$ with four unit exits, each containing
an active mark or a negative circuit. Its members lie in distinct
sets represented by degree-four vertices of $T$.
\end{itemize}
The forest need not account for other vertices or edges of $K$.

\begin{lemma}\label{r22.6}
Under these assumptions the prescribed residues on all links of $J^+$ and remaining
ports admit simultaneous integer representatives giving a nowhere-zero $6$-flow after restoration
of the marks. One remaining even port may be prescribed either representative of its residue.
\end{lemma}

\begin{proof}
We argue by contradiction. First encode the choice between the
two representatives at each incidence as a matching problem.
A matching obstruction will have odd components whose boundaries
weigh less than six. We show that each of these components gives
one of the four-boundaries recorded in Section~\ref{sec22.6}.
We then count the exits of the forest to rule out the obstruction.

\proofstage{Encoding the choices.}
We construct an auxiliary matching graph, using weights in which the total at each
vertex is six. At an ordinary vertex the three positive representatives $b_{i}$ sum to six or twelve.
The indicator for subtracting six from $b_{i}$ has weight $b_{i}$. If the sum is twelve, complement the
three indicators and their weights, the latter by replacing $b_{i}$ by $6-b_{i}$. Exactly one normalized
indicator is to be selected. For a nearest integer $q$ an indicator for changing it has weight
$|q|$. Indeed it is the subtraction indicator when $q$ is positive and its complement when $q$ is
negative.

Use the same rule for every link of $J^+$, including the links at
new marks. Signed transmission pairs its two possible representatives
bijectively with those at the other end. The endpoint indicators are
therefore equal or complementary, even with independent tie choices
at residue three. In the equal case their weights agree and one edge
represents both. In the complementary case the weights sum to six.
Use two edges through a new mandatory vertex. These rules apply also
at the replacements below.

At an inactive mark admitting all single changes, use one optional
vertex with the three change indicators of weight two. Otherwise
number two available single changes $1,2$. Let $P,Q,R$ represent positions
$1,2,3$ in a triangle, with only $R$ optional at this stage. Complement just the first
change indicator. The three external weights are then $4,2,2$, so
the internal weights making all three totals six are
\[
               w(PQ)=w(PR)=1,\qquad w(QR)=3 .
\]
Count selected port incidences as external matches. When $R$ is
covered, the selected external positions form an odd subset of the
three positions. Undoing the complement gives precisely the
unchanged list and all double changes. If $R$ is uncovered, $P,Q$
are matched to each other or both externally. These give the two
available single changes.

At $(3,1,2)$ use one vertex with the change indicators of weights $3,1,2$. If $p$ is even,
complement the first indicator. The possibilities are one change for odd $p$, and no change or
the first together with one other change for even $p$. Their total magnitude is at most ten.
At $(3,3,2)$ use three vertices in a triangle, again complementing the first indicator for even
$p$. Give the edge joining the first two vertices weight one, and each other edge weight two.
Their external indicators have weights $3,3,2$. Covering the triangle requires an odd number
of normalized external indicators, giving the required parity. All magnitudes sum to at most
ten.

Here and below a free port means an unprescribed one. A vertex with a free port is also
optional. If left uncovered, select one of its free port incidences unless it may be left uncovered
in its own right. At a covered vertex select none of its free incidences. Let $a$ be the prescribed
even integer, taking $a=0$ when there is no prescription. Remove the prescribed incidence. If
its normalized indicator is one, also remove its vertex as covered, leaving all other incidences
there unselected. In this case the other weights at the vertex sum to $|a|$. If its indicator is
zero its own weight is $|a|$. These statements follow from the two representatives of the residue
and remain true for a complemented indicator.

\proofstage{The matching obstruction.} Suppose there is no matching covering the mandatory vertices. There is a set $D$ of remaining vertices such that at least $|D|+1$ odd components of its complement contain no optional
vertex. Indeed, adjoin a clique of the order of the remaining graph joined to all optional
vertices. A perfect matching in the enlargement is equivalent to a matching covering the
mandatory vertices. By the perfect matching case of Lemma~\ref{ext:tutte}, a violating
deletion leaves at least two more odd components than the number of deleted vertices. Such
a deletion cannot contain the entire clique. At most one remaining component meets it, and
taking $D$ to consist of the old deleted vertices gives the assertion.

Choose $D$ inclusion-maximal with this property. In a nonsingleton
odd component without optional vertices no vertex has degree one.
Indeed, suppose $v$ has only one neighbour $u$ in such a component $C$.
On adding $u$ to $D$, the vertex $v$ is isolated and $C-\{u,v\}$
has odd order. Thus $C$ gives at least two odd components, neither
containing an optional vertex. This contradicts the maximality of $D$.

Choose exactly $|D|+1$ such odd components $C_i$, allowing singletons.
Let $D'$ consist of
$D$ and the vertex removed for the prescription, if any. In the original
matching graph let $X=D'\cup\bigcup_i V(C_i)$. Let $w_i$ denote the
weight leaving $C_i$, counting also any prescribed incidence there.
Let $\ell$ count the weight on edges leaving $X$ and on free port
incidences in $X$. Every edge leaving $C_i$ ends in $D'$. Each edge
leaving $X$ starts in $D'$, and each free incidence counted by $\ell$
is there too, since $C_i$ contains no optional vertex. Thus these
charges use disjoint incidences of $D'$. The deleted vertex, if present,
has remaining capacity $|a|$. Otherwise the only possible extra charge
is the prescribed incidence itself, of weight $|a|$ if its indicator is
zero. Summing gives
\[
\sum_i w_i+\ell\le6|D|+|a|,\qquad \sum_i(6-w_i)\ge6-|a|+\ell.\tag{$*$}
\]
\proofstage{Projecting one odd component.}
Fix $C_i$ with $w_i<6$. A singleton would cost six, so $C_i$ has
minimum degree at least two. It is also nonbipartite. In a
bipartition of an odd component the two classes would have
different sizes. Their weighted degree sums would differ by at
least six, whereas only $w_i$ could contribute to the difference.

Label the vertices of $C_i$ by one and the other vertices of the
matching graph by zero. Project to $Y_i=Y\subseteq V(K)$ by
keeping the ordinary vertices and
active marks of $C_i$, using majority at an active triangle. Ignore
inactive marks. A triangle cannot meet $C_i$ in just one vertex,
by the minimum degree bound. An inactive triangle can therefore
contribute only $P,Q$ together, since $R$ is optional. This costs
$1+3=4$ on its two edges to $R$, so at most one such pair occurs.
In particular $Y$ is nonempty. Otherwise only this pair and
subdivision vertices could occur. They cannot form a circuit,
since subdivision vertices are independent and a link from the
pair to itself would be a loop of $J^+$.

Give an exit of $Y$ its nearest weight. These weights have even
sum by binary conservation. With one possible exception described
below, $w_i$ pays for them separately. An unchanged exit is paid
by its port, its link or a crossing edge of the subdivided link.
At a partial active triangle the two internal edges at the minority
position cost $3,3,4$ according to the position, at least its
nearest weight $3,3,2$. Use these edges if that position changes
label at the exit. Different exits use disjoint charges.

If an inactive pair $P,Q$ occurs, set aside its internal cost four
and omit from this count any exits going to $P,Q$. There are at
most two, both even. The exit bound in $J$ leaves at least one
other exit. The
remaining nearest weight is positive and even. This would cost at
least $4+2=6$. Hence $C_i$ misses every inactive mark.

It follows that $Y$ is connected and has even nearest weight at
most four. Indeed, suppressing subdivisions and contracting the
occupied parts of active triangles preserves connectivity.
If $Y$ were a singleton, it could not be ordinary by the minimum
degree bound, and an active mark would have nearest weight at
least six. A nonsingleton with three exits has a three and hence
weight at least six. Thus $Y$ has exactly four unit exits.
No triangle is partial, since its minority position cannot be a
unit exit and its internal cost would be additional. No free port
occurs on $Y$, since its vertex would be optional. The prescribed
port is even.

The set $Y$ is cyclic. A tree with four exits would have two
vertices. Neither could be an active mark, which has at most one
unit, and two ordinary vertices alone cannot support $C_i$ of
minimum degree two. If $Y$ contains no mark, an odd circuit of
$C_i$ projects to a negative circuit. Before normalization precisely
positive links are subdivided. Complementing all indicators at
a vertex changes the number of subdivisions along a circuit by
an even number. Thus the length modulo two of the lifted circuit
counts the negative links.

The projections are disjoint since all occupied triangles are
whole. A link between two projections would have to be subdivided,
with its middle vertex outside both components. Its two weights
would be one and five, so one component would pay five on one of
its four unit exits. This contradicts $w_i<6$ and proves
nonadjacency.

\proofstage{Counting the deficit.}
Let $c$ count the components with $w_i<6$. Each has $w_i=4$.
Indeed its four unit exits already cost four, and $w_i$ is even
since it is six times the order of $C_i$ minus twice its internal
weight. The other components contribute nonpositive deficits. Hence
\[
2c\ge\sum_i(6-w_i)\ge6-|a|+\ell
\]
by $(\ast)$. In particular $c>0$, since $|a|\le4$. The forest
hypothesis assigns their projections to $c$ distinct vertices of degree
four. Call them selected. If $K$ or $T$ is empty this is already a
contradiction.

\proofstage{Counting the exits of the forest.}
So far we have projected the individual $C_i$. We now project
$X$ itself to $Y(X)$, using majority on active triangles and again ignoring inactive marks.
This is a separate count using only $\ell$. The projection is
monotone, so each previously selected $Y_i$ is contained in
$Y(X)$. By the triangle calculation, $\ell$ pays at least the
nearest weight on crossing links inside $K$ and on odd ports
labelled one. The prescribed port is even and is never charged.
Give each nonpendant vertex of $T$ a single label for its full
preimage. We must pay one unit per outer end whose label this
changes, using only the internal cut of the preimage.

For a single vertex keep its label. At a three-port set use the
majority of the three end labels. At most one changes, paid for by
connectedness. At an unselected four-port set use a majority,
breaking ties arbitrarily. At most two change, paid for by
bridgelessness whenever the labels differ.

At a selected vertex use label one even against the majority.
Its preimage contains a whole projection $Y_i$, so the set $Z$
of its vertices already labelled one is nonempty. If $o,b$
count the odd and even exits of $Z$ in $K$, then $o+b\ge3$
by the exit bound in $J$, and $o$ is even. Consequently
$o+2b\ge4$. All four outer ends of this preimage are odd.
If $r$ are in $Z$, counting each odd exit as one and each even
exit as two leaves at least $4-r$ on the internal cut, exactly
the lower bound needed for the $4-r$ changes. This estimate
uses each full preimage once, including any nested contractions.

Let $I$ consist of the nonpendant vertices of $T$ labelled one, leaving all additional pendant
vertices outside. Every edge of its cut costs at least one, paid for by a change at an end or
by the link or free odd port itself. If the old labels differed,
use the link or port. Otherwise use a changed end. Distinct cut
edges use distinct ends, and links between preimages occur in
none of the internal cuts. Let $n_4(I)$ denote the number of
vertices in $I$ of degree four in $T$ and $\kappa$ the number
of components of $T[I]$. This induced forest has $|I|-\kappa$
edges. As $n_4(I)\ge c>0$,
\[
 \ell\ge|\delta_T(I)|=2|I|+2n_4(I)-2(|I|-\kappa)
       =2n_4(I)+2\kappa\ge2c+2.
\]
Combining the bounds gives $2c\ge6-|a|+\ell\ge2c+8-|a|$, impossible since $|a|\le4$. The matching therefore exists and its integer
lists extend over all marks.
\end{proof}

\begin{proof}[Proof of Theorem~\ref{r22.1}]
The construction through Section~\ref{sec22.6} gives the required type pairs. At active marks use the mixed extension of Section~\ref{sec21}, and at inactive marks use (7). Section~\ref{sec22.6} proves the boundary and forest hypotheses of Lemma~\ref{r22.6}. The formal ends are free ports. In each $R$ negate all residues if needed to match the prescribed even residue, then apply Lemma~\ref{r22.6} with $T=T_R$. Negation and changes of representatives preserve odd types, even at ports paired across different graphs. Undo the vertex replacements in reverse order, including any sign changes at ports.
\end{proof}

\subsection{Restoring groups of three even ports}\label{sec22.8}
\begin{corollary}\label{r22.7}
In Theorem~\ref{r22.1}, join any disjoint triples of even ports within each $R$ to new marks by links of specified signs. Expand the new marks to leaves of alternative \textup{(L)(ii)}. The same conclusion holds with grouped ends even and a prescription allowed at one remaining even port in each member.
\end{corollary}
\begin{proof}
Choose the odd types on $R$ before grouping. Restore the links with their signs, including any earlier terminal sign changes. The new marks are inactive and accept the even lists by (7). They add no edge to $T_R$. Deleting them recovers the previous graph with its even ports. Lemma~\ref{r22.6} requires the three-exit bound only there, before the groups are joined. Apply it with these additional marks and restore all leaves.
\end{proof}

%%%%%%%%%%%%%%%%%%%%%%%%%%%%%%%%%%%%%%%%%%%%%
\section{Proof of the bridgeless cubic theorem}\label{sec23}
We have proved the local results needed to assemble a flow. Section~\ref{sec21.1} establishes (L). Theorem~\ref{r20.2} and the digon calculation in Section~\ref{sec5} give the two-port extensions. Theorem~\ref{r22.1} and Corollary~\ref{r22.7} establish (R). We now use these results to deal with all two-edge-cuts.

The hypothesis for $p=1$ is necessary. After switching a balanced component positive, summing the vertex equations would force its only port to have contribution zero. We first handle the closed case in which there is no two-edge-cut.

\subsection{Closed cubic graphs with no two-edge-cut}\label{sec23.1}
\medskip\noindent\textbf{A replacement in a closed graph.}
We use the frustration index bound of Lemma~\ref{ext:llz}
twice, here and in Section~\ref{sec23.2}.
Suppose $K$ is closed, bridgeless and flow-admissible. Replace a
leaf $W$ as in Section~\ref{sec21.1}(1), obtaining $K'$. Then
\[
                \epsilon(K)\le\epsilon(K')+2.
\]
Indeed choose a minimizing switching of $K'$. Its switch at the
new vertex can be copied at all vertices of $W$. If $W$ switches
to at most one negative edge, take that switching or its global
reversal. These two choices give complementary sets of disagreements
with the three link signs at the new vertex, so at most one link
need disagree. This costs at most one internal edge and one link.

For the exceptional cube use the coordinates of
Proposition~\ref{r9.17}, where $t_i$ denotes the subdivision of
$u_i u_{i+1}$. The replacement reverses the third port. Switch
$t_3$ and $u_1$. All three link signs now agree with the
replacement, and the only negative internal edges are $u_2t_2$
and the edge from $u_1$ to the centre. This proves the bound.

The graph $K'$ is bridgeless, since cuts lift. If it is not
flow-admissible then $\epsilon(K')=1$ by Lemma~\ref{r2.1}.
Indeed deletion of some edge leaves a connected balanced graph, and
$K'$ itself is unbalanced. Hence Lemma~\ref{ext:llz} supplies a
$6$-flow directly on $K$.
\begin{lemma}\label{r23.2}
Every flow-admissible $3$-edge-connected cubic signed graph has a $6$-flow.
\end{lemma}
\begin{proof}
Take a smallest counterexample $K$. Its frustration index is at
least four by Lemma~\ref{ext:llz}, so it has more than two vertices.
Choose an inclusion-minimal nonsingleton proper set $W$ with three
exits. Such a set exists since $V(K)-\{x\}$ is a candidate for any
$x$. By Lemma~\ref{r2.3}, $W$ is a leaf.

If alternative (1) of Section~\ref{sec21.1} is chosen for $W$,
replace $W$ by the corresponding vertex. The smaller graph $K'$ is
$3$-edge-connected, since each cut of $K'$ gives a cut of the same
size in $K$. If $K'$ is not flow-admissible, the preceding argument
gives $\epsilon(K)\le3$, a contradiction. Hence $K'$ is flow-admissible.
By minimality, $K'$ admits a $6$-flow, which extends over $W$ by (L)(i).

Suppose now that alternative (2) of Section~\ref{sec21.1} is chosen.
The exterior $R=K-W$ is connected, since two components would need six
edges to $W$. Every nonempty subset of $R$, including $R$ itself, has
at least three exits by considering its cut in $K$. Apply
Corollary~\ref{r22.7} to $R$ with no designated odd ports, grouping
its three ports and restoring $W$. This gives a $6$-flow on $K$ in
the second case as well.
\end{proof}

\subsection{Minimal shores with two exits}\label{sec23.2}
\begin{proof}[Proof of Theorem~\ref{r23.1}]
Minimize $|V(K)|$ over counterexamples to either part, allowing all values of $p$. A singleton with three ports uses $(2,2,-4)$ up to permutation and negation. A singleton with one port must have a negative loop and uses half the prescribed magnitude on the loop, with the sign chosen for conservation. In a larger connected cubic graph a loop forces a bridge. We may assume $K$ loopless.

If no nonempty set has two exits, apply Lemma~\ref{r23.2} for $p=0$ and Theorem~\ref{r22.1} with no odd ports for $p\ge3$. The hypothesis of that theorem holds because every proper nonempty set has at least two exits by bridgelessness, and we have excluded equality. For $p=1$ deleting the port vertex leaves a nonempty set with two exits. For $p=2$ the whole graph has two exits. We can therefore assume that a nonempty two-exit set exists.

Every proper such set misses all ports by bridgelessness. Both sides of its cut are connected. If a port-free side is balanced, switch it positive and replace it and its two links by one edge with the induced sign. Indeed, if the link signs after switching are $\sigma_1,\sigma_2$, then contributions $b,-b$ at the inner ends give $-\sigma_1 b,\sigma_2 b$ at the outer ends. Thus the new sign is $\sigma_1\sigma_2$, even when the new edge is a loop. The smaller graph is bridgeless. A bridge other than the new edge would lift to a bridge, and the connected opposite side supplies a path between the new ends. For $p=0$ a witnessing flow descends by summation, and for $p=1$ the replacement preserves unbalance because all paths through the replaced side have the same sign. Each bridge within that side separates its two link positions, so capping gives a bridgeless graph. Lemma~\ref{r5.1} therefore reverses the replacement, contrary to minimality. If $p=2$ and $K$ is balanced, switch it positive and apply the same lemma with opposite port values.

Let $P$ range over inclusion-minimal nonempty sets with two exits, allowing $V(K)$ when $p=2$. All are unbalanced. If two overlap and their union is proper, submodularity forces their intersection to have two exits. If their union is the whole graph, both miss all ports, so $p=0$ and each contains the complement of the other, again a two-exit set. Both cases contradict minimality. Thus distinct minimal shores are disjoint.

The two ends of $P$ are at distinct vertices, since otherwise the remaining edge there would be a bridge. An internal bridge separates the ends and gives a smaller two-exit set. Complete $P$ by an edge $e$ between its ends to form $H$. A cut of size two using $e$ would give an internal bridge, and one avoiding $e$ would give a smaller two-exit set on the side missing both ends. Thus $H$ is $3$-edge-connected. It is simple or consists of three parallel edges.

\medskip\noindent\textbf{Removing a piece or setting aside a leaf.}
If every nontrivial three-edge-cut in $H$ uses $e$, remove $P$ as a two-port piece. This includes the unbalanced digon. In either case the three extension properties in Section~\ref{sec5} hold. If the removed piece is the whole graph, the first property settles $p=2$.

Otherwise choose an inclusion-minimal nonsingleton three-exit set $W$ missing both ends of $e$, on the side of a nontrivial three-edge-cut away from $e$. By Lemma~\ref{r2.3} it is a leaf. Retain $P$ but set aside $W$. All three links of $W$ lie in $P$. The graph $H-W$ is connected and bridgeless, since two components need six edges to $W$, and a bridge would give two sides needing six exits with only five available. Consequently $P-W=(H-W)-e$ is connected and contains both ends.

\medskip\noindent\textbf{Replacements inside a retained shore.}
Suppose alternative (1) of Section~\ref{sec21.1} is chosen for $W$. Replace $W$ by the corresponding vertex. The graph
stays bridgeless. If $p=0$, the replacement argument of
Section~\ref{sec23.1} handles loss of flow-admissibility.
Thus minimality suffices unless $p=1$ and the replacement is
balanced. In this case every negative circuit of $K$ meets $W$.

Cap the single port by a link to a negative loop. This graph is
flow-admissible by Lemma~\ref{r2.1}, since $K$ is bridgeless and
unbalanced. Lemma~\ref{r2.2} gives an even nonzero port residue,
which negation fits to the residue of the prescribed integer $a$.
Its signed sum cannot vanish modulo six. Apply
Lemma~\ref{lem:toggle} to the graph with this single port to
choose the parity required by (1).

Suppose that the lift fails. Choose a negative circuit in each member
of the family $\mathcal C$ given by Lemma~\ref{r3.2}. Since $K-W$ is
balanced, each of these circuits meets $W$. By (L)(i), at most one
of them is contained in $W$. Every other such circuit uses two of the
three edges of $\delta_K(W)$. As the chosen circuits are vertex-disjoint,
at most one of them crosses this cut. Hence $|\mathcal C|\le2$.
Since every member has at least two exits, it follows from (5) that
\[
  8\le 12-|a|\le\sum_{C\in\mathcal C}(6-m(C))\le 4|\mathcal C|\le 8.
\]
Thus $|a|=4$ and both members have weight two. Neither contains the prescribed port, since its magnitude is four.
By bridgelessness each member has exactly two outgoing edges. No such cut splits $P$. Indeed it would use
both edges inside the bridgeless $P$, and its terminals would
stay connected through $K-P$. The same cut would persist in
$H=P+e$, a contradiction. Both members meet $W\subseteq P$,
so both would contain all of $P$, contrary to disjointness.

\medskip\noindent\textbf{Restoring all two-port pieces.}
Delete the pieces chosen for removal. In each remaining component set aside the selected leaves $W$, retaining each triple of severed ends as ports. The resulting graphs $R_j$ are connected and nonempty because $P-W$ preserves the connection between the ends of each retained $P$. Each triple lies in one $R_j$ and its leaf satisfies (L)(ii).

The exit count of any nonempty $X\subseteq V(R_j)$ is unchanged from $K$, since every cut link leaves a port. The set $X$ is proper in $K$ because at least one minimal shore was removed or had a leaf set aside. Hence it has at least two exits. If it has just two, it contains an entire minimal shore, but every such shore is missing at least one vertex. This proves the three-exit bound on each $R_j$ \emph{before} the triples are grouped. For a nonempty family, Corollary~\ref{r22.7} now gives (R).

If no $R_j$ remains, $K$ has no ports and the removed pieces form a
cycle, possibly a digon. Lemma~\ref{r5.2}(c) gives the required flow.
Otherwise, contract each removed piece and each remaining component
before setting aside its leaves. Every vertex corresponding to a removed
piece has degree two. By connectedness, the removed pieces form chains
joining the $R_j$, possibly with both ends in the same $R_j$.

By Lemma~\ref{r6.1}, we may restore all chains and leaves, even when
there are no chains. The resulting $6$-flow on $K$ is even at all the
original ports and has the prescribed value, if any, a contradiction.
\end{proof}

Theorem~\ref{r1.1} now follows from the bridge-tree construction in Section~\ref{sec:bridges}.

\clearpage
\noindent\textbf{Declaration of AI use.}
AI tools (OpenAI's ChatGPT and Codex) were used to explore proof strategies, develop and check
parts of the mathematical arguments, and assist in drafting and revising
the manuscript.

\medskip
\phantomsection

\end{document}